\documentclass{article}
\pdfoutput=1	%
\usepackage{fullpage}	%
\usepackage[breaklinks,hidelinks]{hyperref}
\hypersetup{
  pdftitle={Sets in Grounded Arithmetic},
  pdfauthor={Bryan Ford}}

\usepackage{amsmath}
\usepackage{amssymb}
\usepackage{amsthm}
\usepackage{booktabs}
\usepackage{longtable}	%

\newtheorem{thm}{Theorem}[section]
\newtheorem{cor}{Corollary}[section]
\newtheorem{lem}{Lemma}[section]
\newtheorem{rem}{Remark}[section]

\usepackage{times}
\usepackage{xspace}
\usepackage{cite}		%
\usepackage{bussproofs}
\usepackage{stmaryrd}
\usepackage[noabbrev,capitalize]{cleveref}
\usepackage{thmtools}
\usepackage{xstring}
\usepackage{graphicx}
\usepackage{subcaption}
\usepackage{nicematrix}		%
\usepackage{longtable}
\usepackage{pifont}

\usepackage{isabelle}
\usepackage{isabellesym}
\usepackage{pdfpages}
\usepackage{ragged2e}
\newcommand{\SNIP}[2]{\expandafter\newcommand\csname snippet--#1\endcsname{#2}}
\IfFileExists{snips.tex}{\input{snips}}{}

\newcommand{\GetSnip}[1]{%
    \ifcsname snippet--#1\endcsname%
        \csname snippet--#1\endcsname%
    \else%
        \PackageWarning{snips}{Snippet ``#1'' is undefined.}%
        \emph{Warning: Snippet ``#1'' is undefined.}%
    \fi%
}

\newcommand{\Snippet}[1]{{%
  \newcount\i
  \i=0
  \loop
    \GetSnip{#1-\the\i}%
    \advance \i 1
  \ifcsname snippet--#1-\the\i\endcsname
  \repeat
}}

\newcommand{\SnippetPart}[3]{{%
  \newcount\i
  \i=#1
  \loop
    \ifnum \i=#2
      \renewcommand{\isanewline}{}%
    \fi
    \GetSnip{#3-\the\i}%
    \advance \i 1
    \ifnum \i>#2 {}
    \else \repeat
}}

\hypersetup{breaklinks=true}

\newcommand{\com}[1]{}

\long\def\note#1{}	%

\newcommand{\eg}{e.g.,\xspace}

\newcommand{\ga}{GA\xspace}		%
\newcommand{\bga}{BGA\xspace}		%
\newcommand{\pga}{PGA\xspace}		%
\newcommand{\rga}{RGA\xspace}		%
\newcommand{\re}{r.e.\xspace}		%

\newcommand{\limp}{\rightarrow}		%
\newcommand{\liff}{\leftrightarrow}	%
\newcommand{\ldef}{\equiv}		%

\newcommand{\subs}[3]{[{#1}/{#2}]{#3}}

\newcommand{\kwstyle}[1]{\textbf{#1}\xspace}

\newcommand{\kifz}{\kwstyle{ifz}}

\newcommand{\typestyle}[1]{\textsf{#1}\xspace}
\com{	%
\newcommand{\tbool}{\typestyle{bool}}
\newcommand{\ttrue}{\typestyle{true}}
\newcommand{\tfalse}{\typestyle{false}}

\newcommand{\tnat}{\typestyle{nat}}

}%
\newcommand{\tbool}{\typestyle{B}}	%
\newcommand{\ttrue}{\typestyle{T}}
\newcommand{\tfalse}{\typestyle{F}}

\newcommand{\tnat}{\typestyle{N}}

\newcommand{\ctrue}{\ttrue}
\newcommand{\cfalse}{\tfalse}

\newcommand{\judgment}[1]{\textsf{ #1}}

\newcommand{\jbool}{\judgment{\tbool}}

\newcommand{\jnat}{\judgment{\tnat}}

\newcommand{\snull}{\emptyset}		%

\makeatletter
\newlength{\doublefracgap}
\DeclareRobustCommand{\doublefrac}[2]{%
  \mathinner{\mathpalette\doublefrac@{{#1}{#2}}}%
}
\newcommand{\doublefrac@}[2]{\doublefrac@@#1#2}
\newcommand{\doublefrac@@}[3]{%
  \ooalign{%
    \raisebox{\doublefracgap}{$\m@th#1\frac{#2}{\phantom{#3}}$}\cr
    \raisebox{-\doublefracgap}{$\m@th#1\frac{\phantom{#2}}{#3}$}\cr
  }%
}
\newcommand{\ddoublefrac}[2]{{\displaystyle\doublefrac{#1}{#2}}}

\makeatother

\newcommand{\irl}[1]{\ensuremath{\mathit{#1}}}		%

\newcommand{\infrule}[3][]{\cfrac{#2}{#3}\IfStrEq{#1}{}{}{\ \irl{#1}}}
\newcommand{\infeqv}[3][]{\ddoublefrac{#2}{#3}\IfStrEq{#1}{}{}{\ \irl{#1}}}
\newcommand{\infceqv}[4][]{\cfrac{#2\qquad}{}\ddoublefrac{#3}{#4}
				\IfStrEq{#1}{}{}{\ \irl{#1}}}

\newcommand{\pred}{\mathbf P}

\newcommand{\quo}[1]{\ulcorner{#1}\urcorner}

\newcommand{\tofn}[1]{\underline{#1}}

\crefname{thm}{Theorem}{Theorems}
\crefname{cor}{Corollary}{Corollaries}
\crefname{lem}{Lemma}{Lemmas}
\crefname{prop}{Proposition}{Propositions}
\crefname{defi}{Definition}{Definitions}
\crefname{rem}{Remark}{Remarks}
\crefname{exa}{Example}{Examples}

\providecommand{\oga}{OGA\xspace}
\providecommand{\rga}{RGA\xspace}

\providecommand{\hcode}{\mathrm{hcode}}
\providecommand{\hdec}{\mathrm{hdec}}
\providecommand{\godelnum}[1]{\ulcorner #1 \urcorner}
\providecommand{\den}[1]{\llbracket #1 \rrbracket}	%
\newcommand{\Vall}{\mathsf{V}}  %
\newcommand{\isnus}{\textunderscore\penalty3000\hskip0pt\relax}
\newcommand{\isn}[1]{\textsf{\begingroup\let\_\isnus#1\endgroup}}
\providecommand{\iga}{IGA\xspace}	%
\providecommand{\oiga}{OIGA\xspace}	%
\providecommand{\aga}{AGA\xspace}	%
\newcommand{\Mw}{M_{\omega}}		%
\providecommand{\ConO}{\mathit{Con}_{\mathrm{OGA}}}	%
\providecommand{\ConL}{\mathit{Con}_L}	%
\providecommand{\Tr}{\mathrm{Tr}}	%
\providecommand{\Trc}{\mathrm{Tr}^{\circ}}	%
\newcommand{\artifacttag}{\texttt{gset-}\allowbreak\texttt{2026-11-27}\xspace}	%

\title{Sets in Grounded Arithmetic}
\author{Bryan Ford\\EPFL}
\date{}	%

\begin{document}
\maketitle

\begin{abstract}
Grounded arithmetic is a family of proof systems in which a sentence
counts as true only when its truth is earned, by computation or by a
certificate.  This paper studies the sets such systems can build, as
codes for membership predicates, and asks which principles of set
theory they support and at what price.  Where membership is settled by
computation, the sets form a Boolean algebra, and the halting problem
factors into set operations plus two unbounded searches.  Hereditarily
settled sets keep foundation but lose complement, and
hereditariness is not even semi-decidable at PGA.  The decidedness rule of
OGA admits sentences that are decided yet independent, or \emph{fictions}.
Set-theoretic principles then sort
into facts, fictions and failures.  A transitive core built from
pairing, union, guarded replacement and an omega constructor is
$\Sigma_1$-complete and models four ZF axioms, while extensionality,
powerset and full separation fail under code identity.  By G\"odel's
second theorem, every membership in the union of $\{\emptyset\}$ at
the search through OGA's proof checker is a fiction, an artifact of
how the search is presented.  Over the Kripke universes that close
off a truth term, a union keyed to each level's proof checker,
applied to the singleton of the code of $0 = 1$, is a consistency tower.
Proof-grounded systems admit no fictions: every verdict is a
fact of the omega model or undecided; finite sets with extensionality
and $\Delta_0$-separation exist at RGA and above;
bivalence for Kleene's $\mathcal O$ costs a rung that is not
omega-sound; and the data fragment of Martin-L\"of type theory,
without recursor or dependent sums, has an interpretation in RGA whose
products stop where implication introduction does, which is
admissible exactly at a decided hypothesis.  Every theorem is
mechanized in Isabelle/HOL, and the appendices transcribe the main
proofs.
\end{abstract}

\newpage
\setcounter{tocdepth}{2}
\tableofcontents
\newpage

\section{Introduction}
\label{sec:intro}

Classical set theory asserts totalities that no computation could
survey: the set of all subsets, the union of all members, a universe
closed under everything.  This paper asks what set theory looks like
when truth must be earned.  It works in \emph{grounded arithmetic}
(GA), a family of paracomplete logics in which a statement may be
asserted only when a terminating computation, or a certificate, backs
it, so that paradoxes like the Liar harmlessly denote nothing rather
than trivializing the logic.  Sets are codes of membership predicates,
and the question for each classical principle is whether it holds,
in which form, and at what price.  The answer is one storyline in four
worlds of membership, set out in \cref{sec:bg:frame}: a decided world,
where computation settles membership; a fictional world, where a
decidedness rule admits sentences that are decided yet independent of
the system; a Kripke world, where closing off a truth term adds
verdicts that only a classical model backs; and a proof-grounded world,
where no fictions exist at all.  In the fictional world
set-theoretic principles sort into facts, fictions and failures, and
each fiction comes with the list of the open questions it rests on, in
the presentation at hand.

\paragraph{The decided world} (\cref{sec:gsets,sec:halting,sec:hered}).
Sets of numbers whose membership a terminating computation decides,
the pure grounded sets, form a Boolean algebra, complement included.
They are fewer than the recursive sets, since a grounded set needs a
derivable termination judgment.  The two readings of ``settled'',
computing the answer and certifying that an answer exists, coincide
under the disjunction property, and at \oga, which lacks that
property, the halting set is decided and not grounded.  The halting
problem factors into the set operations of this algebra plus two new
formers, the orbit of a state map and a binder that collects the
parameters at which a set is nonempty: a mechanized, structural form
of Kleene's normal form theorem, in which each new former escapes the
decidable on its own and the old ones provably do not.  Sets of sets
that are decided hereditarily get foundation for free, as the
induction principle of their inductive definition, while the
classical prohibitions arrive as theorems: no complement, no universal
set, Mirimanoff's paradox.  The collecting operations leak away for
recursion-theoretic reasons (a remark, not yet mechanized), and
hereditariness is not even semi-decidable (at \pga, which discharges
the diagonal interface the proof needs), so the theorems of no
effectively axiomatized system carve out the hereditary codes.

\paragraph{The fictional world}
(\cref{sec:fset,sec:graded,sec:universes,sec:zf}).  The system \oga\
adds one rule, \textsc{ati}: a universal whose instances are all
certified decided is itself certified decided.  Certificates become
abundant, and a certificate now promises that a question \emph{has} an
answer, not that \oga\ can produce it.  Here, and throughout,
``decided'' means that the certificate $\varphi \lor \neg\varphi$ is
derived, not that $\varphi$ or $\neg\varphi$ is; in the usual sense of
logic, in which a theory decides $\varphi$ when it proves $\varphi$ or
proves $\neg\varphi$, G\"odel's first theorem is untouched.  \oga\
contains Peano arithmetic and proves excluded middle for every
arithmetic sentence over a primitive recursive
matrix~\cite{oga-paper}.  So a fiction of
\oga\ is a sentence independent of \oga\ for which \oga\ proves
excluded middle, and what distinguishes a fiction from its negation
is whether it is true in the omega model $\Mw$.  Membership becomes three-valued,
affirmed, denied or fictional, and a certified diagonal set has a
fictional member whose value is a G\"odel-type sentence, obtained
from the halting diagonal.  Union, replacement and a powerset of
names return as total constructors; the union collects the affirmed
members of its members, which is the union in $\Mw$ over families
whose members are affirmed wherever true.  Equality comes in three
degrees of sameness, uniform, presumably equal and pointwise, and a machine-checked pair of
sets is pointwise equal but not uniformly equal: $\omega$-incompleteness
in set-theoretic form, with the pair's own equality sentence a fiction
priced at itself.  Adopting $\omega$-true fictions is safe, and an
adopted equality sentence transports membership in two sets, though
not the sets as members.  Every code lies in a certified universe
closed under the constructors, but in a degenerate sense: the
universes all have the certified codes as their members, up to the
seed.

A \emph{transitive core}, built from the empty set by pairing, union,
a guarded replacement and an $\omega$ constructor, is transitive and
$\in$-inductive, and on the affirmed side it agrees with $\Mw$: a
membership in a core set that is true in $\Mw$ is affirmed, which for
the core's $\Sigma_1$ membership formulas is $\Sigma_1$-completeness.
No transitive collection that contains $\{\emptyset\}$ and is closed
under the names-powerset is free of fictions, because certified
separation by a sentence that \oga\ neither proves nor refutes
produces one.  Over the core a
classical model satisfies pairing, union, infinity and foundation, and
under code identity extensionality, powerset and full separation fail.
The core's negative side is where G\"odel enters, through the union's
definition: the union finds its members by searching for \oga\
proofs.  \oga's consistency sentence is decided and neither derivable
nor refutable, a fiction of \oga.  At the search through \oga's proof
checker, \oga\ denies no membership in the union of a family with an
affirmed member, under two syntactic side conditions
(\cref{thm:union-undeniable}), so every membership in the union of
$\{\emptyset\}$, in the core built at that search, is a fiction,
unconditionally (\cref{thm:empty-union}).  The fiction comes from how
the union's search is presented, not from the search's key.  On the
core the provability key already agrees with $\Sigma_1$ truth.  A
search with the same hits that first rejects recognizably false codes
lets \oga\ deny every membership in $\bigcup\{\emptyset\}$, while a
G\"odel-style replacement over $\omega$ keeps a fictional member at
every search (\cref{thm:two-outcomes}).

\paragraph{The Kripke world} (\cref{sec:kripke}).  Over the Kripke
universes, the systems obtained by repeatedly closing off the truth
term of the companion paper on induction, a union keyed to a proof
checker is that paper's consistency tower in set clothing: at each
level its memberships are neither affirmed nor denied, and the next
level denies them.  The same levels add \emph{Kripke facts}, verdicts
on sentences that $\Mw$ does not value, such as the Liar's affirmation
at level~$1$; the closed-off model confirms them, by the level's
soundness.

\paragraph{The proof-grounded world} (\cref{sec:pg}).  The systems
\rga\ and \iga\ are \emph{proof-grounded}: sound for a semantics whose
certificates for true universals are their own derivations.  In every
such system there are no fictions and no Kripke facts, so every verdict
is an omega fact or the sentence is undecided.  Implication
introduction is admissible at a hypothesis exactly when the hypothesis
is decided, a restricted deduction theorem (argued; mechanized at a
value atom) that explains where rules
hold and their internalized sentences do not.  The hereditarily finite
sets keep extensionality and $\Delta_0$ separation as sentences at
every system with \rga's rules, while the $\in$-induction sentence
fails in \rga\ and \iga, as any internalized induction sentence at an
undecided universal does, numeric induction included (argued); the
failure is
one of logic, not of set theory.
Inductive predicates given by clause tables have introduction,
inversion and elimination into any formula motive in \iga, with
Kleene's $\mathcal O$ as an instance, but membership in $\mathcal O$ is
undecided at a limit code indexed by the halting problem and becomes
decided only at a rung that is not omega-sound.  An internal transitive
core has $\in$-induction as a rule of \iga.  The data fragment of
Martin-L\"of's type theory (the natural numbers, identity at data
indices, binary products and sums, and products over the numbers and
over identity, with no recursor and no dependent sum) has an
interpretation in \rga\ in which every rule is a derivation.  Its
products stop where the restricted deduction theorem does: under a
value atom, implication introduction at every conclusion is admissible
exactly when the atom is decided.  At the first Kripke universe a
shadow quantifier gives restricted quantification over undecided
domains, and Czajka's decidedness rule for that quantifier is
equivalent to \textsc{ati}.

The graded ZF table (\cref{sec:table}) assembles three of the worlds,
with the core model of \cref{sec:zf} beside them, into one balance
sheet, each classical axiom's verdict in each column with its evidence
class, and places the transitive core and the
hereditarily finite sets against Kripke--Platek and constructive set
theory.

\paragraph{Contributions.}  Every theorem is mechanized in
Isabelle/HOL.  The generic results are mechanized at \pga, \rga\ and
\iga, at \oga\ up to the propositional tier (\oga\ also instantiates
the predicate tiers \isn{ga\_pred} and \isn{ga\_predTI}), and at \bga\
for the computation tiers; one diagonal interface (\cref{sec:hered}) is
discharged at \pga\ only.  Several results are also stated for \rga\
and \oga\ directly.  The contributions, in the order of the paragraphs
above, are these:
\begin{itemize}
\item the decided world: the closure algebra and coincidence theory of
  pure grounded sets with per-theorem tier labels (\cref{sec:gsets}),
  the halting-reduction calculus (\cref{sec:halting}), and hereditary
  decided set theory (\cref{sec:hered});
\item the fictional world: three-grade membership and the totalized
  constructors (\cref{sec:fset}), graded equality and adoption
  (\cref{sec:graded}), the certified universal set, the transitive
  core and G\"odel's second theorem at \oga\ (\cref{sec:universes}),
  and the classical model over the core (\cref{sec:zf});
\item the checker-keyed union over the Kripke universes
  (\cref{sec:kripke});
\item the proof-grounded world (\cref{sec:pg}); and
\item the graded ZF table (\cref{sec:table}).
\end{itemize}
Appendix~\ref{sec:index} lists every cited result with its Isabelle
names, session and viewpoint.  Appendices~\ref{sec:app-grounded}
to~\ref{sec:app-pg} transcribe the headline proofs:
Appendix~\ref{sec:app-grounded} the grounded, halting and hereditary
sets, Appendix~\ref{sec:app-certified} the certified sets and graded
equality, Appendix~\ref{sec:app-core} the universes, the core and
G\"odel's second theorem, Appendix~\ref{sec:app-zf} the ZF model,
Appendix~\ref{sec:app-kripke} the Kripke universes, and
Appendix~\ref{sec:app-pg} the proof-grounded systems.

\paragraph{Reading the metatheory.}
Four kinds of claim appear below, and the paper labels them.  A
claim labeled \emph{a derivation in \oga} (or in another named system)
is something the named system itself derives.  A \emph{classical}
claim is a HOL theorem about a system, about its derivability relation
or about a model: something true of the system from outside, by
classical reasoning.  A rule (``if $\vdash a$ then $\vdash c$''), a
non-derivability and an equivalence between two derivability
statements are classical claims, even when each derivation they
mention is a derivation in the system.  A \emph{remark} is an
argument from the mechanized facts that is not itself mechanized as a
named theorem; its header or its sentence says ``argued''.  A
\emph{prediction} is a claim the paper expects but does not argue in
full; where the author recorded a confidence for a prediction, it is
given as a number between $0$ and $1$, the author's estimate that the
prediction is true.  The label ``classical'' is reserved for HOL
theorems.  The companion papers of the series call the
first kind of claim \emph{grounded}.  This paper names the system
instead, because here ``grounded'' already has a technical meaning: a
grounded set and a grounded membership are backed by a finite
terminating computation, and a derivation in \oga\ need not be so
backed.  Every theorem header names its kind after the Isabelle names
of the clauses it states.  The statuses of a sentence at a system
(affirmed, denied, fiction, undecided; omega fact, Kripke fact) are
classical claims in this sense and are defined in
\cref{sec:bg:frame}.  The verdict classes of the graded ZF table fit
these labels: classes (i) and (ii) are classical facts, some with a
derivation in a named system as a part, and class (iii), the table's
paper analyses, consists of remarks and predictions.

\paragraph{AI disclosure.}
The machine-checked proofs and the first drafts of this paper's text
were produced with substantial assistance from Claude models from
Anthropic, working under the direction and review of the author
(the \hyperref[sec:concl:ai]{AI Contribution Statement} after the
conclusion, and the artifact paragraph of
\cref{sec:concl}).

\Cref{sec:concl} lists the open items: bounded positive separation
and replacement over the core, the open rows over the Kripke
universes, and the collecting constructors of the internal core
without \textsc{ati}.  Among the further directions is the systematic
form of adoption, a rule that takes its warrant from a derivation.
The companion paper on G\"odel's theorems develops that
rule~\cite{goedel-paper}, and the companion paper on induction
measures the progression of systems it generates~\cite{iga-paper}.

\section{Background: Grounded Arithmetic}
\label{sec:bg}

This section collects what the rest of the paper assumes: the idea of
grounded deduction, the grounded arithmetic (GA) systems this paper
uses and how they stack, the judgments and vocabulary its theorems
use, the generic proofs behind the paper's early sections, and the
frame that organizes the whole paper: four worlds of membership and
the statuses a sentence can have in each.  Readers familiar with the
GA papers~\cite{ford24reasoning,ford25have} can skim the first three
subsections for the notation; the frame of
\cref{sec:bg:frame} is this paper's own.  No more than working
familiarity with computability (\eg halting, semi-decidability) is
assumed anywhere.

\subsection{Grounded deduction}
\label{sec:bg:grounded}

Grounded arithmetic starts from a computational discipline: a
statement may be asserted only when a terminating computation backs
it.  Terms denote computations; a term that computes forever simply
denotes no value, harmlessly, rather than being banished by a type
system or crashing the logic.  \ga\ adjusts the inference rules so
that every derivation tracks the termination evidence it rests on.
Terms are untyped.  The only typing is the derivable judgment that a
term denotes a number, read as termination, and it is derived by rules
that run the term's evaluation steps backward, from the numeral it
would reach to the term itself.  This principle is known as \emph{habeas quid}: one must first
provably ``have a thing'' of the appropriate kind before using it in
subsequent reasoning.

The resulting \ga\ formal systems are \emph{paracomplete}: for a
sentence whose backing computation never settles, neither the
sentence nor its negation is derivable, and no contradiction follows.
(GA does have \emph{explosion} in the series' sense, the rule that a
sentence and its negation together derive $0 = 1$.  What a paradox
fails to supply is the pair of derivations that the rule consumes.)
The Liar --- ``this sentence is false'' or $L \equiv \neg L$ --- is
the canonical example.  It explodes under classical proof by
contradiction, but in \ga\ it harmlessly denotes no value (true,
false, provable or refutable), because of the \emph{habeas quid}
precondition on proofs by contradiction.  Curry's paradox, ``if this
is true then pigs fly'' or $C \equiv C \limp P$, explodes even under
intuitionistic logic, and \ga\ defuses it with a \emph{habeas quid}
precondition on implication introduction: from a derivation of $\psi$
under the hypothesis $\chi$, the implication $\chi \limp \psi$ follows
only when $\chi$ is \emph{decided}, that is, when $\chi \lor \neg\chi$
is derivable.  This precondition recurs throughout the paper.  The
semantic idea behind both preconditions is grounded truth
(\cref{sec:related}), built into a working proof system rather than
a semantic analysis conducted from outside.

\subsection{The systems}
\label{sec:bg:systems}

The first four systems below form a ladder and carry most of this
paper's results, each extending the last by a distinct kind of expressive
commitment.  One further system, \iga, enters in
\cref{sec:kripke,sec:pg}.\footnote{The family includes further
systems.  \oiga\ is \iga\ with \textsc{ati}~\cite{iga-paper}.  The
adoption systems, among them \aga\ (\oga\ with the adoption rule),
come from the paper on G\"odel's theorems~\cite{goedel-paper}, and the
coinduction paper adds systems with greatest fixed
points~\cite{coind-paper}.  These systems appear in this paper only
in pointers and comparisons.}  The first two systems serve mainly as
generic homes for the paper's early results; \rga\ and \oga\ are
where this paper lives, and \cref{sec:fset,sec:graded,sec:universes,sec:zf}
are about \oga.

\emph{\bga\ (basic grounded arithmetic)} is the computation core:
natural-number terms with zero, successor, equality, and a branching
combinator; grounded evaluation; and the arithmetic of it.  \bga\ is
the natural home of the ``computed'' notions of \cref{sec:gsets},
anything a term can settle simply by evaluating.

\emph{\pga\ (propositional grounded arithmetic)} adds the grounded
propositional layer: negation, disjunction, and the
\emph{decidedness certificate}, the addition this paper leans on
hardest.  The certificate is a judgment asserting of a proposition
that it definitely has a yes-or-no answer.  In a paracomplete logic
this is real information (the Liar has no such certificate), and it
must be derived, not assumed.  \pga\ also proves the two
soundness-like properties that this paper's early sections consume:
\emph{numeral faithfulness} (distinct numerals are never provably
equal) and the \emph{disjunction property} (a derivable disjunction
has at least one derivable disjunct).

\emph{\rga\ (reflective grounded arithmetic)} extends \pga\ with
universal and existential quantification, to a full grounded
predicate logic, and is the first family member in which set theory
in this paper's sense becomes possible.  \rga\ can \emph{represent}
computations inside itself: every primitive recursive function
arrives as a term, and every unbounded search as a formula.
Representation is what lets formulas serve as membership predicates
for coded sets.  The price of staying grounded is the wall of
\cref{thm:wall}: \rga's certificates never outrun groundedness, so
the search-shaped membership predicates that the collecting
operations of set theory produce cannot in general be certified in
\rga.  In the vocabulary of the later papers, \rga\ is
\emph{proof-grounded}: it is sound and complete for a
certificate-grounded semantics, with \rga's own proofs as the
certificates of its true universals~\cite{rga-paper,iga-paper}.

\emph{\oga\ (omega grounded arithmetic)} extends \rga\ by exactly
one rule, \textsc{ati}, the decidedness rule for universals: if every
instance of a universal statement is certified decided, then the
universal itself is certified decided.  One schematic derivation
covers the instances, so the rule is finitely stated.  Under
\textsc{ati} decidedness certificates become abundant, covering the
search-shaped predicates that \rga\ must refuse.  The certificate's
promise weakens accordingly: it now guarantees that a question
\emph{has} an answer, but not that \oga\ can \emph{produce} it.  So
\oga, alone among the four systems, gives up the disjunction property
and hosts sentences that are certified decided yet neither provable
nor refutable.  In the later papers' vocabulary \oga\ is
\emph{omega-grounded}: it is sound for the omega model $\Mw$ of
\cref{sec:bg:vocab}, for which \rga\ is sound as well, and it has no
certificate-grounded semantics at all
(classical)~\cite{oga-paper,iga-paper}.  \oga\ contains Peano
arithmetic, and on arithmetic sentences it is classical: it proves
excluded middle for every arithmetic formula over a primitive
recursive matrix (classical)~\cite{oga-paper}.  To keep a
semantic account of its undecided-but-certified sentences, \oga\
comes with a \emph{value semantics}, recalled in
\cref{sec:bg:vocab}.  The companion papers on \rga~\cite{rga-paper}
and \oga~\cite{oga-paper} develop both systems and the value
semantics in full; this paper uses them as given.

\emph{\iga\ (inductive grounded arithmetic)} is \rga\ with a rule of
\emph{ground induction}: induction along any least fixed point that
the system proves a number to belong to~\cite{iga-paper}.  \iga\ is
proof-grounded, like \rga.  Above \iga\ the companion paper on
induction builds a tower of \emph{Kripke universes}, the systems
obtained by repeatedly closing off \iga's truth term
(\cref{sec:kripke}).  A \emph{rung} is a rule added above \iga\ in
this way: \textsc{ati}, a closing-off, or a bivalence rule such as the
\emph{class rung} of \cref{sec:pg:w}.

\subsection{Judgments, notation and vocabulary}
\label{sec:bg:notation}

Four judgment forms carry every theorem in this paper.
$\snull \vdash \varphi$ asserts that $\varphi$ is derivable from no
hypotheses (hypotheses, when present, are written to the left of
$\vdash$).  $t\,\jnat$ asserts that the term $t$ denotes a natural
number: its computation terminates on a numeral.  $\varphi\,\jbool$
is the decidedness certificate, and by definition it is the
disjunction $\varphi \lor \neg\varphi$; a sentence with a derivable
certificate is \emph{decided}.  ``Decided'' is a proof-theoretic notion
here, distinct from algorithmic decidability, and distinct from the
usual sense in logic, in which a theory decides $\varphi$ when it
proves $\varphi$ or proves $\neg\varphi$: a decided sentence has its
certificate $\varphi \lor \neg\varphi$ derived, not necessarily
$\varphi$ or $\neg\varphi$.  G\"odel's first theorem is untouched, and
the gap between the two senses is the subject of the paper.  And $\tofn a$ is the \emph{numeral} of
$a$: the formal name of that number ($\mathbf 0$ with $a$
successors).  Substitution $\subs{\tofn a}{0}{t}$ plugs the numeral
into a term or formula's free variable (variables are numbered, de
Bruijn style, rather than named; variable $0$ is the paper's standing
\emph{membership slot}).  The branching combinator $c \mathbin{\kifz}
a : b$ evaluates to $a$ if $c$ computes to zero, else to $b$.

\label{sec:bg:vocab}
The later sections use the following vocabulary, collected here so
that each term has one definition.
\begin{itemize}
\item \emph{Connectives and terms.}  Negation and disjunction are
  primitive; conjunction is $\neg(\neg\chi \lor \neg\psi)$, and
  implication is material: $\chi \limp \psi$ is by definition
  $\neg\chi \lor \psi$, so $\chi \limp \chi$ is the decidedness
  certificate of $\chi$.  In \rga\ and above, $t \cdot u$ is application and $\lambda$ binds the variable
  $\mathbf v_0$; ${\uparrow} t$ is $t$ with its free variables shifted
  past one new binder.
\item \emph{Computed facts.}  A closed formula that \rga's operational
  semantics, \emph{grounded evaluation}, evaluates to true or to false
  by a finite computation, with no proof involved, is a computed fact.
\item \emph{The gated universal and its atoms.}  In \rga\ and above,
  universal quantification is an operator $\mathbf A$ applied to a
  family $u$: $\mathbf A \cdot u$ says that every instance $u \cdot
  \tofn n$ holds, and its decidedness may itself be certified (in
  \oga, by \textsc{ati}).  A formula of this form is
  \emph{universal-headed}.
\item \emph{The omega model} $\Mw$ is the intended model of
  computation.  It is \emph{partial}: it gives a closed term at most
  one value, and some terms have none.  A universal-headed sentence is
  true in $\Mw$ when every numeral instance is true and false when
  some instance is false, so a universal over a family with a
  valueless instance may have no value.  A sentence is
  \emph{$\omega$-true} when it is true in $\Mw$.
\item \emph{The value semantics of \oga.}  Every formula built by
  negation and disjunction from computed facts and from
  universal-headed formulas that \oga\ decides receives a value in a
  Boolean algebra.  Each decided universal-headed formula is an
  \emph{atom} of the algebra, a free generator, whether or not \oga\
  proves it.  A formula's \emph{pedigree} is the set of atoms its
  value depends on that are fictions in the sense of
  \cref{sec:bg:frame}.  The pedigree is computed from the formula's
  presentation: two formulas that \oga\ proves equivalent can have
  different pedigrees (\cref{sec:fset:grades}).
\item \emph{The searches.}  The union and the powerset of
  \cref{sec:fset} find members by searching for \oga\ proofs.  The
  constructions are stated once, for any primitive recursive search
  whose hits are exactly \oga's theorems, and the development has two
  such searches: the \emph{original search}, built on \oga's
  derivation relation, and the \emph{checker search}, built on \oga's
  proof checker (\cref{sec:universes:negative}).  The constructions,
  their specification theorems and the transitive core's laws of
  \cref{sec:universes:core} are proved once for any such search, and
  hold at both.  The powerset's completeness and the universes are
  stated at the original search, and the fiction of the core's union
  of $\{\emptyset\}$ is proved at the checker search.
\item \emph{The ex falso transformer} of the companion paper on
  G\"odel's theorems is a primitive recursive map that turns a checked
  proof of $0 = 1$ into a checked proof of any given
  sentence~\cite{goedel-paper}.
\item \emph{Grounded}, unqualified, is a technical word here: a
  grounded set is one whose membership a terminating computation
  decides (\cref{sec:gsets}), and a grounded membership is one that a
  finite computation establishes (\cref{sec:fset:grades}).  The word
  \emph{grade} is reserved for the status axis of
  \cref{sec:bg:frame} (affirmed, denied, open); the adjective
  \emph{graded}, as in graded equality, says that a notion is
  stratified into finitely many levels, indexed by the kind of
  evidence behind an assertion.  Neither carries fuzzy-logic degrees
  of truth, and no monoid or semiring indexes them as in graded type
  systems.
\end{itemize}

\subsection{Generic proofs and the tier ladder}
\label{sec:bg:tiers}

Nearly every result in \cref{sec:gsets,sec:halting,sec:hered} is
proved once, not once per system.  In the Isabelle/HOL formalization,
each bundle of assumed inference rules is a \emph{locale}, a named
abstract interface, and a concrete system \emph{instantiates} a locale
when the formalization proves that the system's rules satisfy the
locale's assumptions; every theorem over the locale then holds for the
system.  The locales form a ladder tracking the family:
\isn{ga\_comp\_rules} (computation and equality, the \bga\ layer),
\isn{ga\_comp\_rules\_faithful} (adding numeral faithfulness),
\isn{ga\_comp} and \isn{ga\_comp\_faithful} (adding the
representation of the recursive functions by terms), \isn{ga\_prop}
(the propositional layer with certificates, the \pga\ layer), and
\isn{ga\_prop\_honest} (adding the disjunction property), with finer
intermediate interfaces where results need them.  Above \isn{ga\_prop}
sit the predicate tiers \isn{ga\_pred} (both quantifiers) and
\isn{ga\_predTI} (adding the decidedness rules for the quantifiers,
the interface form of \textsc{ati}).  Each theorem in the
generic sections carries its \emph{tier label}, the weakest locale at
which it is proved, so the reader can see how little logic a result
needs, and any future system that instantiates that locale inherits
the theorem outright.

\Cref{tab:tiers} lists the instantiations, which the paper's claims
follow.  \pga, \rga\ and \iga\ instantiate every interface of the
ladder through \isn{ga\_prop\_honest}.  \oga\ instantiates the
computation interfaces and \isn{ga\_prop}, but not
\isn{ga\_prop\_honest}, since it lacks the disjunction property; it
also instantiates both predicate tiers.  \bga\ instantiates
\isn{ga\_comp\_rules}, \isn{ga\_comp} (with its universal standard
library) and numeral faithfulness.  So every generic result of
\cref{sec:gsets,sec:halting,sec:hered}, all of which sit at
\isn{ga\_prop\_honest} or below, is mechanized at \pga, \rga\ and
\iga, those at \isn{ga\_prop} and below also at \oga, and those at the computation tiers also at \bga.  The
diagonal interface \isn{hered\_selfref} of \cref{sec:hered:transcend} is
discharged at \pga\ only, and its results are labeled accordingly.
Some results of \cref{sec:gsets,sec:halting} are also stated for \rga\
and \oga\ directly; each says so.

\begin{table}[t]
\centering
\small
\begin{tabular}{@{}ll@{}}
\toprule
System & Interfaces instantiated \\
\midrule
\bga & \isn{ga\_comp\_rules}, \isn{ga\_comp}, numeral faithfulness \\
\pga & \isn{ga\_comp\_rules}, \isn{ga\_comp\_rules\_faithful},
  \isn{ga\_comp}, \isn{ga\_comp\_faithful}, \isn{ga\_prop},
  \isn{ga\_prop\_honest} \\
\rga & as \pga, and \isn{ga\_pred} \\
\iga & as \pga\ (\isn{ga\_pred} open) \\
\oga & as \pga\ without \isn{ga\_prop\_honest}; \isn{ga\_pred},
  \isn{ga\_predTI} \\
\bottomrule
\end{tabular}
\caption{The tier interfaces each system instantiates (classical;
sessions \isn{GD} for \bga\ and \pga, \isn{OGA} and \isn{GA\_Tiers}
for \oga, \isn{GA\_Tiers} for \rga\ and \iga).  \oga\ never
reaches \isn{ga\_prop\_honest}: it has no disjunction property.}
\label{tab:tiers}
\end{table}

From \cref{sec:fset} onward the paper
is no longer generic: the results are \oga's, depending on
\textsc{ati}, and the boundary is marked where it is crossed.

\subsection{The frame: four worlds and the statuses of a sentence}
\label{sec:bg:frame}

The paper tells one story, in four worlds of membership.  Each world
is a discipline for what may count as a member, and each is defined
by what settles a membership question.
\begin{enumerate}
\item \emph{The decided world} (\cref{sec:gsets,sec:halting,sec:hered}):
  membership is settled by computation, or by a decidedness
  certificate that the disjunction property turns into an answer.
    Every system of the family hosts it, and its theorems are proved
  over the generic interfaces of \cref{sec:bg:tiers}.  Its sets form a
  Boolean algebra, the halting problem factors into its
  set operations, and its hereditary sets keep foundation.
\item \emph{The fictional world}
  (\cref{sec:fset,sec:graded,sec:universes,sec:zf}): \textsc{ati}
  certifies decidedness without supplying the answer, so in \oga\ a
  sentence can be decided yet independent of \oga.  Such a sentence is
  a \emph{fiction}.  Set-theoretic principles there sort into facts,
  fictions and failures; a transitive core keeps the facts, and
  G\"odel's second theorem supplies the core's fictions, through a
  union that finds its members by searching for \oga\ proofs.
\item \emph{The Kripke world} (\cref{sec:kripke}): the Kripke
  universes close off a truth term, and some of their verdicts are
  backed by the closed-off model rather than by $\Mw$.  A system is
  \emph{Kripke-grounded} when a Kripke universe warrants it: it is
  sound for the closed-off model at its level.  Whether such a system
  is also omega-sound, or proof-grounded, are separate questions, and
  the three kinds (proof-grounded, omega-grounded, Kripke-grounded)
  are separate axes rather than a partition.  It is the thinnest of
  the four worlds: its set theory so far is one construction, a union
  keyed to a proof checker, which is a consistency tower in this
  world.
\item \emph{The proof-grounded world} (\cref{sec:pg}): \rga\ and \iga\
  without any rung.  There are no fictions, and every verdict is a
  fact of $\Mw$.  The second half is a consequence of the
  certificate semantics in the sense of \cref{sec:pg:status}, which makes every theorem true in $\Mw$
  (\isn{gs\_omega\_true}), and not of the disjunction and witness
  properties alone, which by themselves do not entail omega-soundness.
  Implication introduction is admissible at a
  hypothesis exactly when the hypothesis is decided, a restricted
  deduction theorem that separates the rules that hold there from
  their internalized sentences.
\end{enumerate}
The worlds are disciplines, not a partition of the systems: \rga\
hosts both the decided world and the proof-grounded one.

Every world is described with one vocabulary of \emph{statuses},
relative to a system's derivability, on two axes.

\emph{The grade} of a sentence $\varphi$ at a system is
\emph{affirmed} when the system derives $\varphi$, \emph{denied} when
it derives $\neg\varphi$, and \emph{open} when it does neither.  An
open sentence is a \emph{fiction} when the system derives its
decidedness certificate $\varphi \lor \neg\varphi$, and
\emph{undecided} when it does not.  In \oga\ a fiction built from
computed facts and decided universal-headed formulas also carries a
value in the algebra of atoms, and every fictional membership of
\cref{sec:fset} is of that kind; at a Kripke universe there is no
valuation layer, and there ``fiction'' means exactly decided and open.

\emph{The provenance} says what backs a sentence from outside the
system.  An affirmed or denied verdict is an \emph{omega fact} (or
simply a \emph{fact}) when $\Mw$ confirms it, and a \emph{Kripke fact}
when $\Mw$ gives the sentence no value.  At a Kripke universe the
closed-off model of \cref{sec:kripke} then confirms a Kripke fact, as
a consequence of the level's soundness for that model
(\cref{sec:kripke:status}).  A fiction has no verdict to
confirm, and its provenance is its value in $\Mw$: an
\emph{$\omega$-true} fiction or an \emph{$\omega$-false} one.  In an
omega-grounded system a certificate is $\omega$-true, so a fiction
of \oga\ has a value in $\Mw$, and of a certified sentence and its
negation exactly one is $\omega$-true (\cref{thm:omtrue-one}).  The
status of a fiction is symmetric under negation: $\varphi$ is a
fiction exactly when $\neg\varphi$ is.  What separates them is
provenance.  The paradigm fictions of this paper, the consistency of
\oga\ and the totality sentences of \cref{sec:fset}, are
$\omega$-true, and their negations are $\omega$-false fictions.

The worlds fill different cells.  In the decided world, at a sound
system with the disjunction property, every membership of a decided
set is affirmed or denied, an omega fact.  The
fictional world adds fictions, $\omega$-true and $\omega$-false.  The
Kripke world adds Kripke facts, and a further property, \emph{split},
that \cref{sec:kripke:status} defines.  The proof-grounded world has
only omega facts and undecided sentences (\cref{thm:pg-status}).  A
status is itself a classical claim about a system, in the labels of
\cref{sec:intro}: that $\varphi$ is a fiction of \oga\ says that \oga\
derives $\varphi \lor \neg\varphi$ (a derivation in \oga) and derives
neither $\varphi$ nor $\neg\varphi$ (classical).

\section{Pure Grounded Sets}
\label{sec:gsets}

\providecommand{\indic}[1]{\mathopen{[\![}#1\mathclose{]\!]}}

In an ordinary set theory a set may be specified by any property at
all, whether or not one could ever check it.  Grounded arithmetic
takes the opposite stance: truth has to be \emph{earned} by a
terminating computation, so a collection deserves to be called a set
only to the degree that some computation can settle what belongs to it
(\cref{sec:bg} recalls the grounded-arithmetic setting).  This section
develops the sets whose membership a computation settles cleanly --- the
pure grounded sets --- and shows that they enjoy the full algebra one
expects of decidable sets, complement included.

Membership can be settled in two different senses, and keeping the two
apart is the thread that runs through the whole paper.  A computation
may settle membership by \emph{computing} an answer --- returning $1$
for ``in'' and $0$ for ``out'' --- or by carrying a \emph{certificate}
that the membership question is decidable, a proof-level guarantee that
the question has a definite yes-or-no answer even if the computation
that produces it is never run.  For well-behaved systems the two senses
pick out exactly the same sets.  They can also come apart, and where
they do is precisely where the paper's ``fictions'' begin
(\cref{sec:fset}).  This section treats the computing sense first, then
the certificate sense, then the theorem that unites them.

A word on scope.  Everything in this section, and in
\cref{sec:halting,sec:hered}, is proved once over a generic interface
and applies to every system that instantiates the interface, from
\bga\ through \oga, \emph{except where otherwise noted}.  The
instantiations are those of \cref{sec:bg:tiers}: every result at
\isn{ga\_prop\_honest} is mechanized for \pga, \rga\ and \iga, those
at \isn{ga\_prop} also for \oga, and those at the computation tiers
also for \bga.  The results stated for \rga\ and \oga\ directly say
so.  The exceptions are deliberate and are flagged
as they arise; the first, the hinge of the whole paper, appears at the
end of this section, where one of its theorems is exactly what \oga\
declines to satisfy.

\subsection{The computed dimension}
\label{sec:gsets:computed}

Fix a domain of discourse that can be coded as numbers: a type whose
elements each have a numeral code, so that an element $a$ is named
inside the logic by its \emph{numeral} $\tofn a$ --- the object-language
term $\mathbf 0$ with $a$ successors applied, the formal name of the
number~$a$.  A subset $S$ of that domain is a \emph{grounded set} when a
single program-like term decides its membership indicator: substituting
the code of any element for the term's one free variable yields a value
provably equal to $\tofn 1$ for members and $\tofn 0$ for non-members.

This is the value-form (computed) reading of decisiveness.  It lives
already at the bottom of the tier ladder of \cref{sec:bg:tiers}, the
locale \isn{ga\_comp\_rules} of computation and equality, which has no
logical connectives.  Concretely, writing $\snull \vdash \phi$ for ``$\phi$ is derivable from
no hypotheses'' and $t\,\jnat$ for the judgment that the term $t$
denotes a natural number (its computation terminates on a numeral), a
set $S$ is a grounded set (\isn{gset}) if some term $t$ meets two
conditions:

\begin{itemize}
\item a \emph{schematic termination} judgment
  $\mathbf v_0\,\jnat \vdash t\,\jnat$ --- under the single hypothesis
  $\mathbf v_0\,\jnat$ that its free variable stands for some natural,
  $t$ provably denotes a natural.  \emph{Schematic} means one uniform
  derivation, valid for the free variable as such, rather than a
  separate proof for each numeral.
\item a family of \emph{value equations}
  $\snull \vdash \subs{\tofn a}{0}{t} = \tofn{\indic{a \in S}}$ for
  every element $a$, where the substitution $\subs{\tofn a}{0}{t}$ plugs
  the numeral $\tofn a$ into the term's free variable (variable $0$, in
  the de Bruijn convention that numbers variables rather than naming
  them), and $\indic{a\in S}$ is $1$ if $a \in S$ and $0$ otherwise.
\end{itemize}

\noindent
Dropping the uniform termination judgment and keeping only the value
equations gives the \emph{pointwise} variant \isn{gset\_pw}.  So every
grounded set is pointwise grounded, by definition.  A
grounded set is exactly a domain on which
the membership test is a \emph{grounded total function}
(\isn{gtf}) --- a term with the same schematic-termination judgment
whose computed values track the function on all codes --- and
grounded total functions compose.

A grounded set is recursive, since its term computes the membership
indicator, but ``grounded'' is a stronger demand than ``recursive.''
A grounded set needs a \emph{derivable} termination judgment, and a
system derives only some of the termination facts that hold.

\begin{thm}[Grounded is stronger than recursive;
  \isn{gset\_proper\_subclass}; classical]
\label{thm:gset-proper}
At \bga\ with its universal standard library, some recursive set of
numbers is not a grounded set.
\end{thm}

\noindent
The library is the locale \isn{bga\_univ}.  The witness is a diagonal against a census of all pairs
of a term and a derivation certifying the term's termination: each
grounded set is a row of the census, and the flipped diagonal is
recursive yet differs from every row.  So the grounded sets are a
proper subclass of the recursive sets, and the algebra below is the
algebra of that subclass.  \Cref{thm:gset-proper,thm:cantor} are
mechanized instances of a standard fact: the functions that a sound,
effectively axiomatized theory proves total form a proper subclass of
the total recursive functions, and no such function enumerates them
all.

The same flip, run against a single certified enumeration instead of
the census, stays inside the grounded sets: Cantor's diagonal is a
theorem of the decided world.

\begin{thm}[Cantor on certified enumerations;
  \isn{no\_certified\_enumeration\_onto},
  \isn{rga\_no\_certified\_enumeration\_onto}; classical]
\label{thm:cantor}
At \isn{ga\_comp}: for every binary program certified as a
grounded total function of two arguments, every row of the
enumeration it defines is a grounded set, and some grounded set
differs from every row.
\end{thm}

\noindent
The missed set is the flipped diagonal, computed by the branching
combinator below.  The census escapes the grounded sets because it
ranges over every certificate at once; one certified enumeration is
beaten by a grounded set.

\subsection{The closure algebra}
\label{sec:gsets:closure}

Grounded sets are closed under the full Boolean algebra of operations.
Each closure is witnessed by a term assembled with the branching
combinator $\kifz$: the term $c \mathbin{\kifz} a : b$ evaluates to $a$
when $c$ computes to zero and to $b$ otherwise, which is all one needs
to combine indicator computations.  All of the following hold at the
bottom locale \isn{ga\_comp\_rules}.

\begin{thm}[Closure algebra; \isn{gset\_compl},
  \isn{gset\_vimage}; classical]
\label{thm:gset-closure}
Over any codable domain:
\begin{enumerate}
\item the empty set is grounded, as are every
  singleton and unordered pair;
\item if $S$ and $T$ are grounded, so are $S \cup T$,
  $S \cap T$, and the complement $-S$; and
\item if $f$ is a grounded total function and $S$ is grounded, then the
  preimage $f^{-1}(S)$ is grounded.
\end{enumerate}
\end{thm}

The complement clause is the one to keep in view.  Its witnessing term
simply flips the indicator --- $t \mathbin{\kifz} \tofn 1 : \tofn 0$,
returning $1$ where $t$ returned $0$ and vice versa --- so nothing about
the size of the ambient domain obstructs it, and the pure grounded sets
carry an unrestricted complement relative to the whole domain.
\Cref{sec:hered} is where that clause is lost: heredity will forbid
exactly the domain-facing complement that \cref{thm:gset-closure} grants
here.

\subsection{The semi-decided faces}
\label{sec:gsets:semi}

A weaker notion asks only for a one-sided witness.  A set $S$ is
\emph{semi-grounded} (\isn{sgset}) if some well-formed formula
asserts membership exactly on the positive side: the formula is provable
for every element of $S$, with nothing promised for elements outside
it.  This is the set-theoretic face of a semi-decidable (recursively
enumerable) property --- one whose members can be confirmed but whose
non-members need not be.  A grounded set has both semi-decided faces at
once.

\begin{lem}[Both faces are semi-decided; \isn{gset\_imp\_sgset},
  \isn{gset\_imp\_co\_sgset}, \isn{rga\_gset\_imp\_sgset}; classical]
\label{lem:gset-sgset}
If $S$ is grounded then $S$ is semi-grounded
and so is its complement $-S$.
\end{lem}

The witnessing formula is the value equation $t = \tofn 1$ for $S$, and
$t = \tofn 0$ for its complement.  Reading a proof of such an equation
back into membership consumes one mild soundness fact, \emph{numeral
faithfulness}: that distinct numerals are never provably equal, so in
particular $\snull \vdash \tofn 1 = \tofn 0$ is not derivable.  Without
it a proof on a non-member could compose the two value equations into
exactly that forbidden equation.  These two results therefore sit one
step up the ladder, at \isn{ga\_comp\_rules\_faithful} (the locale
\isn{ga\_comp\_rules} augmented with numeral faithfulness).  Numeral
faithfulness is a fragment of soundness that every consistent GA
system supplies.  Its successor rules derive $0 = 1$ from an equation
between distinct numerals, so faithfulness follows from the classical
theorem that the system is consistent (for \rga, that theorem is in
the \rga\ paper~\cite{rga-paper}).

At \rga\ and at \oga\ the semi-grounded sets are a familiar class.

\begin{thm}[Semi-grounded is recursively enumerable;
  \isn{rga\_gcr\_sgset\_iff\_re}, \isn{oga\_sgset\_iff\_re},
  \isn{rga\_gcr\_gset\_imp\_recs}, \isn{oga\_gset\_imp\_recs};
  classical]
\label{thm:sgset-re}
At \rga\ and at \oga, a set of numbers is semi-grounded if and only
if it is recursively enumerable, and every grounded set is recursive.
\end{thm}

\noindent
Both facts are stated for the two systems directly, in the
generic predicates (the earlier written-out form at \rga\ is
\isn{rga\_sgset\_iff\_re}).  The diagonal halting set $K$ is
recursively enumerable and not recursive, so at both systems it is
semi-grounded and not grounded (\cref{cor:halting-set}).

\subsection{The decided dimension and its coincidence}
\label{sec:gsets:decided}

The second sense of settling membership needs one more ingredient in the
logic: a way to certify that a proposition is decidable.  Once the
system carries the boolean-certificate judgment $t\,\jbool$ --- read
``$t$ is a decidable proposition,'' one that definitely holds or
definitely fails --- decisiveness acquires its certificate reading.
This judgment first exists at the locale \isn{ga\_prop}, the tier
of the propositional systems (\pga\ onward).  A set $S$ is
\emph{decided} (\isn{dgset}) if some formula $\varphi$ is
schematically boolean, $\mathbf v_0\,\jnat \vdash \varphi\,\jbool$, and
membership matches provability of its instances,
$a \in S \liff \snull \vdash \subs{\tofn a}{0}{\varphi}$.  The
definition is deliberately one-sided: it demands provability on the
positive side only, asking nothing of non-members beyond the shared
decidability certificate.  That asymmetry is what will later let a set
be decided without being grounded (\cref{thm:dgset-not-gset}).

Below one further assumption the computing and certificate senses
coincide.

\begin{thm}[Computed and decided coincide;
  \isn{gset\_iff\_dgset}, \isn{rga\_gset\_iff\_dgset},
  \isn{gi\_gset\_iff\_dgset}; classical]
\label{thm:gset-iff-dgset}
Assuming the empty-context disjunction property
($\snull \vdash a \lor b$ implies $\snull \vdash a$ or
$\snull \vdash b$) together with numeral faithfulness --- the locale
\isn{ga\_prop\_honest} --- a set is grounded if and only if it is
decided: $\isn{gset}\;S \liff \isn{dgset}\;S$.
\end{thm}

The \emph{disjunction property} in the hypothesis is the requirement
that a proof of an alternative $a \lor b$ can always be converted into a
proof of one specific side --- the system never establishes ``$a$ or
$b$'' without being able to say which.  Given it, the proof runs both
ways.  The forward direction builds the certificate
$\varphi := (t = \tofn 1)$ and reads members off the value equation; the
converse takes each element's decidability certificate, splits it by the
disjunction property into a proof of membership or a proof of
non-membership, and repackages the outcome into a computed indicator
through the branching combinator.  The uniform termination judgment
of that indicator needs no disjunction property: it follows from the
schematic certificate by a case analysis made under hypotheses.  The
disjunction property is consumed only by the value equations, one
numeral at a time (Appendix~\ref{sec:app-g-coincide}).  For \pga, \rga\
and \iga, which instantiate the interface, the computed and decided
sets are the very same objects (\isn{rga\_gset\_iff\_dgset},
\isn{gi\_gset\_iff\_dgset}).  \bga\ lies below the certificate tier, so
the question does not arise there.  \oga\ is the section's promised
exception, the ``otherwise noted''.  It instantiates \isn{ga\_prop} but
not \isn{ga\_prop\_honest}, since it declines the disjunction property,
and the gap opens: at \oga\ the halting set is decided in the generic
sense and not grounded (\isn{oga\_gp\_dgset\_not\_gset}), a mechanized
witness that both the hypothesis and the conclusion of
\cref{thm:gset-iff-dgset} fail there (\cref{thm:dgset-not-gset}).  The
gap is not a defect to be repaired.  It is where the fictions of
\cref{sec:fset} live.

\subsection{Portability}
\label{sec:gsets:portability}

Every generic result above is stated over one of the locales and so
assumes only that membership is backed by a real computation, and
nothing about any particular system's extra powers.  Each result
transfers to any system that instantiates the relevant locale, per
the convention set at the start of the section.  The hypotheses of
\cref{thm:gset-iff-dgset} are themselves theorems of the systems that
satisfy them: \rga, for instance, has its disjunction property and
its numeral faithfulness as classical theorems, earned properties and
not axioms, which is why a system like \oga\ can coherently decline
one of them.  \iga\ has the disjunction property and extends
\rga~\cite{iga-paper}, and the coincidence holds there
(\isn{gi\_gset\_iff\_dgset}).

The grounded sets of this section are sets of numbers, so membership
chains do not yet arise; they arrive with the sets of sets of
\cref{sec:hered}, whose hereditary discipline is an inductive
definition and so well-founded.  Reading that definition
coinductively instead, so as to admit a Quine atom (a set that is its
own sole member, $x = \{x\}$), would give a non-well-founded grounded
set theory in the style of Aczel.  The coinduction paper's greatest
fixed points in GA~\cite{coind-paper} are the machinery such a reading
would use; this paper leaves that direction to future work.

\section{The Halting-Reduction Calculus}
\label{sec:halting}

This section puts the grounded sets of \cref{sec:gsets} to work on
the halting problem.  Its slogan is the classical one:
\emph{semi-decidable = decidable plus one unbounded search}.  The
calculus below is a mechanized, structural form of Kleene's normal
form theorem, written in set notation over the syntax of primitive
recursive (p.r.) functions: every halting question factors into four
set formers, two with the shapes of the closure algebra of
\cref{thm:gset-closure} and two new ones that carry the only unbounded
searches.  The calculus is recursion theory in HOL, with no
assumption about any logic.  Its bridges to grounded sets are the
theorems of \cref{sec:halting:bridge}.  Appendix~\ref{sec:app-g-grammar}
transcribes the grammar, the master reduction, the two normal forms
and the escape theorems.

\subsection{The grammar and the master reduction}
\label{sec:halting:master}

A p.r.\ function arrives as an \emph{index}, a finite tree $i$
recording how it was built from initial functions by substitution and
primitive recursion, with $\den i$ the binary function it denotes.  A
partial computation is a total p.r.\ \emph{step function}
$\mathit{sf}$, with $\mathit{sf}\;x\;y$ the state after $y$ steps on
input $x$ and $0$ meaning ``still running'', so the computation halts
at $x$ when its \emph{positivity set} $\{y \mid \mathit{sf}\;x\;y >
0\}$ is nonempty.  The calculus has \emph{labels}, p.r.\ functions of
a parameter $p$ and a point $t$ built from pairing, projections,
arithmetic and calls $\mathsf F\,j$ to the functions of other indices,
and four formers of sets, read at a parameter $p$:
\[
  \begin{array}{rcl}
  \den{\mathsf{Pos}\,\ell}_p &=& \{t \mid \den\ell\,p\,t \neq 0\},\\
  \den{\mathsf{Vimage}\,\ell\,e}_p &=& \{t \mid \den\ell\,p\,t \in \den e_p\},\\
  \den{\mathsf{OrbitMeets}\,\mathit{st}\,\mathit{sd}\,e}_p &=&
    \{\den{\mathit{st}}_p^{\,y}(\den{\mathit{sd}}\,p\,0) \mid y \in \mathbb N\} \cap \den e_p,\\
  \den{\mathsf{Collect}\,e}_p &=& \{q \mid \den e_q \neq \emptyset\}.
  \end{array}
\]
Positivity sets and preimages have the shapes of the closure algebra.
The \emph{orbit} of a state map from a seed is the set of its iterates,
and the collecting binder gathers the parameters at which a set is
nonempty.  An expression is \emph{well formed at} $i$ when every call
$\mathsf F\,j$ in its labels has $j$ a proper subterm of $i$.  Without
that discipline the theorem below would be trivial: the label
$\mathsf F\,i$ itself already has the positivity set of $\den i$.

\begin{thm}[Master reduction; \isn{halt\_master\_pos},
  \isn{halt\_master\_sect}; classical]
\label{thm:halt-master}
For every index $i$ there is an expression $e$, well formed at $i$,
whose denotation is the positivity set of $\den i$, a set of pair codes
$\langle u, v\rangle$, and does not depend on the parameter.
Consequently, $\den i$ halts at an input $x$ exactly when a section of
$e$ at $x$ is nonempty.
\end{thm}

\noindent
The proof is a structural induction on the index that descends only
along the outer function of each substitution.  Substitution costs a
preimage: composition with a total function is a preimage, where
composition of graphs would need an existential.  Recursion costs an
orbit: the recursion runs as a machine whose state pairs a counter with
the accumulated value, certified by one induction on the iteration
count, and its expression is one collection around one orbit, with the
recursion's constituent functions as black-box labels.  So every master
expression is a stack of preimages over either a positivity leaf or one
collection around one orbit.  Appendix~\ref{sec:app-g-nf} adds two normal
forms: a structural one, pointwise in the input, with Kleene's
$T$-predicate data exposed as three labels, and a flat one in which a
step function is its own Kleene matrix (\isn{halt\_master\_pos\_nf},
\isn{halt\_master\_nf}).

\subsection{Where the unbounded searches enter}
\label{sec:halting:escape}

The two old formers stay decidable, and each new one escapes on its
own.  Call an expression \emph{plain} when it is built from positivity
and preimage alone.

\begin{thm}[The formers and decidability; \isn{hsexp\_free\_n2pr},
  \isn{hsexp\_free\_recs}, \isn{collect\_escape},
  \isn{orbit\_escape}; classical]
\label{thm:orbit-escape}
The four formers behave as follows.
\begin{enumerate}
\item The membership test of a plain expression is primitive recursive,
  uniformly in the parameter, and its denotation at every parameter is
  recursive.
\item There is an expression consisting of one collecting binder
  around one positivity set, with no orbit, whose denotation at every
  parameter is the diagonal halting set $K$.
\item There are a p.r.\ state map, a p.r.\ seed and a recursive test
  set for which the set of inputs whose orbit meets the test is not
  recursive.
\end{enumerate}
\end{thm}

\noindent
In the witness of clause~3 membership in the orbit is decidable; what
escapes is whether the orbit meets the test, a search over the orbit's
points.  The master reduction uses the two searches only together, one
collection around one orbit, at a recursion.

Upward, the grammar expresses nothing harder than halting.

\begin{thm}[$\Sigma_1$-soundness; \isn{hsdenote\_renp\_uniform};
  classical]
\label{thm:hsdenote-renp}
Every expression of the grammar, well formed or not, denotes a
uniformly semi-decidable family: the set of pairs $\langle p,
t\rangle$ such that $t$ is in the set the expression denotes at the
parameter $p$ is recursively enumerable.
\end{thm}

\noindent
The grammar has no negation, and that, not anything about orbits, is
what keeps it inside $\Sigma_1$.  With the master reduction (one
collection around a master expression denotes each halting set), the
grammar expresses exactly the recursively enumerable sets (the last
step a remark, argued and not mechanized).

\subsection{The bridges to grounded sets}
\label{sec:halting:bridge}

The calculus is about sets of numbers in HOL.  Two facts carry its
plain part into the grounded sets of \cref{sec:gsets}.  At
\isn{ga\_comp}, the positivity set of a grounded total function is a
grounded set (\isn{gset\_pos}; classical).  And the labels qualify,
system by system.

\begin{thm}[The leaves are grounded; \isn{pga\_hlabel\_gtf},
  \isn{oga\_hlabel\_gtf}, \isn{rga\_gcr\_hlabel\_gtf},
  \isn{pga\_hsexp\_free\_gset}, \isn{hsexp\_free\_gset},
  \isn{rga\_gcr\_hsexp\_free\_gset}; classical]
\label{thm:halt-leaves}
At \pga, at \oga\ and at \rga, every label of the calculus is a
grounded total function, and the set that a plain expression denotes
is a grounded set.
\end{thm}

\noindent
So the leaves and the substitution steps of a halting reduction stay
inside the closure algebra at these three systems.  At \rga\ the
statements are in the generic predicates; the earlier written-out
forms are \isn{rga\_hlabel\_gtf} and \isn{rga\_hsexp\_free\_gset}.
The ungrounded
ingredients are the orbit and the collecting binder, and the diagonal
halting set shows that they add something.

\begin{cor}[The halting set;
  \isn{halting\_semigrounded\_not\_grounded},
  \isn{rga\_gcr\_halting\_semigrounded},
  \isn{rga\_gcr\_halting\_not\_grounded},
  \isn{oga\_halting\_not\_grounded}; classical]
\label{cor:halting-set}
At \bga\ with its universal standard library, at \rga\ and at \oga,
the diagonal halting set $K$ is semi-grounded and not grounded.
\end{cor}

\noindent
At \bga\ the library is the locale \isn{bga\_univ}.
Membership in $K$ is a single proof search, which is the positive
face, while no term with a derivable termination judgment computes
$K$'s indicator.  At \rga\ and \oga, where semi-grounded is
recursively enumerable (\cref{thm:sgset-re}), the semi-grounded sets
thus acquire a compositional syntax:
\[
  \text{semi-grounded}
  \;=\;
  \text{positivity and preimage} \;+\; \text{orbit and collection},
\]
where the inclusion from left to right is the remark after
\cref{thm:hsdenote-renp}.
Internalizing the calculus, re-running it inside a GA system on coded
sets rather than about them, is future work; its kinships with
ancestral logic and the rudimentary set functions are taken up in
\cref{sec:related}.

\section{Hereditary Decided Sets}
\label{sec:hered}

The sets of \cref{sec:gsets} are sets \emph{of natural numbers}.
Classical set theory
proper begins when sets can contain \emph{other sets}.
In a grounded setting there is an obvious way to arrange this:
since every set of \cref{sec:gsets} is presented by a formula,
and formulas have numeric codes,
a set of numbers can be read as a set of \emph{codes},
hence as a set of sets.  This section develops that reading under the
most demanding discipline available at this point of the paper:
every set involved must be \emph{decided} (carry the certificate of
\cref{sec:gsets:decided}), and this discipline must also hold
\emph{hereditarily} --- the members of a set, the members of its
members, and so on all the way down, must be decided sets in turn.

The resulting theory is a study in what that discipline buys and what
it costs, and the headline trade was promised in
\cref{sec:gsets:closure}: heredity buys \emph{foundation} --- induction
over membership, for free, by construction --- and pays for it with
\emph{complement}, the one operation of \cref{thm:gset-closure} that
hereditary sets provably cannot perform.  Around that trade the
classical set-theoretic questions sort themselves into three groups:
constructions that survive (pairing, union of two sets, separation,
with choice and the numerals of an infinity axiom as remarks),
operations and totalities
that are forbidden outright (complement, a universal set, self-membered
sets), and one question --- \emph{which codes are hereditary?} --- that
is not even semi-decidable, so that no effectively axiomatized system
proves exactly the right answers.  Except for two locale-assumption
bundles flagged below, everything holds at the tiers of
\cref{sec:gsets}, under the section-opening convention of that
section.  Each result names its tier.  The results at \isn{ga\_prop}
and \isn{ga\_prop\_honest} are mechanized for \pga, \rga\ and \iga,
and those at \isn{ga\_prop} (separation, no complement, Mirimanoff's
paradox) also for \oga.

\subsection{Codes, certificates, heredity}
\label{sec:hered:defs}

Fix the codable domain to be formula codes themselves.  A code $n$
\emph{names} the set of numbers whose membership instance is provable:
writing $\varphi_n$ for the formula that $n$ codes, the named set is
\[
  \hdec\;n \;\equiv\; \{\,m \mid \snull \vdash \subs{\tofn m}{0}{\varphi_n}\,\},
\]
the collection of $m$ for which the instance of $\varphi_n$ at the
numeral $\tofn m$ is derivable (definition \isn{hdec}; the
substitution notation is that of \cref{sec:gsets:computed}).  The code
is \emph{certified}, $\isn{hcert}\;n$, when $\varphi_n$ carries the
schematic decidedness certificate of \cref{sec:gsets:decided} --- one
uniform derivation that the membership question is decidable at every
instance.  A certified code names precisely a decided set of
\cref{sec:gsets}, so nothing in this section leaves the decided world.

Heredity is then the least class closed under the evident rule
(an \emph{inductive definition}, so the class comes equipped with an
induction principle):
\[
  \dfrac{\isn{hcert}\;n \qquad
         \forall m \in \hdec\;n.\;\; \hcode\;m}
        {\hcode\;n}
\]
--- a code is \emph{hereditary} when it is certified and all its
members are hereditary (\isn{hcode}); a set of numbers is a \emph{hereditary set} when
some hereditary code names it (\isn{hset}).  All of this lives at
plain \isn{ga\_prop}, the tier where certificates first exist.

Because \isn{hcode} is a least fixed point, membership chains
bottom out: there is no infinite descent and no cycle.  That is
\emph{foundation}, and it costs nothing --- the induction principle of
the inductive definition, restated in membership form, \emph{is} the set theorist's
$\in$-induction: to prove a property of every hereditary code, prove
it for a code assuming it for the code's members.

\subsection{The constructions that survive}
\label{sec:hered:holds}

\begin{thm}[Hereditary constructors; \isn{hset\_empty}, \isn{hpair},
  \isn{hunion2}, \isn{hsep}, with the instances \isn{rga\_hpair},
  \isn{gi\_hunion2}; classical]
\label{thm:hered-constructors}
Over the hereditary codes:
\begin{enumerate}
\item \emph{Empty set} (at \isn{ga\_prop\_honest}): some hereditary
  code names $\emptyset$.
\item \emph{Pairing} (at \isn{ga\_prop\_honest}): for hereditary
  $n_1, n_2$ there is a hereditary code naming exactly
  $\{n_1, n_2\}$.
\item \emph{Binary union} (at \isn{ga\_prop\_honest}): for hereditary
  $n_1, n_2$ there is a hereditary code naming
  $\hdec\;n_1 \cup \hdec\;n_2$.
\item \emph{Separation by certified predicates} (at \isn{ga\_prop}):
  for hereditary $n$ and any certified code $c$, hereditary or not,
  there is a hereditary code naming $\hdec\;n \cap \hdec\;c$.
\end{enumerate}
\end{thm}

The witnesses are exactly what a reader of \cref{sec:gsets} would
guess --- pairing is the formula ``$\mathbf v_0$ equals $\tofn{n_1}$ or
$\tofn{n_2}$,'' union is disjunction, separation is conjunction --- and
the tier accounting repays attention.  Separation here is intersection
with a certified code that has no parameters, not Zermelo's schema of
separation by a formula with set parameters.  Separation is \emph{pure}
\isn{ga\_prop}: the containment face of an intersection is just
conjunction elimination, with no disjunction property consumed.
Pairing and union sit at \isn{ga\_prop\_honest}, the
disjunction-property tier, because reading a member \emph{off} a
proved disjunction is precisely what the disjunction property
licenses.  Even the empty set sits there.  Its emptiness is a fact
about what is \emph{not} derivable, and numeral faithfulness is what
reads it off.

Two smaller facts round out the constructions.  On a nonempty
hereditary set, the least member, selected by HOL's least-element
operator (a classical choice at the metalevel), is a genuine member
and itself hereditary (stated at \isn{ga\_prop\_honest}, though the
proof consumes no disjunction property); that the selection can be read as a computation is a
remark, not mechanized.  The \emph{Zermelo numerals} $\emptyset$,
$\{\emptyset\}$, $\{\{\emptyset\}\}$, \dots\ are all hereditary at
\isn{ga\_prop\_honest}, and the $\omega$-set collecting them is
hereditary \emph{given} a certified code naming their range, which no
system supplies yet.  So
the decided world has, for now, the numerals but no infinity
axiom.

\subsection{The operations that are forbidden}
\label{sec:hered:forbidden}

\begin{thm}[No complement; \isn{no\_hcompl}, \isn{oga\_no\_hcompl};
  classical]
\label{thm:no-hcompl}
At plain \isn{ga\_prop}, unconditionally: for no hereditary $n$ is
there a hereditary $p$ with $\hdec\;p = -\,\hdec\;n$.
\end{thm}

The proof is two lines of well-foundedness.  No hereditary code is
self-membered (the base case of foundation),
so $p$, absent from its own set, would lie in $n$'s set, and $n$
likewise in $p$'s --- a two-element membership cycle, which the same
induction forbids.  Note what the theorem does
\emph{not} say: the complement of a hereditary set is still a perfectly
good \emph{decided} set --- \cref{thm:gset-closure}'s complement clause
survives at the level of \cref{sec:gsets}.
Decidedness survives complementation; \emph{heredity} dies, because the
complement of a small set of well-behaved codes contains every
ill-behaved code there is.  This is the local, computability-flavored
echo of a classical fact: the universe is not a set.

The global version is a theorem too, Mirimanoff's paradox made
mechanical: one argument with two corollaries.  No certified code
names the class of hereditary codes: if it were hereditary it would
be self-membered; if not, the closure rule would make it hereditary
after all.  Hence
that class is not a hereditary set, not a decided set, and at the
disjunction-property tier not even a computed grounded set, through
\cref{thm:gset-iff-dgset} (\isn{dgset\_hcode\_absent}, at \oga\
\isn{oga\_dgset\_hcode\_absent}; classical).

Finally, the discipline excludes self-membership in a pointed way.  A
\emph{Quine atom} --- a set that is exactly its own singleton --- can
perfectly well exist as a \emph{certified} code.  It takes a
code-level fixed-point construction (the ability of a formula to refer
to its own code).  At \pga, \rga, \iga\ and \oga\ there is a
certified $q$ with $\hdec\;q = \{q\}$ (\isn{pga\_quine\_atom},
\isn{rga\_quine\_atom},
\isn{gi\_quine\_atom}, \isn{oga\_quine\_atom}; classical), fully
decided, nothing ungrounded about it.  It is nonetheless not
hereditary (\isn{quine\_decided\_not\_hereditary}, stated in a locale
\isn{hered\_quine} bundling the fixed-point assumption, which all
four systems discharge: \isn{rga\_quine\_decided\_not\_hereditary},
\isn{gi\_quine\_decided\_not\_hereditary},
\isn{oga\_quine\_decided\_not\_hereditary}; classical).
Decided and hereditary are genuinely different disciplines, and the
Quine atom is the obvious witness separating them.

\subsection{Hereditariness is not recursively enumerable}
\label{sec:hered:transcend}

How hard is the question ``is this code hereditary?''  Harder than
anything a formal system can enumerate.  The results of this
subsection are stated in a locale \isn{hered\_selfref} extending
the disjunction-property tier by one assumption bundle, a
diagonal construction (built from a code-level recursion theorem with
compiled search machinery) that rich systems possess.  \pga\ discharges the
bundle outright, so for \pga\ these are unconditional theorems
(Appendix~\ref{sec:index}).

\begin{thm}[Hereditariness is not semi-decidable;
  \isn{hcode\_not\_semidecided}; classical]
\label{thm:hered-not-sd}
In the locale \isn{hered\_selfref}, and so unconditionally at \pga, no
p.r.\ step function semi-decides hereditariness: there is no
$\mathit{sf}$ with $\hcode\;n \liff \exists s.\,\mathit{sf}\;n\;s \neq 0$
for all $n$.
\end{thm}

Contrast the calibration of \cref{sec:halting}: halting questions are
exactly semi-decidable, while hereditariness is not even that --- the
membership discipline piles unboundedly many decided questions on top
of one another, and the pile is strictly harder than any one of them.
The proof is a diagonal with a self-referential twist worthy of its
subject: from a purported semi-decider $\mathit{sf}$, the bundle builds a
certified code $d$ whose members form a family of certified codes,
where the family's $s$-th member set is $\{\mathit{bad}\}$ (a fixed
non-hereditary code) exactly when $\mathit{sf}$ accepts $d$ at stage
$s$.  If $\mathit{sf}$ ever accepts $d$, then $d$'s members reach
$\mathit{bad}$ and $d$ is not hereditary; if it never does, every
member set is empty and $d$ \emph{is} hereditary.  Either way
$\mathit{sf}$ is wrong about $d$.

\begin{cor}[Provability shortfall; \isn{provability\_shortfall};
  classical]
\label{cor:prov-shortfall}
For any formula $W$ whose provable instances are semi-decidable (as
they are in any system whose proofs can be searched), the set
$\{n \mid \snull \vdash \subs{\tofn n}{0}{W}\}$ is not the set of hereditary
codes.
\end{cor}

The corollary is stated for the system's own derivability.  Its
reach is wider, as a classical consequence of
\cref{thm:hered-not-sd}: the theorems of any effectively axiomatized
system form a recursively enumerable set, so no formula's theorems in
any such system carve out exactly the hereditary codes.  Even the
\emph{semi}-hereditary variant of the
discipline (require only well-formedness in place of the certificate)
cannot capture itself, back at plain
\isn{ga\_prop} with no assumption bundle at all.

So, at \pga, the hereditary
codes are not recursively enumerable, so no proof search finds them.
The exact complexity is open.  The class is the well-founded part of a
recursively enumerable membership relation, in the shape of Kleene's
$\mathcal O$, so $\Pi^1_1$ is the natural upper bound, and
$\Pi^1_1$-completeness is a conjecture (a prediction).

\subsection{The boundary, and what lies beyond}
\label{sec:hered:boundary}

Three classical constructions are absent from
\cref{thm:hered-constructors}: unbounded union, replacement and
powerset.  In the decided world their failures are paper analyses
(remarks, class (iii) of the table of \cref{sec:table}).  The
mechanized results
about them come later: \oga's total union, image and powerset in
\cref{sec:fset}, and, over the transitive core of
\cref{sec:universes}, the failure of powerset and separation under
code identity (\cref{thm:zf-negative-full}).

What cannot be repaired inside the decided world is the subject of the
next section.  There, rather than demand that every membership
question be settled, the system \oga\ keeps the questions decided
while letting their answers be fictions, and the collecting
operations that leak here return as total constructors, with their
leaks turned into fictional memberships.

\section{Sets with Fictional Membership}
\label{sec:fset}

\Cref{sec:hered} ended at a boundary: the collecting operations ---
unbounded union, replacement, powerset --- spend decidedness that the
hereditary discipline cannot refund.  This section crosses the
boundary into the fictional world of \cref{sec:bg:frame}.  From here
on the ambient system is \oga, because the constructions depend on
the one rule that \oga\ has and the weaker systems lack.

The wall, first, as a theorem.  In \rga, a set given by an unbounded
search --- ``some stage of this computation succeeds'' --- cannot in
general even be \emph{certified}.

\begin{thm}[The wall; \isn{rga\_rrep\_not\_decided}; classical]
\label{thm:wall}
There are representable membership predicates for which \rga\ does
not derive the decidedness certificate.  For the representer of the
diagonal halting predicate, \rga\ fails to derive the decidedness of
some closed instance, so a fortiori it derives no schematic
certificate.
\end{thm}

\noindent
The witness is a diagonal non-halting point, where the membership
term is ungrounded and \rga's certificates never outrun groundedness.
So at \rga\ the program of \cref{sec:hered} stalls: the sets one most
wants, the ones the collecting operations produce, do not carry
certificates.

\oga\ extends \rga\ by exactly one rule, \textsc{ati}
(\cref{sec:bg:systems}): a universal statement over a decided family
is itself certified as decided.  Under \textsc{ati}, every
search-shaped membership question over a decided matrix is certifiably
a yes-or-no question.  The certificate promises that the question
\emph{has} an answer; it does not promise that the system can
\emph{produce} the answer.  The gap between those two promises is
where the hypothesis of \cref{thm:gset-iff-dgset}, the disjunction
property, fails for \oga\ (\cref{thm:boundary,thm:dgset-not-gset}
below).  This section builds the set theory of that gap.

\subsection{Membership with three outcomes}
\label{sec:fset:grades}

\oga\ is classical on arithmetic: it contains Peano arithmetic and
proves excluded middle for every arithmetic formula over a primitive
recursive matrix (\cref{sec:bg:systems}).  So the sentences that \oga\
decides without deriving or refuting them are, in familiar terms,
sentences independent of \oga\ for which \oga\ proves excluded
middle.  The value semantics of \cref{sec:bg:vocab} keeps
an account of them.  Every certified formula built from computed facts
and decided universal-headed formulas has a value in the Boolean
algebra of atoms, and the atoms its value depends on that are
fictions form its \emph{pedigree}: the list of the open questions that
the formula's value is charged against.  The evaluation has no clause
for conversion, so a certified formula whose head is an unreduced
application has no value; the constructions of this paper never need
one.  The \oga\ paper develops the value semantics in
full~\cite{oga-paper}.

Sets inherit the scheme.  A code $n$ names a membership formula
$\varphi_n$; the \emph{membership instance} of $m$ is that formula at
the numeral $\tofn m$ (\isn{fmfml}), and its value is the membership
value of $m$ in $n$ (\isn{fmv}).  The set discipline, the
\isn{fsetc} predicate, playing the role \isn{hcert} played in
\cref{sec:hered}, demands that every membership question have a value.
(A set whose membership formula is a Liar sentence fails the
discipline; nothing in this section touches ungrounded formulas.)
Membership then comes in three grades, the grades of
\cref{sec:bg:frame} at \oga:
\[
  \begin{array}{lll}
  \isn{fmem}\;m\;n
    &\text{\emph{affirmed}:}
    &\text{the membership instance is provable;}\\
  \isn{fnonmem}\;m\;n
    &\text{\emph{denied}:}
    &\text{its negation is provable;}\\
  \isn{ffictmem}\;m\;n
    &\text{\emph{fictional}:}
    &\text{valued, but neither provable nor refutable.}
  \end{array}
\]
For any set satisfying the discipline the three grades are exhaustive
and the first two exclude each other.  A valued formula is decided, so
a fictional membership is a fiction in the sense of
\cref{sec:bg:frame}: a membership instance that \oga\ decides and that
is independent of \oga.  This instantiates the definition of
\cref{sec:bg:frame} at \oga's memberships.  The pedigree is a separate notion.  An affirmed membership
can still have a value with a nonempty pedigree, for example a
provable implication between two distinct fictional atoms; such a
membership is affirmed, and its value is \emph{ideal-dependent}.

Three features of the definition matter below.  First, the grade is
symmetric under negation.  The complement of a set, whose membership
formula is the negated formula, has exactly the same fictional
memberships; this is a remark, argued from the definitions.  What
distinguishes a membership from its complement's is
provenance: a fictional membership is $\omega$-true or
$\omega$-false, and of the two complementary memberships exactly one is
$\omega$-true (\cref{thm:omtrue-one}).  Second, the pedigree is
computed from a formula's presentation and is not invariant under
provable equivalence.  For a fictional atom $\mathbf A \cdot u$, the
eta-variant $\mathbf A \cdot \lambda.(({\uparrow}u) \cdot \mathbf v_0)$
is provably equivalent to it, decided by \textsc{ati}, and a different
atom, so the two formulas have different pedigrees.  \Cref{sec:graded}
meets a pair of sentences, each a theorem exactly when the other is,
with different pedigrees (their provable equivalence is a remark).
A fiction's pedigree is typically the fiction itself, so
the pedigree itemizes the open questions that a value is charged
against, in the presentation at hand, and does not measure them.
Third, beneath ``affirmed'' sits one further distinction that
\cref{sec:fset:boundary} needs: an affirmed membership is
\emph{grounded} (\isn{fmem\_ground}) when the membership instance
evaluates to true in \rga's operational semantics, a finite
terminating computation with no proof involved.  That an affirmed
membership can lack such a computation in \oga\ is a remark (argued
from an \oga-provable universal that \rga's semantics cannot
evaluate), and that is what the wall theorem above left room for.

\subsection{The paradigm fiction}
\label{sec:fset:diag}

One concrete set carries the conceptual load.  Fix a p.r.\ function
$f$ of two arguments, read as a staged search: the search at $n$
\emph{hits} at stage $i$ when $f\,n\,i \neq 0$.  Let $\varphi_f$ be
the \emph{totality universal} ``the search at every $n$ hits at some
stage'', the gated universal $\forall n\,\exists i\,(f\,n\,i \neq 0)$.
It is a $\Pi_2$ sentence in general.  At the witness used below the
search at $n$ hits already at stage $0$ exactly when a fixed program
has not halted by step $n$, so there $\varphi_f$ is effectively the
$\Pi_1$ sentence ``the program never halts''.  The \emph{diagonal set}
$\isn{fdiag}\,f$ has the membership formula ``$\mathbf v_0 = \tofn 0$
and $\varphi_f$'': classically it is $\{0\}$ if $\varphi_f$ holds and
$\emptyset$ if not.

\begin{thm}[A certified set with a fictional member;
  \isn{fdiag\_cert\_fict\_member}, \isn{fdiag\_fmped\_fict};
  classical, with the certificate a derivation in \oga]
\label{thm:fdiag}
The diagonal set satisfies the set discipline and is certified: its
membership formula is schematically decided, by \textup{\textsc{ati}}
on the totality universal.  If $\varphi_f$ is neither provable nor
refutable, the membership of $0$ is fictional: valued, unprovable,
irrefutable, with the atom $\varphi_f$ as its value.  If every
instance of $\varphi_f$ is true in $\Mw$ and $\varphi_f$ is
unprovable, the pedigree of the membership of $0$ is exactly
$\{\varphi_f\}$.  One $f$ satisfies all these hypotheses at once.
\end{thm}

\noindent
The witness $f$ comes from the halting diagonal: its $\varphi_f$ is
an $\omega$-true fiction, a true universal that \oga\ cannot prove,
obtained here from the halting diagonal rather than from a provability
fixed point (\cref{thm:boundary}).  That one $f$ meets the hypotheses
of both clauses is a one-step combination of named theorems, not a
named theorem itself (Appendix~\ref{sec:app-c-boundary}).  Classically, $\isn{fdiag}\,f$ is
$\{0\}$ or $\emptyset$, and it is merely not known which.  The
grounded reading makes the set a single certified object whose
membership at $0$ has as its value the named open question
$\varphi_f$, and every later use of that membership carries
$\varphi_f$ in its pedigree.  The hereditary discipline of
\cref{sec:hered} had no way to admit this set; the certificate
discipline admits it exactly as it admits the empty set.

The diagonal set concentrates one search at one point.  The
\emph{search set} $R_f$ of $f$ (\isn{frset}; it returns in
\cref{sec:graded}) spreads the searches over all points: $m$ is a
member when the search at $m$ hits at some stage.  When $f$ is a step
function, $R_f$ is a halting set.  For this set the three grades
locate fiction exactly.

\begin{thm}[The halting set in three grades;
  \isn{oga\_halting\_set\_graded}, \isn{fict\_iff\_gap}; classical]
\label{thm:halt-graded}
For every p.r.\ function $f$ of two arguments, the search set $R_f$
satisfies the set discipline, and for every $m$:
\begin{enumerate}
\item $m$ is an affirmed member exactly when the search at $m$ hits
  at some stage;
\item a denied member is a point where the search never hits, and
  every point where \rga\ proves that the search never hits is a
  denied member; and
\item if the membership of $m$ is fictional, then the universal ``the
  search at $m$ never hits'' is a \emph{genuine} fiction: its value
  is its own atom, and \rga's operational semantics gives it no value.
  That universal is a genuine fiction exactly when the search at $m$
  never hits and \rga\ does not prove that it never hits.
\end{enumerate}
\end{thm}

\noindent
So the fictional memberships of a halting set lie where the search
diverges and \rga\ cannot prove the divergence.  A hit is always
affirmed, and divergence that \rga\ proves is always denied.  The
classification is a containment: a fictional membership lies in that
gap, and a point of the gap whose divergence \oga\ (rather than \rga)
proves is denied, not fictional.

\subsection{The boundary facts}
\label{sec:fset:boundary}

Two facts calibrate what the \oga\ certificate does and does not
deliver, and a third makes the failure of the coincidence theorem of
\cref{sec:gsets} mechanical.

\begin{thm}[The boundary facts; \isn{oga\_totality\_fict\_true},
  \isn{decided\_not\_complete}, \isn{fcert\_not\_grounded}; classical]
\label{thm:boundary}
Two facts hold.
\begin{enumerate}
\item \emph{A certificate is decidedness, not provability}: some
  totality universal is certified, true at every instance in $\Mw$,
  and neither provable nor refutable in \oga.  More generally, a
  certified universal that is true at every instance and unprovable
  is a fiction, and true in $\Mw$.
\item \emph{Certification does not imply grounding}: if $\varphi_f$
  is neither provable nor refutable, the diagonal set is certified
  while its membership at $0$ admits no finite grounding computation;
  the $f$ of clause~1 is such an $f$.
\end{enumerate}
\end{thm}

\noindent
Clause~1 is where \oga\ loses the disjunction property: a fiction is
a sentence $\psi$ with $\snull \vdash \psi \lor \neg\psi$ and neither
disjunct derivable.  It refutes, for \oga, the principle ``a decided,
semantically true statement is provable'', and it is G\"odel's first
incompleteness phenomenon in \oga's own form.

\begin{thm}[Decided but not grounded; \isn{oga\_dgset\_not\_gset},
  \isn{oga\_gp\_dgset\_not\_gset}; classical]
\label{thm:dgset-not-gset}
At \oga\ the diagonal halting set $K$ is decided and not grounded:
some term $t$ has a schematic decidedness certificate
$\mathbf v_0\,\jnat \vdash t\,\jbool$ with $a \in K$ exactly when
$\snull \vdash \subs{\tofn a}{0}{t}$, and no term computes $K$'s
indicator with a derivable termination judgment.
\end{thm}

\noindent
This is the hinge of \cref{sec:gsets} in mechanized form: at \oga\
the conclusion of \cref{thm:gset-iff-dgset} fails, and with it the
disjunction property that the theorem assumes.  In the generic
predicates of \cref{sec:gsets} it reads: \oga\ instantiates
\isn{ga\_prop}, and there the halting set is a decided set and not a
grounded one.  Of the three kinds of ``yes'' (grounded, provable,
valued), valued and provable are separated by a machine-checked
witness (\cref{thm:fdiag}), and so are valued and grounded
(\cref{thm:boundary}, clause~2).  That provable and grounded also come
apart in \oga\ is a remark, argued from an \oga-provable universal
that \rga's semantics cannot evaluate.  The constructions of this
paper track which kind they deliver.

\subsection{The collecting constructors, totalized}
\label{sec:fset:constructors}

Each constructor that survived \cref{sec:hered} survives here with
its characterization intact, and each collecting operation that leaked
in \cref{sec:hered} returns as a total constructor, its leak converted
into fictional membership.

\emph{The inherited constructors.}  The empty set and pairing behave
as before, now with full three-grade characterizations: a pair's
membership is affirmed on its two elements and denied, not merely
unprovable, everywhere else (classical).  Pair membership is a numeral
equation on codes, so a pair distinguishes codes that have the same
members; \cref{sec:graded:adoption} returns to this.  Separation by a
formula $\psi$ (\isn{fname}, the set $\{m \in A \mid \psi(m)\}$
carved out syntactically by conjunction) has both faces: membership is
affirmed exactly when membership in $A$ is affirmed and the instance
of $\psi$ is provable (classical).  The interpretation theorem
\isn{tfset\_interpretation} packages these constructors with union,
replacement, powerset, graded equality and foundation (classical).

\emph{Single-slot codes.}  The next two theorems share one side
condition, \isn{fslot}: the membership formula of $A$ has no free
variable other than the membership slot, so it is a predicate of the
would-be member alone.  Call such a code \emph{single-slot}.  This is
syntactic hygiene, not a semantic restriction, and it is mechanized
for every construction the paper uses: the search set, the diagonal
set, the powerset, the separation names for a slot-only formula, the
empty set, pairs,
$\Vall$, unions and images (classical; Appendix~\ref{sec:index} and
\cref{thm:core}).

\emph{The search for proofs.}  The union and the powerset find
members by searching for \oga\ proofs.  They are defined once, in the
locale \isn{oga\_pf\_search} of a primitive recursive search whose
hits are exactly \oga's theorems, and their specification theorems
below hold at both of \oga's searches (\cref{sec:bg:vocab}); clause~4
of \cref{thm:fpow}, the powerset's completeness, is stated at the
original search.  The search is a \emph{provability} search because
the definition is uniform over all codes.  The membership formula of
an arbitrary code need not be $\Sigma_1$: the powerset's names and the
gated universals that \textsc{ati} decides are not.  \oga\ has no
truth predicate for arbitrary formulas, by Tarski's undefinability
theorem, and derivability is what it can express uniformly.  On the
transitive core of \cref{sec:universes:core} the situation is
different.  Every core membership formula is $\Sigma_1$
(\isn{fcore\_s1fm}), so on the core the provability key already
agrees with $\Sigma_1$ truth: an inner membership is derivable exactly
when it is true in $\Mw$ (\isn{fcore\_s1fm\_inst} with
\cref{thm:core} and soundness).  What the provability-keyed union
cannot do at the checker search is \emph{deny} a membership
(\cref{thm:union-undeniable}), and the reason is not the key but the
search's presentation: its index reports every proof the checker
accepts, so a denial would yield the consistency sentence.  A search
that rejects a recognizably false code before searching, with the
same hits, lets \oga\ deny every membership in
$\bigcup\{\emptyset\}$ (\cref{thm:two-outcomes}).  The fiction of
$\bigcup\{\emptyset\}$ is therefore a property of how the union's
search is presented, not of the core as a set structure; and other
fictions of the core, such as the image of a G\"odel-style
replacement whose index tests for a proof of $0 = 1$, survive every
presentation of the search (\cref{thm:two-outcomes}, clause~4).

\begin{thm}[Union, totalized; \isn{funion\_spec}; classical, with
  each instance of the implication clause (clause~2) a derivation in \oga]
\label{thm:funion}
The union $\bigcup A$ has the membership formula ``some $m$ satisfies
$A$'s membership formula, and the search for an \oga\ proof of
$x \in m$ hits''.  Let $A$ be certified and single-slot.  Then
$\bigcup A$ satisfies the set discipline, and:
\begin{enumerate}
\item if $m$ is an affirmed member of $A$ and $x$ an affirmed member
  of $m$, then $x$ is an affirmed member of $\bigcup A$; and
\item for any $m$ whose membership in $A$ may be merely fictional,
  and any affirmed $x \in m$, the implication ``if $m \in A$ then
  $x \in \bigcup A$'' between the two membership formulas is a theorem
  of \oga\ itself: the affirmative face holds internally, conditioned
  on exactly the membership it depends on.
\end{enumerate}
\end{thm}

\noindent
The union collects \emph{affirmed} inner memberships.  Its extent in
$\Mw$ is
\[
  x \in \textstyle\bigcup A \text{ true in } \Mw
  \quad\Longleftrightarrow\quad
  \text{some } m \text{ has } m \in A \text{ true in } \Mw
  \text{ and } \snull \vdash x \in m ,
\]
the union of the affirmed parts of $A$'s members in $\Mw$, not the
union of their extents in $\Mw$; both directions are mechanized for
every single-slot $A$ (\isn{funion\_omega\_extent}; classical;
Appendix~\ref{sec:app-c-union}).  So the union axiom holds in both
directions over families whose members' memberships are affirmed
whenever they are true in $\Mw$, which is the case on the transitive
core of \cref{sec:universes:core}.  Over other families the union
drops the members it cannot prove.  There is an $f$ whose totality
universal is an $\omega$-true fiction, for which the diagonal set is
$\{0\}$ in $\Mw$, while every membership in the union of the
singleton $\{\isn{fdiag}\,f\}$ is false in $\Mw$ and none is affirmed
(\isn{funion\_drops\_fiction}, at the original search; classical).
The membership of $0$ in that union is denied or a fiction
(\isn{funion\_drops\_fiction\_zero}).  At the checker search, for such
an $f$, the membership of $0$ in the union of $\{\isn{fdiag}\,f\}$ is
a fiction, and at the original search it is one under a law that is
open there
(\cref{thm:union-undeniable}).
A search in the outer position would lose the
fictional members of $A$; the search in the inner position loses the
fictional members of $A$'s members, the same loss one step down.

Where the search conjunct is not decided by a hit, the membership
value of $\bigcup A$ is the negation of a gated universal, ``no stage
of this search succeeds'', and where \oga\ decides that universal
without settling it the membership is a fiction.  At the checker
search \oga\ denies no membership in the union of a single-slot family
with an affirmed member, by G\"odel's second theorem, so for a
certified such family every membership of the union that is not
affirmed is a fiction; the union of
$\{\emptyset\}$ has every membership a fiction
(\cref{sec:universes:negative}).  The leak of \cref{sec:hered} has not
been repaired; it has become a fictional membership with a pedigree.

\begin{thm}[Replacement, totalized; \isn{frepl\_spec}; classical,
  with clause 2 a derivation in \oga]
\label{thm:frepl}
Let $A$ be certified and single-slot, and $f$ any p.r.\ function,
given by a binary index read at second argument $0$.  Then the image
$f[A]$, with the membership formula ``some $m$ satisfies $A$'s
membership formula and $f(m)$ is $x$'', satisfies the set discipline,
and:
\begin{enumerate}
\item if $m$ is an affirmed member of $A$, then $f(m)$ is an affirmed
  member of $f[A]$; and
\item as with union, the implication ``if $m \in A$ then
  $f(m) \in f[A]$'' is a theorem of \oga\ itself for every $m$,
  affirmed or not.
\end{enumerate}
\end{thm}

\noindent
The image needs no proof search: the graph of a p.r.\ function is
decided for free, so replacement is a theorem of \oga\ without the
search locale.  Replacement acts on codes, and a p.r.\ map on codes
need not respect co-extensiveness, unlike classical replacement by a
class function on extensional sets.  The restriction to primitive
recursive functions reflects the current representation machinery,
not a known obstruction.  The image's membership formula needs an
internal rendering of $f$'s graph, and the compiler that produces such
renderings is at present defined for p.r.\ indices.  Some
effectiveness demand is essential, since an arbitrary total function
has no internal graph, but nothing in the design appears to require
primitive recursion specifically: extending the constructor to
general-recursive functions carrying a totality certificate is future
work.

\emph{Powerset.}  The powerset $\mathcal P_f(A)$ collects
\emph{names}: codes of subset-shaped formulas over $A$, the subset
invariant enforced syntactically (membership of $b$ conjoins a
machine check that $b$ has the subset shape with an internal search
for $b$'s own certificate).

\begin{thm}[Powerset of names; \isn{fsetc\_fpow},
  \isn{fcert\_fpow}, \isn{fpow\_fsub}, \isn{fpow\_ext\_complete},
  \isn{fpow\_provable\_grounded}; classical]
\label{thm:fpow}
For any code $A$, with no hypothesis on $A$:
\begin{enumerate}
\item $\mathcal P_f(A)$ satisfies the set discipline and is
  itself certified;
\item every \emph{certified separation name} over $A$, a code of the
  form ``member of $A$ and $\psi$'' carrying its own decidedness
  certificate, is an affirmed member;
\item affirmed membership inverts: an affirmed member has the subset
  shape (a computed check) and \oga\ proves its internal certificate
  premise, and a certified affirmed member is a subset of $A$
  schematically, by one uniform derivation, and hence also
  pointwise;
\item if $A$ is certified, every certified $B$ that is a subset of $A$
  schematically has its separation name over $A$ as an affirmed
  member, pointwise equal to $B$; and
\item an affirmed member yields a finite hit of the search for a
  proof of its internal certificate premise.
\end{enumerate}
\end{thm}

\noindent
Clause~4 is the section's strongest positive fact: the powerset axiom
up to pointwise equality, for certified, schematically contained
subsets, with none of them missed, only renamed.  Clauses~2 and~3
bracket the powerset's affirmed membership: every certified
separation name over $A$ is an affirmed member, and every affirmed
member is a separation name whose internal certificate universal \oga\
proves.  No converse is claimed: that internal universal is a closed
sentence, and nothing shows that its proof yields the schematic
certificate.  Clause~5 is the computational content of an affirmed
membership: it reaches a finite search hit, though not a grounding
evaluation of the member's own formula.

Clause~2 carries a fiction into any collection closed under the
names-powerset, through certified separation by a sentence that \oga\
neither proves nor refutes; the trilemma of \cref{sec:universes:core}
gives the witness and turns it into a statement about collections
closed under $\mathcal P_f$.

This is the ``names, not extents'' resolution of \cref{sec:hered}'s
powerset failure: the classical demand for a set of all sub-extents is
unmeetable for computability reasons, but the set of all certified
subset names is a disciplined object, with the fictional content
living one step down, inside the members' own membership values.
Cantor's diagonal on certified enumerations is a theorem of the
decided world (\cref{thm:cantor}).  In the fictional world the
diagonal, run over the names of a powerset, should define a subset
that those names miss and land as a new fictional name in a larger
stock of names, so that the stock grows by vocabulary, not by
cardinality (a prediction).

In the decided world the collecting axioms of set theory fail for
computability reasons.  In the fictional world they return as total
constructors with certificates, and each failure becomes a fictional
membership whose pedigree is itemized; the union is the union in
$\Mw$ over families whose members are affirmed wherever true.  How
equality comes in degrees is the subject of \cref{sec:graded}, and the
axiom-by-axiom balance sheet is \cref{sec:table}.

\section{Graded Equality and Adoption}
\label{sec:graded}

When is a set equal to a set?  Classical set theory answers with
\emph{extensionality}: sets with the same members are the same set.
In a world where membership comes in grades, ``the same members'' comes
in degrees too, and this section works out what replaces the classical
answer.  The findings have three parts.  First, equality comes in degrees, as
membership came in grades: ``the same members, instance by instance'' and ``the
same members, by one uniform argument'' come apart, and a
machine-checked pair of sets sits exactly in the gap.  The gap is
$\omega$-incompleteness: every instance of a universal is provable and
the universal is not.  Second, the gap carries a value, a fiction
whose pedigree is computed.  Third, \oga\ can \emph{adopt} the missing
equality, assume it with its consistency guaranteed, and an adopted
equality sentence transports membership \emph{in} the two sets.  It
does not transport the sets \emph{as members}, because the
constructors of \cref{sec:fset} distinguish codes that have the same
members, so graded equality does not by itself supply extensionality.

\subsection{The ladder of sameness}
\label{sec:graded:ladder}

Fix two set codes $n_1, n_2$ in the discipline of \cref{sec:fset}.
Three relations of increasing modesty say that $n_1$'s members are
among $n_2$'s, and they differ in \emph{where the quantification over
members lives}, inside \oga\ or in the metatheory looking at \oga:
\begin{itemize}
\item \emph{Schematic containment} (\isn{fsub}): there is one
  uniform derivation inside \oga, under the sole assumption that the
  membership slot holds a number, of the implication ``membership in
  $n_1$ implies membership in $n_2$''.  One object-level argument
  covers every instance at once.
\item \emph{Valued containment} (\isn{fsubfml}): the quantification
  moves into \oga's own language.  The gated universal ``for all $m$,
  $m \in n_1$ implies $m \in n_2$'' is a single \oga\ formula, taken
  not as a claim to prove but as a formula to \emph{value} in the
  sense of \cref{sec:fset:grades}.  Its value may be a fiction:
  ``presumably contained''.
\item \emph{Pointwise containment} (\isn{fsubpw}): the
  quantification retreats to the metatheory.  For each $m$
  separately, the implication instance is an \oga\ theorem; the
  ``for all $m$'' prefacing those infinitely many facts is the
  metatheory's, with no single \oga\ argument tying them together.
\end{itemize}
Equality at each degree is mutual containment.  \emph{Uniform
equality} \isn{feq} arises from the schematic relation, and
\emph{pointwise equality} \isn{feqpw} from the instance-wise one.  At
the valued degree the two containments combine into the \emph{equality
sentence} $\isn{eqsent}\;n_1\;n_2$, the gated universal of the
membership biconditional, whose value is the valued degree's verdict.
Uniform implies pointwise (the one derivation instantiates), and
uniformly equal sets agree as membership predicates: their membership
values agree at every point, up to the coherence relation of the value
semantics.  The three degrees of sameness, from strongest to weakest:
\begin{description}
\item[uniformly equal (\isn{feq}):] mutual schematic containment;
  one \oga\ derivation each way identifies the extents;
\item[presumably equal:] the equality sentence
  $\isn{eqsent}\;n_1\;n_2$ is valued, possibly as a fiction; the
  sets are equal up to named open questions, the value's pedigree
  listing which;
\item[pointwise equal (\isn{feqpw}):] every individual membership
  question is settled the same way on both sides, with only the
  metatheory collecting the instances.
\end{description}
Uniform equality yields the equality sentence (classical, the
sentence a derivation in \oga), so then the valued
verdict is a theorem and the degrees agree.  At each degree,
co-extensive sets are equal by definition, since equality is mutual
containment; no degree has an extensionality axiom that could fail.
The question is whether the degrees separate: can sets be pointwise
equal while uniform equality fails and the valued verdict is a
fiction?  In \pga, where decided and grounded coincide
(\cref{thm:gset-iff-dgset}), nothing of the kind is expected, and
likewise in \rga\ and \iga\ (a prediction; the ladder is defined at
\oga).  In \oga\ the answer is yes.

\subsection{Pointwise and uniform equality separated}
\label{sec:graded:showpiece}

The witness pair has two ingredients.  The first is the
\emph{everything set} $\Vall$ (\isn{ftop}), whose membership formula
is $0 = 0$, so every membership in it is affirmed by a one-line
derivation.  ($\Vall$ is the letter of NF and NBG for the universal
set or class; here $\Vall$ is a set and a member of itself, and not the
union of a cumulative hierarchy.)  The second is the search set $R_f$
of \cref{sec:fset:diag}: $n$ is a member when the search of $f$ at
$n$ hits at some stage.  Choose $f$ so that its search in fact hits
at every $n$, making $R_f$ the same set as $\Vall$ in extension, while
the single \oga\ sentence asserting this, the gated universal
$\gamma_f$ (\isn{gsent}, ``for all $n$, the search at $n$ hits''), is
unprovable.  Such an $f$ exists: at a suitable point $x$ outside the
diagonal halting set (one exists by the gap argument,
Appendix~\ref{sec:app-c-boundary}), the search family of $x$ hits
everywhere while its sentence is unprovable.  There
$\gamma_f$ says that $x$ never halts on $x$, the $\Pi_1$ form of
\cref{sec:fset:diag}.

\begin{thm}[Pointwise and uniform equality separated;
  \isn{graded\_extensionality}, \isn{feq\_iff\_gsent},
  \isn{graded\_extensionality\_eqsent}; classical]
\label{thm:graded-ext}
Suppose (i) $f$'s search hits at every $n$, for every $n$ at some
stage $i$ with $f\,n\,i \neq 0$, and (ii) \oga\ does not derive the
sentence $\gamma_f$ asserting this.  Then:
\begin{enumerate}
\item $\Vall$ and $R_f$ are \emph{pointwise} equal: at every single
  $n$, the implication between the two memberships, in each
  direction, is a theorem of \oga, and both memberships are
  themselves theorems of \oga, each decided
  (\isn{graded\_extensionality\_both\_thm}, which needs only
  hypothesis~(i));
\item they are \emph{not} uniformly equal: no schematic derivation
  identifies them;
\item for every $f$, with no hypothesis, $\Vall$ and $R_f$ are
  uniformly equal exactly when \oga\ derives $\gamma_f$; and
\item at the valued degree, $\gamma_f$ is valued as its own atom and is
  a fiction with pedigree $\{\gamma_f\}$; the pair's own equality
  sentence $\isn{eqsent}\;\Vall\;R_f$ is derivable in \oga\ exactly
  when $\gamma_f$ is, decided, valued as its own atom, and a fiction
  with pedigree $\{\isn{eqsent}\;\Vall\;R_f\}$.
\end{enumerate}
\end{thm}

\noindent
Clause~3 holds for every $f$; under hypothesis~(ii) it gives
clause~2.  Clause~4 makes the pair's verdict a theorem: $\Vall$ and
$R_f$ are presumably equal, and the price is one fiction, the
equality sentence itself.  The equivalence of clause~4 is between two
derivability statements (\isn{eqsent\_gsent\_iff}): under
hypothesis~(ii) neither sentence is derivable, and the clause does not
say that either sentence derives the other.  Under hypothesis~(i) the
equality fiction is $\omega$-true, by a one-step combination of named
facts: every instance of the equality sentence is $\omega$-true
(\isn{eqsent\_pair\_inst}), the sentence is decided
(\isn{eqsent\_pair\_decided}) and unprovable (clause~4 with
hypothesis~(ii)), and a decided universal that is true at every
instance and unprovable is an $\omega$-true fiction
(\isn{decided\_not\_complete}).  The two pedigrees in clause~4 differ,
although each sentence is a theorem exactly when the other is; that
\oga\ also proves the two sentences equivalent is a remark (both are
decided, so implication introduction applies after instantiating the
universals at an open argument).  A variant of the theorem replaces hypothesis~(i) by the
truth in $\Mw$ of every instance of the search and keeps clauses~1, 2
and the fiction and pedigree of $\gamma_f$.

Read as logic, the theorem is $\omega$-incompleteness transported to
coded sets: \oga\ proves every instance of $\gamma_f$ but does not
prove $\gamma_f$, and the separation of pointwise from uniform equality is
exactly that gap, the G\"odel phenomenon in set-theoretic clothing.
Read against the ladder of \cref{sec:graded:ladder}, every instance of
the uniform equality's antecedent is a theorem, the uniform equality is
underivable, and the valued degree delivers the verdict in between, a
fiction priced at one named sentence.  The pricing is exact as a
statement about this presentation of the pair; by
\cref{sec:fset:grades} another presentation can carry another,
provably equivalent atom.

\subsection{Adoption and its limits}
\label{sec:graded:adoption}

A fiction of this quality, decided, true at every instance,
irrefutable and merely unprovable, can be \emph{adopted}: made a
hypothesis of subsequent derivations.  \emph{Fiction} names a status,
and un-adopted fictions change nothing about what is derivable.
\emph{Adoption} is an optional operation on a fiction, not a second
kind of fiction.  Derivability from an adopted stock $E$ is
derivability in \oga{+}$E$, \oga\ extended by $E$ as axioms, and the
hypothesis notation keeps the dependence in plain sight.  The companion
paper on G\"odel's theorems also uses the word for a rule of
inference, keyed to a system's own proof checker, which derives such a
sentence from a checked warrant inside an extended
system~\cite{goedel-paper}; \cref{sec:concl} returns to that
systematic form.

Adoption needs a warrant that tells a sentence from its negation, and
status cannot: $\varphi$ is a fiction exactly when $\neg\varphi$ is
(\cref{sec:bg:frame}).  Truth in $\Mw$ can.

\begin{thm}[Exactly one is $\omega$-true;
  \isn{omtrue\_cert\_exactly\_one}; classical]
\label{thm:omtrue-one}
Of a sentence that \oga\ decides and its negation, exactly one is
true in $\Mw$.
\end{thm}

\noindent
The remaining facts are routine consequences of \oga's soundness for
$\Mw$, and Appendix~\ref{sec:app-c-adopt} proves them (all classical).
Reasoning from a finite stock of well-formed $\omega$-true sentences is
consistent; in particular, under hypothesis~(i) of
\cref{thm:graded-ext}, adopting $\gamma_f$ is safe.  The warrant is per
sentence, so two such stocks can be adopted together:
adoption warranted by truth in the one model $\Mw$ composes, and by
\cref{thm:omtrue-one} it picks one side of every fiction.  The
equality sentence of two certified codes is decided, by
\textsc{ati}.  From it as a hypothesis, for well-formed
single-slot $m$ and $n$, \oga\ derives every implication ``$k \in m$
implies $k \in n$'' (a derivation in \oga\ from the adopted
hypothesis).

That is substitution on the \emph{set side}: an adopted equality
sentence transports membership in the two sets.  Substitution on the
\emph{member side}, from $m \in C$ to $n \in C$, is what
extensionality must also deliver, and it fails.  Pair membership is a
numeral equation on codes, so a pair distinguishes codes that have the
same members.  The empty set is an affirmed member of $\{\emptyset\}$, while
$\bigcup\emptyset$, which has no affirmed member, is a different code
and so a denied member of $\{\emptyset\}$.  The two codes are moreover
uniformly equal, since \oga\ refutes both membership formulas at an
open argument (\isn{feq\_fempty\_union}, \isn{eqsent\_fempty\_union},
\isn{pair\_not\_leibniz}; classical; Appendix~\ref{sec:app-c-adopt}).
So uniformly equal codes need not be interchangeable as members
(\isn{feq\_not\_member\_leibniz}; classical).  No reading of $=$ that
identifies $\emptyset$ with $\bigcup\emptyset$ validates Leibniz's rule
at the atom $x \in y$.  Graded equality, adopted or not, does not turn
the constructors of \cref{sec:fset} into an extensional set theory.
This is the one place the argument is given; \cref{sec:zf,sec:table}
refer to it.

The picture that emerges is extensionality as a principle priced and
scoped.  Pointwise-equal sets can be treated as having the same
members by adopting their equality sentences into the working stock.
The guarantee holds so long as the adopted equalities are true, and
for pointwise-equal pairs whose equality sentence is $\omega$-true the
warrant is \cref{thm:omtrue-one}'s side of the fiction.  A conclusion
that rests on adopted content is a theorem of \oga{+}$E$ and not of
\oga, so its provenance stays recoverable.  What adoption does not
reach is the sets as members.  The balance sheet of \cref{sec:table}
records extensionality's row accordingly.

\section{Universes and the Transitive Core}
\label{sec:universes}

Set theorists want more than a stock of constructors.  They want
\emph{universes}: single sets closed under all the constructions they
need at once, so that a whole development can live inside one of
them.  Classically this want is codified by Tarski's axiom, the
backbone of Tarski--Grothendieck set theory (the foundation used by
Mizar~\cite{trybulec90tarski}): \emph{every set belongs to some
universe}, a transitive set closed under pairing, union, powerset and
the rest.  In this section ``universe'' always means a set in that
sense.  The companion paper on induction~\cite{iga-paper} uses the
word for a system, a \emph{Kripke universe}, the result of closing off
the truth term of the system below it; \cref{sec:kripke} studies sets
over those systems, and the two notions are unrelated.  The question
here is what the fictional world of \cref{sec:fset,sec:graded} makes
of universe-scale structure, and where its fictions sit.

The answer has three parts.  First, every code lies in a certified
set closed under every constructor of \cref{sec:fset:constructors},
with the certificates threaded through the closure.  The construction
is degenerate: the affirmed members of such a set are, apart from its
seed, exactly the certified codes, so there is in effect one universe,
the certified universal set, which is a member of itself and is not
transitive.  Second,
the fictional world contains a \emph{transitive core}, the closure of
the empty set under pairing, union, a guarded replacement and an
$\omega$ constructor.  The core is transitive and well-founded under
affirmed membership, and on the affirmed side it is exactly as the
omega model $\Mw$ says: a membership in a core set that is true in
$\Mw$ is affirmed.  Every fiction of the core is therefore false in
$\Mw$.  Third, such fictions exist.  G\"odel's second theorem,
mechanized for \oga, makes every membership in the core's union of
$\{\emptyset\}$ a fiction; this is a theorem for the core built over
a search through \oga's own proof checker, and a fact about a union
that finds its members by searching for \oga\ proofs.  At that search
\oga\ denies no membership in the union of any single-slot family
with an affirmed member.  All of this is
machine-checked except where a statement is labeled a prediction or
a remark.

\subsection{The certified universal set}
\label{sec:universes:tarski}

The universe of a code $x$, $\isn{funiv}\;x$, is the set of codes
reachable from $x$ and the empty set by the constructors of
\cref{sec:fset}, together with two admission rules: certified members
of members (transitivity) and certified subsets of members.  The
generation relation is an inductive definition at the level of codes.
The universe itself is then presented as a single set code, the
search set of a primitive recursive checker of coded generation
derivations, so that ``$m$ is a member of the universe of $x$'' is a
membership statement of the \cref{sec:fset} kind.

\begin{thm}[Closure of the certified codes;
  \isn{tarski\_constructor}, \isn{tg\_interpretation}; classical]
\label{thm:tarski}
For \emph{every} code $x$, with no hypothesis on $x$: the universe
$\isn{funiv}\;x$ satisfies the full set discipline and is itself
certified, and the following are affirmed memberships:
\begin{enumerate}
\item $x$ itself, and the empty set, belong to the universe;
\item \emph{pairing}: if $m, n$ belong, so does their pair;
\item \emph{separation}: if $A$ belongs and the separated code
  $\{m \in A \mid \psi\}$ is certified, it belongs;
\item \emph{union and replacement}: if $A$ belongs and is certified
  and single-slot, then $\bigcup A$ and every p.r.\ image $f[A]$
  belong;
\item \emph{powerset}: if $A$ belongs, $\mathcal P_f(A)$ belongs;
\item \emph{transitivity}: if $A$ belongs and $b$ is a certified
  member of $A$, then $b$ belongs; and
\item \emph{subsets}: if $A$ belongs and is certified, and $B$ is a
  certified subset of
  $A$ (in the schematic sense of \cref{sec:graded:ladder}), then a
  separation-name for $B$'s extent within $A$ belongs.
\end{enumerate}
Moreover certification is hereditary in the universe: if the seed $x$
is certified, every member of its universe is certified, and the union and replacement gates
preserve certification.
\end{thm}

\noindent
The Isabelle name recalls Tarski's axiom; the closure is degenerate,
as the next theorem shows.  The work in this theorem is the
internalization: an inductive class
of codes, defined in HOL, becomes the affirmed extent of one certified
code (Appendix~\ref{sec:app-core:tarski}).  As a universe axiom it says
much less than its classical namesake, because the everything set
$\Vall$ of \cref{sec:graded}, whose membership formula is $0 = 0$, is
in every universe (\cref{thm:core-funiv} below).  $\Vall$ affirms every
code, so the transitivity rule admits every certified code.

\begin{thm}[The extent of a universe; \isn{funiv\_extent},
  \isn{funiv\_extent\_cert}, \isn{funiv\_extent\_set},
  \isn{funiv\_mem\_funiv}, \isn{funiv\_self\_mem}; classical]
\label{thm:funiv-extent}
For every code $x$, a code $b$ is an affirmed member of
$\isn{funiv}\;x$ exactly when $b$ is certified or $b$ is $x$.  So if
$x$ is certified, the affirmed members of $\isn{funiv}\;x$ are exactly
the certified codes, the same set for every certified seed.  Every
universe is an affirmed member of every universe, its own included.
\end{thm}

\noindent
From right to left: $\Vall$ is generated in every universe, it
affirms every code, and the transitivity rule then generates each
certified code.  From left to right: every rule of the generation
relation except the seed's concludes a certified code, by an
induction on the relation.  The universe is itself certified
(\isn{fcert\_funiv}), which gives the last sentence.  The universe is
not transitive under affirmed membership.  $\Vall$ is an affirmed
member and affirms every code, including uncertified ones such as a
Liar code, and those are not members; the transitivity rule admits
only certified members of members (an argued consequence of the
theorem).
So Tarski's axiom holds here only in a degenerate form: the certified
codes form one certified set, the \emph{certified universal set},
closed under every constructor, and every code lies in such a set
(adjoin the code as a seed).  There is no
smallness condition and, in effect, one universe: the universal set of
the certified world.  This is the situation of positive set theories
with a universal set, not that of Tarski--Grothendieck universes.
The certificates are what the closure tracks: where classical
closure is unconditional, separation admits certified separated sets,
transitivity certified members, and so on.  Proper and distinct
universes would need a different admission rule, for example one
that does not admit members through a set that affirms every code;
none is mechanized.

\subsection{The transitive core}
\label{sec:universes:core}

The universe admits \emph{any} certified code in the appropriate
position.  Certification, as \cref{sec:fset:boundary} established, is
decidedness rather than groundedness, so certified codes with
fictional members (the diagonal set of \cref{thm:fdiag} is one) are
among its members.  That raises a sharper question, the mirror image
of \cref{sec:hered}'s: within the fictional world, is there a
collection of sets built from nothing, closed under set-forming
operations and transitive, on which affirmation and truth in $\Mw$
agree?  There is, and this subsection builds it.

\paragraph{The constructor closure and its two leaks.}  The first
candidate is the closure of the empty set under the pure constructors
alone --- pairing, union, replacement and powerset --- with the
admission gates of the full universe (seed, separation, subsets,
transitive members) left out.  Call this collection
$\isn{funiv\_g}$ the \emph{constructor closure}.

\begin{thm}[The constructor closure; \isn{funiv\_g\_fcert},
  \isn{funiv\_g\_trans\_pair}, \isn{funiv\_g\_repl\_not\_trans};
  classical]
\label{thm:closure}
The constructor closure contains the empty set and is closed under
the pure constructors by definition; every code in it is certified,
from a base of nothing --- no seed, no assumption.  It is transitive
at pairs: the members of a pair are exactly its two components, so
the members of a pair in the closure are in the closure.  It is not
transitive at
replacement: the image of $\{\emptyset\}$ under the constant map with
value $\Vall$ belongs to the
closure and has $\Vall$ as an affirmed member, and $\Vall$ is not in
the closure.
\end{thm}

\noindent
Replacement by a p.r.\ map puts no condition on the images, so a
closure that admits $f[A]$ for every $f$ admits sets whose members
were never constructed.  The repair is a guard.  Powerset is the
second leak, and the core leaves it out (\cref{thm:trilemma} below
gives the reason).

\paragraph{The transitive core.}  The \emph{transitive core}
$\isn{fcore}$ is the least collection of codes that contains the
empty set and is closed under four constructors:
\begin{itemize}
\item \emph{pairing}: the pair of two core codes;
\item \emph{union}: $\bigcup A$ for a core code $A$;
\item \emph{guarded replacement}: the image $f[A]$ of a core code
  $A$ under a p.r.\ function $f$, admitted only when $f$ sends every
  affirmed member of $A$ to a core code; and
\item \emph{the $\omega$ constructor}: for every index of a p.r.\
  function that computes the von Neumann numerals ($0$ is the empty
  set, and the successor of $x$ is $x \cup \{x\}$, built as the union
  $\bigcup\{x, \{x\}\}$), the image of the everything set under that
  function, whose membership formula says ``$x$ is the function's
  value at some $n$''.
\end{itemize}
There is no powerset constructor.  The $\omega$ constructor is stated
for every index computing the numeral map, so no index is chosen; one
exists, since the numeral map is primitive recursive.  The image of
the everything set under the numeral map is the set $\omega$ whose
affirmed members are exactly the von Neumann numerals
(\isn{fomega\_mem\_iff}).  The guard of replacement is a condition in
HOL on all the affirmed members of $A$, not a check that \oga\
performs.  The core is therefore a class of the metatheory, and it is
not even recursively enumerable (\cref{sec:zf:negative}).

The union of \cref{sec:fset:constructors} finds its members by a
proof search, and the development defines the union, and the core
with it, over any search that hits at a code exactly when \oga\
derives the coded sentence.  Two searches carry it.  The
\emph{original search} enumerates \oga's derivations directly, and
the core over it, written $\isn{fcore}$, is the one used throughout.  The \emph{checker
search} runs \oga's proof checker of \cref{sec:universes:negative}
over the numbers.  The core's construction and its laws,
$\Sigma_1$-completeness, transitivity, $\in$-induction and the
trilemma, are proved once for any such search and hold at both
(\isn{sfcore\_omega\_complete}, \isn{sfcore\_trans},
\isn{sfc\_trilemma}, and at the checker search
\isn{fcoreT\_omega\_complete}, \isn{fcoreT\_trans},
\isn{fcoreT\_mem\_induct}).  The facts about the core's fictions
(\cref{thm:core-fict}) and the core inside the universes
(\cref{sec:universes:inside}) are stated at the original search.  The
two searches differ in one further respect, which
\cref{sec:universes:negative} needs.

\begin{thm}[The transitive core; \isn{fcore\_omega\_complete},
  \isn{fcore\_trans}, \isn{fcore\_mem\_induct},
  \isn{fcore\_funion\_mem\_iff}, \isn{fcore\_frepl\_mem\_iff};
  classical]
\label{thm:core}
Every core code is certified and single-slot, so every membership in
a core set is valued.  Moreover:
\begin{enumerate}
\item \emph{$\Sigma_1$-completeness on the core}: if the membership
  instance of $m$ in
  a core code $A$ is true in $\Mw$, then $m$ is an affirmed member of
  $A$.  Since \oga\ is sound for $\Mw$, membership in a core set is
  affirmed exactly when it is true in $\Mw$;
\item \emph{transitivity}: every affirmed member of a core code is a
  core code;
\item \emph{$\in$-induction}: a property that holds of a core code
  whenever it holds of all the code's affirmed members holds of every
  core code.  Hence every nonempty collection of core codes has an
  element none of whose affirmed members lies in the collection, there
  is no infinite descending chain of affirmed memberships starting at
  a core code, and no core code is an affirmed member of itself; and
\item \emph{the constructors' members}: an affirmed member of
  $\bigcup A$, for a core code $A$, is an affirmed member of an
  affirmed member of $A$, and conversely; an affirmed member of
  $f[A]$ is $f(m)$ for an affirmed member $m$ of $A$, and conversely.
\end{enumerate}
\end{thm}

\noindent
Clause~1 is the standard $\Sigma_1$-completeness of a theory that
contains Peano arithmetic~\cite{hajek93metamathematics}, applied to the
core; the contribution is that the constructors stay within
$\Sigma_1$.  Every core membership formula is
$\Sigma_1$: the empty set's is a false equation, a pair's a
disjunction of numeral equations, and a union's, an image's and
$\omega$'s are existentials over decided equations of compiled
primitive recursive terms, with, in the union's case, a proof search
inside.  Mechanized, every core code's membership formula, and each
of its numeral instances, lies in a syntactic $\Sigma_1$ class: terms
built from variables, zero, successor and compiled primitive
recursive functions, and formulas built from equations of such terms
and searches over a primitive recursive matrix by conjunction,
disjunction and the existential quantifier (\isn{fcore\_s1fm},
\isn{fcore\_s1fm\_inst}; classical).  So clause~1 says that \oga\ derives
every true $\Sigma_1$ sentence of this shape.  The development calls
the property omega-completeness (\isn{fcore\_omega\_complete}); the
name is not the $\omega$-rule
sense of the word (``a theory proving every instance proves the
universal''), which is the property that fails in \cref{sec:graded}.

The hardest case of clause~1 is the union.  A membership $x \in
\bigcup A$ says that some $m$ is a member of $A$ and that a search
for an \oga\ proof of ``$x \in m$'' succeeds.  If this is true in
$\Mw$, then the search has a stage at which it hits, a hit yields a
derivation, and the derivation is an \oga\ proof that $x$ is a member;
induction on the core supplies the same for the membership of $m$ in
$A$.  No positive universal ever needs to be proved, which is where
fiction would enter.  In general the union collects only the
affirmed members of the members of $A$ (\cref{thm:funion}); on the
core, by clause~1, these are all the members that $\Mw$ sees, and that
is why the union axiom holds there (\cref{sec:zf}).  Clause~1 does not
claim the stronger property of \cref{sec:fset:grades}, that every
affirmed instance evaluates to true in \rga's operational semantics.

Transitivity needs no ranks.  The proof defines the core codes all of
whose affirmed members are again such codes, inductively, and shows
that every core code is one; the induction rule of that definition is
$\in$-induction over the core, which is foundation's mechanism, for
free.  The guard on replacement is what makes the argument go
through: the witness of \cref{thm:closure} is not a core code
(\isn{fcore\_not\_f4w}).

Clause~1 also fixes where the core's fictions can be.

\begin{thm}[The core's fictions; \isn{fcert\_omv\_valued},
  \isn{fcore\_omv\_valued}, \isn{fcore\_fict\_omega\_false},
  \isn{fcore\_fict\_iff}; classical]
\label{thm:core-fict}
Every membership instance of a certified code has a value in $\Mw$,
so every membership in a core set has one.  A fictional membership in
a core set is false in $\Mw$.  A membership in a core set is
fictional exactly when its denial is true in $\Mw$ and \oga\ does not
derive that denial.
\end{thm}

\noindent
In the status frame of \cref{sec:bg:frame}, the core's fictions are all
omega-false: each is a true ``no'' that \oga\ cannot prove.  A true
``yes'' cannot be fictional, since it would be affirmed by clause~1.

\paragraph{Why no powerset: the trilemma.}  The powerset of names
$\mathcal P_f$ of \cref{thm:fpow} cannot be added to the core without
giving up clause~1 of \cref{thm:core}.

\begin{thm}[The trilemma;
  \isn{fcore\_not\_pow\_member}, \isn{fc\_trilemma}; classical]
\label{thm:trilemma}
The following hold.
\begin{enumerate}
\item No core code is an affirmed member of the powerset
  $\mathcal P_f(A)$ of any code $A$ whatsoever.
\item Let $K$ be any collection of codes that contains
  $\{\emptyset\}$, is closed under $\mathcal P_f$, and is transitive
  (closed under affirmed members).  Then some code in $K$ has a
  fictional member, so no such collection is free of fictions.
\end{enumerate}
\end{thm}

\noindent
The first clause is a fact about code shapes: an affirmed member of a
powerset passes the powerset's shape test, so it is a separation-name,
and no core code has the shape of a separation-name
(\isn{fcore\_not\_fname}).  The second clause carries the content, and
its witness is built explicitly.  Separate $\{\emptyset\}$ by a
totality universal that \oga\ neither proves nor refutes (one exists:
\cref{thm:boundary}).  The result is a certified separation-name, so
an affirmed member of $\mathcal P_f(\{\emptyset\})$
(\isn{fc\_sepw\_pow}), and its member $\emptyset$ is fictional
(\isn{fc\_sepw\_fict0}): valued, neither provable nor refutable.  A
transitive $K$ closed under $\mathcal P_f$ contains this name, and
with it a fiction.  Powerset is only the vehicle.  The underlying fact
is that certified separation by a sentence that \oga\ neither proves
nor refutes produces a fiction, so any collection that contains this one certified
separation-name has one.  The trilemma holds at the checker search as
well (\isn{fcT\_trilemma}), and at every search
(\isn{sfc\_trilemma}).

\begin{rem}[An omega-true fiction under powerset; argued from the
  mechanized facts]
Some totality universal is a fiction and true in $\Mw$
(\isn{oga\_totality\_fict\_true\_univ}).  With it, the
fictional membership of the witness at $\emptyset$ is true in $\Mw$,
since its pair conjunct is affirmed (\isn{fmem\_fpairI1}) and \oga\ is
sound.  So a transitive collection that contains $\{\emptyset\}$ and
is closed under $\mathcal P_f$ hosts an omega-true fiction, and is not
omega-complete.
\end{rem}

\noindent
The core's fictions are omega-false (\cref{thm:core-fict}); the
fiction that $\mathcal P_f$ brings in is omega-true.  So the core
leaves $\mathcal P_f$ out, and must, to keep clause~1.  The full
universal set of \cref{thm:tarski} keeps $\mathcal P_f$ and transitivity at
certified members, and hosts fictions of both kinds.

\subsection{The core inside every universe}
\label{sec:universes:inside}

\begin{thm}[The core inside every universe; \isn{fcore\_funiv},
  \isn{fc\_uderiv\_ftop}; classical]
\label{thm:core-funiv}
For every code $x$, every core code is an affirmed member of the
universe $\isn{funiv}\;x$.  The everything set $\Vall$ is an affirmed
member of every universe: it is generated in every universe, and a
generated code is an affirmed member.
\end{thm}

\noindent
The universe of $x$ contains $\{\emptyset\}$ and is closed under
replacement, so it contains the image of $\{\emptyset\}$ under the
constant map with value $\Vall$, the witness of \cref{thm:closure}.
That image has $\Vall$ as a certified member, which the transitivity
rule admits.  The first sentence is then a corollary of certification:
core codes are certified (\cref{thm:core}), and every certified code
lies in every universe (\cref{thm:funiv-extent}).  With it, the core's
$\omega$ set lies in every universe, which supplies the universe-level
witness of infinity.

\subsection{The negative side: G\"odel's second theorem at \oga}
\label{sec:universes:negative}

The core contains the set $\bigcup\{\emptyset\}$, the union of the
pair whose two components are both the empty set.  Its membership
formula at any $x$ says that some member $m$ of $\{\emptyset\}$ has
an \oga\ proof of ``$x \in m$'', found by search.  At $m = \emptyset$
that sentence is the false equation $\mathbf S\,\mathbf 0 =
\mathbf 0$, so ``$x \in \bigcup\{\emptyset\}$'' says that \oga\
proves $\mathbf S\,\mathbf 0 = \mathbf 0$.  Its true answer is
``no'', and \oga\ does not affirm it.  To deny it, though, \oga\
would have to derive that its own proof search never finds a
derivation of $\mathbf S\,\mathbf 0 = \mathbf 0$, which is a
statement of \oga's consistency.  The fiction this produces is a
property of the union's definition by a provability search, through
which G\"odel's second theorem reaches the core.  Every core
membership formula is $\Sigma_1$ (\cref{thm:core}), so on the core
the provability key already agrees with $\Sigma_1$ truth; what makes
the denial underivable is the search's presentation, and a search that
rejects a recognizably false code before searching refutes these
memberships (\cref{thm:two-outcomes}).  The fictions below are facts
about the union's search as presented.

\paragraph{G\"odel's second theorem at \oga.}  The companion paper
on G\"odel's theorems proves the second theorem once, for any
calculus with \rga's rules that strips ill-formed hypotheses (drops
from a context the formulas that are not well formed) and any
internal proof checker that satisfies a list of
laws~\cite{goedel-paper}.  \oga\ has a \emph{transparent} checker in
that sense: \rga's own table of rule checks plus one cell for
\textsc{ati}, a cell that recomputes the premise of
\textsc{ati} from its conclusion.  The table is faithful: it accepts a
node exactly when the node is a step of an \oga\ derivation
(\isn{drvChkO\_fires\_iff}).  Write $\ConO$ for \oga's
\emph{consistency sentence}, the universal ``no number is accepted
by \oga's checker as a proof of $0 = 1$''.

\begin{thm}[G\"odel's second theorem at \oga; \isn{oga\_goedel2},
  \isn{oga\_ConOGA\_decided}, \isn{oga\_ConOGA\_open}; classical, with
  the certificate a derivation in \oga]
\label{thm:oga-goedel2}
\oga\ does not derive $\ConO$.  \oga\ derives the decidedness
certificate of $\ConO$, in every context.  \oga\ does not refute
$\ConO$.
\end{thm}

\noindent
The certificate comes from \textsc{ati}: at every number the
checker's verdict is a decided Boolean already in \rga, and \textsc{ati}
gathers the verdicts into a decided universal.  The non-refutation
comes from \oga's soundness for $\Mw$, where $\ConO$ is true.  So
$\ConO$ is decided, not derived and not refuted: a fiction of \oga,
and an omega-true one.  \oga\ stands in nearly the same
relation to \rga's consistency sentence: \oga\ decides it and does
not refute it (\isn{oga\_ConRGA\_decided},
\isn{oga\_not\_refutes\_ConRGA}), and whether \oga\ derives it is
open~\cite{conrga-paper}.

\paragraph{The union of $\{\emptyset\}$.}  The checker search of
\cref{sec:universes:core} is the search that runs this checker.

\begin{thm}[The union of $\{\emptyset\}$;
  \isn{oga\_empty\_union\_not\_affirmed},
  \isn{oga\_empty\_union\_denial\_is\_Con},
  \isn{fcoreT\_empty\_union\_fict},
  \isn{fcoreT\_empty\_union\_denial\_true},
  \isn{fcoreT\_not\_fiction\_free}; classical]
\label{thm:empty-union}
For every number $x$, at every search: \oga\ does not affirm
$x \in \bigcup\{\emptyset\}$, and the denial of
$x \in \bigcup\{\emptyset\}$ is true in $\Mw$ exactly when \oga\ does
not derive $0 = 1$; since \oga\ is consistent, the denial is true.  At
the checker search, $\bigcup\{\emptyset\}$ is a core code and every
membership in it is a fiction, valued and neither affirmed nor
denied, with its denial true in $\Mw$.  So the core at the checker
search is not free of fictions.
\end{thm}

\noindent
So the denial of each membership is, in $\Mw$, exactly \oga's
consistency.  The fiction needs one step more, inside \oga: a
derivation of the denial would yield a derivation of $\ConO$, which
\cref{thm:oga-goedel2} excludes.  That step turns an accepted proof
of $\mathbf S\,\mathbf 0 = \mathbf 0$, at an open proof code (a term
that need not be a numeral), into a hit of the union's search, so it
must read the search's index at an open argument.  At the checker
search the index is an explicit tree, and \rga\ derives its value
there as a conjunction of four tests that the checker formula
supplies (Appendix~\ref{sec:app-core:empty}).

Nothing in this argument is specific to the empty set.  The denial of
a membership $x \in \bigcup A$ at an affirmed member $n$ of $A$ says,
inside \oga, that the search for a proof of $x \in n$ never hits.  The
ex falso transformer of \cref{sec:bg:vocab} turns a checked proof of
$0 = 1$ into a checked proof of $x \in n$, so a derivation of the
denial yields a derivation of $\ConO$, which \cref{thm:oga-goedel2}
excludes.  The step from a checked proof
to a hit of the union's search reads the search's index at an open
proof code; that the index registers a hit there is the
\emph{open-code law} at the instance (Appendix~\ref{sec:app-core:empty}).

\begin{thm}[No membership in such a union is denied;
  \isn{pfT\_union\_undeniable}, \isn{pfT\_open\_code\_law\_inst},
  \isn{union\_undeniable\_of\_law}, \isn{fdiag\_union\_zero\_fict\_T},
  \isn{fdiag\_union\_zero\_fict\_of\_law}; classical]
\label{thm:union-undeniable}
Let $A$ be single-slot, with an affirmed member $n$.
\begin{enumerate}
\item At the checker search, for every $x$ at which $n$'s membership
  formula is well formed, \oga\ does not derive the denial of
  $x \in \bigcup A$.  The open-code law of the checker search's index
  holds at every instance.
\item At any search, the same holds under the open-code law of the
  search's index at the one instance $\langle n, x\rangle$.
\item For some $f$ whose totality universal $\varphi_f$ is an
  $\omega$-true fiction, the membership of $0$ in
  $\bigcup\{\isn{fdiag}\,f\}$ at the checker search is a fiction,
  and an $\omega$-false one.  At the original search the same holds
  under the open-code law at the one instance
  $\langle \isn{fdiag}\,f, 0\rangle$.
\end{enumerate}
\end{thm}

\noindent
If $A$ is also certified, $\bigcup A$ satisfies the set discipline
(\cref{thm:funion}), so at the checker search every membership in it
is affirmed or a fiction: the negative side of a provability-keyed
union over a family with an affirmed member is entirely fictional.
The union of $\{\emptyset\}$ of \cref{thm:empty-union} is the case
$A = \{\emptyset\}$, $n = \emptyset$.  Clause~3 settles, at the
checker search, the question that \isn{funion\_drops\_fiction\_zero}
leaves between denial and fiction (\cref{sec:fset:constructors}).
The open-code law at the original search's index stays open.

\begin{rem}[The original search; a prediction]
At the original search the construction is the same, and so is every
theorem of \cref{sec:universes:core}.  Its index, though, is selected
by a choice operator among the indices that compute the search, so
\rga\ derives no law for its value at an open argument, and the one
step of the proof that reads it is open there.  That consistency
statements depend on the presentation of the proof predicate is
classical~\cite{feferman60arithmetization}; here the two presentations
are two indices of searches with the same hits.  That every membership
in the original core's $\bigcup\{\emptyset\}$ is a fiction is a
prediction; its mechanism is checked in $\Mw$ (the first sentence of
\cref{thm:empty-union}), and the conditional form, under the law at
one instance, is clause~2 of \cref{thm:union-undeniable}.
\end{rem}

\begin{thm}[One core, two outcomes; \isn{sunion\_empty\_denied},
  \isn{pfR\_law\_fails\_at\_refQ}, \isn{pfR\_key\_sigma1\_core},
  \isn{surviving\_fict}; classical]
\label{thm:two-outcomes}
Let the \emph{guarded search} be the checker search whose step first
rejects a recognizably false closed code (a false numeral equation,
or a disjunction of two) and otherwise searches as before.  The
following hold.
\begin{enumerate}
\item The guarded search has the same hits as the checker search,
  exactly \oga's theorems, so it instantiates the search locale and
  carries the transitive core with every theorem of
  \cref{sec:universes:core}.
\item At the guarded search, $\bigcup\{\emptyset\}$ is a core code
  and \oga\ \emph{denies} every membership in it.
\item The open-code law of the guarded search's index fails at every
  rejected instance whose membership formula is well formed, and holds
  at every instance that is not rejected, so the
  $\omega$-false memberships of $\bigcup\{\omega\}$ and the membership
  of $0$ in $\bigcup\{\isn{fdiag}\,f\}$ remain fictions there.  On the
  core the search's hits at a membership instance are its truth in
  $\Mw$, and every core membership formula is $\Sigma_1$.
\item At every search, the replacement over $\omega$ whose image at
  $m$ is $\{\emptyset\}$ if some $k \le m$ is a checker-accepted proof
  of $0 = 1$ and $\emptyset$ otherwise is a core code of which
  $\{\emptyset\}$ is a fictional member.
\end{enumerate}
\end{thm}

\noindent
Clauses~1 to~3 say that which of a provability-keyed union's
memberships are fictions is decided by the open-code law at the
instance, not by the search's key: two searches with the same hits
give one core two negative sides.  Clause~4 says that some fictions
of the core survive every presentation of the search, since denying
that member would say that no accepted proof of $0 = 1$ exists.

\paragraph{A union keyed to \oga's checker.}  A second example uses
the checker formula itself in place of a search.  The
\emph{checker-keyed union} (\isn{kunion}; \cref{sec:kripke} defines
it for any checker) has the membership formula ``some member $m$ of
$A$ has its instance at $x$ accepted by the checker''.  Take the
checker to be \oga's, and the family to be $\{e_1\}$, where $e_1$ is
the code of the formula $0 = 1$, another code of an empty set.  Call
the union $\bigcup_{\mathrm O}\{e_1\}$ (\isn{kUO}).

\begin{thm}[Every membership is a fiction; \isn{oga\_kunion\_fict},
  \isn{kUO\_denial\_omega\_true}; classical]
\label{thm:kunion-fict}
For every number $x$, the membership $x \in \bigcup_{\mathrm
O}\{e_1\}$ is a fiction of \oga: valued, decided, neither affirmed
nor denied.  Its denial is true in $\Mw$.
\end{thm}

\noindent
The proof is a conversion.  In \oga, the membership is interderivable
with the refutation of $\ConO$, and its denial with $\ConO$ itself
(\cref{thm:kunion-conversions}).  \Cref{thm:oga-goedel2} then excludes
both, and \textsc{ati} decides the membership through the
decidedness of $\ConO$.  The checker-keyed union is not a core
constructor.

What stands is a core with two sides.  On the affirmed side, the core
is $\Sigma_1$-complete, transitive and $\in$-inductive, and it lies
inside every universe.  On the negative side, its fictions are exactly
the true ``no'' answers that \oga\ cannot prove
(\cref{thm:core-fict}), and they exist: at the checker search every
membership in the core's $\bigcup\{\emptyset\}$ is one
(\cref{thm:empty-union}), and no membership in the union of a
single-slot family with an affirmed member is denied
(\cref{thm:union-undeniable}).  Both are facts about the union's
search as presented (\cref{thm:two-outcomes}).

\section{A Classical Model of ZF Axioms over the Transitive Core}
\label{sec:zf}

The sections so far asked about the classical axioms one at a time,
each as a statement about the constructors.  A set theorist will ask
a further question: do the codes form a model of a set theory?  That
is, with a first-order calculus in the language of ZF, does the
transitive core of \cref{sec:universes:core}, read through a
satisfaction relation, satisfy some of its axioms and validate its
derivations?  This section gives the first answer.  The core
satisfies four axioms --- pairing, union, infinity and foundation ---
and fails extensionality, powerset and full separation, each failure
with an exact witness.  The model is classical: it is defined in HOL,
with membership read as affirmed membership, that is, as derivability
in \oga, and equality read as identity of codes.  On the core,
affirmed membership coincides with truth in $\Mw$ (\cref{thm:core}),
and the constructors' membership laws are those of a structure built
by pure recursion, so the structure is a classical one.  \oga's role
is that its affirmed side is this structure: \oga\ enters through the
proofs of the constructor laws, chiefly the $\Sigma_1$-completeness of
the core.  The core is not definable in \oga\ (it is not even
recursively enumerable, \cref{sec:zf:negative}), so no consistency
result relative to \oga\ follows.

\subsection{The object calculus and its satisfaction}
\label{sec:zf:calculus}

The \emph{object calculus} is classical first-order logic with
equality over the language $\{\in, =\}$ of ZF.  Its rules are the
usual ones: hypothesis, substitution, weakening, reductio and double negation, the
rules for disjunction, the equality rules with Leibniz's rule, and
the quantifier rules, with variables numbered de Bruijn style as in
\cref{sec:bg:notation}.  Its axioms are the ZF axioms of
extensionality, pairing, union, powerset, infinity (a set with an
empty member, closed under $x \mapsto x \cup \{x\}$) and foundation
(every set with a member has a member disjoint from it), the
separation and replacement schemas, and optionally choice.  A
derivation is a finite list of judgments, each justified by a rule
from earlier ones (\isn{zf.derives}, \isn{zf.valid}).  The calculus is
an object of HOL, like \oga's own derivations.

The model is the transitive core, read through a classical
\emph{satisfaction relation} (\isn{satC}).  Every quantifier ranges
over core codes.  The atom $x \in y$ holds at an assignment of core
codes when the code assigned to $x$ is an affirmed member of the code
assigned to $y$, that is, when \oga\ derives the membership.  The
atom $x = y$ holds when the two codes are identical.  Negation and
disjunction are HOL's.  A fictional membership, neither affirmed nor
denied, is read as a non-membership; by \cref{thm:core-fict} such a
membership is false in $\Mw$ anyway, so on the core the reading
agrees with $\Mw$.

The soundness theorem below concerns the \emph{variable-only language}:
the relational language in which every
membership or equality atom has variables as its two arguments, and
every formula, in a context or as a conclusion, is built from such
atoms by negation, disjunction and the universal quantifier
(\isn{zwf\_prf}).  The language $\{\in, =\}$ has no function symbols,
so every formula of ZF in its usual sense, with the other connectives
defined, belongs to that language.  The calculus as formalized admits
non-variable terms as arguments, and that the restriction loses no
theorem whose formulas are variable-only is a prediction (a
conservativity question about the unrestricted calculus).

\subsection{The four axioms}
\label{sec:zf:roster}

\begin{thm}[The roster over the core; \isn{axc\_pair\_sat},
  \isn{axc\_union\_sat}, \isn{axc\_inf\_sat}, \isn{axc\_found\_sat},
  \isn{axc\_sat}, \isn{zf\_sound\_c}; classical]
\label{thm:zf-roster}
At every assignment of core codes, the transitive core satisfies the
following axioms of ZF:
\begin{enumerate}
\item \emph{pairing}, with the pair as witness;
\item \emph{union}, with $\bigcup F$ itself as witness;
\item \emph{infinity}, with the $\omega$ set of
  \cref{sec:universes:core} as witness, the successor of $x$ being
  $\bigcup\{x, \{x\}\}$; and
\item \emph{foundation}.
\end{enumerate}
Every derivation in the variable-only language in which every line that
is a ZF axiom is one of these four preserves satisfaction: if its
hypotheses are satisfied at an assignment of core codes, so is its
conclusion.
\end{thm}

\noindent
Each witness comes from \cref{thm:core}.  For union the point is
transitivity together with clause~1: the axiom quantifies over core
codes only, and the affirmed members of $\bigcup F$ are the affirmed
members of affirmed members of $F$, which are core codes, so the
restriction to the core costs nothing.  For infinity the $\omega$ set
has exactly the von Neumann numerals as affirmed members, and the
successor witness is the core's own successor.  For foundation the
witness is the $\in$-minimal element of clause~3 of \cref{thm:core},
applied to the core members of the given set.

The condition in the last sentence is on lines, not on uses of the
axiom rule, because a derivation in the development's calculus is an
unlabeled list of judgments (\isn{gaxc\_prf}).  So a derivation that
proves, say, an instance of the separation schema by logic alone and
lists it as a line lies outside the class the theorem covers, even
though no axiom outside the four is used.  The soundness argument
consumes the condition only at the axiom rule
(Appendix~\ref{sec:app-zf}), so the wider class is sound as well (a
remark, argued from the proof's structure); a mechanized proof would
need a calculus that labels its uses of the axiom rule.

\begin{thm}[Consistency of the roster;
  \isn{zfcore\_consistent}; classical]
\label{thm:zf-consistent}
No derivation in the variable-only language in which every line that is
a ZF axiom is one of pairing, union, infinity and foundation derives
a contradiction ($\neg(v_0 = v_0)$) from no hypotheses.
\end{thm}

\noindent
The theorem follows from \cref{thm:zf-roster}: a derivation of
$\neg(v_0 = v_0)$ would make it satisfied at the assignment that
sends every variable to the empty set.  It establishes nothing beyond
what any classical model of the four axioms gives.  They are a weak
fragment of ZF, with simple models such as the sets of rank below
$\omega + \omega$, and HOL could give their consistency by such a
model directly.  What \cref{thm:zf-roster} adds is the identity of
the model: it is \oga's own transitive core, built from codes by the
constructors of \cref{sec:fset}, every membership it asserts an \oga\
theorem.

\subsection{What the core does not satisfy}
\label{sec:zf:negative}

\begin{thm}[Extensionality and powerset over the core;
  \isn{axc\_ext\_fails}, \isn{zfcore\_fempty\_ne\_union},
  \isn{zfcore\_union\_fempty\_empty}, \isn{axc\_pow\_not\_fpow};
  classical]
\label{thm:zf-negative}
The following hold, with equality read as code identity.
\begin{enumerate}
\item The core does not satisfy extensionality: the empty set and the
  union of the empty set are two distinct core codes, and neither has
  an affirmed member.
\item The powerset constructor supplies no powerset in the core's
  sense: for no code $x$ are the core members of $\mathcal P_f(x)$
  exactly the core codes all of whose core members are members of
  $x$.
\end{enumerate}
\end{thm}

\noindent
Extensionality fails because codes are intensional: two constructions
with the same members are two codes.  The empty set and
$\bigcup\emptyset$ are moreover uniformly equal, and graded equality,
adopted or not, does not repair the failure, since pairing and every
constructor keyed to numeral codes distinguish co-extensive codes as
members (\isn{pair\_not\_leibniz}; \cref{sec:graded:adoption} gives
the argument).  So a satisfaction relation that read $=$ through the
equality sentences would not validate Leibniz's rule at the atom
$x \in y$.  For powerset the
failure in \cref{thm:zf-negative} is clause~1 of \cref{thm:trilemma}:
the empty set is a core subset of every set, but no core code is an
affirmed member of any $\mathcal P_f(x)$.

The failure of powerset is not confined to the constructor's code,
and separation by an arbitrary formula fails as well.

\begin{thm}[No powerset and no full separation over the core;
  \isn{axc\_pow\_fails}, \isn{zfc\_no\_core\_pow\_empty},
  \isn{sepc\_par\_vn\_iff}, \isn{sepc\_no\_core\_difference},
  \isn{axc\_sep\_fails}, \isn{axc\_sep\_fails\_ex}; classical]
\label{thm:zf-negative-full}
The following hold, with equality read as code identity.
\begin{enumerate}
\item The core satisfies no form of the powerset axiom: the axiom is
  false over the core at every assignment, whatever the witness.
  Already the empty set has no core powerset: no core code has, among
  the core codes, exactly those without affirmed members as its
  affirmed members.
\item The core does not satisfy the separation schema.  There is a
  core code $p$, the guarded replacement of $\omega$ by a
  primitive recursive map, whose numeral members are exactly the
  numerals of the members of the diagonal halting set $K$, and no core
  code has as its core members exactly the members of $\omega$ that
  are not members of $p$.  So the separation instance of set
  difference, by the formula $\neg(x \in w)$ with the parameter $w$,
  is false at every core assignment that gives $w$ the value $p$, and
  so at some core assignment.  It is not claimed false at every
  assignment.
\end{enumerate}
\end{thm}

\noindent
Both proofs are computability arguments on affirmed extents, and both
go through a primitive recursive inverse of the numeral map
(\isn{zfc\_vinv}).  For powerset there are core sets $y_e$, computed
from $e$, that have an affirmed member exactly when $e$ lies in $K$
(\isn{zfc\_pow\_family}).  For $e$ outside $K$ these are many codes of
one extension, the empty one.  The affirmed members of any code form a
recursively enumerable collection, by search through \oga's
derivations (\isn{fmem\_extent\_rens}, \isn{fcore\_extent\_rens},
\isn{fcore\_omega\_extent\_rens}; classical), so a core powerset of
$\emptyset$, which would have to
affirm exactly the $y_e$ with $e \notin K$, would make the complement
of $K$ recursively enumerable, which it is not.  For separation the
parameter $p$ carries $K$ in its numeral members, and a core code for
the members of $\omega$ outside $p$ would enumerate the complement of
$K$ in the same way.  Neither proof uses the $\Sigma_1$-completeness
of the core; both use only that affirmed extents of codes are
recursively enumerable.

Both obstructions are obstructions of code identity.  The separation
failure, restated with equality read as code identity, is
\isn{sep\_fails\_code\_identity} (classical).  Its parameter $p$ has
the code $\{\emptyset\}$ of the pair constructor as a member, a junk
member that is co-extensive with the core's von Neumann numeral $1$
and a different code (\isn{sepc\_par\_junk\_coextensive}; classical).
The core is
well-founded under affirmed membership (\cref{thm:core}), so it has an
extensional quotient, its Mostowski collapse, in which co-extensive
codes are identified.  In that quotient the empty set has a powerset,
$\{\emptyset\}$, since every core code without affirmed members
collapses to $\emptyset$ (a remark, argued from the definitions).  The
difference instance of clause~2 is predicted to have a witness there
too, by a limit construction that realizes
$\omega \setminus (K \cup \{1\})$ (a prediction, confidence $0.8$).
Which axioms the extensional
quotient satisfies is open.  Under code identity the core sits below
the familiar weak set theories.  Kripke--Platek set theory
(KP)~\cite{barwise75admissible} has
extensionality, pairing, union, $\Delta_0$-separation,
$\Delta_0$-collection and the $\in$-induction schema; the core lacks
extensionality, and the separation instance of clause~2 has a
$\Delta_0$ formula, a negated membership, so the core also lacks
$\Delta_0$-separation.  It is below CZF and below basic set theory for
the same reasons.  It is a closure under operations that preserve
recursively enumerable affirmed extents --- pairing, union, primitive
recursive images, $\omega$ --- and not under difference.  Its
relatives are the positive set theories, whose comprehension is
restricted to positive formulas, and hereditarily recursively
enumerable structures.

The remaining axioms are open, and the expectations about them, with
their mechanisms, are these.
\begin{itemize}
\item \emph{Bounded positive separation} (the target).  Separation by
  formulas built from $\in$, $=$, conjunction, disjunction and
  bounded existential quantifiers is the expected positive result.
  The failing instance of \cref{thm:zf-negative-full} lies outside
  this class: its formula is a negated membership.
  The route is a translation of such formulas into \oga\ sentences,
  and its first step is mechanized: each atom at an assignment of
  core codes has an internal \oga\ sentence that \oga\ derives exactly
  when the atom is satisfied, and that is true in $\Mw$ exactly then
  (\isn{satC\_name\_mem\_iff}, \isn{satC\_name\_eq\_iff} for
  derivability, \isn{satC\_name\_mem\_omv}, \isn{satC\_name\_eq\_omv}
  for truth in $\Mw$; classical).
  Membership is named by the set's membership formula, which works
  because the core is $\Sigma_1$-complete; equality is named by the
  equation of two numerals.  A negated membership atom is not
  expected to have such a name, and the reason is the negative side of
  \cref{sec:universes:negative}: a membership that \oga\ does not
  affirm need not be one that \oga\ denies.  An unbounded existential
  is not expected to have one either, for a different reason: it
  ranges over all core codes, so its name would need the core
  predicate inside \oga, and that predicate is not even recursively
  enumerable (\isn{fcore\_not\_re}; classical;
  \cref{thm:app-zf-core-not-re}).  The complement of the halting set
  reduces to it through a halting-keyed guarded replacement, so the
  obstacle is the guard, a condition in HOL on every affirmed member.
\item \emph{Replacement} (open).  The schema needs functional
  formulas to be turned into the p.r.\ indices that the guarded
  replacement constructor consumes.
\end{itemize}

So the model has the shape of a weak set theory with the collecting
axioms that the constructors build directly: pairs, unions, $\omega$,
and foundation from the core's $\in$-induction.  Under code identity
it lacks extensionality, powerset and full separation, the last two
for one computability reason.  A powerset of names in the sense of
\cref{thm:fpow} is excluded for a second reason, the trilemma: it
would bring an omega-true fiction into a transitive collection, which
the core's $\Sigma_1$-completeness forbids.

\section{The Checker-Keyed Union over the Kripke Universes}
\label{sec:kripke}

Every construction so far lives in \oga, whose one extra rule makes
certificates abundant and fictions possible.  The series also has
stronger systems of a different kind.  The companion paper on
induction~\cite{iga-paper} builds, above \iga\
(\cref{sec:bg:systems}), a tower of systems obtained by
\emph{closing off} \iga's truth term: the next system adds the
bivalence of the truth term of the one below, which makes that truth
term false of every sentence outside its fixed point.
``Closing off'' is Kripke's own phrase for passing from a fixed point
of his truth construction to its classical
reading~\cite{kripke75outline}.  The system at each stage is a
\emph{Kripke universe}, indexed by its \emph{level}: level $0$ is
\iga, and level $n+1$ closes off the truth term of level $n$.  A
Kripke universe is a system and not a set, and it has nothing to do
with the universes of \cref{sec:universes}.
The closest precedents are Scott's hierarchy of truth definitions
over a model of the $\lambda$-calculus, with its sequence of
universes of classes~\cite{scott75combinators}, and Kahle's
universes over Frege structures~\cite{kahle03universes}.  The
companion paper compares the tower with both, and \cref{sec:related}
returns to them.

The Kripke universes are sound for the \emph{closed-off model} of the
companion paper, the classical reading of the truth term's least
fixed point.  Along the tower of the truth term $\Tr$ they are not
sound for $\Mw$ from level~$1$ on: level~$1$ derives a sentence not
true in $\Mw$ (\isn{up\_itb\_not\_omega\_sound}; classical), and the
companion paper extends this to every level of that tower, each of
which derives the Liar.  For the levels of the constant-free
presentation, the ones that carry the union below, only soundness for
the closed-off model and consistency are established; whether they
are sound for $\Mw$ is not settled.  Their warrant is the closed-off
model: they are Kripke-grounded in the sense of \cref{sec:bg:frame}.
The companion paper proves that the Kripke universes of
the constant-free presentation of the truth term form a consistency
tower: each derives the consistency of the level below and not its
own~\cite{iga-paper}.  The levels have no \textsc{ati}, so the set
stack of \cref{sec:fset}, whose certificates need \textsc{ati}, does
not carry over.  This section asks what set theory sees of the tower
anyway.  The answer so far is one constructor, the union keyed to a
proof checker, with its specification, and one family on which it is
exact: the union of $\{e_1\}$, a set whose every candidate member is a
member exactly when the checked system is inconsistent.  That set is
the consistency tower in set notation.  A status table places it, and
the Liar, in the frame of \cref{sec:bg:frame}.  The Kripke world is
therefore the thinnest of the four: one construction, which is the
companion paper's tower restated, and the statuses it takes.

\subsection{The checker-keyed union}
\label{sec:kripke:union}

The union of \cref{sec:fset} finds members by searching for \oga\
proofs.  At a Kripke universe the relevant proofs are the level's
own, and the companion papers supply a checker for them: a primitive
recursive table of rule checks, compiled into a formula that says
``this number is a proof of that sentence''.  The \emph{level
checker} of a list $L$ of truth terms is \iga's checker with one tag
rule for each element of $L$, and it is faithful: it accepts a node
exactly when the node is a step of a derivation in
$\iga+\mathrm{Biv}(L)$~\cite{iga-paper}.  For any checker table $D$,
write $\mathit{Con}_D$ for the sentence ``no number is accepted by
the checker of $D$ as a proof of $0 = 1$''.  At the table of \oga's
checker this is $\ConO$; at the level checker of $L$ it is the level
consistency sentence $\ConL$ of the companion paper.

The \emph{checker-keyed union} $\bigcup_D A$ (\isn{kunion}) is
defined by the checker formula itself: its membership formula at $x$
says that some $m$ satisfies $A$'s membership formula and that some
number is accepted by the checker of $D$ as a proof of the
instance at $x$ of the formula with code $m$.  The instance's code is
computed by an explicit substitution term, read only at numerals.
The definition's specification is the expected one.

\begin{thm}[The specification; \isn{kunion\_honest}; classical]
\label{thm:kunion-spec}
Work in any calculus with \rga's rules that strips ill-formed
hypotheses.  Let the table $D$ be faithful to a rule relation, and
let $A$ be single-slot.  If a context affirms that the code of a
well-formed formula $t$ is a member of $A$, and the rule relation
proves the instance of $t$ at $x$ from no hypotheses, then that
context affirms $x \in \bigcup_D A$.
\end{thm}

\noindent
So the checker-keyed union affirms every member instance that the
table proves.  On one family it does more.  Let $e_1$ be the code
of the formula $0 = 1$, a code of an empty set, and consider
$\bigcup_D\{e_1\}$.  A number $x$ is a member of this union exactly
when some number is a checked proof of $0 = 1$, whatever $x$ is, so
membership is inconsistency and non-membership is consistency.  That reading is internal, in every
calculus of the relevant kind.

\begin{thm}[The conversions; \isn{kunion\_den\_iff\_Con},
  \isn{kunion\_mem\_iff\_negCon}; classical, each direction turning a
  derivation in the calculus into another]
\label{thm:kunion-conversions}
Let the calculus have \rga's rules and strip ill-formed hypotheses
(\rga, \iga, \oga\ and every Kripke universe qualify), and let $D$ be
any checker table.  For every context $\Gamma$ and number $x$:
$\Gamma$ derives the denial of $x \in \bigcup_D\{e_1\}$ exactly when
$\Gamma$ derives $\mathit{Con}_D$, and $\Gamma$ derives
$x \in \bigcup_D\{e_1\}$ exactly when $\Gamma$ derives
$\neg\mathit{Con}_D$.
\end{thm}

\noindent
The four directions are \isn{kunion\_den\_of\_Con},
\isn{kunion\_Con\_of\_den}, \isn{kunion\_mem\_of\_negCon} and
\isn{kunion\_negCon\_of\_mem}, and each builds a derivation from a
given one using the calculus's rules alone.  None uses a property of
the table, so the conversions hold at \oga's checker, at every level
checker, and at tables that check nothing in particular.  The hardest
direction is the first: from $\mathit{Con}_D$ to the denial of a
membership at an arbitrary member.  The proof splits on the decided
equation ``the member is $e_1$''.  Off $e_1$ the pair refutes the
member; at $e_1$ the equation rewrites the consistency sentence into
the denial that the member's instance has a checked proof.

At \oga's own checker, \cref{thm:kunion-conversions} with
\cref{thm:oga-goedel2} gives \cref{thm:kunion-fict}: every membership
in $\bigcup_{\mathrm O}\{e_1\}$ is a fiction.  At the levels, it gives
the tower.

\subsection{The tower in set clothing}
\label{sec:kripke:tower}

Write $\bigcup_L\{e_1\}$ (\isn{kU}) for the union keyed to the level
checker of a list $L$.  The theorem below concerns the constant-free
stratified lists of the companion paper: $[\,]$, and $L$ followed by
the constant-free truth term of $L$, for each such $L$.  The list of
length $n$ gives the constant-free Kripke universe at level $n$, and
appending one term passes to level $n+1$.

\begin{thm}[The tower in set clothing; \isn{kU\_tower},
  \isn{kU\_denial\_omega\_true}, \isn{kU\_Nil\_undecided},
  \isn{kU\_tower\_strict}; classical, with the denial in clause~1 a
  derivation in the Kripke universe at the next level]
\label{thm:ku-tower}
For every constant-free stratified list $L$ and every number $x$:
\begin{enumerate}
\item the Kripke universe one level above $L$ denies
  $x \in \bigcup_L\{e_1\}$;
\item the Kripke universe of $L$ neither affirms nor denies
  $x \in \bigcup_L\{e_1\}$, and the level above does not affirm it;
\item the denial is true in $\Mw$; and
\item at level $0$, that is at \iga, the membership is moreover
  undecided: \iga\ does not derive its decidedness certificate.
\end{enumerate}
Along any constant-free stratified list $L$, with prefix levels
taken at lengths $i < j \leq$ the length of $L$, the level of the
length-$j$ prefix denies the memberships of the union keyed to the
length-$i$ prefix, which the level of that prefix neither affirms nor
denies.
\end{thm}

\noindent
The theorem is the consistency tower of the companion paper,
restated through \cref{thm:kunion-conversions}: clause~1 is the
derivation of $\ConL$ one level up, and clause~2 is G\"odel's second
theorem at the level checker together with the next level's
consistency.  Clause~4 uses \iga's disjunction property: a
decidedness certificate is a derivable disjunction, and neither
disjunct is derivable.  What the set-theoretic form adds is the
location of the change.  Each closing-off resolves set-theoretic
questions on the denial side of a proof-search constructor, and it
resolves them for the level below, never for itself.  The memberships
it resolves are true ``no'' answers, so a resolution is an omega
fact, in agreement with $\Mw$.  At \oga\ the same construction
yields a fiction (\cref{thm:kunion-fict}), and at \iga\ an
undecided sentence.  \oga\ and \iga\ differ in more than one way
(ground induction and the checkers differ too), but the decisive
difference here is \textsc{ati}, which decides what \iga\ leaves
undecided without resolving it: in \oga\ the membership is decided
through the decidedness of $\ConO$, while \iga's disjunction property
shows that \iga\ derives no decidedness certificate for it.

\subsection{The statuses of a membership}
\label{sec:kripke:status}

The status frame of \cref{sec:bg:frame} applies at every system: the grade
of a sentence (affirmed, denied, or open, and open either a fiction or
undecided) and the provenance of a verdict (an omega fact, or a Kripke
fact).  The Kripke universes are where the second provenance occurs.
A \emph{Kripke fact} is an affirmed or denied sentence that has no
value in $\Mw$ at all; $\Mw$ is a partial valuation, and the
sentences keyed to a truth term are typically outside its domain.  A
Kripke fact is true in the closed-off model, by the soundness of the
level for that model, which holds at both towers used here.  At a
Kripke universe there is no valuation layer of the kind \oga\ has,
so there ``fiction'' means exactly decided and open.  One further
property is relative to a truth term: a sentence is \emph{split} at a
given point when the system affirms it while denying the truth term at
that point; for the Liar the point is the sentence's own.  That is the
Kripke--Feferman signature, $\varphi$ together with the untruth of
$\varphi$, which Kripke--Feferman truth with consistency exhibits at
the Liar~\cite{reinhardt86remarks,feferman91reflecting}.  The statuses are mechanized as definitions
(\isn{kst\_open}, \isn{kst\_fict}, \isn{kst\_kfact} and their
companions).

The Liar takes all of these values in turn.  The Liar sentence
says that the truth term is false at the sentence's own point; it is
a Liar sentence of the kind that \cref{sec:fset:grades} sets aside.
It has no value in $\Mw$ (\isn{liar\_valueless}).

\begin{thm}[The Liar at levels $0$ and $1$; \isn{liar\_row\_0},
  \isn{liar\_row\_1}; classical, with the Liar's affirmation at
  level~$1$ a derivation in that level]
\label{thm:liar-rows}
At level $0$ (\iga) the Liar is undecided.  At level $1$, \iga\ with
the bivalence of the truth term, the Liar is affirmed, a Kripke fact
and split: the level derives the Liar, the Liar is true in the closed-off model
and has no value in $\Mw$, and the level denies the truth term at
the Liar's point (the Liar is literally that denial) and does not affirm
it.
\end{thm}

\noindent
The Liar's rows live on the tower of the truth term $\Tr$, the
union's on the constant-free tower of $\Trc$.  One system carries
both, a \emph{mixed level}: the system of the list $[\Trc, \Tr]$,
which adds the bivalence of $\Tr$ to the constant-free level~$1$ and so
contains both level-$1$ systems.  It is consistent
(\isn{lvl\_mix\_sound}), and it denies every membership in
$\bigcup_{[\,]}\{e_1\}$, affirms none, and affirms the Liar
(\isn{kU\_mixed\_level\_1}; classical, with the denial and the
affirmation derivations in that system).

\Cref{tab:kripke-status} collects the rows.  Each entry is
machine-checked except those marked as predictions or as open.

\begin{table}[!t]
\centering\footnotesize
\begin{tabular}{@{}>{\RaggedRight\arraybackslash}p{0.21\textwidth}%
  >{\RaggedRight\arraybackslash}p{0.16\textwidth}%
  >{\RaggedRight\arraybackslash}p{0.2\textwidth}%
  >{\RaggedRight\arraybackslash}p{0.2\textwidth}%
  >{\RaggedRight\arraybackslash}p{0.12\textwidth}@{}}
\toprule
\textbf{Sentence} & \textbf{\iga\ (level $0$)} & \textbf{level $1$} &
\textbf{level $2$} & \textbf{\oga}\\
\midrule
the Liar (tower of $\Tr$)
  & undecided \newline \isn{liar\_row\_0}
  & affirmed, Kripke fact, split \newline \isn{liar\_row\_1}
  & open question (prediction: affirmed, not split)
  & ---\\
$x \in \bigcup_{[\,]}\{e_1\}$ (constant-free tower)
  & undecided \newline \isn{kU\_row\_Nil}
  & denied, omega fact \newline \isn{kU\_row\_next}
  & denied, omega fact \newline \isn{kU\_tower\_strict}
  & ---\\
$x \in \bigcup_{[\Trc]}\{e_1\}$ (constant-free tower)
  & ---
  & open \newline \isn{kU\_row\_open}; fiction or undecided unknown
  & denied, omega fact \newline \isn{kU\_row\_next}
  & ---\\
$x \in \bigcup_{\mathrm O}\{e_1\}$ (\oga's checker)
  & ---
  & ---
  & ---
  & fiction \newline \isn{kUO\_row}\\
\bottomrule
\end{tabular}
\caption{The statuses of four sentences at the first Kripke universes
and at \oga, in the frame of \cref{sec:bg:frame}.  The Liar's levels are
those of the tower of $\Tr$ (level~$1$ is \iga\ with the bivalence of
$\Tr$); the union's are the constant-free Kripke universes, where the
level of a list is its length.  The names are those of the mechanized
rows, each a classical fact.}
\label{tab:kripke-status}
\end{table}

\paragraph{What is open.}  Three questions remain, each a
prediction or an open problem.
\begin{itemize}
\item \emph{Decidedness at a level.}  At a level $n \geq 1$ the
  membership $x \in \bigcup_L\{e_1\}$ is open, but whether it is a
  fiction or undecided is not known.  A derivation of its
  decidedness certificate at the level would make it a fiction.  A
  proof that the level does not derive that certificate, for instance
  from a disjunction property of the level, would make it undecided.
  A refutation of the certificate cannot serve: from the negation of
  $\varphi \lor \neg\varphi$ the level derives both $\neg\varphi$ and
  $\neg\neg\varphi$, so a refutation would make the level
  inconsistent.  Neither alternative is proved.
\item \emph{The Liar at level $2$.}  The truth term of level $2$
  reads the truth term of level $1$ both positively and negatively,
  so it is predicted to affirm the Liar's truth, and the Liar would
  then be affirmed and no longer split at level~$2$.  This is a
  prediction, so the split at level~$1$ is not called temporary.
\item \emph{The truth-teller.}  The sentence that says the truth
  term is true at its own point is predicted to be undecided at \iga\
  and denied at level~$1$ (the latter with confidence $0.5$), by
  bivalence and ground induction at the
  truth term: in the case where the truth-teller holds, ground
  induction with the decided motive ``the point is not the
  truth-teller's'' yields a contradiction.  Neither row is
  mechanized, so the table omits the sentence.
\end{itemize}

The pattern the rows suggest, as a prediction, is that the tower
changes set theory in two ways.  Memberships keyed to the truth term
gain Kripke facts, true only in the closed-off model.  Memberships
keyed to proof search gain omega facts one level late.

\section{Sets and Types without \textsc{ati}}
\label{sec:pg}

\providecommand{\Ord}{\mathcal{O}}			%
\providecommand{\HC}{\mathrm{HC}}			%
\providecommand{\hcin}{\mathrel{\in_{\mathrm{H}}}}	%
\providecommand{\shad}[1]{\widehat{#1}}		%

Every set world after \cref{sec:hered} rests on a rule beyond \rga.
The fictional world of \cref{sec:fset,sec:graded,sec:universes,sec:zf}
rests on \textsc{ati}, and the Kripke universes of \cref{sec:kripke}
rest on the closing-off.  This section asks what is left without
them: what set and type reasoning the systems \rga\ and \iga\ support
on their own.  The question matters because these two systems have a
property that \oga\ and the Kripke universes give up.  They are
\emph{proof-grounded}: sound for a semantics whose certificates for
true universals are the systems' own derivations (\cref{sec:bg:systems}).
Three consequences carry everything below: a derivation of a
disjunction names a side (the disjunction property), a refuted
universal has a refuted numeral instance (the witness property), and
every theorem is true in the omega model $\Mw$.  The third comes from
the certificate semantics itself (\isn{gs\_omega\_true}), not from the
first two: the disjunction and witness properties alone do not entail
omega-soundness, so that every verdict below is an omega fact, with no
Kripke facts, is a consequence of the semantics.

\paragraph{A restricted deduction theorem.}  One fact of grounded logic
explains where rules hold and their internalized sentences do not.

\begin{rem}[A restricted deduction theorem; argued, with
  \isn{ir\_impI\_bool} one direction and \cref{thm:pg-boundary} the
  mechanized instance at a value atom]
Implication introduction is admissible at a hypothesis, for every
conclusion, exactly when the hypothesis is decided.  In one direction,
a GA calculus introduces $\chi \limp \psi$ from a derivation of $\psi$
under $\chi$ when $\chi$ is decided (\isn{ir\_impI\_bool}).  In the
other, take the conclusion to be $\chi$ itself: the rule would turn the
trivial derivation of $\chi$ under $\chi$ into $\chi \limp \chi$, which
is $\neg\chi \lor \chi$ by the definition of implication
(\cref{sec:bg:vocab}), the decidedness of $\chi$.
\end{rem}

\noindent
The fact is elementary; its use here is as a lens.  Rules are free,
and internalized implications cost decidedness.  It recurs below:
\begin{itemize}
\item the sentence form of $\in$-induction fails at an undecided
  universal, while its rule form holds (\cref{thm:pg-found});
\item products over an inductive predicate, read as implications from
  membership, need the decidedness of membership, which only a rung
  above \iga\ supplies (\cref{sec:pg:w}, a remark);
\item the data fragment's products stop where the domain's
  membership stops being decided (\cref{thm:pg-boundary});
\item for a restricted universal over a decided domain, the
  decidedness rule is exactly \textsc{ati} (\cref{thm:pg-xihi}); and
\item the sentence forms of separation and collection for unbounded
  formulas are predicted to fail in \rga\ and \iga\ for the same reason,
  while \oga, which decides unbounded set quantifiers, has them
  (\cref{sec:pg:hf}).
\end{itemize}

The section proceeds as follows.  \Cref{sec:pg:status} shows that a
proof-grounded system has no fictions and no Kripke facts.
\Cref{sec:pg:hf} gives the hereditarily finite sets at every system
of the series.  \Cref{sec:pg:w} develops inductive predicates in the
style of W-types in \iga, and \cref{sec:pg:hc} builds with them an
internal counterpart of the transitive core of
\cref{sec:universes:core}.  \Cref{sec:pg:fun} turns to function types,
and \cref{sec:pg:picture} assembles the picture: what a proof-grounded
type theory in this family has, and what each further rule adds.

The section uses the status frame of \cref{sec:bg:frame}, with its
Kripke-grounded systems, and the Kripke universes of
\cref{sec:kripke}, with their closed-off model.  The tower of $\Tr$
from level~$1$ on (level~$1$ here, every level in~\cite{iga-paper})
and the class rung of \cref{sec:pg:w} are proved not omega-sound, and
so not proof-grounded, since a proof-grounded system's theorems are
true in $\Mw$.  Whether the constant-free levels are omega-sound, or
proof-grounded, is open.  \iga\ and the rungs are those of
\cref{sec:bg:systems}, and one further rung appears.  For a closed
order $R$, the
rule $\mathrm{AccBiv}_R$ makes the accessibility of every number along
$R$ decided.  A number is \emph{accessible} along $R$ when all its
$R$-predecessors are accessible, a least fixed point, so that
classically no infinite descending $R$-chain starts at it.  The
companion paper on induction uses $\iga + \mathrm{AccBiv}$ at ordinal
notation systems to reach the strength of well-ordering
proofs~\cite{iga-paper}.

\subsection{What a proof-grounded system loses}
\label{sec:pg:status}

A \emph{certificate semantics} evaluates a sentence by running its
computation, as \rga's operational semantics does, except that a
universal is valued true only through a \emph{certificate}: a
derivation, in a fixed calculus, of the universal's instance at a
fresh variable.  A calculus is proof-grounded when every derivation in
it is sound for the certificate semantics whose certificates are its
own derivations.  Three classical consequences carry everything below:
the \emph{disjunction property} (a derivable disjunction has a
derivable disjunct), the \emph{witness property} (a refuted universal
has a refuted numeral instance), and the truth of every theorem in
$\Mw$.  The proof-grounded systems include \rga, \iga, and $\iga +
\mathrm{AccBiv}_R$ at the Veblen order of the notations below
$\Gamma_0$, at Buchholz's countable order, and at every closed order
$R$ that meets two hypotheses: the pairs of $R$ that \iga\ does not
refute form a well-founded relation, and the extended system derives
accessibility at a free variable (\isn{givR\_gsem\_sound}).  A
calculus \emph{certifies} a family $f$ when it derives the uniform
decidedness sentence $\forall v.\,(f\,v)$ decided.

\begin{thm}[No fictions; \isn{pg\_decided\_iff}, \isn{pg\_no\_fict},
  \isn{pg\_no\_kfact}, \isn{pg\_status}, \isn{pg\_cert\_factual},
  \isn{pg\_cert\_not\_gap}; classical]
\label{thm:pg-status}
In every proof-grounded calculus, and so in each of the systems just
listed:
\begin{enumerate}
\item a sentence is decided exactly when the calculus affirms it or
  denies it;
\item no sentence is a fiction, and no sentence is a Kripke fact, so
  every sentence is an omega fact or undecided; and
\item if the calculus certifies a family, then every instance of the
  family is an omega fact, so a family with an undecided instance is
  not certified.
\end{enumerate}
\end{thm}

\noindent
The proof is short.  A decidedness
certificate for $\varphi$ is a derivable disjunction $\varphi \lor
\neg\varphi$, so by the disjunction property one side is derivable,
and a decided sentence is never open.  An affirmed or denied verdict
is true in $\Mw$ because every theorem is, so its provenance is an
omega fact; a Kripke fact needs a verdict on a sentence with no value
in $\Mw$, which a theorem true in $\Mw$ cannot be.  Clause~3
instantiates the uniform certificate at a numeral and applies
clause~1.

In the status frame of \cref{sec:bg:frame}, a proof-grounded system
has only affirmed, denied and undecided sentences, and every verdict
is an omega fact; the \iga\ column of \cref{tab:kripke-status} shows
the contrast with \oga\ on the checker-keyed union.

Clause~3 is the wall of \cref{thm:wall} in general form:
certification never outruns factuality.  At the halting family it
takes a concrete shape.  For a point $x$ write $\mathrm{ofam}(x, n)$
for ``the diagonal computation at $x$ has not halted by stage $n$'',
a decided equation at each $n$, so that $\forall n.\,\mathrm{ofam}(x,
n)$ says that $x$ never halts.  \rga\ certifies the family
$\mathrm{ofam}(x, \cdot)$ at every $x$ (\isn{pg\_rga\_cert\_ofam}).
Some non-halting $x$ leaves the universal undecided at \iga\
(\isn{gi\_halting\_undecided}), and at that point
\iga\ certifies no family one of whose instances computes in one step
to the universal (\isn{pg\_iga\_cert\_not\_halting}).

\subsection{The hereditarily finite sets at every system}
\label{sec:pg:hf}

The finite sets need no rung.  A number $n$ codes the finite set of
those $m$ whose binary digit $m$ in $n$ is $1$ (Ackermann's coding),
so that $\emptyset$ is $0$, $\{\emptyset\}$ is $1$, and every
hereditarily finite set has exactly one code.  Classically, Ackermann's
coding makes the hereditarily finite sets and the natural numbers
interpretable in each other, and the hereditarily finite sets are the
standard model of ZF with infinity replaced by its
negation~\cite{ackermann37widerspruchsfreiheit,kaye07interpretations}.  Membership is then a
computation on numbers, and the bounded quantifiers $\forall z \in a$
and $\exists z \in a$ range over finitely many numbers.  The
mechanization states the set-theoretic rules as an interface of
packages, one per axiom or rule, and realizes the interface with the
hereditarily finite sets inside every calculus that has \rga's rules,
so in \rga, \iga, \oga, the Kripke universes and every system of the
series.  Every such calculus gets the structural rules: the empty set
and pairs, extensionality as a rule (from a derivation that $a$ and
$b$ have the same members, a derivation of $a = b$), a \emph{bounded
rule} (a bounded universal $\forall z \in a.\,\psi$ is decided when
$\psi$ is decided at every member), $\in$-induction as a rule, and
the axioms of pairing, union and powerset as sentences.

\begin{thm}[Sentences at every system; \isn{gs\_zf\_ext\_bati},
  \isn{gs\_d0\_fm\_decided}, \isn{gs\_zf\_sep\_d0},
  \isn{gs\_zf\_coll\_d0\_rule}; classical, with each sentence at \rga\
  and at \iga\ a derivation in that system]
\label{thm:pg-hf}
In every calculus with \rga's rules, over the hereditarily finite
sets:
\begin{enumerate}
\item extensionality holds as a sentence: $\forall a\, \forall b\,
  (\forall z\,(z \in a \liff z \in b) \limp a = b)$ is derivable;
\item every $\Delta_0$ formula --- built from membership and equality
  between variables by negation, disjunction and bounded quantifiers
  --- is decided at set-valued variables,
  and separation by such a formula holds as a sentence schema at set
  parameters: for a set $a$ and set values of the formula's other
  variables, the separated set $\{x \in a \mid \varphi\}$ satisfies $\forall z\,(z
  \in \{x \in a \mid \varphi\} \liff z \in a \land \varphi)$; and
\item $\Delta_0$ collection holds as a rule: from a derivation of
  $\forall x \in a\, \exists y\, \varphi$, with $\varphi$ a $\Delta_0$
  formula, a set $b$ is formed with $\forall x \in a\, \exists y \in
  b\, \varphi$ derivable.
\end{enumerate}
\end{thm}

\noindent
The sentences hold at \rga\ and at \iga\ by inheritance
(\isn{hf\_rga\_zf\_ext\_bati}, \isn{hf\_iga\_zf\_sep\_d0} and their
companions in Appendix~\ref{sec:index}).  Extensionality's sentence is
the instructive case.  In a grounded calculus an implication can be
introduced only at a decided antecedent: from a derivation of $\psi$
under the hypothesis $\chi$, the implication $\chi \limp \psi$
follows when $\chi$ is decided.  The antecedent $\forall z\,(z \in a
\liff z \in b)$ is an unbounded universal, but it is equivalent by
the rules to $a \subseteq b \land b \subseteq a$, two bounded
universals, and the bounded rule decides them.  A failed inclusion
refutes the antecedent; a pair of inclusions gives $a = b$ member by
member.  With set-level \textsc{ati}, which decides unbounded set
quantifiers, the antecedent is decided directly (\isn{gs\_zf\_ext}, at
\oga\ \isn{hf\_oga\_zf\_ext}); the bounded rule makes set-level
\textsc{ati} unnecessary for this sentence.

What \rga\ and \iga\ lack, and \oga\ has through set-level
\textsc{ati}, are the sentence forms of the axioms that quantify over
all sets.  \oga\ has all three for pure formulas as sentences:
foundation in its $\in$-induction form, separation, and collection
(\isn{hf\_oga\_zf\_found}, \isn{hf\_oga\_zf\_sep\_pure},
\isn{hf\_oga\_zf\_coll\_sent}).  The collection sentence holds at any
set term, and it is proved once over the interface of set packages
with set-level \textsc{ati} (\isn{gs\_zf\_coll\_sent}).  Collection also holds as a rule, with
the premise $\forall x \in a\, \exists y\, \varphi$
(\isn{hf\_oga\_zf\_repl\_pure}), and \oga\ has excluded middle for
unbounded pure sentences (\isn{hf\_oga\_em\_unbounded}).  In \rga\ and
\iga\ the failure of the $\in$-induction sentence is a theorem; for
separation and collection it is a prediction.

\begin{thm}[The $\in$-induction sentence fails; \isn{gi\_found\_sentence\_fails},
  \isn{rga\_found\_sentence\_fails}; classical]
\label{thm:pg-found}
There is a non-halting point $x$ such that \rga\ certifies the family
$f = \mathrm{ofam}(x, \cdot)$ and \iga\ does not derive the sentence
\[
  \bigl(\forall y.\,(\forall z \in y.\, f\,z) \limp f\,y\bigr)
  \;\limp\; \forall y.\, f\,y ,
\]
with $\forall z \in y$ read over the hereditarily finite sets.  The
same holds at \rga.
\end{thm}

\noindent
The proof uses only the disjunction and witness properties, in every
proof-grounded calculus at a family whose universal $\forall y.\,f\,y$
is undecided (\isn{pg\_found\_sentence\_fails}); the halting gap
supplies such a family at \rga\ and \iga.  The sentence is the
disjunction $\neg(\text{antecedent}) \lor \forall y.\, f\,y$, so a
derivation of it would derive one side.  The right side would decide
the universal.  The left side refutes a universal, so by the witness
property it refutes the antecedent's instance at some numeral $n$; a
refuted implication refutes its consequent, so $f\,n$ is refuted, and
then so is $\forall y.\,f\,y$, which again decides the universal.

Nothing in this argument is about sets.  The antecedent's bounded
quantifier enters only as an opaque formula, so the same argument
shows that the calculus does not derive the sentence $(\forall
y.\,(X(y) \limp f\,y)) \limp \forall y.\,f\,y$ for any antecedent $X$,
the step of numeric induction included (a remark, argued; the
mechanized form fixes the bounded antecedent).  The failure is one of
logic, not of set theory: any internalized induction sentence at an
undecided universal fails in the same way.  The theorem is the restricted deduction theorem at an undecided
universal: the induction step, a universal over all sets, is a
hypothesis that is not decided.  The rule form of $\in$-induction
holds at every system: from a derivation of the induction step, the
conclusion at every set follows.  The theorem concerns foundation in
its induction form; regularity, the sentence that every nonempty set
has an $\in$-minimal member, has a $\Delta_0$ matrix over the
hereditarily finite sets, and its status is not mechanized.  At the
accessibility rungs no undecided universal of this kind is
mechanized, and at the Kripke universes and the class rung no
disjunction property is available, so the argument does not apply
there.

\subsection{Inductive predicates and Kleene's \texorpdfstring{$\Ord$}{O}}
\label{sec:pg:w}

Martin-L\"of's W-types~\cite{martin-lof80intuitionistic} are the
inductive types of type theory: the trees built by a fixed family of
constructors, each with finitely or infinitely many subtrees.  What
the mechanization provides in \iga\ is their first-order counterpart
in a type-free setting, the \emph{inductive-predicate locale}
(W-style): an inductive predicate on codes in the sense of the theory
of inductive definitions~\cite{aczel77inductive}, the least fixed point of a table of tagged clauses.  The
locale is stated once over the generic calculus, and its parameter is
a \emph{clause table}.  Each clause says that a point is a member
when, for some witnesses, the point is a given head term wrapped in
the clause's tag and some side conditions hold, in which the
collection being defined may occur positively.  The collection $W$ is
the least fixed point of the disjunction of the clauses.  There is no
type of shapes and no arity family, the side conditions may be any
positive formulas, and no recursor or computation rule is claimed:
the locale gives introduction, inversion, and elimination into
formula motives.

\begin{thm}[The inductive-predicate locale; \isn{wt\_intro}, \isn{wt\_inv\_node},
  \isn{wt\_elim}, \isn{wt\_omv\_eq\_lfp}, \isn{wt\_o\_phi}; classical,
  with each conclusion in clauses~1--3 a derivation in every calculus
  with the stated rules, so clauses~1--2 in \rga\ and clauses~1--3 in
  \iga]
\label{thm:pg-wtype}
For every clause table:
\begin{enumerate}
\item \emph{introduction}, in every calculus with \rga's rules: an
  instance of a clause at witnesses with natural-number values gives
  membership in $W$;
\item \emph{inversion}, in every calculus with \rga's rules: a member
  whose code carries a clause's tag, apart from the tags of the other
  clauses, satisfies that clause's content at some witnesses, at an
  open argument;
\item \emph{elimination}, in every calculus with ground induction, so
  in \iga: a property that every clause preserves holds at every
  member of $W$, for every formula motive; the premise is a closure
  condition over every extension of the context; and
\item the numbers $q$ at which $q \in W$ is true in $\Mw$ are
  exactly the least fixed point of the clause operator.
\end{enumerate}
Kleene's $\Ord$, as defined in \iga, is an instance: its seven clauses
(zero, successor, limit, and four for its order) are a clause table,
and its elimination is \iga's induction along $\Ord$
(\isn{o\_ind}).
\end{thm}

\noindent
Kleene's $\Ord$ is the set of notations for computable ordinals: a
code for $0$, the successor of a notation, and the limit of a
sequence of notations, increasing in $\Ord$'s order, given by a code
of a computable sequence.  It resembles the Brouwer tree type, with
$\omega$-branching at limits, but it is an intensional set of codes,
defined jointly with its order, and its limits range over indices of
increasing sequences rather than over arbitrary families.
Introduction, inversion and elimination need no rung, and elimination
needs no decidedness of $\Ord$ at all.

What \rga\ and \iga\ do not have is \emph{bivalence for the inductive
predicate}: the decidedness of membership in $W$.  The mechanized form is for Kleene's
$\Ord$: in every proof-grounded calculus with a halting gap, a
non-halting point whose halting universal the calculus leaves
undecided, membership in $\Ord$ is not decided at every number, and
\rga\ and \iga\ have such a gap.  That every proof-grounded
calculus with \rga's rules and a recursively enumerable set of
derivations lacks the decidedness of $\Ord$ follows by the standard
argument: the decided memberships would enumerate the non-halting
points.  That is a remark, argued and not mechanized; at the
accessibility rungs nothing about this bivalence is mechanized.

\begin{thm}[Bivalence for $\Ord$ and the halting gap;
  \isn{pw\_mem\_I\_num}, \isn{pw\_mem\_E\_num},
  \isn{pw\_omv\_true\_iff}, \isn{pg\_oMem\_undecided\_gen},
  \isn{pg\_O\_not\_cert\_gen}, \isn{pg\_oMem\_undecided},
  \isn{imb\_oMem\_biv}, \isn{imb\_O\_cert}; classical, with
  the decidedness in clause~3 a derivation in the class rung]
\label{thm:pg-wbiv}
Membership in Kleene's $\Ord$ behaves as follows.
\begin{enumerate}
\item For every point $x$ there is a limit code $c(x)$ whose $n$-th
  branch is the notation $n + 1$ while the diagonal computation at $x$
  has not halted by stage $n$, and an ill-shaped code afterwards.
  \rga\ derives $c(x) \in \Ord$ from $\forall n.\,\mathrm{ofam}(x, n)$,
  and $\forall n.\,\mathrm{ofam}(x, n)$ from $c(x) \in \Ord$, each as a
  rule.  In $\Mw$, $c(x) \in \Ord$ is true exactly when $x$ never
  halts, and false exactly when $x$ halts.
\item In every proof-grounded calculus, at a non-halting $x$ whose
  universal $\forall n.\,\mathrm{ofam}(x, n)$ is undecided, the
  membership $c(x) \in \Ord$ is undecided, and the calculus does not
  certify the membership family of $\Ord$.  Such a point exists for
  \iga\ and for \rga, and there the membership is true in $\Mw$
  although \iga\ leaves it undecided.
\item The class rung decides $a \in \Ord$ at every natural number $a$
  and certifies the membership family.
\end{enumerate}
\end{thm}

\noindent
Clause~2 uses the disjunction property as \cref{thm:pg-found} does.  A
decidedness certificate would give, by the disjunction property, a
derivation of the membership, and then of the halting universal
through the rule of clause~1, or a refutation of the membership,
which is false in $\Mw$.  At an undecided point neither is possible.

The \emph{class rung} of clause~3 is \iga\ with one rule: membership
in the least fixed point of a closed, positive, genuinely recursive
body is decided at every number, provided the body is \emph{leaf-decided}, that is, its
non-recursive parts have a value in $\Mw$ at every numeral
environment.  The body of $\Ord$ is leaf-decided: its leaves are
numeral equations and the graph of Kleene's $T$-predicate
(\isn{dpos\_oPhi}).  The class rung is sound for the closed-off model
of \cref{sec:kripke} and consistent (\isn{imb\_closed\_off\_sound},
\isn{mubivD\_consistent}).  It is not omega-sound: at the order in
which the only predecessor of each number is its successor, along
which no number is accessible, the rule decides accessibility, so the class rung derives a sentence not true
in $\Mw$ (\isn{imb\_stepD\_lem}, \isn{stepD\_lem\_not\_true},
\isn{imb\_not\_omega\_sound}).  So it
has no sound certificate semantics either
(\isn{imb\_not\_proof\_grounded}).  Bivalence for the inductive
predicate is Kripke-grounded.

For type theory the consequence is a division of labor, by the
restricted deduction theorem.  A dependent product over $W$, $\Pi(a :
W).\,B(a)$, read internally as $\forall a.\,(a \in W \limp B(a))$,
needs implication introduction at the hypothesis $a \in W$, so it
needs that hypothesis decided.  The hypothetical judgment ``$B(a)$
from $a \in W$'' needs nothing: it is what elimination proves.  So
the internal products over $W$, like bivalence for $W$, belong to the class
rung, while introduction, inversion and elimination already belong to
\iga.  No product over $W$ is mechanized; the placement is a remark,
argued from the principle.

\subsection{The internal transitive core}
\label{sec:pg:hc}

The hereditary codes of \cref{sec:hered} and the transitive core of
\cref{sec:universes:core} are collections defined in HOL: their
$\in$-induction is an induction principle of HOL, about memberships
that some system derives.  The inductive-predicate locale gives a collection of the same
kind \emph{inside} \iga, whose $\in$-induction is a rule of \iga.  A
code $x$ is read through the decompiler as a primitive recursive
enumeration $D(x, n)$: the value at $n$ of the primitive recursive tree
that $x$ decodes to.  The value $1$ is a skip, the value $y + 2$ lists
$y$ as a member, and $0$ marks an ill-formed code.  Membership between
codes is the $\Sigma_1$ formula
\[
  y \hcin x \;:\equiv\; \exists n.\; D(x, n) = y + 2
\]
(\isn{hcMem}).  The \emph{hereditarily enumerated collection} $\HC$
(\isn{trmHC}) is the instance of the inductive-predicate locale with one clause: $x$ is in $\HC$ when every
value of $x$'s enumeration is a skip or lists a member of $\HC$.  The
skip value makes every recursively enumerable collection of codes
listable by a primitive recursive enumeration (a standard fact of
recursion theory, not mechanized here), and reading the enumeration at a fixed step makes the
graph atom $D(x, n) = v$ an equation, which is functional at open
codes by the injectivity of the successor alone.

\begin{thm}[The internal transitive core; \isn{hc\_trans},
  \isn{hc\_empty}, \isn{hc\_pair}, \isn{hc\_ind}, \isn{hc\_not\_self},
  \isn{hc\_no\_desc}, \isn{hc\_iga\_status}, \isn{hc\_rga\_status};
  classical, with each conclusion of clauses~1--2
  a derivation in every calculus with the stated rules, so clause~1 in
  \rga\ and clauses~1--2 in \iga]
\label{thm:pg-hc}
The collection $\HC$ has the following properties.
\begin{enumerate}
\item In every calculus with \rga's rules: $\HC$ is transitive as a
  rule (from $x \in \HC$ and $y \hcin x$, derive $y \in \HC$); it
  contains an empty set, whose non-membership at every numeral is a
  derivable $\Pi_1$ sentence; and it is closed under singletons and pairs at open
  elements, each member of a pair being one of its two elements as a
  derivable disjunction.
\item In every calculus with ground induction, so in \iga:
  $\in$-induction holds as a rule at every motive; from $a \in \HC$
  the $\Pi_1$ sentence $\neg(a \hcin a)$ is derivable; and there is no
  descending sequence, as a rule: from derivations that a closed $f$
  is total, that $f(0) \in \HC$, and that $f(i+1) \hcin f(i)$ for all
  $i$, everything is derivable.
\item In \iga\ and in \rga, every sentence $x \in \HC$ and $y \hcin x$
  is an omega fact or undecided, never a fiction.
\end{enumerate}
\end{thm}

\noindent
No self-membership is a sentence at each member because its proof
splits only on the decided equation $D(a, n) = a + 2$.  No descending
sequence stays a rule because its premise, $\forall i.\, f(i+1) \hcin
f(i)$, is $\Pi_2$: the sentence form would need implication
introduction at an undecided hypothesis.

$\HC$ and the transitive core of \cref{sec:universes:core} use
different codes.  A core code is an \oga\ formula code whose members
are its \oga-derivable memberships; an $\HC$ code is an enumeration
whose members are given by a $\Sigma_1$ formula.  On the part of the
core generated from the empty set by pairing, the two agree.

\begin{thm}[The finite stage; \isn{hc\_tr\_HC}, \isn{hc\_tr\_mem},
  \isn{hc\_tr\_mem\_rev}; classical]
\label{thm:pg-hc-tr}
Translate core codes into $\HC$ codes by sending the empty set to the
empty set of $\HC$ and a pair to the $\HC$ pair of the translations.
Then every translation is, by a derivation in \rga, a
member of $\HC$; every affirmed member of a
translated core code has a translation that \rga\ derives to be a
member of the translation; and every member $y$ that \rga\ derives
for a translation is, by a derivation in \rga, equal to the
translation of an affirmed member.  The translation is \isn{hcTr}.
\end{thm}

\noindent
Unions, replacement, the rank as an ordinal notation and the $\omega$
constructor are not mechanized for $\HC$.  The union of an $\HC$ code
needs an enumeration that runs the enumerations of its members, that
is, a step-indexed universal evaluator for primitive recursive codes
whose law holds in \rga\ at open codes.  No such evaluator is in the
development;
the series' universal function is chosen by a choice operator, and its laws
are proved at numerals only.  So the internal core has, for now, the finite
stage and the induction principle, and the collecting constructors are
open.

\subsection{Function types}
\label{sec:pg:fun}

A function type is a dependent product, and a dependent product is a
universal over a domain.  In a grounded calculus that universal can
be introduced in two ways: at an eigenvariable, when the domain is
the numbers themselves, or through an implication from a domain
hypothesis, when it is not.  By the restricted deduction theorem, the second
way needs the hypothesis decided.  The results of this subsection
follow that division: function types over decided domains in \rga\
itself, and restricted quantification over undecided domains one level
up.
Appendix~\ref{sec:app-pg} states them in full
(\cref{thm:pg-dfrag,thm:pg-shadow}).

\paragraph{The data fragment in \rga.}  Following Smith's
interpretation of Martin-L\"of's type theory in a type-free theory of
propositions~\cite{smith84interpretation}, the mechanization reads a
fragment of type theory in \rga, over the codes of an applicative
machine: a small combinatory machine whose codes are numbers, with
evaluation laws that \rga\ derives at open codes.  A type is read as a
\emph{partial equivalence relation} (PER) on codes, an \rga\ formula
saying that two codes are equal objects of the type; the typing is
semantic, over an untyped machine.  The \emph{data fragment} has the
natural numbers $N$, the identity type $I(N, s, t)$ whose indices are
data (numerals or data variables, never codes), binary products and
sums, the dependent product over $N$, and the product over an
identity domain.  It has no recursor, no dependent sum, no finite
types and no higher types: a product's domain is $N$ or an identity
type.  Every rule of the fragment holds as a derivation in \rga, and
none rests on \textsc{ati} or on \rga's soundness.  $\Pi$-introduction
over $N$ is \rga's universal introduction at an eigen-numeral, with
no implication.  The fragment's one implication is at the product over
an identity domain, whose antecedent is a decided numeral equation.
Canonicity holds at $N$: a closed object of $N$ evaluates, derivably,
to a numeral.  The fragment is a part of Beeson's ML$_0$, Martin-L\"of's
theory without universes and W-types, which has a realizability
interpretation in a theory of partial functions on
numbers~\cite[Chap.~XI and Thm.~XIII.7.5.1]{beeson85foundations}.  It
stops where the domain stops being decided.

\begin{thm}[The boundary; \isn{df\_dom\_app\_iff}; classical]
\label{thm:pg-boundary}
In \rga, at a context $\Gamma$ and well-formed terms $f$, $x$, $y$:
implication introduction under the value atom ``$f\,x$ evaluates to
$y$'', for every well-formed conclusion, is admissible at $\Gamma$
exactly when $\Gamma$ derives that the value atom is decided.
\end{thm}

\noindent
This is the restricted deduction theorem at the value atom.  A product over
the identity domain $I(N, f\,x, y)$, read as the value atom implying
the codomain's relation, therefore has $\Pi$-introduction at every
codomain when the atom is decided.  The converse direction takes the
conclusion to be the value atom itself, which is not the relation of
any type; that $\Pi$-introduction at every codomain \emph{type}
already forces decidedness is a prediction.  The value atom is
$\Sigma^0_1$, and \rga\ is predicted not to decide it in general, by
\cref{thm:wall}, once the machine is shown faithful to the universal
function of the series (a prediction, confidence $0.95$).

\paragraph{A sub-calculus with the recursor, in \rga.}  A second
mechanization goes past the data fragment while staying on the
decided side of the boundary.  Its source is a syntactic type
calculus in Martin-L\"of's style, without universes, read at the codes
of the same machine extended by one row for closures.  It has the
natural numbers with their recursor, the finite types, identity types,
dependent sums, binary sums, and dependent products whose domain is
\emph{positive}, that is, built without products; codomains and the
recursor's motives are not restricted.  A positive type's relation has
a decided matrix once its witnesses are supplied, so the hypothesis of
a product over it is decided, as the boundary requires.  Every
judgment the sub-calculus derives, over a context whose types it
derives, holds in the PER reading of the compiled codes: at related
closings of the context, \rga\ derives the relation instance
(\isn{gmk\_soundP}; classical, each instance a derivation in \rga).
Nothing in this rests on \textsc{ati} or on \rga's soundness.  For a
closed term of type $N$, \rga\ derives that the compiled code has a
value (\isn{gmk\_total\_N}), and by \rga's witness property and
consistency that value is a unique numeral (\isn{gmk\_codeval\_N};
classical, resting on \rga's semantic soundness).  The sub-calculus
derives no closed element of the empty type, relative to \rga's
consistency (\isn{gmk\_consistent}; classical).  Three limits apply.
The value is that of the compiled code under the machine: no reduction
on source terms is defined, and no normalization is claimed.  Identity
types are read extensionally.  And the sub-calculus has no $\lambda$
over a variable of function type, so nothing is claimed about its
strength.

With \textsc{ati} the guard is not needed.  In \oga\ every relation
instance of the reading is decided, though not thereby derivable, and
the same reading is sound for the calculus with products over every
domain (\isn{gma\_soundT}; classical, each instance a derivation in
\oga); an element of $(N \to N) \to N$ is an example.  The compiled
code of a closed term of type $N$ again has a unique numeral value
(\isn{gma\_codeval\_N}; classical).  \oga\ has no witness property, so
the value is found differently: from \oga's omega-soundness, together
with \rga's omega-soundness and its soundness and completeness at
closed values.  The same limits apply.  That the reading in \rga\
needs the positivity guard is not shown, and no theorem relates the
two readings beyond their sharing the relation formulas.

\paragraph{Restricted quantification over undecided domains, one level up.}  At
level~$1$, the Kripke universe that is \iga\ with the bivalence of its
truth term (\cref{sec:kripke}), every domain becomes usable through
its \emph{shadow}.  For a domain term $X$, the shadow
$\shad X(x)$ (\isn{shA}) says that the truth term holds of the
sentence $X\,x$ with the value true.  The level's bivalence rule
decides the shadow at every number, so the shadow has a decided
membership even when $X$ itself is undecided.  The quantifier over the
shadow, $\forall x : \shad X.\, \varphi$ (\isn{shq}), is the universal
over the numbers with the decided hypothesis $\shad X(x)$.  Czajka's
illative systems give the rules such a restricted quantifier should
obey: introduction and elimination ($\Xi$I, $\Xi$E), their negative
forms ($\neg\Xi$I, $\neg\Xi$E), and the decidedness rule ($\Xi$HI),
which concludes that the quantifier is decided from the decidedness of
its body~\cite{czajka15semantic}.  At level~$1$ the first four hold
at every domain, with no decidedness of $X$, and in the closed-off
model the quantifier ranges exactly over the points where $X$ is true
in $\Mw$ (\cref{thm:pg-shadow}).  The domain of non-halting codes,
whose membership \iga\ does not decide, is an example.  So the
closing-off gives restricted quantification over undecided domains its
introduction and elimination rules.  The shadow quantifier is a
proposition, not a type with elements: it has no PER, no $\lambda$ and
no application.  The closing-off does not give its decidedness.

\begin{thm}[The decidedness rule is \textsc{ati};
  \isn{shq\_XiHI\_iff\_ATI}; classical]
\label{thm:pg-xihi}
In every calculus with the bivalence of the truth term, Czajka's
$\Xi$HI is admissible for the shadow quantifier, at every domain and
every body, exactly when \textup{\textsc{ati}} is admissible in its
open form: a universal whose body is decided at a fresh variable is
decided.
\end{thm}

\noindent
From $\Xi$HI to \textsc{ati}, take the full domain, whose shadow is
derivable at every number, so that the quantifier over it is the plain
universal.  From \textsc{ati} to $\Xi$HI, apply \textsc{ati} to the
material body $\neg\shad X(x) \lor \varphi$, which is decided at a
fresh point because the shadow is decided and $\varphi$ is decided
under it.  The decidedness of the restricted quantifier is therefore
\textsc{ati}'s and not the closing-off's.

The same construction applies to the domain of level-$0$
propositions: the codes of sentences to which the truth term of
level~$0$ gives the value true or the value false (\isn{shProp}).  At
level~$1$ its shadow is a domain with a decided membership whose
members in the closed-off model are exactly the codes of sentences
with a value in $\Mw$ (\isn{MC\_shProp\_iff}); the Liar is not a
member (\isn{MC\_shProp\_liar}).  It is a decided predicate of
level-$0$ propositions, not a universe in the type-theoretic sense:
there is no decoding into types and no closure under the connectives
or under products is mechanized.  It is close to Kahle's universes
over Frege structures~\cite{kahle03universes}, which are closed under
the truth conditions.  That the tower of truth terms iterates the
construction, level by level, is a prediction.

\subsection{The picture}
\label{sec:pg:picture}

The accessibility rungs remain to place.  They stay proof-grounded,
and the following remark shows that they add strength without adding
verdicts of a new kind.

\begin{rem}[Argued from the mechanized facts]
In a proof-grounded calculus with the rule $\mathrm{AccBiv}_R$ at a
closed order $R$, accessibility along $R$ is derivable at every
numeral (\isn{gs\_acc\_total}, whose omega-soundness hypothesis holds
in every proof-grounded calculus by \isn{gs\_omega\_true}), and its
denial at none, since accessibility is never false in $\Mw$
(\isn{acc\_omv\_never\_false}) and theorems are true there.  So every
instance the rule decides comes out affirmed.  What the rule adds is
the well-ordering proof.  At the Veblen order, $\iga + \mathrm{AccBiv}$
derives the well-foundedness of the notations below $\Gamma_0$
(\isn{giv\_WF\_gamma0}), which \iga\ does not derive
(\isn{gi\_not\_WF\_gamma0}).
\end{rem}

The picture is then the following.  A proof-grounded type theory in
this family has inductive predicates with introduction, inversion and
elimination (\cref{thm:pg-wtype}), induction along every order it
proves accessible, and function types over decided domains
(\cref{sec:pg:fun}).  It has no fictions and no Kripke facts, and
every certified family is factual at every point
(\cref{thm:pg-status}).  It has no type of propositions: the one of
\cref{sec:pg:fun} needs the closing-off, and that a proof-grounded
system has none is a prediction.  Each rung above it adds one kind of
thing, at a stated price.  \textsc{ati}, in \oga\ and \oiga, adds the
decidedness of unbounded quantifiers, and, in any calculus that has
both \textsc{ati} and the closing-off, the decidedness of the shadow
quantifier (\isn{shq\_B\_ati});
the price is fictions.  The
closing-off adds restricted quantification over undecided domains,
read through their shadows, and the decided predicate of lower-level
propositions; the price is that the warrant becomes the closed-off
model, so the result is Kripke-grounded.  The class rung adds
bivalence for the inductive predicate, again Kripke-grounded
(\cref{thm:pg-wbiv}), and with it, by the restricted deduction theorem, the implication introduction that
internal products over $W$ need.  $\mathrm{AccBiv}$ adds strength and
keeps proof-groundedness.  On the set side the same division holds:
the hereditarily finite sets keep extensionality as a sentence and
$\Delta_0$ separation as a schema at set parameters at every system
(\cref{thm:pg-hf}), while the $\in$-induction sentence fails in \rga\
and \iga\ (\cref{thm:pg-found}) and holds in \oga, and the internal
core keeps $\in$-induction as a rule (\cref{thm:pg-hc}).

\section{The Graded ZF Table}
\label{sec:table}

The preceding sections built the four worlds of \cref{sec:bg:frame}
and, inside the fictional one, a model of part of ZF.  This section
asks the question a classically trained reader has been holding since
\cref{sec:hered}: \emph{how much of ordinary ZF-style set theory do
these worlds support?}  The natural way to answer is axiom by axiom,
because the classical axioms are the agreed checklist of what a set
theory should provide.  For each classical principle the table below
asks whether it holds, in which world, in what form, and on what
evidence.  Read column-wise it answers a complementary question, what
kind of set theory each world amounts to, and
\cref{sec:table:compare} sharpens that reading by comparison with the
classical weak set theories.  Because evidence quality varies by row,
every verdict carries one of three class marks:
\begin{itemize}
\item[(i)] \emph{machine-proven}: a named, checked theorem is cited;
\item[(ii)] \emph{proven by instance}: the general phenomenon is
  exhibited by a machine-checked witness rather than a general
  theorem;
\item[(iii)] \emph{remark or prediction}: argued on paper, or
  expected, and not mechanized.
\end{itemize}
In the labels of \cref{sec:intro}, classes (i) and (ii) are classical
facts, some with a derivation in a named system as a part, and class
(iii) is a remark or a prediction.  The Kripke world has its own table of
statuses, \cref{tab:kripke-status}, since the set stack of
\cref{sec:fset} does not carry over to the Kripke universes.

\begin{table}[!t]
\centering\footnotesize\setlength{\tabcolsep}{3pt}
\begin{tabular}{@{}>{\RaggedRight\arraybackslash}p{0.105\textwidth}%
  >{\RaggedRight\arraybackslash}p{0.18\textwidth}%
  >{\RaggedRight\arraybackslash}p{0.245\textwidth}%
  >{\RaggedRight\arraybackslash}p{0.205\textwidth}%
  >{\RaggedRight\arraybackslash}p{0.205\textwidth}@{}}
\toprule
\textbf{Principle} & \textbf{Decided world (\cref{sec:gsets,sec:hered})} &
\textbf{Fictional world (\crefrange{sec:fset}{sec:universes})} &
\textbf{Core model (\cref{sec:zf})} &
\textbf{Proof-grounded world (\cref{sec:pg})}\\
\midrule
Empty set & holds: \isn{hcode\_empty\_witness} (i)
  & total: \isn{fempty}, \isn{fempty\_denied} (i)
  & in the core by definition: \isn{fc\_empty} (i)
  & HF: the code $0$; internal core: \isn{hc\_empty} (i)\\
Pairing & holds: \isn{hpair}, \isn{rga\_hpair} (i)
  & total, both faces: \isn{fmem\_fpairI1}, \isn{fpair\_denied} (i)
  & satisfied: \isn{axc\_pair\_sat} (i)
  & sentence: \isn{gs\_zf\_pair} (i); internal core: \isn{hc\_pair} (i)\\
Binary union & holds: \isn{hunion2}, \isn{gi\_hunion2} (i)
  & subsumed by big union
  & subsumed by big union
  & subsumed by big union\\
Separation & by a certified parameter-free code: \isn{hsep} (i)
  & by a formula, both faces: \isn{fmem\_fnameI}, \isn{fmem\_fnameE1} (i)
  & full schema fails under code identity: \isn{axc\_sep\_fails} (i); bounded positive: atoms named, \isn{satC\_name\_mem\_iff} (i), schema open (iii)
  & $\Delta_0$ schema as sentences: \isn{gs\_zf\_sep\_d0} (i); unbounded sentence form predicted to fail in \rga, \iga\ (iii)\\
Big union & fails decided: $\Sigma_1$ leak (iii)
  & total, collects affirmed inner members: \isn{funion\_spec} (i)
  & satisfied: \isn{axc\_union\_sat} (i)
  & sentence: \isn{gs\_zf\_union} (i); internal core: open\\
Replacement, collection & fails decided: image leak (iii)
  & total for p.r.\ maps on codes: \isn{frepl\_spec} (i)
  & guarded constructor in the core: \isn{fc\_repl} (i); schema open
  & $\Delta_0$ collection as a rule: \isn{gs\_zf\_coll\_d0\_rule} (i); sentence form predicted to fail in \rga, \iga\ (iii)\\
Powerset & fails decided: co-r.e.\ (iii)
  & total over names: \isn{fsetc\_fpow}, \isn{fcert\_fpow} (i); a collection containing $\{\emptyset\}$, transitive and closed under $\mathcal P_f$ has a fiction: \isn{fc\_trilemma} (i)
  & under code identity, not by the constructor: \isn{axc\_pow\_not\_fpow} (i), and not at all: \isn{axc\_pow\_fails} (i)
  & HF sentence: \isn{gs\_zf\_pow} (i)\\
Infinity & numerals: \isn{hcode\_hnum} (i); no $\omega$ set yet ($\dagger$)
  & the $\omega$ set: \isn{fomega\_mem\_iff} (i)
  & satisfied: \isn{axc\_inf\_sat} (i)
  & --- (the HF sets are finite)\\
Foundation & free: \isn{hcode\_mem\_induct} (i)
  & fails: $\Vall \in \Vall$, \isn{fmem\_ftop} (i); hereditary codes deny self-membership: \isn{fhcode\_self\_denied} (i)
  & satisfied: \isn{axc\_found\_sat} (i)
  & rule: \isn{gs\_found\_hf} (i); sentence fails in \rga, \iga\ (logic, not sets): \isn{gi\_found\_sentence\_fails} (i)\\
Choice & least member, a metalevel choice by code: \isn{hchoice\_hcode} (i)
  & open
  & open
  & open\\
Extensionality & holds for sets as extents (by definition); codes are not identified
  & pointwise and uniform equality separated: \isn{graded\_extensionality} (ii); adoption transports membership in sets, not sets as members: \isn{eqsent\_leibniz\_mem}, \isn{pair\_not\_leibniz} (i)
  & fails under code identity: \isn{axc\_ext\_fails} (i)
  & sentence: \isn{gs\_zf\_ext\_bati} (i)\\
\midrule
Complement & \emph{forbidden}: \isn{no\_hcompl}, \isn{oga\_no\_hcompl} (i)
  & total, the negated formula (iii)
  & ---
  & ---\\
Universal set & \emph{forbidden}: \isn{no\_hset\_of\_all\_hsets} (i)
  & exists, self-membered: \isn{fcert\_ftop}, \isn{fmem\_ftop} (i)
  & not a core code: \isn{fcore\_not\_ftop} (i)
  & ---\\
Universes & ---
  & degenerate (the certified universal set, not transitive): \isn{tarski\_constructor}, \isn{funiv\_extent} (i); every universe in every universe: \isn{funiv\_mem\_funiv} (i)
  & ---
  & ---\\
\bottomrule
\end{tabular}
\caption{The graded ZF table.  Verdict classes (i)/(ii)/(iii) as in
the text; an entry marked ``open'' with no class carries no argument
yet.  The core model is the satisfaction model of \cref{sec:zf} over
the transitive core, with membership read as derivability in \oga\ and
equality as identity of codes.  The proof-grounded column is the
hereditarily finite (HF) sets at every calculus with \rga's rules, and
the internal transitive core of \iga; its sentences are derivations in
\rga\ and \iga.  The extensionality row is the table's one class-(ii)
entry: \cref{thm:graded-ext} is machine-checked, but as a verdict on
the principle it is a witness pair, not a classification of all set
pairs.  The fictional-world entries for the empty set, pairing,
separation, union, replacement, powerset, graded equality and
foundation are packaged as one theorem, \isn{tfset\_interpretation}.
Over the hereditarily finite sets \oga\ also has foundation,
separation and collection for pure formulas as sentences
(\isn{hf\_oga\_zf\_coll\_sent}, \cref{sec:pg:hf}).  The decided-world
entries at the certificate tiers are mechanized for \pga, \rga\ and
\iga, and those at \isn{ga\_prop} also for \oga\
(\cref{sec:bg:tiers}).  $\dagger$: \isn{hinfinity} gives the
$\omega$ set \emph{conditional} on a certified code for the numeral
range, which no system supplies yet (\cref{sec:hered:holds}).}
\label{tab:graded-zf}
\end{table}

\subsection{Reading the table}
\label{sec:table:reading}

\paragraph{The promotion pattern.}  The central movement from the
decided column to the fictional one is the one \cref{sec:fset} built:
every collecting principle that \emph{fails} in the decided world
returns as a total constructor in the fictional world.  The failures
are not repaired, since the recursion theory that causes them is
immovable, but converted: what was undecidable becomes fictional,
with the fiction named in a pedigree.  For the halting set the
conversion is a theorem: \cref{thm:halt-graded} places every
fictional membership of a search set at a point where the search
diverges and \rga\ cannot prove the divergence.  The decided-world
failure verdicts are class-(iii) remarks: the big-union leak (a
decided family of decided singletons, indexed through the Zermelo
numerals by an undecidable set, whose union is recursively enumerable
but not recursive), the replacement leak (images are unions of
singleton families), and the powerset failure (already the subset
codes of the empty set form a co-recursively-enumerable, non-recursive
set).  Over the core the powerset argument, in the same shape, is a
theorem (\cref{thm:zf-negative-full}).  The union's totality has a
scope: it collects affirmed inner memberships, so it is the union of
$\Mw$-extents only over families whose members are affirmed wherever
true (\cref{sec:fset:constructors}).

\paragraph{The polarity flips.}  Three rows reverse polarity between
the worlds.  Complement is the signature example, tracked since
\cref{thm:gset-closure}: pure grounded sets have unrestricted
complement; hereditary decided sets provably have none; and in the
fictional world complement is again trivial, since negating a
membership formula negates its values.  The universal set flips the
same way: forbidden in the decided world by the mechanized Mirimanoff
argument, present in the fictional world as the everything set $\Vall$,
which contains itself, so foundation fails there outright.
Self-membership completes the triple: excluded hereditarily, tolerated
fictionally, and excluded again once heredity is re-imposed within the
fictional world.  The \emph{hereditary fictional codes} (\isn{fhcode})
are the least class of codes in the set discipline all of whose
members that are not denied are again in the class, heredity through
even the fictional memberships.  Every such code provably denies its
own membership in itself, and every admissible reading of the value
semantics denies it too (\isn{fhcode\_self\_denied},
\isn{fhcode\_self\_admiss\_denied}; classical, each denial a derivation
in \oga).  The prohibitions of classical set theory reappear here not
as global laws but as the price of heredity: drop the descent
discipline and the prohibitions lapse, restore it and they return.

\paragraph{The universes row.}  Tarski's axiom holds only in a
degenerate form, the certified universal set.  Every code lies in a
certified universe closed under the constructors (\cref{thm:tarski}), but the everything set lies in every
universe and admits every certified code through the transitivity
gate, so for a certified seed the universe's affirmed members are the
certified codes, whatever the seed (\cref{thm:funiv-extent}).  What
the row records is that the certified codes, a
recursively enumerable class, form one certified set closed under the
constructors.  This is the situation of positive set theories with a
universal set, not of Tarski--Grothendieck set theory, and no
comparison with the strength of ZFC plus universes is intended.

\paragraph{The core column.}  The core column reads the axioms as
first-order sentences over the transitive core, with equality as
identity of codes (\cref{sec:zf}).  The core satisfies the axioms that
its constructors build directly, and its failures are failures under
code identity.  Powerset fails because the codes of empty sets among a
computed family form a co-recursively-enumerable collection, and full
separation fails because a core parameter carries the halting set and
set difference by it would make the halting set's complement
recursively enumerable (\cref{thm:zf-negative-full}).  Both arguments
count distinct codes of one extension, and neither uses the core's
$\Sigma_1$-completeness.  Extensionality fails because distinct codes
can have the same members, and graded equality does not repair it
(\cref{sec:graded:adoption}).  Which axioms an extensional quotient of
the core satisfies is open.

\paragraph{The proof-grounded column.}  Without \textsc{ati} the finite
sets keep most axioms, and the column separates rules from sentences.
Extensionality, pairing, union, powerset and $\Delta_0$ separation
hold as sentences; foundation and $\Delta_0$ collection hold as rules,
and the $\in$-induction sentence fails in \rga\ and \iga, as any
internalized induction sentence at an undecided universal does: a
failure of logic, not of set theory.  The division is the restricted
deduction theorem: implication introduction is admissible at a
hypothesis exactly when the hypothesis is decided.
The bounded rule decides the antecedents of extensionality and of
$\Delta_0$ separation, and nothing decides the unbounded induction
antecedent of foundation's sentence (\cref{sec:pg:hf}).

\subsection{Silhouettes: KP, CZF, and the core}
\label{sec:table:compare}

Readers who know the weak set theories will want the table placed
against them.  Kripke--Platek set theory (KP)~\cite{barwise75admissible}
has extensionality, pairing, union, $\Delta_0$ separation,
$\Delta_0$ collection and the $\in$-induction scheme; it is the theory
of admissible sets, the home of generalized recursion theory, where
$\Sigma_1$ definability plays the role of recursive enumerability, so
its restrictions are themselves computability-motivated.  Constructive
ZF (CZF)~\cite{aczelrathjen01czf} has extensionality, pairing, union,
infinity, bounded separation, strong collection, subset collection
and set induction, with its restrictions calibrated by Aczel's
interpretation in type theory.

The transitive core under code identity sits below both.  It
satisfies pairing, union, infinity and foundation, fails
extensionality and $\Delta_0$ separation (the failing instance of
\cref{thm:zf-negative-full} has the $\Delta_0$ matrix $\neg(x \in w)$),
and has no collection schema stated.  It is a closure of the empty set
under operations that preserve recursively enumerable extents, and its
nearest relatives are positive set theories, whose bounded positive
separation is the core's own target (\cref{sec:zf:negative}), and
hereditarily recursively enumerable structures.  The proof-grounded
column is closer to KP: the hereditarily finite sets keep
extensionality and $\Delta_0$ separation as sentences, and
$\Delta_0$ collection and $\in$-induction as rules.  The fictional
world does something neither KP nor CZF does: it keeps the classical
shape of the collecting constructors and records each excess as a
fictional membership, at the cost of the union collecting only
affirmed inner members.  On the arithmetic side that classical shape
is a theorem of the \oga\ paper: \oga\ contains Peano
arithmetic~\cite{oga-paper}.  In one sentence: set-theoretic
principles sort into facts, fictions and failures, and the fictions
are itemized, membership by membership, in pedigrees.

What the table does not yet contain is part of the record: the
class-(iii) rows name the work that is not yet mechanized (the
decided-world leak counterexamples, the choice questions, the bounded
positive separation and replacement schemas over the core, the
sentence forms of separation and collection without \textsc{ati}), and
\cref{sec:concl} collects them.

\section{Related Work}
\label{sec:related}

This work sits where several lineages meet, and this section compares
it with each in turn.  Theories of grounded and axiomatic
\emph{truth} are the lineage the GA family descends from.  The
\emph{partial set theories and type-free theories of abstraction} are
the nearest relatives of the fictional world, and \emph{positive set
theory} shares its universal set and its positive constructors.  The
\emph{weak and constructive set theories} are the yardsticks of the
graded table, and \emph{operational set theory and explicit
mathematics} add an applicative layer to set theory, as \cref{sec:pg}
does to the grounded calculi.  \emph{Iterated truth and universes}
precede the Kripke universes, and \emph{type theories over type-free
foundations} precede the types of \cref{sec:pg}.  The
\emph{Boolean-valued and algebra-valued models} are the fictional
world's closest structural relatives.  The \emph{paraconsistent and
paracomplete} set theories respond differently to the same paradoxes.
\emph{Transitive-closure logic} and the computability normal forms
lie behind the halting calculus.  \emph{Mechanized set theory} is
where this development lives.

\paragraph{Grounded and axiomatic truth.}  The grounded-arithmetic
family descends on the logic side
from Kripke's theory of truth~\cite{kripke75outline},
in which sentences earn truth values through a monotone grounding
process and ungrounded sentences (the Liar) simply never receive one.
The proof-theoretic study of such semantics is the axiomatic-truth
tradition --- Kripke--Feferman and its
relatives~\cite{feferman91reflecting,halbach06axiomatizing,friedman87axiomatic}
--- which analyzes grounded truth \emph{from} a classical metatheory.
The GA program~\cite{ford24reasoning,ford25have}, its
internal-reasoning and consistency development for
\rga~\cite{conrga-paper}, and
the companion papers on \rga~\cite{rga-paper} and
\oga~\cite{oga-paper},
instead make the grounded discipline the \emph{working logic} itself,
put to work for the task of \emph{reasoning about computation}
along lines heavily inspired by Scott's domain theory~\cite{scott82domains},
LCF~\cite{milner76models}, and PCF~\cite{plotkin77lcf}.
This paper similarly attempts to put paracomplete logic to work
in reasoning about sets.  Its later companions extend the family in
three directions: ground induction and the system \oiga, which
derives \rga's consistency~\cite{iga-paper}; G\"odel's theorems in
grounded arithmetic and the adoption rule
\cite{goedel-paper}; and greatest fixed points and
coinduction~\cite{coind-paper}.
The Kripke universes of \cref{sec:kripke} add the Kripke--Feferman
pattern to this paper's statuses: at level~$1$ the Liar is affirmed
while its truth is denied (\cref{thm:liar-rows}), the signature
``$\varphi$ but not true'' of Kripke--Feferman truth.  The
Kripke--Feferman theory with the consistency axiom, which says that
no sentence is both true and false, likewise derives the Liar
sentence together with the untruth of that sentence, as Reinhardt
and Feferman observed~\cite{reinhardt86remarks,feferman91reflecting};
the level-$1$ row of the Liar is that phenomenon in a closed-off
grounded system.
Halbach's cost--benefit analyses of truth
theories~\cite{halbach18costs} ask a question congenial to this
paper's grading discipline: not merely whether a principle holds, but what
one pays for it.

\paragraph{Partial set theories and type-free abstraction.}  The
closest ancestors of the fictional world are the type-free theories
of sets and classes built on partial membership.  Fitch's basic logic
and its extensions~\cite{fitch42basic,fitch48extension} obtained
consistent combinatory systems with unrestricted abstraction by an
inductive construction of the true and false sentences, the method
that Feferman traces as the origin of partial fixed-point
models~\cite{feferman84toward}.  Gilmore's partial set
theory~\cite{gilmore74consistency} works in classical logic with a
disjoint pair of predicates for membership and non-membership,
admits a positive comprehension scheme over that pair, and is consistent
without extensionality.  Gilmore's later work~\cite{gilmore80combining},
culminating in natural-deduction set theories~\cite{gilmore86natural},
carries the idea into a proof calculus.  Brady proved naive
abstraction together with extensionality consistent in a three-valued
logic based on {\L}ukasiewicz's, by the same kind of fixed-point
construction~\cite{brady71consistency}.  Feferman's type-free
theories~\cite{feferman84toward} and Cantini's axiomatic study of
truth and abstraction~\cite{cantini96logical} systematize this
tradition around Kripke-style truth, with a universal class and
abstraction for every positive condition.  The fictional world shares
the shape: codes whose membership is partial, a universal set that
belongs to itself (\cref{sec:fset}), and extensionality only in graded
form (\cref{thm:graded-ext}), failing outright over the transitive
core under code identity (\cref{thm:zf-negative}).  Two differences
matter.  In the partial theories the three-way split of membership
lives in a model built classically from outside, and the theory
axiomatizes that model; here the grade of a membership is what the
working system itself derives.  And the open grade is itself split:
an open membership is either a fiction, decided and independent of
\oga, or undecided, and every fiction carries a provenance in $\Mw$,
omega-true or omega-false (\cref{sec:fset:grades}).

Aczel's Frege structures~\cite{aczel80frege} are the precedent for
the grounded rule for implication.  In a Frege structure an implication
$a \limp b$ is a proposition when $a$ is a proposition and $b$ is a
proposition whenever $a$ is true, so an implication is formed only at
a propositional antecedent.  The GA systems introduce an implication
only at a decided hypothesis, and \cref{sec:pg} reads that rule as a
restricted deduction theorem: implication introduction is admissible
at a hypothesis exactly when the hypothesis is decided (mechanized at
the value atom, \cref{thm:pg-boundary}).  Read with ``decided'' for ``is a
proposition'', the two disciplines coincide in form.  The difference
is the place of the side condition.  In a Frege structure
propositionhood is a predicate of the theory; in GA decidedness is a
derivable sentence, $\varphi \lor \neg\varphi$, and the rung
\textsc{ati} that makes it abundant is exactly the rung that makes
fictions possible.

\paragraph{Positive set theory.}  Positive set theories admit
comprehension for positive formulas, built without negation or
implication, and have a universal set that is a member of
itself~\cite{forti89consistency,esser99consistency,esser04theorie}.
Their consistency is established by topological models built in
classical set theory.  The fictional
world and the transitive core are positive in a related sense.  The
core is closed under the operations that preserve recursively
enumerable extensions --- pairing, union, primitive recursive images,
the $\omega$ set --- and not under difference: separation by a
negated membership already fails (\cref{thm:zf-negative-full}).  The
open schema that the core is expected to satisfy is separation by
bounded \emph{positive} formulas (\cref{sec:zf:negative}), the
grounded counterpart of positive comprehension.  The universal set of the
fictional world, which belongs to itself, is the analog of
positive set theory's universe.  Positive set theories keep
extensionality and classical logic; the grounded theory keeps neither
as a given, and the difference is what the graded table records.

\paragraph{Weak and constructive set theories.}  Kripke--Platek set
theory, KP, has extensionality, pairing, union, separation and
collection for $\Delta_0$ formulas, and the scheme of
$\in$-induction~\cite{barwise75admissible}.  It is the theory of
admissible sets of generalized recursion theory, where the $\Sigma_1$
relations play the part of the recursively enumerable ones and the
least admissible set above $\omega$, $L_{\omega_1^{\mathrm{CK}}}$, is
the home of hyperarithmetic sets.  Constructive ZF,
CZF~\cite{aczelrathjen01czf}, has extensionality, pairing, union,
infinity, bounded separation, strong collection, subset collection
and set induction, and its restrictions are calibrated to Aczel's
interpretation in Martin-L\"of type theory~\cite{aczel78type}, in the
tradition of Bishop-style constructivism~\cite{bishop67foundations}.
The transitive core of \cref{sec:universes} sits below both theories.
The core satisfies pairing, union, infinity and foundation
(\cref{thm:zf-roster}), but it fails extensionality under code
identity, it fails separation already at a negated membership, which
is a $\Delta_0$ formula (\cref{thm:zf-negative-full}), and replacement is open
(\cref{sec:zf:negative}).  The core's failures are computability facts of
the kind KP is built around: a core membership is affirmed exactly
when it is true in $\Mw$ (\cref{sec:universes:core}), a core code's
affirmed members form a recursively enumerable collection, and a difference or a powerset would make the
complement of the halting set enumerable.  The resemblance to
admissible-set phenomena, with $\Sigma_1$ as the enumerable, is
suggestive and not a theorem of this paper.  Other relatives are
$\Sigma$-definability over hereditarily finite
superstructures~\cite{ershov96definability} and positive set theory
above.  The hereditarily finite sets of \cref{sec:pg:hf} make the
contrast from the other side: in \rga\ they keep extensionality and
$\Delta_0$ separation as derived sentences (\cref{thm:pg-hf}).
\Cref{sec:table:compare} returns to the comparison.

The decided world of \cref{sec:hered} belongs to the
hereditarily-effective-set lineage --- recursion theory done over
hereditarily finite or hereditarily computable sets --- of which
Fitting~\cite{fitting07incompleteness} is a modern exposition.
Hereditariness is not even semi-decidable (\cref{thm:hered-not-sd}),
in the manner of Kleene's system $\mathcal O$ of ordinal
notations~\cite{kleene38notation}, the classical example of a
hereditarily defined set of codes that lies far beyond the
recursively enumerable.  The grounded contribution is to run that
lineage inside generic proof systems, with the certificate discipline
rather than an ambient classical metatheory drawing the lines.

\paragraph{Operational set theory and explicit mathematics.}
Feferman's explicit mathematics~\cite{feferman75language} adds to an
applicative theory of operations a theory of classes given by
names, and his operational set theory, OST~\cite{feferman09operational},
does the same for set theory: sets carry possibly partial operations
applicable to sets and to operations.  In OST the bounded formulas
receive truth values computed by operations, and the strength of the
theory turns on which further operations are added, such as
unbounded existential quantification and a power-set operation.
J{\"a}ger analyzed OST and these
extensions~\cite{jaeger07ost,jaeger09full}; J{\"a}ger relates OST
with a power-set operation to power Kripke--Platek set theory
KP($\mathcal P$)~\cite{jaeger07ost}, whose strength Rathjen's
relativized ordinal analysis calibrates by bounding the power-set
iterations it proves~\cite{rathjen14relativized}; and Cantini and Crosilla added
operations to constructive set theory~\cite{cantini08constructive}.
The grounded calculi of \cref{sec:pg} have an applicative layer too,
the applicative machine of \cref{sec:pg:fun}, and they also
distinguish the statements whose truth value is settled.  The
difference is how a statement is settled.  An operation of OST
\emph{computes} the truth value of the formulas it covers.  The
grounded rung \textsc{ati} derives the decidedness of a certified
universal, the disjunction $\varphi \lor \neg\varphi$, without
supplying either disjunct, and that gap between decided and
derived is where the fictions of \cref{sec:fset} live.

\paragraph{Iterated truth and universes.}  The tower of Kripke
universes has two precedents in the type-free tradition, which the
companion paper on induction compares with it in
detail~\cite{iga-paper}.  Scott iterates his truth definition for a
model of the $\lambda$-calculus into a hierarchy, each stage reading
the earlier ones positively and negatively, and uses it for a
sequence of universes of classes~\cite{scott75combinators}.  Kahle's
universes over Frege structures~\cite{kahle03universes} axiomatize
the idea over a total applicative theory with a truth predicate: a
universe is a class closed under the truth conditions, and a higher
universe turns negative statements about truth at a lower one into
positive ones.  The closing-off step of a Kripke universe does the
same for the truth term of the level below.  What \cref{sec:kripke}
adds is the set-theoretic reading: a proof-search constructor whose
memberships are open at one level and denied at the next.  Kahle's
universes are also the nearest precedent for the decided predicate
of level-$0$ propositions at level~$1$ (\cref{sec:pg:fun}).  That
predicate is weaker than Kahle's universes: it has no decoding and no
closure conditions.  Neither precedent is a universe in the
Tarski--Grothendieck sense of \cref{sec:universes}, and neither is
this paper's Kripke universe one.

\paragraph{Type theories over type-free foundations.}  \Cref{sec:pg}
reads types inside an untyped grounded calculus, which places it in
the tradition of interpreting type theory in a type-free theory of
propositions and truth.  Smith used Aczel's Frege structures to
interpret Martin-L\"of's type theory, without W-types and with one
universe, reading each type as a relation on combinator terms; he
notes that the interpretation can also be viewed as a formalized
realizability interpretation~\cite{smith84interpretation}, in the
line of Kleene's number realizability~\cite{kleene45interpretation}.
Beeson's ML$_0$, the theory without universes, is conservative over
Heyting arithmetic, through a realizability interpretation in a
theory of partial
functions~\cite[Chap.~XI and Thm.~XIII.7.5.1]{beeson85foundations}.
Closer still to the data fragment of \cref{sec:pg:fun} is the
semantics of types as partial equivalence relations over an
operational semantics: Allen's definition of Martin-L\"of's types
without type theory~\cite{allen87nontype}, Harper's construction of
type systems over an operational semantics~\cite{harper92constructing},
and computational type theory as implemented in
Nuprl~\cite{constable86implementing}.  The data fragment is a reading
of that kind, with codes of an applicative machine as the untyped
objects and \rga\ formulas as the relations.  The difference is the
host: every rule is a derivation in a proof-grounded system, which
ties the fragment's boundary to a decidedness question
(\cref{thm:pg-boundary}).  Czajka's illative
systems~\cite{czajka13higher,czajka15semantic} supply the rules for
restricted quantification that \cref{thm:pg-shadow} checks.  His rule
$\Xi$HI, the decidedness of a restricted quantifier, is equivalent to
\textsc{ati} for the shadow quantifier (\cref{thm:pg-xihi}), so in
this family the decidedness of function types comes from the same rung
that produces fictions.

The hereditarily enumerated collection of \cref{sec:pg:hc} has two
set-theoretic precedents.  Aczel's interpretation of constructive set
theory in Martin-L\"of type theory~\cite{aczel78type} reads a set as
a well-founded tree, an element of a W-type over a universe, whose
immediate subtrees are its members.  In the collection of
\cref{sec:pg:hc} a code's primitive recursive enumeration plays the
part of the tree's branching, and the collection is defined inside
\iga\ by an inductive clause of the inductive-predicate locale
(\cref{thm:pg-hc}), an inductive definition in the sense of
Aczel's survey~\cite{aczel77inductive}.  The
realizability models of intuitionistic and constructive set theory,
McCarty's for IZF~\cite{mccarty84realizability} and Rathjen's for
CZF~\cite{rathjen06realizability}, build sets hereditarily from
realizers paired with earlier sets.  The collection of
\cref{sec:pg:hc} is hereditary in the same way, with enumeration
indices in place of realizers, though it is not offered as a model of
either theory.

\paragraph{Boolean-valued and algebra-valued models.}  The fictional
world of \cref{sec:fset} is, structurally, an effective and ramified
cousin of the Boolean-valued models of classical set
theory~\cite{bell05boolean}: sets are names, and membership takes
values in an algebra rather than in $\{0,1\}$.  The ``names, not
extents'' powerset of \cref{sec:fset} is reminiscent of the name
space of forcing.  The differences are substantial.  Classical $V^B$
takes a complete Boolean algebra, gives every axiom of ZF the value
$1$, extensionality included, and builds the powerset of a name from
all algebra-valued functions on the name's domain.  The fictional
world's algebra is not complete.  It is generated by the system's
own decided universal sentences, the fictions among them, which places the construction nearer to the
Lindenbaum algebra of a theory~\cite{rasiowa63mathematics} than to
the complete algebras of forcing.  Extensionality does not take the top value
there, and the powerset of names collects separation names only.
Membership values are computed rather than postulated, and every
departure from two-valued membership is a specific, named fiction
with a computable pedigree.  The pedigree is syntactic: it records
the atoms a value is built from and is not invariant under provable
equivalence.  Where forcing uses names to build new models, the
grounded account uses them to price the old axioms by identifying
which fictions they embody.

\paragraph{Paraconsistent and paracomplete set theories.}
Paraconsistent set theories~\cite{priest06in} respond to the
paradoxes by tolerating contradiction.  The paracomplete side, this
paper's own, keeps consistency and gives up excluded middle at the
paradoxical sentences: Brady's three-valued set
theory~\cite{brady71consistency} (read on its paracomplete side; the
same system is also classed as paraconsistent) and Field's theory of naive
properties over a paracomplete logic with a new
conditional~\cite{field08saving} are its main representatives.  The
grounded response differs from both sides in refusing to legislate
globally: the paradox-adjacent objects (the universal set, the Quine
atom, the diagonal) are each admitted, excluded, or priced
\emph{locally}, by the certificate and heredity disciplines of the
particular world (\cref{sec:table:reading}).  The grounded response
also needs no new conditional: implication introduction carries the
precondition that the hypothesis be decided, which already defuses
Curry's paradox (\cref{sec:bg:grounded}).  Aczel's
non-well-founded sets~\cite{aczel88nonwellfounded} occupy a
different axis --- rejecting foundation rather than bivalence ---
and mark a natural future direction noted in \cref{sec:gsets}: a
coinductive reading of the grounded representing terms, with the
Quine atom as base case.  The coinduction paper supplies greatest
fixed points in GA and cites Aczel's work as a
neighbor~\cite{coind-paper}; a coinductive grounded set theory built
on that machinery is future work.

\paragraph{Transitive closure and normal forms.}  The
halting-reduction calculus of \cref{sec:halting} touches two
classical lineages.  Its flat normal form is Kleene's normal form
theorem~\cite{kleene52introduction} in set-theoretic dress, with the
$T$-predicate's data exposed as labels; its grammar --- positivity
and preimage over primitive recursive labels, one
reflexive--transitive-closure former and one collecting binder --- is
the set-level face of ancestral (transitive-closure)
logic~\cite{cohenavron19middle}, whose thesis is that first-order
logic plus one ancestral operator is the natural home of finitary
mathematics.  The escape theorem of \cref{sec:halting} shows that
whether an orbit meets a decidable test, read as a set of parameters,
already leaves the decidable; that is one collection around one
orbit, the shape in which the master reduction uses the two formers.
The
substitution/recursion
divide of the calculus mirrors Jensen's division between rudimentary
and primitive-recursive set functions~\cite{jensen72fine}, run
set-ward.

\paragraph{Mechanized set theory.}  Isabelle~\cite{nipkow02isabelle}
hosts this development, as it hosts Isabelle/ZF, Paulson's
mechanization of classical set theory~\cite{paulson93set}, and
Paulson's mechanized incompleteness theorems for the hereditarily
finite sets~\cite{paulson14machine}, the classical counterpart of the
hereditarily finite sets of \cref{sec:pg:hf}.  Mizar's foundation is
the Tarski--Grothendieck theory~\cite{trybulec90tarski}.  The universe
theorem of \cref{sec:universes} is not a form of the
Tarski--Grothendieck axiom, since each universe of that theorem
contains every certified code.  The partial
set theories above give membership three outcomes in a model; the
author is not aware of prior set theories, mechanized or not, in
which the outcome is the working system's own derivation status ---
affirmed, denied or open, with an open membership either a fiction or
undecided --- and in which each fiction is certified, valued in an
algebra, and given a pedigree and a provenance.  The results table of
Appendix~\ref{sec:index} is offered partly as a map for readers who
wish to check that claim against the sources.

\section{Conclusion and Outlook}
\label{sec:concl}

This paper set out to discover what set theory looks like when truth
must be earned, and the answer comes in four worlds.  Where membership
is settled by computation (\cref{sec:gsets}), sets form a full Boolean
algebra, and the halting problem factors into set operations of the
same shape plus an orbit and a collection (\cref{sec:halting}), a
structural form of Kleene's normal form theorem.  Where the discipline
is tightened to heredity (\cref{sec:hered}), foundation comes free and
the classical prohibitions --- no complement, no universal set ---
arrive as theorems, while the collecting axioms leak away for
recursion-theoretic reasons.  Where \oga's decidedness rule makes
certificates abundant (\cref{sec:fset,sec:graded,sec:universes}), a
sentence can be decided and yet independent of \oga: a fiction.  The
collecting axioms return as total constructors, with their leaks
turned into fictions; the union collects the affirmed members of
members, and the union axiom holds over families whose memberships
are all affirmed where true.
Pointwise and uniform equality of sets separate at a G\"odel-type
sentence, which is $\omega$-incompleteness in set notation, and
adopting such sentences is safe; an adopted equality sentence
transports membership in two sets, not the sets as members.  The
certified codes form one certified set, closed under every
constructor and containing itself: a universe only in a degenerate
sense.  Inside the fictional world, the transitive core is the part
built by construction: $\Sigma_1$-complete, transitive and
$\in$-inductive, without the powerset of names, whose fiction would be
omega-true, and a classical model of pairing, union, infinity and
foundation that fails extensionality, powerset and full separation
under code identity (\cref{sec:universes,sec:zf}).  Its fictions are
exactly the true ``no'' answers that \oga\ cannot prove, and G\"odel's
second theorem supplies them, through the union's definition by a
search for \oga\ proofs: at the checker search \oga\ denies no
membership in the union of a single-slot family with an affirmed
member, so every membership in the core's union of $\{\emptyset\}$ is
a fiction, and so is every membership in the union of $\{e_1\}$ keyed
to \oga's checker formula.  These are facts about the
union's search as presented: a search that rejects a recognizably
false code before searching refutes the memberships of
$\bigcup\{\emptyset\}$ instead, while other fictions of the core
survive every presentation (\cref{thm:two-outcomes}).  Over the Kripke
universes a union keyed to each level's checker is the consistency
tower in set notation (\cref{sec:kripke}).  Without \textsc{ati}
(\cref{sec:pg}), the proof-grounded systems \rga\ and \iga\ have no
fictions at all, every verdict an omega fact or undecided.  The
hereditarily finite sets, inductive predicates with their
elimination, an internal transitive core and the data fragment of
Martin-L\"of's type theory live there, and a restricted deduction
theorem places them: implication introduction is admissible at a
hypothesis exactly when the hypothesis is decided.  Each rung above adds one kind of thing at
a stated price.  The balance sheet of \cref{sec:table} records all of
it, verdict classes and all: facts, fictions and failures.

The open items fall into the groups below: the open class-(iii) rows
of the table, the open questions about the transitive core, the
Kripke universes and the proof-grounded systems, and the larger
programs that they belong to.

\paragraph{Completing the table.}  The staged items named in
\cref{sec:table}: the decided-world leak counterexamples (the
Zermelo-numeral union leak and its replacement twin --- elementary
recursion theory over the diagonal construction already mechanized), the
promotion showpiece that would run the \emph{same} counterexample
family through the fictional world and watch the leak become a named
fiction, the choice questions of the fictional world, the sentence
forms of separation and collection for unbounded formulas without
\textsc{ati}, and the complexity of hereditariness ($\Pi^1_1$ the
natural upper bound).

\paragraph{The core and its universes.}  At the checker search the
core's fictions are a theorem (\cref{thm:empty-union}), and so is the
absence of denials in every union of a single-slot family with an
affirmed member (\cref{thm:union-undeniable}).  At the original search
the construction is the same, but its index is selected by a choice
operator, and the open-code law, the one step of the proof that reads
the index at an open argument, is open.  An explicit searcher
index whose value at an open proof code is tied to the checker
formula, as at the checker search, is expected to settle the law
there (a prediction).  The universes of
\cref{sec:universes:tarski} are degenerate because the everything set
admits every certified code through the transitivity rule
(\cref{thm:funiv-extent}).  Proper and distinct universes need a
different admission rule, a smallness condition of some kind, and
designing one is a research question rather than a repair.

\paragraph{The model over the core.}  The failures of powerset and of
full separation over the core are theorems under code identity
(\cref{thm:zf-negative-full}), and \cref{sec:zf} leaves two items, each
with its expected mechanism: bounded positive separation, by
translating such formulas into \oga\ sentences from the atoms'
internal names; and the replacement schema, which needs functional
formulas as indices.  Whether restricting derivations to variable-only
formulas loses a variable-only theorem of the unrestricted calculus is
a further item.  Beyond them lies the
extensional quotient of the core, its Mostowski collapse, in which the
specific obstructions of \cref{sec:zf:negative} vanish: which axioms
it satisfies, and what its height is, are open.  Graded equality does
not lead there by itself, since pairing and the other constructors
are keyed to numeral codes and distinguish co-extensive sets.

\paragraph{The Kripke universes.}  The open rows of
\cref{tab:kripke-status}: whether the union's memberships at a level
from $1$ on are fictions or undecided (a derivation of the
decidedness certificate at the level would make them fictions, and a
proof that the level does not derive it, for instance from a
disjunction property of the level, would make them undecided); the
Liar at level~$2$; and the truth-teller, at \iga\ and at level~$1$.  A set stack native to the levels is a further
step.  At a level the certificates come from bivalence of the truth
terms below rather than from \textsc{ati}, and the expectation is
that a level decides the truth-reflected shadow of a set, the set
whose membership is the truth of the original membership, rather
than the set itself.  At level~$1$ the shadow of every domain is
decided (\cref{thm:pg-shadow}), which is the first step; the bridge
from a membership to its shadow is mechanized for the domain of truth
and the full domain only, and the universes of propositions at higher
levels are predicted, not proved.

\paragraph{Without \textsc{ati}.}  The open items of \cref{sec:pg}.
The accessibility rungs $\iga + \mathrm{AccBiv}$ are proof-grounded
at the Veblen and Buchholz orders and at every closed order meeting
the two hypotheses stated before \cref{thm:pg-status}, so that
theorem covers them there, but the failure of the $\in$-induction
sentence and of bivalence for the inductive predicate there needs a halting universal that the
rung leaves undecided, which is not mechanized for them.  The
$\in$-induction sentence fails at any undecided universal, whatever
its antecedent, numeric induction's included; a mechanized form with
an arbitrary antecedent is a short further item.  The internal
transitive core lacks its collecting constructors: unions, guarded
replacement, the rank and the $\omega$ constructor all need a
step-indexed universal evaluator whose law \rga\ derives at open
codes, and the applicative machine of \cref{sec:pg:fun} is the
expected candidate; that membership in the core is undecided at a
code indexed by the halting problem, the analog of
\cref{thm:pg-wbiv}, is expected by the same argument and not
mechanized.  The data fragment has one open obligation at its
boundary, that \rga\ does not decide the value atom of
\cref{thm:pg-boundary} in general, through the faithfulness of the
applicative machine to the series' universal function; the recursor,
the finite types and the dependent sum are read in the sub-calculus
of \cref{sec:pg:fun}, whose products are over positive domains only.  That the
sentence forms of separation and collection for unbounded formulas
fail without \textsc{ati}, as the $\in$-induction sentence does in
\rga\ and \iga, is a prediction; with set-level \textsc{ati}, \oga\
has all three for pure formulas.

\paragraph{Adoption as a rule.}  The adoption discipline of
\cref{sec:graded:adoption} takes its safety warrant from the
metatheory.  A rule that takes the warrant from a derivation instead
now exists in the series: adoption, keyed to a system's own proof
checker, which concludes a universal from a sentence saying that the
checker accepts a computed proof of each
instance~\cite{goedel-paper}.  \rga\ with adoption derives \rga's
consistency sentence, and \iga\ with adoption
derives the consistency sentences of \iga\ and of \rga; each is a derivation in
the extended system.  \aga, which is \oga\ with the adoption rule, is
$\omega$-sound and consistent (classical).  The companion paper on
induction measures the strength of the progression that iterated
adoption generates~\cite{iga-paper}.  Adoption mirrors \textsc{ati}
one step up: \textsc{ati} consumes instance-wise decidedness
certificates, and adoption consumes instance-wise provability
certificates.  The lineage is that of Turing's ordinal logics and
Feferman's transfinite
progressions~\cite{turing39ordinals,feferman62transfinite}.  What
remains open for this paper is the set-theoretic use of the rule:
adopting \oga's fictions with their pedigrees, the equality sentences
of \cref{sec:graded} first among them, through a rule rather than as
hypotheses.

\paragraph{Stronger foundations.}  The later papers of the series
build systems of greater consistency strength than \rga, the
base of \oga.  G\"odel's second theorem holds at \rga: \rga\ does not
derive its own consistency sentence
(classical)~\cite{goedel-paper}.  \iga\ derives the consistency of
Peano arithmetic (a derivation in \iga), and
\oiga\ derives \rga's consistency (a
derivation in \oiga)~\cite{iga-paper}.  The Kripke universes, the
iterated closings-off of \iga's truth term, form a strict tower in
their constant-free presentation: each level derives the
consistency of every level below it, which that level does not
derive (classical, with each consistency sentence derived in the
higher level)~\cite{iga-paper}.  The internal-reasoning paper's no-go
theorem excludes the internal-soundness fold with that paper's record
motive at every extension of \rga\ that is sound for $\Mw$
(classical)~\cite{conrga-paper}.  Appendix~\ref{sec:index} gives the
mechanized names of these results.
\Cref{sec:kripke,sec:pg} use \iga\ and the Kripke universes;
\cref{sec:gsets,sec:halting,sec:hered,sec:fset,sec:graded,sec:universes,sec:zf}
do not.

\paragraph{Other directions.}
The standard set-theoretic models of the dependent type theories
underlying proof assistants such as Rocq, Lean, and
Agda~\cite{huet16coq,moura21lean,norell07towards} consume
Tarski--Grothendieck universes.  Grounded universes with a smallness
condition, which \cref{sec:universes} does not yet have, would be the
prerequisite for modeling such theories with their idealizations
priced rather than assumed.  \Cref{sec:pg} suggests where the price
would fall.  Function types need no \textsc{ati} in the grounded
reading: products over $N$ are interpreted in \rga, and restricted
quantification over undecided domains has its rules at level~$1$.
What \textsc{ati} adds is the decidedness of those restricted
quantifiers (\cref{thm:pg-xihi}), which an encoding of
types as decided predicates on codes demands.  Other promising
future-work avenues include a coinductive, Aczel-style reading of the
grounded sets (non-well-foundedness with the Quine atom as base case),
which would use the greatest fixed points of the coinduction
paper~\cite{coind-paper}; the remaining instantiations of
\cref{sec:bg:tiers}, \iga\ at the predicate tier \isn{ga\_pred} (which
needs \iga's strip metatheorem) and the combined faithful interfaces
at \bga, together with the self-reference interface
\isn{hered\_selfref} at the systems other than \pga, and the
hypothesis of \isn{hinfinity}, a certified code for the numeral range,
which no system supplies yet; and
the internalization of the halting-reduction calculus, re-running it
inside a GA system on coded sets rather than about them.

\paragraph{Artifact.}
Every theorem in this paper, as distinct from its remarks and
predictions, is checked in Isabelle/HOL~\cite{nipkow02isabelle}, with
Isabelle2025-2.  The development checked is the one at the tag
\artifacttag of the project repository.  No session in the closure
of the paper's sessions enables \texttt{quick\_and\_dirty}, so the
build rejects unfinished proofs (\texttt{sorry}), and no theory in that
closure declares an axiom: the development adds no axioms to HOL.
Turning \texttt{quick\_and\_dirty} off does not discharge the
assumptions of a locale, and many results are stated generically, in
locales.
Every locale whose theorems the paper cites is interpreted
at a concrete system, with one exception stated below: the search
locale at \oga's two searches \isn{pf} and \isn{pfT}, the locale of
the classical model at \oga's operator codes (\isn{zfI}, a sublocale
of \oga; \isn{zfI.zf\_sound\_c}, \isn{zfI.zfcore\_consistent}), the tier interfaces of \cref{sec:bg:tiers} at
\pga, \rga, \iga\ and \oga\ (\isn{GA\_Tiers}), the self-reference
interface \isn{hered\_selfref} at \pga\ (\isn{pga\_hered\_diag}), the
generic calculus with stripping at \rga, \iga, \oga\ and every Kripke
level (\isn{gcalc\_strip\_rga}, \isn{gig\_gcalc\_strip},
\isn{oga\_gcalc\_strip}, \isn{cf\_lvl\_strip}), the interface of
hereditarily finite sets (\isn{hfR}, \isn{hfA}), the proof-grounded
calculi at \rga\ and \iga\
(\isn{pg\_rga\_gsem\_sound} and its companions), the inductive-predicate locale at
Kleene's $\mathcal O$ and at the hereditarily enumerated collection,
the data fragment at \rga\ (\isn{dfRGA}), and the calculi with the
truth term's bivalence at level~$1$.  The exception is the locale of a
calculus with both \textsc{ati} and the truth term's bivalence
(\isn{gcalc\_trbiv\_ati}): no concrete calculus is shown to instantiate
it, and the one theorem the paper cites from it is stated
conditionally.  Appendix~\ref{sec:index} lists
the sessions with their parents and theories, and every result with
its Isabelle names, session and viewpoint.  Documentation-only
theories reference every name of Appendix~\ref{sec:index} and fail the
build if any of them is missing or depends on an oracle; they are the
last four sessions below.  From the repository root, one command
builds every session the paper cites, a closure of 73 sessions:
\begin{quote}\raggedright\small
\texttt{isabelle build -d hol OGA\_ZF OGA\_GSet GA\_Tiers OGA\_Goedel2
IGA\_Univ\_Set GZF\_HF PG\_Sets IGA\_WType IGA\_Univ\_Shadow
RGA\_DFrag GML\_Codes GML\_Codes\_ATI RGA\_Goedel RGA\_Adopt IGA\_Adopt AGA IGA\_PGSem
IGA\_Closing IGA\_RE IGA\_ConPA\_Main OIGA\_Fold IGA\_Univ\_CFCon
ConOGA OGA\_ConDec GSet\_Audit\_IGA GSet\_Audit\_Univ
GSet\_Audit\_ConPA GSet\_Audit\_Fold GSet\_Audit\_Codes}
\end{quote}
The development was produced by the author directing
Claude models from Anthropic, as the \hyperref[sec:concl:ai]{AI Contribution Statement}
describes.

\section*{AI Contribution Statement}
\phantomsection\label{sec:concl:ai}
\addcontentsline{toc}{section}{AI Contribution Statement}

This work was carried out with substantial assistance from Claude
models from Anthropic, working under the
direction and review of the human author.  The AI contributions include the
mechanization of large parts of the set-theoretic development ---
the grounded-set closure algebra and its tier registrations, the
halting-reduction calculus, the hereditary constructor and
impossibility suites, the fictional membership world with its
constructor and boundary theorems, the graded-extensionality and
adoption results, the universe constructions and the transitive
core, the interpretation of a ZF calculus over the core, G\"odel's
second theorem at \oga\ with its set-theoretic corollaries, the
checker-keyed union over the Kripke universes, and the sets and types
of the proof-grounded systems --- as well as the
drafting of this paper's text.  The human author directed the
research and the paper's structure, contributed the guiding
questions and thought experiments that several of the developments
formalize, reviewed and edited both proofs and prose throughout, and
bears sole responsibility for the paper's claims, framing, and
treatment of related work.  The collaboration is documented in the
project repository: working notebooks record the campaigns and
design decisions, and individual commits carry explicit AI co-author
attribution.  The formal results themselves are machine-checked by
Isabelle, whose kernel does not care who wrote the proof script.

\bibliographystyle{plainurl}
\bibliography{logic}

\appendix
\clearpage
\section{The Theorems and Their Isabelle Names}
\label{sec:index}

Every result cited in the text appears below with its names in the
development, its session and its viewpoint.  The base sessions are
\isn{GD}, which holds the generic set theories, and \isn{Recursion},
an infrastructure parent; \isn{RGA} and \isn{OGA} hold the systems.
The paper's own sessions are the following.

\begin{center}\footnotesize
\begin{tabular}{@{}>{\RaggedRight\arraybackslash}p{0.17\textwidth}%
  >{\RaggedRight\arraybackslash}p{0.15\textwidth}%
  >{\RaggedRight\arraybackslash}p{0.62\textwidth}@{}}
\toprule
Session & Parent & Theories and contents\\
\midrule
\isn{GD} & HOL & \isn{GA\_Set}, \isn{GA\_Set\_Halt}, \isn{GA\_Set\_Hered},
  \isn{PGA\_Diag}: the generic grounded sets, the halting calculus, the
  hereditary sets\\
\isn{RGA} & \isn{Recursion} & \isn{RGA\_Represent}, \isn{RGA\_Sound}, \isn{Halt\_Gset},
  \isn{Census\_Gset}, \isn{Cantor\_Gset}: the grounded sets of \bga\ and
  \rga\\
\isn{OGA} & \isn{RGA} & \isn{OGA\_Fset}, \isn{OGA\_Tfset}, \isn{OGA\_Fafi\_C5},
  \isn{OGA\_Godel}, \isn{OGA\_Univ}, \isn{OGA\_Tier}, \isn{OGA\_Halt}: the
  fictional world, graded equality, the universes\\
\isn{OGA\_GCore} & \isn{OGA} & \isn{OGA\_GCore}, \isn{OGA\_FCore},
  \isn{OGA\_Fict\_True}: the constructor closure, the transitive core at
  every search, the totality fiction's $\omega$-truth\\
\isn{OGA\_GSet} & \isn{OGA\_ZF} & \isn{SF\_Formers},
  \isn{SF\_Graded}, \isn{SF\_Slot}, \isn{SF\_Total}, \isn{SF\_Decided},
  \isn{SF\_Core}, \isn{SF\_Univ}, \isn{SF\_Union}, \isn{SF\_Leibniz},
  \isn{SF\_Sigma1}, \isn{SF\_SepWit}, \isn{SF\_SepCode},
  \isn{SF\_Graded2}: the plain
  formers and Collect's escape, the equality sentence's grade,
  single-slotness, grounded total functions, the decided set that is
  not grounded, the core's fictions, the extent of a universe, the
  union's $\omega$-extent, the failure of Leibniz's rule for members,
  the core's $\Sigma_1$ shape, the r.e.\ extents, the code-identity
  witness of the separation failure, the pointwise equality of the
  graded pair with both memberships theorems; \isn{Paper\_Audit\_OGA}, the
  audit of the names of this appendix\\
\isn{GA\_Tiers} & \isn{IGA\_PGSem} & \isn{GR\_Walker}, \isn{GR\_Kit},
  \isn{GR\_Register}, \isn{GR\_Pred}, \isn{GR\_Quine},
  \isn{GR\_Payoff} (with \isn{OGA\_GSet} loaded): \rga\ and \iga\
  at the honest propositional tier, \oga\ at the propositional and
  predicate tiers; the generic results as instances\\
\isn{OGA\_ZF} & \isn{OGA\_GCore} & \isn{ZF\_Calculus}, \isn{ZF\_Interp},
  \isn{ZF\_Core\_Interp}, \isn{ZF\_Core\_Vinv}, \isn{ZF\_Core\_Pow},
  \isn{ZF\_Core\_Sep}, \isn{ZF\_Core\_RE}, \isn{ZF\_Interp\_Inst}: the
  classical model over the core, and its locale at concrete operator
  codes\\
\isn{OGA\_Goedel2} & \isn{IGA\_Goedel} & \isn{G2O\_Table},
  \isn{G2O\_Goedel}, \isn{G2O\_Set}, \isn{G2O\_Core}, \isn{G2O\_Zero},
  \isn{G2O\_SUnion}, \isn{G2O\_Surv}:
  G\"odel's second theorem at \oga, the union of $\{\emptyset\}$, the
  core at the checker search, the undeniable unions, the guarded
  search, the surviving fiction\\
\isn{IGA\_Univ\_Set} & \isn{IGA\_Univ\_CFCon} & \isn{KU\_Core},
  \isn{KU\_Tower}, \isn{KU\_OGA}, \isn{KU\_Liar}: the checker-keyed union
  and the Kripke universes\\
\isn{GZF\_HF} & \isn{OIGA} & \isn{GSet\_D0}, \isn{HF\_Coll} and the
  interface: the hereditarily finite sets\\
\isn{PG\_Sets} & \isn{IGA\_Adopt} & \isn{PG\_Sets}, \isn{PW\_Witness},
  \isn{PW\_Status}: the statuses without \textsc{ati}, the
  $\in$-induction sentence, bivalence for the inductive predicate; the session also re-checks
  theories of \isn{IGA\_Closing}, \isn{IGA\_RE}, \isn{IGA\_Univ\_Set}
  and \isn{GZF\_HF}\\
\isn{IGA\_WType} & \isn{PG\_Sets} & \isn{WT\_Kit}, \isn{WT\_Locale},
  \isn{WT\_O}, \isn{HC\_Core}, \isn{HC\_Ind}, \isn{HC\_Cons},
  \isn{HC\_Pair}, \isn{HC\_Link}: the inductive-predicate locale and the internal core\\
\isn{IGA\_Univ\_Shadow} & \isn{IGA\_Univ\_Set} & \isn{SH\_Core},
  \isn{SH\_Sem}, \isn{SH\_XiHI}, \isn{SH\_Show}, \isn{SH\_Prop},
  \isn{SH\_Check}: the shadow quantifier\\
\isn{RGA\_DFrag} & \isn{RGA\_AppMach} & \isn{DF\_Mach}, \isn{DF\_Per},
  \isn{DF\_Rules}, \isn{DF\_Frag}, \isn{DF\_Check}: the data fragment\\
\isn{GML\_Codes} & \isn{GML\_Smith} & \isn{GMK\_Guard}, \isn{GMK\_Inst},
  \isn{GMK\_Main}, \isn{GMK\_CheckS}: the sub-calculus with the recursor, at codes\\
\isn{GML\_Codes\_ATI} & \isn{GML\_Codes} & \isn{GMA\_Host}, \isn{GMA\_Main},
  \isn{GMA\_Check}: the same reading with \textsc{ati}, in \oga\\
\bottomrule
\end{tabular}
\end{center}

\noindent
The theory lists of \isn{GD}, \isn{RGA}, \isn{OGA}, \isn{GZF\_HF},
\isn{GML\_Codes} and \isn{GML\_Codes\_ATI} are representative: these
sessions hold further theories.  The theory
\isn{Paper\_Audit\_OGA} and four documentation-only sessions,
\isn{GSet\_Audit\_IGA}, \isn{GSet\_Audit\_Univ},
\isn{GSet\_Audit\_ConPA} and \isn{GSet\_Audit\_Fold}, reference the
names of this appendix and fail on an oracle.  The session \isn{RGA\_AppMach}, the applicative machine, is a child of
\isn{OIGA}.  The results cited from the companion papers are in
\isn{RGA\_Goedel} (G\"odel's second theorem for \rga); \isn{RGA\_Adopt},
\isn{IGA\_Adopt} and \isn{AGA} (adoption); \isn{IGA\_PGSem} (the absence
of a certificate-grounded semantics); \isn{IGA\_Closing} (the
accessibility rungs and the class rung); \isn{IGA\_RE} (the undecided
halting universal at \iga);
\isn{IGA\_ConPA\_Main}, \isn{OIGA\_Fold} and \isn{IGA\_Univ\_CFCon} (the
consistency results of the induction paper); \isn{ConOGA} (the
internal-reasoning paper's no-go theorem); and \isn{OGA\_ConDec}
(\oga's relation to \rga's consistency sentence).  The viewpoints are those
of \cref{sec:intro}: a derivation in \oga\ (or in another named
system), something the system itself derives; classical, a HOL
theorem about a system, its derivability or a model; or def., a
definition.  A rule, a HOL fact quantifying over derivations, is
classical even where each derivation it yields is a derivation in the
system.  Locale-generic results hold at the tier the text names
(\cref{sec:bg:tiers}).  A name qualified by a locale, as in
\isn{oga.omega\_sound}, distinguishes it from a homonym elsewhere.
A name with the prefix \isn{pf.} is a theorem of the locale
\isn{oga\_pf\_search} at \oga's original search \isn{pf}
(\cref{sec:bg:vocab}).

{\footnotesize
\setlength{\tabcolsep}{4pt}
\begin{longtable}{@{}p{0.36\textwidth}p{0.35\textwidth}p{0.12\textwidth}p{0.11\textwidth}@{}}
\toprule
Statement & Isabelle name & Session & View \\
\midrule
\endhead
\bottomrule
\endfoot
\multicolumn{4}{@{}l}{\emph{Pure grounded sets} (\cref{sec:gsets})}\\
grounded set; its pointwise variant; grounded total function & \isn{gset}, \isn{gset\_pw}, \isn{gtf} & GD & def. \\
grounded implies pointwise; grounded sets are the domains of grounded total functions; these compose & \isn{gset\_imp\_pw}, \isn{gset\_iff\_gtf\_char},\newline \isn{gtf\_comp} & GD & classical \\
grounded is stronger than recursive (Thm.~\ref{thm:gset-proper}); the census diagonal & \isn{gset\_proper\_subclass},\newline \isn{census\_recs\_not\_gset} & RGA & classical \\
Cantor on certified enumerations (Thm.~\ref{thm:cantor}); at \rga & \isn{no\_certified\_enumeration\_onto},\newline \isn{rga\_no\_certified\_enumeration\_onto} & RGA; GA\_\allowbreak{}Tiers & classical \\
the closure algebra (Thm.~\ref{thm:gset-closure}) & \isn{gset\_empty}, \isn{gset\_singleton},\newline \isn{gset\_upair}, \isn{gset\_union}, \isn{gset\_inter},\newline \isn{gset\_compl}, \isn{gset\_vimage} & GD & classical \\
semi-grounded set; decided set & \isn{sgset}, \isn{dgset} & GD & def. \\
both faces are semi-decided (Lemma~\ref{lem:gset-sgset}); at \rga & \isn{gset\_imp\_sgset}, \isn{gset\_imp\_co\_sgset},\newline \isn{rga\_gset\_imp\_sgset} & GD; GA\_\allowbreak{}Tiers & classical \\
computed and decided coincide (Thm.~\ref{thm:gset-iff-dgset}), at \rga\ and at \iga; decided sets are closed under complement & \isn{gset\_iff\_dgset}, \isn{rga\_gset\_iff\_dgset},\newline \isn{gi\_gset\_iff\_dgset}, \isn{dgset\_compl} & GD; GA\_\allowbreak{}Tiers & classical \\
semi-grounded is \re, at \oga\ and at \rga; grounded sets are recursive there (Thm.~\ref{thm:sgset-re}) & \isn{oga\_sgset\_iff\_re}, \isn{rga\_sgset\_iff\_re},\newline \isn{rga\_gcr\_sgset\_iff\_re}, \isn{oga\_gset\_imp\_recs},\newline \isn{rga\_gcr\_gset\_imp\_recs} & OGA\_\allowbreak{}GSet; GA\_\allowbreak{}Tiers & classical \\
the tier interfaces at \rga, \iga\ and \oga\ (\cref{tab:tiers}): the general-recursive representation, the tiers proved once in the generic calculus, numeral faithfulness at \iga & \isn{rga\_n2gr\_rep}, \isn{gk\_ga\_comp\_rules},\newline \isn{gk\_ga\_comp}, \isn{gk\_ga\_prop}, \isn{gk\_ga\_pred},\newline \isn{gi\_num\_faithful} & GA\_\allowbreak{}Tiers & classical \\
\rga's disjunction property and numeral faithfulness; \rga's consistency & \isn{wosr\_or\_inv}, \isn{rga\_open\_iff},\newline \isn{rga\_provable\_wosr}, \isn{wosr\_eqnum\_invD},\newline \isn{rga\_consistent} & RGA & classical \\
\midrule
\multicolumn{4}{@{}l}{\emph{The halting-reduction calculus} (\cref{sec:halting})}\\
the orbit former & \isn{orbit} & GD & def. \\
master reduction (Thm.~\ref{thm:halt-master}) & \isn{halt\_master\_pos}, \isn{halt\_master\_sect} & GD & classical \\
the structural and the flat normal forms; a step function is its own Kleene matrix & \isn{halt\_master\_pos\_nf}, \isn{halt\_master\_nf},\newline \isn{sfwalk\_halt} & GD & classical \\
escape (Thm.~\ref{thm:orbit-escape}); $\Sigma_1$-soundness of the grammar (Thm.~\ref{thm:hsdenote-renp}) & \isn{orbit\_escape}, \isn{hsdenote\_renp},\newline \isn{hsdenote\_renp\_uniform} & GD & classical \\
the halting set is semi-grounded and not grounded (Cor.~\ref{cor:halting-set}) & \isn{halting\_semigrounded\_not\_grounded},\newline \isn{sgset\_halting}, \isn{gset\_halting\_absent} & RGA & classical \\
positivity sets are grounded & \isn{gset\_pos} & GD & classical \\
plain expressions; their membership tests are primitive recursive and their denotations recursive; Collect over one positivity expression denotes the halting set (Thm.~\ref{thm:orbit-escape}) & \isn{sf\_plain}; \isn{hsexp\_free\_n2pr},\newline \isn{hsexp\_free\_recs}, \isn{collect\_escape} & OGA\_\allowbreak{}GSet & def.; classical \\
a p.r.\ function is a grounded total function, at \pga, \oga\ and \rga; so is every label of the halting calculus; plain expressions denote grounded sets (Thm.~\ref{thm:halt-leaves}) & \isn{pga\_gtf\_pr}, \isn{oga\_gtf\_pr}, \isn{rga\_gtf\_pr},\newline \isn{pga\_hlabel\_gtf}, \isn{oga\_hlabel\_gtf},\newline \isn{rga\_hlabel\_gtf}, \isn{pga\_hsexp\_free\_gset},\newline \isn{hsexp\_free\_gset}, \isn{rga\_hsexp\_free\_gset};\newline at \rga\ in the generic predicates \isn{rga\_gcr\_gtf\_pr},\newline \isn{rga\_gcr\_hlabel\_gtf}, \isn{rga\_gcr\_hsexp\_free\_gset} & OGA\_\allowbreak{}GSet; GA\_\allowbreak{}Tiers & classical \\
the halting set is semi-grounded and not grounded, at \oga\ and at \rga\ (Cor.~\ref{cor:halting-set}) & \isn{oga\_halting\_semigrounded},\newline \isn{oga\_halting\_not\_grounded},\newline \isn{rga\_halting\_semigrounded},\newline \isn{rga\_halting\_not\_grounded},\newline \isn{rga\_gcr\_halting\_semigrounded},\newline \isn{rga\_gcr\_halting\_not\_grounded} & OGA\_\allowbreak{}GSet; GA\_\allowbreak{}Tiers & classical \\
\midrule
\multicolumn{4}{@{}l}{\emph{Hereditary decided sets} (\cref{sec:hered})}\\
named set; certified code; hereditary code; hereditary set & \isn{hdec}, \isn{hcert}, \isn{hcode}, \isn{hset} & GD & def. \\
certified codes name decided sets; one-step inversion; $\in$-induction & \isn{hcert\_dgset}, \isn{hset\_dgset},\newline \isn{hcode\_mem}, \isn{hcode\_mem\_induct} & GD & classical \\
hereditary constructors (Thm.~\ref{thm:hered-constructors}); instances at \rga\ and \iga & \isn{hcode\_empty\_witness}, \isn{hset\_empty},\newline \isn{hpair}, \isn{hunion2}, \isn{hsep};\newline \isn{rga\_hpair}, \isn{gi\_hunion2} & GD; GA\_\allowbreak{}Tiers & classical \\
the least member of a nonempty hereditary set is a hereditary member & \isn{hchoice\_mem}, \isn{hchoice\_least},\newline \isn{hchoice\_hcode} & GD & classical \\
the Zermelo numerals; the $\omega$-set given a certified range code & \isn{hcode\_hnum}, \isn{hinfinity} & GD & classical \\
no complement (Thm.~\ref{thm:no-hcompl}), also at \oga; no self-membership; no two-cycle & \isn{no\_hcompl}, \isn{oga\_no\_hcompl},\newline \isn{hcode\_not\_self}, \isn{hcode\_asym} & GD; GA\_\allowbreak{}Tiers & classical \\
Mirimanoff: the hereditary codes are no hereditary, decided or grounded set & \isn{no\_hset\_of\_all\_hsets},\newline \isn{hset\_univ\_absent}, \isn{dgset\_hcode\_absent},\newline \isn{oga\_dgset\_hcode\_absent}, \isn{gset\_hcode\_absent} & GD; GA\_\allowbreak{}Tiers & classical \\
a certified Quine atom exists at \pga, \rga, \iga\ and \oga\ and is not hereditary & \isn{pga\_quine\_atom}, \isn{quine\_code\_realized},\newline \isn{rga\_quine\_atom}, \isn{gi\_quine\_atom},\newline \isn{oga\_quine\_atom},\newline \isn{quine\_decided\_not\_hereditary},\newline \isn{rga\_quine\_decided\_not\_hereditary},\newline \isn{gi\_quine\_decided\_not\_hereditary},\newline \isn{oga\_quine\_decided\_not\_hereditary} & GD; GA\_\allowbreak{}Tiers & classical \\
hereditariness is not semi-decidable (Thm.~\ref{thm:hered-not-sd}); the provability shortfall (Cor.~\ref{cor:prov-shortfall}) (locale \isn{hered\_selfref}) & \isn{hcode\_not\_semidecided},\newline \isn{provability\_shortfall} & GD & classical \\
\pga\ discharges the diagonal bundle; the semi-hereditary variant cannot capture itself & \isn{pga\_hered\_diag}, \isn{pga\_T3a}, \isn{pga\_T3b},\newline \isn{no\_semicapture\_hscode} & GD & classical \\
\midrule
\multicolumn{4}{@{}l}{\emph{Sets with fictional membership} (\cref{sec:fset})}\\
the wall (Thm.~\ref{thm:wall}) & \isn{rga\_rrep\_not\_decided} & RGA & classical \\
membership instance and value; the set discipline; the three grades; grounded membership & \isn{fmfml}, \isn{fmv}, \isn{fsetc}, \isn{fmem},\newline \isn{fnonmem}, \isn{ffictmem}, \isn{fmem\_ground} & OGA & def. \\
the grades are exhaustive and the first two exclusive & \isn{fset\_trichotomy}, \isn{fmem\_fnonmem\_excl} & OGA & classical \\
a totality universal that is a fiction exists & \isn{oga\_totality\_fict\_uncond} & OGA & classical \\
the totality fiction's instances are $\omega$-true, and so is the universal & \isn{oga\_totality\_fict\_true},\newline \isn{oga\_totality\_fict\_true\_univ} & OGA\_\allowbreak{}GCore & classical \\
the diagonal set is certified (Thm.~\ref{thm:fdiag}) & \isn{fdiag\_fcert} & OGA & a derivation in \oga \\
its value at $0$; its pedigree, under $\omega$-truth and unprovability; such an $f$ exists (Thm.~\ref{thm:fdiag}) & \isn{fdiag\_value}, \isn{fdiag\_fmped\_fict},\newline \isn{fdiag\_fmped\_fict\_uncond} & OGA & classical \\
its member $0$ is fictional (Thm.~\ref{thm:fdiag}) & \isn{fdiag\_fict0}, \isn{fdiag\_cert\_fict\_member} & OGA & classical \\
at \oga\ the halting set has a decided certificate and is not grounded, also in the generic predicates (Thm.~\ref{thm:dgset-not-gset}) & \isn{oga\_dgset\_not\_gset},\newline \isn{oga\_gp\_dgset\_not\_gset} & OGA\_\allowbreak{}GSet; GA\_\allowbreak{}Tiers & classical \\
the search set; the halting set in three grades (Thm.~\ref{thm:halt-graded}) & \isn{frset}; \isn{oga\_halting\_set\_graded},\newline \isn{fict\_iff\_gap} & OGA & def.; classical \\
the boundary facts (Thm.~\ref{thm:boundary}) & \isn{rrep\_univ\_gap}, \isn{oga\_totality\_fict\_uncond},\newline \isn{oga\_totality\_fict\_true},\newline \isn{oga\_totality\_fict\_true\_univ},\newline \isn{decided\_not\_complete},\newline \isn{fcert\_not\_grounded} & OGA; OGA\_\allowbreak{}GCore & classical \\
empty set and pair; the empty set's memberships denied; pair membership affirmed on the pair and denied off it & \isn{fempty}, \isn{fpair}; \isn{fempty\_denied},\newline \isn{fmem\_fpairI1}, \isn{fmem\_fpairI2}, \isn{fpair\_denied} & OGA & def.; classical \\
separation names; both faces of their membership & \isn{fname}; \isn{fmem\_fnameI}, \isn{fmem\_fnameE1},\newline \isn{fmem\_fnameE2} & OGA & def.; classical \\
the single-slot condition & \isn{fslot} & OGA & def. \\
the search set, the diagonal set, the powerset of names and separation-names are single-slot; so is every core code (\cref{sec:fset}) & \isn{fslot\_frset}, \isn{fslot\_fdiag},\newline \isn{fslot\_fpow}, \isn{fslot\_fname},\newline \isn{fcore\_fslot},\newline \isn{fc\_fslot\_fempty}, \isn{fc\_fslot\_fpair}, \isn{fc\_fslot\_ftop},\newline \isn{fc\_fslot\_funion}, \isn{fc\_fslot\_frepl} & OGA\_\allowbreak{}GSet; OGA\_\allowbreak{}GCore & classical \\
union and replacement totalized (Thms.~\ref{thm:funion}, \ref{thm:frepl}) & \isn{pf.funion\_spec}, \isn{frepl\_spec} & OGA & classical; each instance of clause 2 a derivation in \oga \\
the union's $\omega$-extent, both directions; the forward direction at every search (\cref{sec:fset:constructors}) & \isn{funion\_omega\_extent},\newline \isn{sfunion\_omega\_extent}; \isn{fc\_union\_omv\_wit} & OGA\_\allowbreak{}GSet; OGA\_\allowbreak{}GCore & classical \\
the union drops a fiction: the union of $\{\isn{fdiag}\,f\}$ has every membership $\omega$-false and none affirmed; the membership of $0$ denied or a fiction & \isn{funion\_drops\_fiction},\newline \isn{funion\_drops\_fiction\_zero} & OGA\_\allowbreak{}GSet & classical \\
powerset of names (Thm.~\ref{thm:fpow}) & \isn{pf.fsetc\_fpow}, \isn{pf.fcert\_fpow}, \isn{pf.fname\_fpowI},\newline \isn{pf.fmem\_fpow\_shape}, \isn{pf.fmem\_fpow\_cert},\newline \isn{pf.fpow\_fsub}, \isn{pf.fpow\_relsub}, \isn{fpow\_ext\_complete},\newline \isn{pf.fpow\_provable\_grounded} & OGA & classical \\
the fictional-world constructors packaged (\cref{tab:graded-zf}) & \isn{tfset\_interpretation} & OGA & classical \\
\midrule
\multicolumn{4}{@{}l}{\emph{Graded equality and adoption} (\cref{sec:graded})}\\
schematic, valued and pointwise containment; uniform and pointwise equality; the equality sentence & \isn{fsub}, \isn{fsubfml}, \isn{fsubpw},\newline \isn{feq}, \isn{feqpw}, \isn{eqsent} & OGA & def. \\
uniform implies pointwise; uniformly equal sets agree in value & \isn{feq\_feqpw}, \isn{feq\_adm\_agree} & OGA & classical \\
the everything set; the G\"odel-type sentence & \isn{ftop}, \isn{gsent} & OGA & def. \\
a search family with an unprovable G\"odel-type sentence exists; its sentence is a genuine fiction & \isn{gsent\_gap}, \isn{gsent\_genuine\_fict\_uncond},\newline \isn{graded\_extensionality\_uncond} & OGA & classical \\
graded extensionality (Thm.~\ref{thm:graded-ext}); the variant from semantic truth & \isn{graded\_extensionality},\newline \isn{graded\_extensionality\_omtrue},\newline \isn{feq\_proves\_gsent},\newline \isn{graded\_extensionality\_both\_thm} (OGA\_GSet) & OGA & classical \\
adoption is safe (\cref{sec:graded:adoption}); the adoptable profile & \isn{omtrue\_fset\_consistent},\newline \isn{gsent\_adoption\_consistent}; \isn{adoptable} & OGA & classical; def. \\
certified adoption is confluent; the adoptable-fiction bundle & \isn{adoption\_confluent},\newline \isn{gsent\_adoptable\_bundle} & OGA & classical \\
equality sentences are decided & \isn{eqsent\_decided} & OGA & classical \\
Leibniz from one adoption, for membership in the two sets & \isn{eqsent\_leibniz\_mem} & OGA & a derivation in \oga\ from the adopted hypothesis \\
uniform equality of the full set and the search set and the G\"odel-type sentence: each gives the other; uniform equality gives the equality sentence (Thm.~\ref{thm:graded-ext}) & \isn{gsent\_feq}, \isn{feq\_iff\_gsent},\newline \isn{feq\_eqsent} & OGA\_\allowbreak{}GSet & classical \\
the equality sentence of the pair: derivable exactly when the G\"odel-type sentence is, decided, valued as its own atom, its instances $\omega$-true, irrefutable, a fiction; clauses~3--4 at the equality sentence (Thm.~\ref{thm:graded-ext}) & \isn{eqsent\_gsent\_iff}, \isn{eqsent\_pair\_decided},\newline \isn{eqsent\_pair\_feval}, \isn{eqsent\_pair\_inst},\newline \isn{eqsent\_pair\_irrefutable}, \isn{eqsent\_pair\_fict},\newline \isn{graded\_extensionality\_eqsent} & OGA\_\allowbreak{}GSet & classical \\
the empty set and the union of the empty set: uniformly equal, with a derivable equality sentence; the first an affirmed member of $\{\emptyset\}$, the second a denied one; uniformly equal codes that are not interchangeable as members (\cref{sec:graded:adoption}) & \isn{feq\_fempty\_union}, \isn{eqsent\_fempty\_union},\newline \isn{pair\_not\_leibniz}, \isn{feq\_not\_member\_leibniz} & OGA\_\allowbreak{}GSet & classical \\
of a certified sentence and its negation exactly one is $\omega$-true (Thm.~\ref{thm:omtrue-one}) & \isn{omtrue\_cert\_exactly\_one} & OGA\_\allowbreak{}GSet & classical \\
\midrule
\multicolumn{4}{@{}l}{\emph{Universes and the transitive core} (\cref{sec:universes})}\\
the universe of a code & \isn{funiv} & OGA & def. \\
the Tarski constructor (Thm.~\ref{thm:tarski}); the gates preserve certification; hereditary certification & \isn{tarski\_constructor}, \isn{tg\_interpretation},\newline \isn{tg\_union\_cert}, \isn{tg\_repl\_cert},\newline \isn{tg\_univ\_hered} & OGA & classical \\
the extent of a universe: its affirmed members are the certified codes and the seed; for a certified seed exactly the certified codes; every universe a member of every universe (Thm.~\ref{thm:funiv-extent}) & \isn{funiv\_extent}, \isn{funiv\_extent\_cert},\newline \isn{funiv\_extent\_set}, \isn{funiv\_mem\_funiv},\newline \isn{funiv\_self\_mem} & OGA\_\allowbreak{}GSet & classical \\
the ingredients: the everything set is generated in every universe and affirms every code; a generated code is a member; the universe is certified & \isn{fc\_uderiv\_ftop}, \isn{fmem\_ftop},\newline \isn{fmem\_funivI}, \isn{tg\_univ\_hered},\newline \isn{fcert\_funiv} & OGA\_\allowbreak{}GCore; OGA & classical \\
the constructor closure & \isn{funiv\_g} & OGA\_\allowbreak{}GCore & def. \\
the constructor closure (Thm.~\ref{thm:closure}); certified names are powerset members & \isn{funiv\_g\_fempty}, \isn{funiv\_g\_fcert},\newline \isn{fmem\_fpair\_iff}, \isn{funiv\_g\_trans\_pair},\newline \isn{funiv\_g\_repl\_not\_trans}, \isn{pow\_member\_is\_fname} & OGA\_\allowbreak{}GCore & classical \\
the successor, the von Neumann numerals, the indices of the numeral map, the $\omega$ set; the transitive core & \isn{fc\_suc}, \isn{fc\_vn}, \isn{fomega\_idx}, \isn{fomega};\newline \isn{fcore} & OGA\_\allowbreak{}GCore & def. \\
an index of the numeral map exists; the $\omega$ set's members are the numerals & \isn{fomega\_idx\_ex}, \isn{fomega\_mem\_iff} & OGA\_\allowbreak{}GCore & classical \\
core codes are certified, single-slot, valued & \isn{fcore\_fcert}, \isn{fcore\_fslot},\newline \isn{fcore\_fsetc} & OGA\_\allowbreak{}GCore & classical \\
the transitive core (Thm.~\ref{thm:core}): omega-completeness, transitivity, $\in$-induction, the constructors' members & \isn{fcore\_omega\_complete}, \isn{fcore\_fmem\_iff\_omv},\newline \isn{fcore\_trans}, \isn{fcore\_mem\_induct},\newline \isn{fcore\_mem\_minimal}, \isn{fcore\_no\_descending\_chain},\newline \isn{fcore\_not\_self\_mem}, \isn{fcore\_funion\_mem\_iff},\newline \isn{fcore\_frepl\_mem\_iff} & OGA\_\allowbreak{}GCore & classical \\
the closure's replacement witness is not a core code; nor is the everything set & \isn{fcore\_not\_f4w}, \isn{fcore\_not\_ftop} & OGA\_\allowbreak{}GCore & classical \\
the core's membership formulas and their numeral instances lie in a syntactic $\Sigma_1$ class (\cref{sec:universes:core}) & \isn{s1fm}; \isn{fcore\_s1fm}, \isn{fcore\_s1fm\_inst} & OGA\_\allowbreak{}GSet & def.; classical \\
the core at every search, its theorems there; the paper's core is its instance at the original search & \isn{sfcore}; \isn{sfcore\_omega\_complete},\newline \isn{sfcore\_trans}, \isn{sfc\_trilemma}; \isn{fcore\_eq} & OGA\_\allowbreak{}GCore & def.; classical \\
the core at the checker search and its theorems & \isn{fcoreT}; \isn{fcoreT\_omega\_complete},\newline \isn{fcoreT\_trans}, \isn{fcoreT\_mem\_induct},\newline \isn{fcoreT\_not\_fname}, \isn{fcT\_trilemma} & OGA\_\allowbreak{}Goedel2 & def.; classical \\
the core's fictions (Thm.~\ref{thm:core-fict}): certified memberships have a value in $\Mw$; a core fiction is $\omega$-false; the characterization & \isn{fcert\_omv\_valued}, \isn{fcore\_omv\_valued},\newline \isn{fcore\_fict\_omega\_false},\newline \isn{fcore\_fict\_iff} & OGA\_\allowbreak{}GSet & classical \\
the trilemma (Thm.~\ref{thm:trilemma}): no core code is a separation-name or a powerset member; the witness; no transitive powerset-closed collection containing $\{\emptyset\}$ is fiction-free & \isn{fcore\_not\_fname}, \isn{fcore\_not\_pow\_member},\newline \isn{fc\_sepw}, \isn{fc\_sepw\_pow}, \isn{fc\_sepw\_fict0},\newline \isn{fc\_trilemma}, \isn{fc\_no\_transitive\_pow\_fictionfree} & OGA\_\allowbreak{}GCore & def.; classical \\
the core inside every universe; the everything set in every universe (Thm.~\ref{thm:core-funiv}) & \isn{fcore\_funiv}, \isn{fcore\_uderiv},\newline \isn{fc\_uderiv\_ftop}, \isn{fmem\_funivI} & OGA\_\allowbreak{}GCore; OGA & classical \\
the union's membership formula; its certificate & \isn{pf.funion\_inst}, \isn{pf.funion\_gate} & OGA & classical \\
\oga\ is sound for $\Mw$; \oga\ is consistent & \isn{oga.omega\_sound}, \isn{OGA\_Sound.oga.consistent} & OGA & classical \\
\rga\ does not derive its consistency sentence & \isn{rga\_goedel2} & RGA\_\allowbreak{}Goedel & classical \\
\oga's checker table; its faithfulness; the consistency sentence $\ConO$ & \isn{chkO}, \isn{drvChkO\_fires\_iff}, \isn{ConOGA} & OGA\_\allowbreak{}Goedel2 & def.; classical \\
G\"odel's second theorem at \oga\ (Thm.~\ref{thm:oga-goedel2}) & \isn{oga\_goedel2}, \isn{oga\_not\_refutes\_ConOGA},\newline \isn{oga\_ConOGA\_open} & OGA\_\allowbreak{}Goedel2 & classical \\
\oga\ decides $\ConO$ in every context (Thm.~\ref{thm:oga-goedel2}) & \isn{oga\_ConOGA\_decided} & OGA\_\allowbreak{}Goedel2 & a derivation in \oga \\
\oga\ decides \rga's consistency sentence and does not refute it & \isn{oga\_ConRGA\_decided}, \isn{oga\_not\_refutes\_ConRGA} & OGA\_\allowbreak{}ConDec & a derivation in \oga; classical \\
the union of $\{\emptyset\}$ (Thm.~\ref{thm:empty-union}), at every search (locale \isn{oga\_pf\_search}) & \isn{oga\_empty\_union\_not\_affirmed},\newline \isn{oga\_empty\_union\_denial\_is\_Con},\newline \isn{oga\_empty\_union\_denial\_true},\newline \isn{oga\_pf\_union\_denial\_is\_Con}, \isn{oga\_pfT\_union\_denial\_is\_Con} & OGA\_\allowbreak{}Goedel2 & classical \\
the checker search satisfies the search interface & \isn{sfPfTIdx\_correct}, \isn{sfPfT\_iff} & OGA\_\allowbreak{}Goedel2 & classical \\
the bridge under the open-code law & \isn{oga\_pf\_union\_undeniable\_of\_law},\newline \isn{oga\_pfT\_union\_undeniable\_of\_law},\newline \isn{oga\_pfT\_union\_fict\_of\_law},\newline \isn{pf.oga\_empty\_union\_fict\_of\_law} & OGA\_\allowbreak{}Goedel2 & classical \\
the search index reads its argument at an open code (locale \isn{oga\_pf\_search}) & \isn{gI}; \isn{gI\_open\_read} & OGA & def.; classical \\
the open-code law at the checker search; every membership in the union of $\{\emptyset\}$ there a fiction, unconditionally (Thm.~\ref{thm:empty-union}) & \isn{sfPfTIdxS\_open\_ne0}, \isn{oga\_pfT\_open\_code\_law},\newline \isn{oga\_empty\_union\_undeniable}, \isn{oga\_empty\_union\_fict} & OGA\_\allowbreak{}Goedel2 & classical \\
the core at the checker search: every membership in its $\bigcup\{\emptyset\}$ a fiction, the denial $\omega$-true; the core not fiction-free (Thm.~\ref{thm:empty-union}) & \isn{fcoreT\_empty\_union\_fict},\newline \isn{fcoreT\_empty\_union\_denial\_true},\newline \isn{fcoreT\_not\_fiction\_free} & OGA\_\allowbreak{}Goedel2 & classical \\
no membership in the union of a single-slot family with an affirmed member denied at the checker search; the open-code law there at every instance; the same at any search under the law at one instance (Thm.~\ref{thm:union-undeniable}) & \isn{pfT\_union\_undeniable},\newline \isn{pfT\_open\_code\_law\_inst},\newline \isn{union\_undeniable\_of\_law} & OGA\_\allowbreak{}Goedel2 & classical \\
the membership of $0$ in $\bigcup\{\isn{fdiag}\,f\}$ a fiction at the checker search, and at the original search under the law at one instance; no membership in that union at the checker search true in $\Mw$ (Thm.~\ref{thm:union-undeniable}) & \isn{fdiag\_union\_zero\_fict\_T},\newline \isn{fdiag\_union\_zero\_fict\_of\_law},\newline \isn{fdiag\_pair\_union\_not\_omega\_T} &OGA\_\allowbreak{}Goedel2 & classical \\
the guarded search (a pre-check rejecting recognizably false codes; the same hits) as a third instance of the search locale & \isn{refQ}, \isn{okQ}, \isn{okH}, \isn{sfPfR}, \isn{sfPfRI},\newline \isn{sfPfR\_iff}, \isn{refQ\_underivable} & OGA\_\allowbreak{}Goedel2 & def.; classical \\
one core, two outcomes (Thm.~\ref{thm:two-outcomes}): $\bigcup\{\emptyset\}$'s memberships denied at the guarded search; the law failing at the rejected instances with a well-formed membership formula and holding at every other instance; the fictions that remain; the key's hits omega truth on the core & \isn{sunion\_empty\_denied}, \isn{sunion\_single\_denied},\newline \isn{pfR\_law\_fails\_at\_refQ}, \isn{pfR\_open\_code\_law\_inst},\newline \isn{pfR\_union\_undeniable\_at}, \isn{sunion\_omega\_fict},\newline \isn{fdiag\_sunion\_zero\_fict}, \isn{pfR\_key\_sigma1\_core} & OGA\_\allowbreak{}Goedel2 & classical \\
the surviving fiction at every search (Thm.~\ref{thm:two-outcomes}, clause~4) & \isn{survX}, \isn{survI}; \isn{surviving\_fict},\newline \isn{surviving\_fict\_pf}, \isn{surviving\_fict\_pfT}, \isn{surviving\_fict\_pfR} & OGA\_\allowbreak{}Goedel2 & def.; classical \\
the union keyed to \oga's checker; every membership a fiction (Thm.~\ref{thm:kunion-fict}) & \isn{kUO}; \isn{oga\_kunion\_fict},\newline \isn{oga\_kunion\_decided}, \isn{oga\_kunion\_not\_affirmed},\newline \isn{oga\_kunion\_not\_denied}, \isn{kUO\_denial\_omega\_true} & IGA\_\allowbreak{}Univ\_\allowbreak{}Set & def.; classical \\
\midrule
\multicolumn{4}{@{}l}{\emph{The classical model over the core} (\cref{sec:zf})}\\
the object calculus: axioms, schemas, derivations & \isn{zf\_syntax}, \isn{zf\_axiom}, \isn{zf.derives},\newline \isn{zf.valid} & OGA\_\allowbreak{}ZF; \isn{zf.valid} inherited from GD & def. \\
satisfaction over a domain, over the core; the variable-only language &\isn{satD}, \isn{satC}, \isn{zwf}, \isn{zwf\_prf} & OGA\_\allowbreak{}ZF & def. \\
the roster (Thm.~\ref{thm:zf-roster}); the per-line axiom condition & \isn{axc\_pair\_sat}, \isn{axc\_union\_sat},\newline \isn{axc\_inf\_sat}, \isn{axc\_found\_sat},\newline \isn{zf\_axiom\_c}, \isn{gaxc\_prf}, \isn{axc\_sat}, \isn{zf\_sound\_c} & OGA\_\allowbreak{}ZF & classical \\
consistency of the roster (Thm.~\ref{thm:zf-consistent}) & \isn{zfcore\_consistent}; at \oga's operator codes \isn{zfI.zfcore\_consistent}, \isn{zfI.zf\_sound\_c} & OGA\_\allowbreak{}ZF & classical \\
extensionality and powerset over the core (Thm.~\ref{thm:zf-negative}) & \isn{axc\_ext\_fails}, \isn{zfcore\_fempty\_ne\_union},\newline \isn{zfcore\_union\_fempty\_empty}, \isn{axc\_pow\_not\_fpow} & OGA\_\allowbreak{}ZF & classical \\
no powerset over the core in any form (Thm.~\ref{thm:zf-negative-full}, clause~1); the family $y_e$; the inverse of the numeral map & \isn{axc\_pow\_fails}, \isn{zfc\_no\_core\_pow\_empty},\newline \isn{zfc\_pow\_family}, \isn{zfc\_vinv} & OGA\_\allowbreak{}ZF & def.; classical \\
no full separation over the core (Thm.~\ref{thm:zf-negative-full}, clause~2) & \isn{axc\_sep\_fails}, \isn{axc\_sep\_fails\_ex},\newline \isn{sepc\_no\_core\_difference}, \isn{sepc\_par\_vn\_iff} & OGA\_\allowbreak{}ZF & classical \\
the core is not \re; the reduction of the complement of $K$ (Thm.~\ref{thm:app-zf-core-not-re}) & \isn{fcore\_not\_re},\newline \isn{fcore\_reduce\_compl\_diagK},\newline \isn{zfc\_rex\_core\_iff} & OGA\_\allowbreak{}ZF & classical \\
every code's affirmed extent is \re; so is a core code's, and its $\omega$-extent & \isn{fmem\_extent\_rens}, \isn{fcore\_extent\_rens},\newline \isn{fcore\_omega\_extent\_rens} & OGA\_\allowbreak{}GSet & classical \\
the separation failure under code identity; the parameter's junk member $\{\emptyset\}$ is co-extensive with the numeral $1$ and a different code (\cref{sec:zf:negative}) & \isn{sep\_fails\_code\_identity},\newline \isn{sepc\_par\_junk\_coextensive} & OGA\_\allowbreak{}GSet & classical \\
the atoms' internal names & \isn{satC\_name\_mem\_iff}, \isn{satC\_name\_mem\_omv},\newline \isn{satC\_name\_eq\_iff}, \isn{satC\_name\_eq\_omv} & OGA\_\allowbreak{}ZF & classical \\
\midrule
\multicolumn{4}{@{}l}{\emph{The graded ZF table} (\cref{sec:table})}\\
hereditary fictional sets & \isn{fhcode} & OGA & def. \\
hereditary self-denial & \isn{fhcode\_self\_denied}, \isn{fhcode\_self\_admiss\_denied} & OGA & classical; each instance a derivation in \oga \\
\midrule
\multicolumn{4}{@{}l}{\emph{Set theory over the Kripke universes} (\cref{sec:kripke})}\\
level~$1$ of the tower of $\Tr$ is not sound for $\Mw$ & \isn{up\_itb\_not\_omega\_sound} & IGA\_\allowbreak{}Univ & classical \\
the code $e_1$; the checker-keyed union; the consistency sentence of a table & \isn{ku\_e1}, \isn{kunion}, \isn{kPrv}, \isn{ku\_Con} & IGA\_\allowbreak{}Univ\_\allowbreak{}Set & def. \\
the specification (Thm.~\ref{thm:kunion-spec}) & \isn{kunion\_honest} & IGA\_\allowbreak{}Univ\_\allowbreak{}Set & classical \\
the conversions (Thm.~\ref{thm:kunion-conversions}) & \isn{kunion\_den\_of\_Con}, \isn{kunion\_Con\_of\_den},\newline \isn{kunion\_mem\_of\_negCon},\newline \isn{kunion\_negCon\_of\_mem},\newline \isn{kunion\_den\_iff\_Con}, \isn{kunion\_mem\_iff\_negCon} & IGA\_\allowbreak{}Univ\_\allowbreak{}Set & classical \\
the union keyed to a level checker & \isn{kU} & IGA\_\allowbreak{}Univ\_\allowbreak{}Set & def. \\
the tower in set clothing (Thm.~\ref{thm:ku-tower}) & \isn{kU\_tower}, \isn{kU\_tower\_strict},\newline \isn{kU\_Nil\_not\_affirmed}, \isn{kU\_Nil\_not\_denied},\newline \isn{kU\_Nil\_undecided}, \isn{kU\_Nil\_denied\_next},\newline \isn{kU\_denial\_omega\_true} & IGA\_\allowbreak{}Univ\_\allowbreak{}Set & classical; clause 1 a derivation in the level \\
the statuses & \isn{kst\_affirmed}, \isn{kst\_denied}, \isn{kst\_decided},\newline \isn{kst\_open}, \isn{kst\_fict}, \isn{kst\_undec},\newline \isn{kst\_ofact}, \isn{kst\_kfact}, \isn{kst\_split} & IGA\_\allowbreak{}Univ\_\allowbreak{}Set & def. \\
the union's rows; the row at \oga's checker (\cref{tab:kripke-status}) & \isn{kU\_row\_Nil}, \isn{kU\_row\_open}, \isn{kU\_row\_next};\newline \isn{kUO\_row} & IGA\_\allowbreak{}Univ\_\allowbreak{}Set & classical \\
the Liar has no value in $\Mw$; its rows (Thm.~\ref{thm:liar-rows}) & \isn{liar\_omv\_not\_false}, \isn{liar\_valueless},\newline \isn{liar\_row\_0}, \isn{liar\_row\_1} & IGA\_\allowbreak{}Univ\_\allowbreak{}Set & classical \\
the mixed level & \isn{lvl\_mix\_sound}, \isn{kU\_mixed\_level\_1} & IGA\_\allowbreak{}Univ\_\allowbreak{}Set & classical \\
the level checker is faithful; each level derives the consistency of the one below and not its own & \isn{drvChkL\_fires\_iff}, \isn{cf\_lvl\_Con},\newline \isn{cf\_lvl\_goedel2} & IGA\_\allowbreak{}Univ\_\allowbreak{}CFCon & classical; the consistency sentence derived in the level above \\
\multicolumn{4}{@{}l}{\emph{Sets and types without} \textsc{ati} (\cref{sec:pg})}\\
implication introduction at a decided hypothesis (the restricted deduction theorem, one direction) & \isn{ir\_impI\_bool} & RGA & classical \\
certification of a formula and of a family & \isn{pg\_certfm}, \isn{pg\_cert} & PG\_\allowbreak{}Sets & def. \\
no fictions (Thm.~\ref{thm:pg-status}): decided iff affirmed or denied; no fiction; no Kripke fact; omega fact or undecided; certified families factual; the wall at certification & \isn{pg\_decided\_iff}, \isn{pg\_no\_fict},\newline \isn{pg\_no\_kfact}, \isn{pg\_status},\newline \isn{pg\_cert\_factual}, \isn{pg\_cert\_not\_gap} & PG\_\allowbreak{}Sets & classical \\
the instances at \rga, \iga, and $\iga + \mathrm{AccBiv}$ at the Veblen order, at a closed order under two hypotheses and at Buchholz's order (with the companions \_no\_fict, \_no\_kfact, \_cert\_factual, \_cert\_not\_gap) & \isn{pg\_rga\_status}, \isn{pg\_iga\_status},\newline \isn{pg\_giv\_status}, \isn{pg\_givR\_status},\newline \isn{pg\_givbh\_status} & PG\_\allowbreak{}Sets & classical \\
\rga\ and the accessibility rungs are proof-grounded & \isn{pg\_rga\_gsem\_sound};\newline \isn{giv\_gsem\_sound}, \isn{givR\_gsem\_sound},\newline \isn{givbh\_gsem\_sound} & PG\_\allowbreak{}Sets;\newline IGA\_\allowbreak{}Closing & classical \\
the halting family: certified in \rga; undecided at \iga; \iga\ certifies no family reaching it & \isn{pg\_rga\_cert\_ofam},\newline \isn{gi\_halting\_undecided},\newline \isn{pg\_iga\_cert\_not\_halting} & PG\_\allowbreak{}Sets;\newline IGA\_\allowbreak{}RE & classical \\
the $\Delta_0$ formulas; at every calculus: extensionality, the bounded rule and $\in$-induction as rules, pairing, union and powerset as sentences & \isn{d0\_fm}; \isn{g\_hf\_ext}, \isn{g\_hf\_bati},\newline \isn{gs\_found\_hf}, \isn{gs\_zf\_pair},\newline \isn{gs\_zf\_union}, \isn{gs\_zf\_pow} & GZF\_\allowbreak{}HF & def.; classical \\
sentences at every system (Thm.~\ref{thm:pg-hf}) & \isn{gs\_zf\_ext\_bati}, \isn{gs\_d0\_fm\_decided},\newline \isn{gs\_zf\_sep\_d0},\newline \isn{gs\_zf\_coll\_d0\_rule} & GZF\_\allowbreak{}HF & classical; each sentence at \rga\ and \iga\ a derivation in that system \\
the extensionality sentence at \rga\ and at \iga & \isn{hf\_rga\_ext\_sentence},\newline \isn{hf\_iga\_ext\_sentence} & GZF\_\allowbreak{}HF & a derivation in \rga, in \iga \\
the inheritance at \rga\ and at \iga & \isn{hf\_rga\_zf\_ext\_bati}, \isn{hf\_iga\_zf\_ext\_bati},\newline \isn{hf\_rga\_zf\_sep\_d0}, \isn{hf\_iga\_zf\_sep\_d0},\newline \isn{hf\_rga\_zf\_coll\_d0}, \isn{hf\_iga\_zf\_coll\_d0} & GZF\_\allowbreak{}HF & classical \\
with set-level \textsc{ati}: extensionality; foundation and separation for pure formulas as sentences, and collection for pure formulas as a rule; excluded middle for an unbounded pure sentence at \oga & \isn{gs\_zf\_ext}, \isn{hf\_oga\_zf\_ext},\newline \isn{hf\_oga\_zf\_found}, \isn{hf\_oga\_zf\_sep\_pure},\newline \isn{hf\_oga\_zf\_repl\_pure}, \isn{hf\_oga\_em\_unbounded} & GZF\_\allowbreak{}HF & classical; the excluded middle a derivation in \oga \\
with set-level \textsc{ati}: collection for pure formulas as a sentence, at any set term, and at \oga\ (\cref{sec:pg:hf}) & \isn{gs\_zf\_coll\_sent}, \isn{hf\_oga\_zf\_coll\_sent} & GZF\_\allowbreak{}HF & classical \\
the $\in$-induction sentence fails in \rga\ and \iga\ (Thm.~\ref{thm:pg-found}); the generic form, at an undecided universal & \isn{gi\_found\_sentence\_fails},\newline \isn{rga\_found\_sentence\_fails},\newline \isn{pg\_found\_sentence\_fails} & PG\_\allowbreak{}Sets & classical \\
the inductive-predicate locale and its inductive form; the collection & \isn{gcalc\_wtype}, \isn{gcalc\_wtype\_ind};\newline \isn{wtFix} & IGA\_\allowbreak{}WType & def. \\
the inductive-predicate locale (Thm.~\ref{thm:pg-wtype}) & \isn{wt\_intro}, \isn{wt\_inv\_node},\newline \isn{wt\_elim}, \isn{wt\_omv\_eq\_lfp} & IGA\_\allowbreak{}WType & classical; each conclusion except \isn{wt\_omv\_eq\_lfp}'s a derivation in every calculus with the stated rules, so in \iga \\
Kleene's $\mathcal O$ as an instance; its elimination rule, under two names; its limit inversion & \isn{wt\_o\_phi}, \isn{wt\_o\_fix}, \isn{o\_ind}, \isn{wt\_o\_ind},\newline \isn{wt\_o\_pw\_lim\_E} & IGA\_\allowbreak{}WType; IGA & classical \\
the limit code; its membership and the halting universal as rules; its omega reading (Thm.~\ref{thm:pg-wbiv}) & \isn{pwc}; \isn{pw\_mem\_I}, \isn{pw\_mem\_E},\newline \isn{pw\_mem\_I\_num}, \isn{pw\_mem\_E\_num},\newline \isn{pw\_omv\_true\_iff}, \isn{pw\_omv\_false\_iff} & PG\_\allowbreak{}Sets & def.; classical \\
membership in $\mathcal O$ is undecided in \rga\ and \iga, and in every proof-grounded calculus with a halting gap (Thm.~\ref{thm:pg-wbiv}) & \isn{pg\_oMem\_undecided\_gen},\newline \isn{pg\_O\_not\_cert\_gen}, \isn{pg\_oMem\_undecided},\newline \isn{pg\_rga\_oMem\_undecided},\newline \isn{pg\_oMem\_witness\_status} & PG\_\allowbreak{}Sets & classical \\
the class rung; it decides and certifies membership in $\mathcal O$ (Thm.~\ref{thm:pg-wbiv}) & \isn{imb}; \isn{imb\_oMem\_biv}, \isn{imb\_O\_cert} & IGA\_\allowbreak{}Closing; PG\_\allowbreak{}Sets & def.; classical, each decidedness a derivation in the class rung \\
the body of $\mathcal O$ is leaf-decided & \isn{dpos\_oPhi} & IGA & classical \\
the class rung: closed-off sound, consistent, not omega-sound, not proof-grounded & \isn{imb\_closed\_off\_sound}, \isn{mubivD\_consistent},\newline \isn{imb\_stepD\_lem}, \isn{stepD\_lem\_not\_true},\newline \isn{imb\_not\_omega\_sound},\newline \isn{imb\_not\_proof\_grounded} & IGA\_\allowbreak{}Closing & classical; \isn{imb\_stepD\_lem} a derivation in the class rung \\
the decompiler reading; membership; the collection $\mathrm{HC}$ & \isn{hcD}, \isn{hcMem}, \isn{trmHC} & IGA\_\allowbreak{}WType & def. \\
the internal transitive core at every calculus (Thm.~\ref{thm:pg-hc}, clause 1) & \isn{hc\_trans}, \isn{hc\_empty}, \isn{hc\_empty\_sent},\newline \isn{hc\_sing}, \isn{hc\_sing\_E}, \isn{hc\_pair},\newline \isn{hc\_pair\_E} & IGA\_\allowbreak{}WType & classical; each conclusion a derivation in every calculus with \rga's rules, so in \rga\ and \iga \\
with ground induction (Thm.~\ref{thm:pg-hc}, clause 2) & \isn{hc\_ind}, \isn{hc\_iga\_ind}, \isn{hc\_not\_self},\newline \isn{hc\_iga\_not\_self}, \isn{hc\_no\_desc},\newline \isn{hc\_iga\_no\_desc} & IGA\_\allowbreak{}WType & classical; each conclusion a derivation in \iga \\
the statuses and the omega reading of $\mathrm{HC}$ (Thm.~\ref{thm:pg-hc}, clause 3) & \isn{hc\_iga\_status}, \isn{hc\_rga\_status},\newline \isn{hc\_omv\_eq\_lfp} & IGA\_\allowbreak{}WType & classical \\
the finite stage (Thm.~\ref{thm:pg-hc-tr}) & \isn{hcTr}; \isn{hc\_tr\_HC}, \isn{hc\_tr\_mem},\newline \isn{hc\_tr\_mem\_rev} & IGA\_\allowbreak{}WType & def.; classical \\
the data fragment's types and their PERs & \isn{dty}, \isn{dper} & RGA\_\allowbreak{}DFrag & def. \\
the data fragment (Thm.~\ref{thm:pg-dfrag}): $\Pi$ over $N$; symmetry, transitivity, joinability; the one implication; the strict application & \isn{df\_pi\_I}, \isn{df\_pi\_suc}, \isn{df\_pi\_K},\newline \isn{df\_pi\_refl}, \isn{df\_sym}, \isn{df\_trans},\newline \isn{df\_sat}, \isn{df\_piI\_I},\newline \isn{cm\_strict\_frame} & RGA\_\allowbreak{}DFrag & classical; each conclusion a derivation in \rga \\
the fragment's rules, its derivations, their soundness at \rga; canonicity at $N$ & \isn{dfrag}, \isn{dfd}; \isn{dfd\_sound},\newline \isn{dfRGA}; \isn{df\_canon\_N} & RGA\_\allowbreak{}DFrag & def.; classical \\
the boundary (Thm.~\ref{thm:pg-boundary}) & \isn{df\_dom\_app\_iff} & RGA\_\allowbreak{}DFrag & classical \\
the sub-calculus with the recursor, read at codes in \rga\ (\cref{sec:pg:fun}): soundness of the PER reading, products over positive domains only; the compiled code of a closed term of type $N$ has a value, a unique numeral; no closed element of the empty type & \isn{gmk\_soundP}, \isn{gmk\_total\_N},\newline \isn{gmk\_codeval\_N}, \isn{gmk\_consistent} & GML\_\allowbreak{}Codes & classical; each relation instance and the value fact a derivation in \rga; the numeral and the last clause rest on \rga's semantic soundness \\
the same reading with \textsc{ati}, in \oga, products over every domain; the unique numeral value at type $N$ & \isn{gma\_soundT}, \isn{gma\_codeval\_N} & GML\_\allowbreak{}Codes\_\allowbreak{}ATI & classical; each relation instance a derivation in \oga; the numeral rests on the omega-soundness of \oga\ and of \rga \\
the shadow, the shadow quantifier, the formation predicate; the non-halting domain; the level-$0$ propositions & \isn{shA}, \isn{shq}, \isn{shL};\newline \isn{shHalt}; \isn{shProp} & IGA\_\allowbreak{}Univ\_\allowbreak{}Shadow & def. \\
restricted quantification over undecided domains (Thm.~\ref{thm:pg-shadow}): formation and Czajka's rules & \isn{sh\_dec}, \isn{sh\_L}, \isn{shq\_I},\newline \isn{shq\_E}, \isn{shq\_notI}, \isn{shq\_notE} & IGA\_\allowbreak{}Univ\_\allowbreak{}Shadow & classical; each conclusion a derivation at level~$1$ \\
the closed-off reading of the shadow and of the quantifier & \isn{MC\_shA\_iff}, \isn{MC\_shA\_false\_iff},\newline \isn{MC\_shq\_iff} & IGA\_\allowbreak{}Univ\_\allowbreak{}Shadow & classical \\
the non-halting domain at \iga\ and at level~$1$ & \isn{gi\_shHalt\_not\_Dec}, \isn{itb\_shHalt\_L},\newline \isn{MC\_shHalt\_iff} & IGA\_\allowbreak{}Univ\_\allowbreak{}Shadow & classical; \isn{itb\_shHalt\_L} a derivation at level~$1$ \\
$\Xi$HI is \textsc{ati} (Thm.~\ref{thm:pg-xihi}); the full domain; with \textsc{ati} the quantifier is decided & \isn{shq\_XiHI\_iff\_ATI}, \isn{sh\_full},\newline \isn{sh\_full\_dec}, \isn{shq\_B\_ati} & IGA\_\allowbreak{}Univ\_\allowbreak{}Shadow & classical; \isn{shq\_B\_ati} in the locale \isn{gcalc\_trbiv\_ati}, which no concrete calculus is yet shown to instantiate \\
the level-$0$ propositions at level~$1$ & \isn{MC\_shProp\_iff}, \isn{MC\_shProp\_liar} & IGA\_\allowbreak{}Univ\_\allowbreak{}Shadow & classical \\
accessibility under $\mathrm{AccBiv}$ in a proof-grounded calculus; theorems true in $\Mw$; accessibility never false in $\Mw$ & \isn{gs\_acc\_total}, \isn{gs\_omega\_true},\newline \isn{acc\_omv\_never\_false} & IGA\_\allowbreak{}Closing; IGA & classical \\
$\iga + \mathrm{AccBiv}$ at the Veblen order derives well-foundedness below $\Gamma_0$; \iga\ does not & \isn{giv\_WF\_gamma0}, \isn{gi\_not\_WF\_gamma0} & OIGA; IGA & a derivation in $\iga + \mathrm{AccBiv}$; classical \\
\midrule
\multicolumn{4}{@{}l}{\emph{The family and the outlook} (\cref{sec:bg,sec:concl})}\\
no certificate-grounded semantics: the gap, \textsc{ati} unsound; the instance at \oga & \isn{cert\_sem\_gap}, \isn{ati\_cert\_unsound\_abs},\newline \isn{oga.gO.ati\_cert\_unsound} & IGA\_\allowbreak{}PGSem & classical \\
\rga\ and \iga\ with adoption derive consistency sentences & \isn{adr\_ConRGA}, \isn{adi\_ConIGA}, \isn{adi\_ConRGA} & RGA\_\allowbreak{}Adopt, IGA\_\allowbreak{}Adopt & a derivation in the extended system \\
\aga\ is $\omega$-sound and consistent & \isn{aga\_omega\_sound}, \isn{aga\_consistent} & AGA & classical \\
\iga\ derives the consistency of Peano arithmetic & \isn{gi\_ConPA} & IGA\_\allowbreak{}ConPA\_\allowbreak{}Main & a derivation in \iga \\
\oiga\ derives \rga's consistency & \isn{oiga\_ConRGA} & OIGA\_\allowbreak{}Fold & a derivation in \oiga \\
the consistency tower of the Kripke universes & \isn{cf\_separation}, \isn{cf\_tower\_strict} & IGA\_\allowbreak{}Univ\_\allowbreak{}CFCon & classical \\
the internal-reasoning paper's no-go theorem & \isn{xder\_not\_motive} & ConOGA & classical \\
\end{longtable}}

\clearpage
\sloppy
\section*{Appendices B to G: The Headline Proofs in Detail}

The six appendices below give, for each headline theorem, the
statement as it stands in the Isabelle sources with every hypothesis,
the definitions it rests on, and the proof as numbered steps that
follow the mechanized proof.  Each induction's motive is written out,
the hardest case is worked, and the routine cases are listed by name
with what closes them.  A reader re-mechanizing a proof in another
assistant should find in its steps the lemmas they would need.  The
appendices are written for a competent Master's or early PhD student
without logic expertise.  Isabelle names appear throughout, in
\textsf{sans serif}, so that each step can be found in the sources.
Where a proof rests on machinery that a companion paper's appendix
already transcribes, the appendix here transcribes only the part
specific to this paper and cites the rest.
Appendix~\ref{sec:app-grounded} treats the grounded, halting and
hereditary sets (\cref{sec:gsets,sec:halting,sec:hered}), and
Appendix~\ref{sec:app-certified} the certified sets at \oga, graded
equality and the table (\cref{sec:fset,sec:graded,sec:table}).  The
universes and the core, the ZF interpretation, the Kripke universes
and the sets and types without \textsc{ati} follow, in the order of
the main text.  The results table, Appendix~\ref{sec:index}, indexes
every theorem.

\paragraph{Common vocabulary: codes and syntax.}
Every syntactic object has a numeric \emph{code}.  For an element $a$
of a codable type, $\{a\}$ in the sources (written here
$\godelnum{a}$) is its code, and \isn{decode} inverts it.  The
\emph{numeral} $\tofn n$ is the term $\mathbf 0$ with $n$ successors.
$\langle x, y\rangle$ is the Cantor pairing of two numbers, with
projections \isn{cpx} and \isn{cpy}, also written $\pi_1$ and
$\pi_2$.  Variables are de~Bruijn indices:
$\mathbf v_0$ is the \emph{membership slot}, the variable a candidate
member's numeral replaces, and $\mathbf v_1$ is the next one.
$\subs{s}{k}{t}$ substitutes $s$ for $\mathbf v_k$ in $t$.  A term or
formula is \emph{well-formed} (\isn{wft}, \isn{wff}) when it is built
correctly from the constructors, and \emph{closed} when no variable
occurs free.  In \rga\ and above, $t \cdot u$ is application,
$\lambda$ binds $\mathbf v_0$, and $\mathbf A \cdot u$ is the
\emph{gated universal} of a family $u$, with \emph{instances}
$u \cdot \tofn n$.  A formula that is $\mathbf A \cdot u$ is
\emph{universal-headed}.  Conjunction is $\neg(\neg a \lor \neg b)$,
and the existential $\exists.\,\psi$ is $\neg(\mathbf A \cdot
\lambda.\,\neg\psi)$, as everywhere in the series.  ${\uparrow} t$ is
$t$ with its free variables shifted past one new binder.

\paragraph{Judgments and tiers.}
$\Gamma \vdash c$ is a derivation from the finite context $\Gamma$, in
the system or abstract interface named.  $\snull \vdash c$ has no
hypotheses, and $h \triangleright \Gamma$ adds the hypothesis $h$.
$t\,\jnat$ says that $t$ denotes a number, and $\varphi\,\jbool$ that
$\varphi$ is \emph{decided}: by definition $\varphi\,\jbool$ is
$\varphi \lor \neg\varphi$.  A \emph{schematic} judgment is one made
under the hypothesis $\mathbf v_0\,\jnat$, one derivation for the slot
as such: $\mathbf v_0\,\jnat \triangleright \snull \vdash t\,\jnat$
for termination, $\mathbf v_0\,\jnat \triangleright \snull \vdash
\varphi\,\jbool$ for a \emph{certificate}.  The interfaces
(\cref{sec:bg:tiers}) are Isabelle locales.  A theorem \emph{at} a
locale is proved from the locale's assumptions and holds at every
system that instantiates it.  The instantiations are listed in
\cref{sec:bg:tiers}.  The rules of an interface
appear in the proofs under their Isabelle names (\isn{ir\_eq\_trans},
\isn{ir\_nat\_ifz\_eqI1}, and so on); each is one inference rule of the
systems, and the name says which.

\paragraph{Computation.}
A primitive recursive function arrives as an \emph{index}, a finite
tree (\isn{pridx}) built from initial functions by substitution and
primitive recursion.  $\den i$ (\isn{pr2fi}) is the binary function
that $i$ denotes, and \isn{n2pr} says of a binary HOL function that it
is primitive recursive.  A partial computation is a total \emph{step
function} $\mathit{sf}$; it \emph{halts} at $x$
(\isn{sfdomp}) when $\mathit{sf}\,x\,y \neq 0$ for some $y$.
\isn{sfApp} is a universal step function, and $K$ (\isn{diagK}) is the
diagonal halting set $\{x \mid \mathit{sfApp}$ halts at $\langle x,
x\rangle\}$.  \isn{recs}, \isn{rens} and \isn{renp} say that a set is
recursive, that a set is recursively enumerable (\re), and that a
predicate is recursively enumerable.  In \rga\ and above, $\mathsf{cmp}\,f$ is the
compiled term of the index $f$, with value equations for its closed
applications (\isn{cmp\_correct}).  The representer $\mathsf{rrep}\,f$
of the search of $f$ is a family whose instance at $n$ says ``some
stage of the search at $n$ hits'', that is, $\den f\,n\,i \neq 0$ for
some $i$; written out, $\mathsf{rrep}\,f \cdot Y$ is
$\neg\forall s.\ \mathsf{cmp}\,f \cdot Y \cdot s = 0$.  Its matrix
$\mathsf{rmat}\,f\,n$ is the family of equations ``stage $i$
misses''.  The RGA paper~\cite{rga-paper} transcribes both.

\paragraph{Models.}
\emph{Grounded evaluation} (\isn{rga.osr}) is \rga's operational
semantics: a closed formula evaluates to a truth value by a finite
computation, a gated universal through a certificate.  The
\emph{omega model} $\Mw$ (\isn{rga.omv}) gives a closed term at most
one value (\isn{omv\_unique}), and a gated universal is true there
when every numeral instance is true and false when some instance is
false.  $\mathrm{val}_\omega(t) = b$ says that $t$ has the Boolean
value $b$ in $\Mw$; a term may have no value.  A sentence is
\emph{$\omega$-true} when it is true in $\Mw$.  \oga\ is sound for
$\Mw$ (\isn{oga.omega\_sound}): a derivation from $\omega$-true
hypotheses ends in an $\omega$-true formula~\cite{oga-paper}.  \oga\
is consistent: it does not derive $\mathbf 0 = \tofn 1$
(\isn{OGA\_Sound.oga.consistent}).  A grounded true formula is derivable in \oga\
(\isn{c2\_true\_oga}).

\paragraph{Certified sets, grades and values.}
A code $n$ names the membership formula $\varphi_n$
(\isn{decode}~$n$), and the \emph{membership instance} of $m$ in $n$
is $\subs{\tofn m}{0}{\varphi_n}$ (\isn{fmfml}).  The code $n$ is
\emph{single-slot} (\isn{fslot}) when $\varphi_n$ has no free variable
but the slot $\mathbf v_0$.  The membership of
$m$ is \emph{affirmed} (\isn{fmem}~$m$~$n$) when \oga\ derives the
instance, \emph{denied} (\isn{fnonmem}) when \oga\ derives its
negation, and \emph{fictional} (\isn{ffictmem}) when it has a value
and is neither.  The code is \emph{certified} (\isn{fcert}) when
$\varphi_n$ has a schematic certificate in \oga, and it satisfies the
\emph{set discipline} (\isn{fsetc}) when every membership instance has
a value.  Values are given by the evaluation \isn{feval} of the \oga\
paper~\cite{oga-paper}.  It has five clauses: a grounded true formula
has the value top, a grounded false one bottom, a universal-headed
formula that \oga\ decides has its own \emph{atom} as value
(\isn{fatom}), and negation and disjunction act on values.  A
\emph{valuation} assigns truth values to atoms, and the admissible
valuations (\isn{admiss}) are those coherent with \oga's derivations.  A
value is \emph{super-true} (\isn{suptrue}) when every admissible
valuation makes it true.  A universal-headed sentence is a
\emph{fiction} (\isn{fict}) when \oga\ decides it and neither derives
nor refutes it.  The
\emph{pedigree} of a value is the set of its atoms that are fictions;
the paper's word ``fact'' is reserved for the provenance of
\cref{sec:bg:frame}.

\paragraph{The two searches.}
The locale \isn{oga\_pf\_search} fixes a primitive recursive search
step whose search at a code $c$ hits at some stage exactly when \oga\
derives the sentence coded by $c$ (\isn{sfPfO\_iff}).  It also fixes
an index of that step at formula codes (\isn{sfPfI\_pr2fi}).  \oga\
instantiates the locale twice: the original search \isn{pf}, through
\oga's derivations, and the checker search \isn{pfT}, keyed to \oga's
proof checker.  At \isn{pf} the index is selected by a choice operator
(\isn{priof}); at \isn{pfT} it is an explicit tree
(\isn{rga.sfPfTIdxS}).  Every theorem of the locale holds at both, so
a name such as \isn{pf.funion\_spec} is the locale's theorem at the
original search.  The constructions, their specification theorems and
the core's laws (the construction, $\Sigma_1$-completeness,
transitivity, $\in$-induction, the trilemma) are proved once in the
locale and hold at both searches; their names are given at \isn{pf},
and the core at \isn{pfT} is \isn{fcoreT} (the main text's \isn{fcore}
is \isn{sfcore} at \isn{pf}, \isn{fcore\_eq}).  The powerset's
completeness (\isn{fpow\_ext\_complete}), the universes and the core's
fictions are stated at the original search, and the unconditional
fiction of the core's $\bigcup\{\emptyset\}$ at the checker search.

\paragraph{Statuses and viewpoints.}
The two-axis statuses of a sentence at a system --- the grade
(affirmed, denied, open; open splits into fiction and undecided) and
the provenance (omega fact, Kripke fact) --- are those of
\cref{sec:bg:frame}, with the Kripke-specific ones in
\cref{sec:kripke:status}, and a fiction's provenance is its value in
$\Mw$, $\omega$-true or $\omega$-false.  A system is \emph{proof-grounded} when it
is sound for a certificate semantics whose certificates are its own
derivations, \emph{omega-grounded} when it is sound for $\Mw$, and
\emph{Kripke-grounded} when it is warranted by a Kripke universe, as
defined in \cref{sec:bg:frame}.
Every theorem header names its viewpoint as in \cref{sec:intro}:
\emph{classical} for a HOL theorem about a system, its derivability or
a model; \emph{a derivation in} a named system for what that system
derives.  A \emph{remark} is an argument from the mechanized facts
that is not itself mechanized (``argued''), and a \emph{prediction} is
a claim without an argument, with the author's confidence where
recorded.

\section{The Grounded, Halting and Hereditary Sets}
\label{sec:app-grounded}

This appendix gives the proofs behind \cref{sec:gsets,sec:halting,sec:hered}.
The master reduction of the halting set, the $\Sigma_1$-soundness of
its grammar, the normal forms and the escape theorem are transcribed
step by step.  The closure algebra, the census, Cantor's diagonal on
certified enumerations, the coincidence of
the computed and decided readings, and the hereditary results are
compressed: their steps are named and one case of each is worked.
One fact is cited rather than transcribed: that the diagonal halting
set $K$ is not co-\re, transcribed in the RGA
paper~\cite[``The Diagonal, and the Gap Lemma'']{rga-paper}.
Every theorem here is classical, a HOL theorem about every system
instantiated at the locale named.  The techniques exhibited here and
invoked by name later are the branching engine
(Appendix~\ref{sec:app-g-closure}), reading membership back by numeral
faithfulness (Appendix~\ref{sec:app-g-coincide}), recursion as iteration
(Appendix~\ref{sec:app-g-grammar}), and the self-instantiation of an inductive
premise (Appendix~\ref{sec:app-g-found}).

\subsection{The closure algebra}
\label{sec:app-g-closure}

The closure algebra comes first because its branching engine is used
by every later proof of this appendix.  A term $t$ \emph{represents} a
function $f$ on a domain $D$ (\isn{gtf\_rep}) when
\[
  \mathbf v_0\,\jnat \triangleright \snull \vdash t\,\jnat
  \quad\text{and}\quad
  \snull \vdash \subs{\tofn x}{0}{t} = \tofn{(f\,x)}
  \text{ for every } x \in D .
\]
A set $S$ of a codable type is \emph{grounded} (\isn{gset}) when some
term represents, on all codes, the function sending a code $x$ to the
code of the boolean ``$\isn{decode}\;x \in S$'' (the code of true is
$1$, of false $0$).  A function $f$ is a \emph{grounded total
function} (\isn{gtf}) when some term represents, on all codes, the
function sending $x$ to the code of $f\,(\isn{decode}\;x)$.  Dropping
the termination judgment gives the pointwise variant \isn{gset\_pw},
so \isn{gset\_imp\_pw} holds by definition.

\begin{thm}[\isn{gset\_empty}, \isn{gset\_singleton},
  \isn{gset\_upair}, \isn{gset\_union}, \isn{gset\_inter},
  \isn{gset\_compl}, \isn{gset\_vimage}; classical]
\label{thm:app-gset-closure}
At \isn{ga\_comp\_rules}, for sets $S, T$ of an arbitrary codable type
and elements $a, b$: $\emptyset$, $\{a\}$ and $\{a, b\}$ are grounded;
if $S$ and $T$ are grounded, so are $S \cup T$, $S \cap T$ and $-S$;
and if $f$ is a grounded total function and $S$ is grounded, then
$f^{-1}(S)$ is grounded.
\end{thm}

\noindent
This is \cref{thm:gset-closure}, clause by clause.

\paragraph{Proof.}
\begin{enumerate}
\item \emph{The branching engine} (\isn{gtf\_rep\_ifz}).  If $c$, $a$
  and $b$ represent $f$, $g$ and $h$ on $D$, then
  $c \mathbin{\kifz} a : b$ represents
  $x \mapsto (\text{if } f\,x = 0 \text{ then } g\,x \text{ else }
  h\,x)$ on $D$.  Termination: the rule \isn{ir\_nat\_ifzTI} combines
  the three schematic judgments.  Values: fix $x \in D$ and write
  $[x]t$ for $\subs{\tofn x}{0}{t}$; substitution distributes over the
  branching combinator.  If $f\,x = 0$, then from
  $\snull \vdash [x]c = \tofn 0$ and $\snull \vdash [x]a\,\jnat$ the
  rule \isn{ir\_nat\_ifz\_eqI1} gives
  $\snull \vdash ([x]c \mathbin{\kifz} [x]a : [x]b) = [x]a$, and
  \isn{ir\_eq\_trans} chains it with $[x]a = \tofn{(g\,x)}$.  The case
  $f\,x = k + 1$ is the one worth working.  First
  $\snull \vdash \tofn{(k+1)} \neq \tofn 0$ (\isn{ir\_suc\_ne0}).  This
  is transported along $\snull \vdash [x]c = \tofn{(k+1)}$ to
  $\snull \vdash [x]c \neq \tofn 0$ (\isn{ir\_ne\_eq\_ne1}).  Then
  \isn{ir\_nat\_ifz\_eqI2} selects the branch $[x]b$, and
  \isn{ir\_eq\_trans} with $[x]b = \tofn{(h\,x)}$ closes.  The
  well-formedness side conditions come from \isn{ir\_eq\_any\_nat1} and
  \isn{entails\_wff}.
\item \emph{Boolean operations} (\isn{gset\_compl}, \isn{gset\_inter},
  \isn{gset\_union}).  Each is one application of the engine with
  constant branches (a numeral represents a constant,
  \isn{gtf\_rep\_const}), followed by \isn{gtf\_rep\_cong} and the
  coding of booleans.  If $t$ and $u$ decide $S$ and $T$:
  complement is $t \mathbin{\kifz} \tofn 1 : \tofn 0$, intersection is
  $t \mathbin{\kifz} \tofn 0 : u$, and union is
  $t \mathbin{\kifz} u : \tofn 1$.  No hypothesis restricts the
  complement, so it is taken relative to the whole domain.
\item \emph{Singletons} (\isn{trmEqk\_val}, \isn{gtf\_rep\_eqk}).  The
  equality tests are defined by recursion on $k$: $\mathit{eq}_0$ is
  $\mathbf v_0 \mathbin{\kifz} \tofn 1 : \tofn 0$, and
  $\mathit{eq}_{k+1}$ is $\mathbf v_0 \mathbin{\kifz} \tofn 0 :
  \subs{\pred\,\mathbf v_0}{0}{\mathit{eq}_k}$, with $\pred$ the
  predecessor that sends $0$ to $0$ (\isn{trmEqk}).  Termination
  (\isn{trmEqk\_TI}) is an induction on $k$, using \isn{ir\_predTI} and
  cut.  The values are an induction on $k$ with motive: for every $x$,
  $\snull \vdash \subs{\tofn x}{0}{\mathit{eq}_k} =
  \tofn{(\text{if } x = k \text{ then } 1 \text{ else } 0)}$.  Each
  step splits $x = 0$ from $x = y + 1$ and uses the two predecessor
  equations (\isn{ir\_pred\_zero\_eq}, \isn{ir\_pred\_suc\_eq}) with
  equality substitution (\isn{ir\_eq\_subs}).  Then \isn{gset\_empty}
  is the constant $\tofn 0$, \isn{gset\_singleton} is the test at the
  code of $a$, and \isn{gset\_upair} is the union of two singletons.
\item \emph{Preimage} (\isn{gtf\_rep\_comp}, \isn{gset\_vimage}).  If
  $t$ represents $f$ on $D$ and $u$ represents $g$ on $f(D)$, then
  $\subs{t}{0}{u}$ represents $g \circ f$ on $D$.  Termination:
  substitute $t$ for $\mathbf v_0$ in $u$'s schematic judgment
  (\isn{entails\_wfcsub1}), weaken, and cut against $t$'s judgment.
  Values: substitute the provable equation
  $\snull \vdash [x]t = \tofn{(f\,x)}$ into $u$ (\isn{ir\_eq\_subsym}),
  and compose the two substitutions at the closed numeral.
  \isn{gset\_iff\_gtf\_char} says that a set is grounded exactly when
  its indicator is a grounded total function, so \isn{gset\_vimage}
  composes the indicator of $S$ with $f$.
\end{enumerate}
The two techniques are the \emph{branching engine} of step~1 and
\emph{composition by substitution into a schematic judgment, then cut}
of step~4.

\subsection{Grounded is stronger than recursive}
\label{sec:app-g-census}

\begin{thm}[\isn{gset\_proper\_subclass},
  \isn{census\_recs\_not\_gset}; classical]
\label{thm:app-gset-proper}
In the locale \isn{bga\_univ} (\bga\ with its universal standard
library), there is a set $S$ of numbers with $\isn{recs}\;S$ and not
$\isn{gcr.gset}\;S$.  The witness is the census diagonal:
$\isn{recs}\;\mathit{censusDiag}$ and not
$\isn{gcr.gset}\;\mathit{censusDiag}$.
\end{thm}

\noindent
This is \cref{thm:gset-proper}.  Here \isn{gcr} is \bga's instantiation
at \isn{ga\_comp\_rules}, so \isn{gcr.gset} is the grounded-set
predicate of Appendix~\ref{sec:app-g-closure} at \bga.  The theory sits in the
session \isn{RGA} but mentions nothing of \rga.

\paragraph{Proof.}
\begin{enumerate}
\item \emph{Certificates} (\isn{certPair}, \isn{certPair\_pair\_iff}).
  Derivability in \bga\ is an existential over \emph{proof objects},
  finite data with codes (\isn{entails\_provesE},
  \isn{entails\_provesI}).  An address $z$ is a \emph{certificate} when
  $z = \langle \godelnum{t}, \godelnum{P}\rangle$ and the proof object
  $P$ proves $\mathbf v_0\,\jnat \triangleright \snull \vdash
  t\,\jnat$.  The test is primitive recursive (\isn{n2pr\_certPair}),
  an instance of the direct proof checker \isn{sfPf1}.
\item \emph{The census} (\isn{censusTrm}, \isn{censusVal}).  The census
  term at $z$ is the decoded term of $z$'s left half when $z$ is a
  certificate, and the numeral $\tofn 0$ otherwise.  It always carries
  the schematic termination judgment (\isn{censusTrm\_cert}).  Such a
  term has exactly one provable value at each numeral
  (\isn{entails\_nat\_ex1\_num}: instantiate the judgment at the
  numeral, and use numeral faithfulness for uniqueness).  So
  $\mathit{censusVal}\;z\;x$, the $r$ with
  $\snull \vdash \subs{\tofn x}{0}{\mathit{censusTrm}\;z} = \tofn r$,
  is defined by description without choice (\isn{censusVal\_eq},
  \isn{censusVal\_unique}).  Row $z$ is
  $\{x \mid \mathit{censusVal}\;z\;x \neq 0\}$ and the diagonal is
  $\mathit{censusDiag} = \{i \mid \mathit{censusVal}\;i\;i = 0\}$.
  Every row is grounded (\isn{census\_rows\_gset}): the term
  $\mathit{censusTrm}\;z \mathbin{\kifz} \tofn 0 : \tofn 1$ represents
  its indicator, by the branching engine.
\item \emph{Exhaustiveness} (\isn{census\_exhaustive}), the one
  conceptual step.  Let $S$ be grounded, with representing term $t$.
  Obtain one proof object $P$ of $t$'s schematic judgment
  (\isn{entails\_provesE}); any will do, so no choice selects it.  The
  address $z = \langle \godelnum t, \godelnum P\rangle$ is a
  certificate, so the census term at $z$ is $t$
  (\isn{censusTrm\_hit}).  By uniqueness of values,
  $\mathit{censusVal}\;z\;x$ is the indicator of $S$ at $x$ for every
  $x$, and row $z$ is $S$.
\item \emph{The diagonal is not grounded} (\isn{census\_not\_gset}).
  If it were, step~3 would give $j$ with row $j$ equal to
  $\mathit{censusDiag}$.  But $j$ is in row $j$ exactly when
  $\mathit{censusVal}\;j\;j \neq 0$, and $j \in \mathit{censusDiag}$
  exactly when $\mathit{censusVal}\;j\;j = 0$.  No fixed point and no
  consistency hypothesis is used.
\item \emph{The diagonal is recursive} (\isn{census\_recs}).  Its
  positive face: $i \in \mathit{censusDiag}$ exactly when some proof
  object proves $\snull \vdash
  \subs{\tofn i}{0}{\mathit{censusTrm}\;i} = \tofn 0$.  The step
  function \isn{censusDiagSf} runs \isn{sfPf1} on candidates
  (\isn{rens\_censusDiag}; the converse direction uses
  \isn{entails\_provesI} and \isn{censusVal\_unique}).  Its negative
  face searches pairs of a value $k \neq 0$ and a proof of that value
  (\isn{censusCoDiagSf}, \isn{rens\_co\_censusDiag}).  Both faces are
  \re, so the set is recursive (\isn{recs\_iff\_rens}).  The primitive
  recursiveness of the code builders (\isn{n2pr\_decode\_cpx},
  \isn{n2pr\_censusTrm\_code} and the like) is routine composition.
\end{enumerate}
The technique, a diagonal whose offending index comes from the
\emph{exhaustiveness} of an enumeration of (term, proof) pairs rather
than from a fixed point, appears nowhere else in these appendices.

\subsection{Cantor on certified enumerations}
\label{sec:app-g-cantor}

A term $t$ \emph{represents} a binary function $f$ (\isn{gtf\_rep2})
when $\mathbf v_0\,\jnat \triangleright \mathbf v_1\,\jnat
\triangleright \snull \vdash t\,\jnat$ and
$\snull \vdash \subs{\tofn x}{0}{\subs{\tofn y}{1}{t}} =
\tofn{(f\,x\,y)}$ for all $x$, $y$.

\begin{thm}[\isn{no\_certified\_enumeration\_onto}; classical]
\label{thm:app-cantor}
At \isn{ga\_comp}: if $t$ represents $f$, then there is a grounded set
$S$ such that, for every $y$, the row $\{x \mid f\,x\,y \neq 0\}$ is
grounded and differs from $S$.
\end{thm}

\noindent
This is \cref{thm:cantor}.  It is generic (theory \isn{Cantor\_Gset}
in the session \isn{RGA}), a theorem of the decided world.

\paragraph{Proof.}  The diagonal term is $\mathit{gdiagT}\;t =
\subs{\mathbf v_0}{1}{t} \mathbin{\kifz} \tofn 1 : \tofn 0$.  Its
termination is the one idea, a \emph{context collapse}
(\isn{entails\_diag\_sub}): substituting $\mathbf v_0$ for $\mathbf v_1$
in the judgment under $\mathbf v_0\,\jnat, \mathbf v_1\,\jnat$ turns
both hypotheses into $\mathbf v_0\,\jnat$, and contexts are finite
sets, so the context collapses to the single hypothesis.  The value
equations at $\tofn x$ follow from those at $(\tofn x, \tofn x)$ by the
two-index substitution law (\isn{sub1\_diag\_gen}).  The flip is the
branching engine of Appendix~\ref{sec:app-g-closure} (\isn{gtf\_rep2\_flip},
\isn{gtf\_rep2\_diag}).  Positivity sets of represented functions are
grounded (\isn{gset\_of\_gtf\_rep\_pos}), so the diagonal set and the
rows are grounded (\isn{gset\_diag}, \isn{gset\_row},
\isn{gtf\_rep2\_row}).  The diagonal differs from row $y$ at $y$, by
cases on $f\,y\,y = 0$ (\isn{gset\_diag\_missed}).

\subsection{Both faces, and the coincidence}
\label{sec:app-g-coincide}

A set $S$ is \emph{semi-grounded} (\isn{sgset}) when some well-formed
formula $t$ has $a \in S$ exactly when
$\snull \vdash \subs{\tofn{\godelnum a}}{0}{t}$.  It is \emph{decided}
(\isn{dgset}) when some such $t$ moreover carries a schematic
certificate, $\mathbf v_0\,\jnat \triangleright \snull \vdash
t\,\jbool$.  Numeral faithfulness (\isn{num\_faithful}) says that
$\snull \vdash \tofn m = \tofn n$ implies $m = n$, and the disjunction
property (\isn{disj\_prop}) that $\snull \vdash a \lor b$ implies
$\snull \vdash a$ or $\snull \vdash b$.

\begin{lem}[\isn{gset\_imp\_sgset}, \isn{gset\_imp\_co\_sgset};
  classical]
\label{lem:app-gset-sgset}
At \isn{ga\_comp\_rules\_faithful}: if $S$ is grounded, then $S$ and
$-S$ are semi-grounded.
\end{lem}

\paragraph{Proof.}  Let $t$ represent the indicator of $S$.  The
witness for $S$ is the formula $t = \tofn 1$.  A member's value
equation is the instance itself.  Conversely, if
$\snull \vdash [a]t = \tofn 1$ and $a \notin S$, the value equation
gives $\snull \vdash [a]t = \tofn 0$; symmetry and transitivity give
$\snull \vdash \tofn 1 = \tofn 0$, and numeral faithfulness gives
$1 = 0$.  The complement uses $t = \tofn 0$ the same way.  This is the
technique of \emph{reading membership back from provability by
numeral faithfulness}, used again below.

\begin{thm}[\isn{gset\_iff\_dgset}, \isn{dgset\_compl}; classical]
\label{thm:app-gset-iff-dgset}
At \isn{ga\_prop\_honest} (\isn{ga\_prop} with numeral faithfulness
and the disjunction property), for every set $S$ of a codable type,
$\isn{gset}\;S$ holds if and only if $\isn{dgset}\;S$.  If $S$ is
decided, so is $-S$.
\end{thm}

\noindent
This is \cref{thm:gset-iff-dgset}.  \pga, \rga\ and \iga\ instantiate
the locale (\isn{gph}; \isn{PGA\_Con}, and \isn{GA\_Tiers}:
\isn{rga\_gset\_iff\_dgset}, \isn{gi\_gset\_iff\_dgset}).

\paragraph{Proof.}
\begin{enumerate}
\item \emph{Forward} (\isn{gset\_imp\_dgset}).  The witness is
  $t = \tofn 1$.  Its certificate is \isn{ir\_eqTI}: an equation
  between numbers is decided.  Membership is read back as in
  \cref{lem:app-gset-sgset}.
\item \emph{A closed certificate splits} (\isn{bool\_decides}).  If
  $\snull \vdash a\,\jbool$ then $\snull \vdash a$ or
  $\snull \vdash \neg a$.  The internal excluded middle
  \isn{ir\_bool\_or\_neg} gives $\snull \vdash a \lor \neg a$, and the
  disjunction property splits it.
\item \emph{Converse} (\isn{dgset\_imp\_gset}), the step worth
  transcribing.  Let $\varphi$ be certified, with $a \in S$ exactly
  when $\snull \vdash [a]\varphi$.  Put
  $\chi = \varphi \mathbin{\kifz} \tofn 0 : \tofn 1$, the formula used
  as the test of a branch.  The value bridges \isn{ga\_true\_eq} and
  \isn{ga\_false\_eq} pin a true formula to the value $1$ and a refuted
  one to $0$.
  \begin{enumerate}
  \item The uniform termination judgment of $\chi$ needs no
    disjunction property.  The rule \isn{ir\_boolE} splits the
    schematic certificate into two cases made under hypotheses.  If
    $\varphi$ holds, \isn{ir\_trueE} and \isn{ir\_true\_eqI} give
    $\varphi = \tofn 1$, \isn{ir\_eq\_any\_nat1} gives
    $\varphi\,\jnat$, and \isn{ir\_nat\_ifzTI} gives $\chi\,\jnat$.  If
    $\varphi$ fails, \isn{ir\_negI2} gives $\neg\varphi$,
    \isn{ir\_false\_eqI} gives $\varphi = \tofn 0$, and the same two
    rules give $\chi\,\jnat$.  So
    $\mathbf v_0\,\jnat \triangleright \snull \vdash \chi\,\jnat$ holds
    already at \isn{ga\_prop}.
  \item The value equations, one numeral at a time, consume the
    disjunction property and numeral faithfulness.  At $x$,
    instantiate the certificate at the numeral
    (\isn{entails\_inst\_num}).  If $\snull \vdash [x]\varphi$, then
    the element is in $S$, $\snull \vdash [x]\varphi \neq \tofn 0$
    (\isn{ir\_true\_ne0}), and \isn{ir\_nat\_ifz\_eqI2} gives the value
    $\tofn 1$.  Otherwise step~2 gives $\snull \vdash \neg[x]\varphi$,
    the element is not in $S$, \isn{ir\_false\_eqI} gives
    $[x]\varphi = \tofn 0$, and \isn{ir\_nat\_ifz\_eqI1} gives the
    value $\tofn 0$.
  \end{enumerate}
\item \emph{Complement} (\isn{dgset\_compl}).  The witness is
  $\neg\varphi$, certified by \isn{ir\_neg\_boolTI}.  A non-member's
  instance of $\varphi$ is not derivable, so step~2 derives the
  negation.  Conversely, $\snull \vdash [a]\varphi$ and
  $\snull \vdash \neg[a]\varphi$ give $\snull \vdash \tofn 1 = \tofn
  0$ through \isn{ir\_true\_eqI} and \isn{ir\_false\_eqI}
  (\isn{not\_true\_and\_neg}), which numeral faithfulness excludes.
\end{enumerate}
The technique is \emph{uniform termination from a uniform certificate
by case analysis under hypotheses}, with honesty used only pointwise.
\oga\ declines the disjunction property (Appendix~\ref{sec:app-certified}), so
an argument of this shape at \oga\ would break at step~3(b), not at
step~3(a).  \oga\ instantiates \isn{ga\_prop} but not
\isn{ga\_prop\_honest}, and \isn{oga\_gp\_dgset\_not\_gset} shows that
the conclusion fails there.

\subsection{The grammar of the halting calculus}
\label{sec:app-g-grammar}

Everything from here to Appendix~\ref{sec:app-g-escape} is HOL recursion
theory with no logic and no locale (theory \isn{GA\_Set\_Halt}), except
the two bridges to grounded sets.  An index is a tree with three
constructors: an initial function (one of $(x, y) \mapsto 0$,
$x + 1$, $x$, $y$), a substitution $\mathit{Sub}(g, h_1, h_2)$, and a
recursion $\mathit{Rec}(g, h, h')$.  Its denotation \isn{pr2fi}
satisfies
\[
  \den{\mathit{Sub}(g, h_1, h_2)}\,u\,v = \den g\,(\den{h_1}\,u\,v)\,(\den{h_2}\,u\,v),
\]
\[
  \den{\mathit{Rec}(g, h, h')}\,u\,0 = \den g\,u\,0, \qquad
  \den{\mathit{Rec}(g, h, h')}\,u\,(y{+}1) =
  \den h\,(\den{h'}\,u\,y)\,(\den{\mathit{Rec}(g, h, h')}\,u\,y).
\]
The \emph{orbit} of a map $f$ from a seed $a$ is
$\mathrm{orbit}\;f\;a = \{f^{y}(a) \mid y \in \mathbb N\}$
(\isn{orbit}).

\paragraph{Labels.}  A label (\isn{hlab}) denotes a binary function of
a \emph{parameter} $p$ and a \emph{point} $t$ (\isn{hldenote}):
\[
  \begin{array}{lll}
  \mathsf{Pt} \mapsto t, & \mathsf{Par} \mapsto p, & \mathsf K\,n \mapsto n,\\
  \mathsf S\,\ell \mapsto \den\ell + 1, &
  \mathsf P\,\ell_1\,\ell_2 \mapsto \langle \den{\ell_1}, \den{\ell_2}\rangle, &
  \mathsf L\,\ell \mapsto \isn{cpx}\,\den\ell, \quad
  \mathsf R\,\ell \mapsto \isn{cpy}\,\den\ell,\\
  \mathsf{Mon}\,\ell_1\,\ell_2 \mapsto \den{\ell_1} \mathbin{\dot-} \den{\ell_2}, &
  \mathsf{Mul}\,\ell_1\,\ell_2 \mapsto \den{\ell_1} \cdot \den{\ell_2}, &
  \mathsf F\,j\,\ell_1\,\ell_2 \mapsto \den j\,\den{\ell_1}\,\den{\ell_2},
  \end{array}
\]
where each $\den\ell$ is read at the same $p$ and $t$, and $\dot-$ is
subtraction cut off at $0$.  Write $\den\ell_p$ for the unary map
$t \mapsto \den\ell\,p\,t$.  The label $\mathsf F\,j\,\ell_1\,\ell_2$
calls the function of the index $j$ as a black box.

\paragraph{Expressions.}  An expression (\isn{hsexp}) denotes, at a
parameter $p$, a set of numbers (\isn{hsdenote}):
\[
  \begin{array}{ll}
  \den{\mathsf{Pos}\,\ell}_p = \{t \mid \den\ell\,p\,t \neq 0\}, &
  \den{\mathsf{Vimage}\,\ell\,e}_p = \{t \mid \den\ell\,p\,t \in \den e_p\},\\
  \den{\mathsf{OrbitMeets}\,\mathit{st}\,\mathit{sd}\,e}_p =
    \mathrm{orbit}\,\den{\mathit{st}}_p\,(\den{\mathit{sd}}\,p\,0) \cap \den e_p, &
  \den{\mathsf{Collect}\,e}_p = \{q \mid \den e_q \neq \emptyset\}.
  \end{array}
\]
The collecting former \emph{rebinds} the parameter: the ambient $p$
is ignored, and the collected $q$ is the parameter of $e$.

\paragraph{The label discipline.}  $j$ is a \emph{proper subterm} of
$i$ (\isn{prsubt}) by structural recursion on $i$.  A label is
\emph{well formed at} $i$ (\isn{hlwf}) when every $\mathsf F\,j$
inside it has $j$ a proper subterm of $i$; the atoms $\mathsf{Pt}$,
$\mathsf{Par}$ and $\mathsf K\,n$ are well formed at every index.  An
expression is well formed at $i$ (\isn{hswf}) when all its labels are.
Without the discipline the master theorem would be trivial:
$\mathsf{Pos}\,(\mathsf F\,i\,(\mathsf L\,\mathsf{Pt})\,(\mathsf R\,\mathsf{Pt}))$
denotes the positivity set of $\den i$ outright.  Well-formedness is
inherited upward along proper subterms (\isn{prsubt\_trans},
\isn{hlwf\_mono}, \isn{hswf\_mono}; each a one-line induction).

\paragraph{Recursion as iteration.}  The recursion library
(\isn{Recursion}) runs a recursion as a machine whose state is a pair
of a counter and a value:
\[
  \mathit{seed}_g\,x = \langle 0, g\,x\,0\rangle, \qquad
  \mathit{step}_{h,h'}\,x\,\langle y, r\rangle = \langle y + 1,\; h\,(h'\,x\,y)\,r\rangle,
\]
\[
  \mathit{sim}\;x\;y = (\mathit{step}_{h,h'}\,x)^{y}(\mathit{seed}_g\,x)
\]
(\isn{n2comp\_recsimb}, \isn{n2comp\_recsims}, \isn{n2comp\_recsim}).
Two invariants certify the machine: the counter after $y$ steps is
$y$ (\isn{cpx\_n2comp\_recsim}), and the value after $y$ steps is the
recursion's value at $y$ (\isn{cpy\_n2comp\_recsim}).  The first is
an induction on $y$, with motive $\isn{cpx}\,(\mathit{sim}\;x\;y) =
y$.  The second follows from the step lemma
\isn{n2comp\_recsim\_step}, itself an induction on $y$, with motive
$\mathit{sim}\;x\;(y{+}1) = \langle y{+}1, \mathit{rec}\;x\;(y{+}1)\rangle$,
where $\mathit{rec}$ is the recursion (\isn{n2comp\_rec}).  This is where
recursion pays its fee: one induction on the iteration count, done
once, in the library.  Four labels express the machine:
\[
  \begin{array}{rcl}
  \mathit{step}(h, h') &=& \mathsf P\,(\mathsf S\,(\mathsf L\,\mathsf{Pt}))\,
    (\mathsf F\,h\,(\mathsf F\,h'\,(\mathsf L\,\mathsf{Par})\,(\mathsf L\,\mathsf{Pt}))\,(\mathsf R\,\mathsf{Pt})),\\
  \mathit{seed}(g) &=& \mathsf P\,(\mathsf K\,0)\,(\mathsf F\,g\,(\mathsf L\,\mathsf{Par})\,(\mathsf K\,0)),\\
  \mathit{eq}(\ell_1, \ell_2) &=& \mathsf{Mul}\,(\mathsf{Mon}\,(\mathsf K\,1)\,(\mathsf{Mon}\,\ell_1\,\ell_2))\,
    (\mathsf{Mon}\,(\mathsf K\,1)\,(\mathsf{Mon}\,\ell_2\,\ell_1)),\\
  \mathit{test} &=& \mathsf{Mul}\,(\mathit{eq}(\mathsf L\,\mathsf{Pt}, \mathsf R\,\mathsf{Par}))\,(\mathsf R\,\mathsf{Pt})
  \end{array}
\]
(\isn{hstep\_lab}, \isn{hseed\_lab}, \isn{heq\_lab}, \isn{htest\_lab}).
The label $\mathit{eq}(\ell_1, \ell_2)$ has value $1$ when
$\den{\ell_1} = \den{\ell_2}$ and $0$ otherwise.  By simplification
(\isn{hstep\_lab\_denote}, \isn{hseed\_lab\_denote},
\isn{htest\_lab\_denote}), at a parameter $p$ the step label is
$\mathit{step}_{\den h, \den{h'}}\,(\isn{cpx}\,p)$, the seed label is
$\mathit{seed}_{\den g}\,(\isn{cpx}\,p)$ at every point, and the test
label is nonzero at $t$ exactly when $\isn{cpx}\,t = \isn{cpy}\,p$ and
$\isn{cpy}\,t \neq 0$.

\subsection{The master reduction}
\label{sec:app-g-master}

\begin{thm}[\isn{halt\_master\_pos}, \isn{halt\_master\_sect};
  classical]
\label{thm:app-halt-master}
For every index $i$ there is an expression $e$, well formed at $i$,
such that for all $p$, $u$, $v$:
\[
  \den i\,u\,v \neq 0 \iff \langle u, v\rangle \in \den e_p .
\]
Consequently, for every $x$, $\mathit{sf} = \den i$ halts at $x$
exactly when
$\den{\mathsf{Vimage}\,(\mathsf P\,\mathsf{Par}\,\mathsf{Pt})\,e}_x \neq
\emptyset$.
\end{thm}

\noindent
This is \cref{thm:halt-master}.  The positivity set is a set of pair
codes, and the quantifier over $p$ is part of what is proved: the
denotation does not depend on the parameter, which the corollary
consumes.

\paragraph{Proof.}
By structural induction on the index $i$, with motive, verbatim:
\emph{there is an expression $e$ with $e$ well formed at $i$ such that
for all $p$, $u$, $v$: $\den i\,u\,v \neq 0$ if and only if
$\langle u, v\rangle \in \den e_p$}.
\begin{enumerate}
\item \emph{Initial functions.}  Four subcases, each closed by
  simplification.  For $(x, y) \mapsto 0$ take
  $\mathsf{Pos}\,(\mathsf K\,0)$, the empty set.  For $x + 1$ take
  $\mathsf{Pos}\,(\mathsf S\,(\mathsf L\,\mathsf{Pt}))$, which is every
  point.  For $x$ take $\mathsf{Pos}\,(\mathsf L\,\mathsf{Pt})$, and for
  $y$ take $\mathsf{Pos}\,(\mathsf R\,\mathsf{Pt})$.  None of these
  labels contains an $\mathsf F$, so each is well formed at every index.
\item \emph{Substitution} $i = \mathit{Sub}(g, h_1, h_2)$.  Only the
  induction hypothesis for the outer function $g$ is used.  It gives
  $e_g$, well formed at $g$, with $\den g\,u\,v \neq 0$ iff
  $\langle u, v\rangle \in \den{e_g}_p$ for all $p, u, v$.  Let $L$ be
  the fan-out
  $\mathsf P\,(\mathsf F\,h_1\,(\mathsf L\,\mathsf{Pt})\,(\mathsf R\,\mathsf{Pt}))\,
  (\mathsf F\,h_2\,(\mathsf L\,\mathsf{Pt})\,(\mathsf R\,\mathsf{Pt}))$,
  which sends $\langle u, v\rangle$ to
  $\langle \den{h_1}\,u\,v, \den{h_2}\,u\,v\rangle$, and put
  $e = \mathsf{Vimage}\,L\,e_g$.  Well-formedness: $h_1$ and $h_2$ are
  proper subterms of $i$ by the definition of \isn{prsubt}, and $e_g$
  lifts from $g$ to $i$ by \isn{hswf\_mono}.  Denotation, for all
  $p, u, v$:
  \[
  \begin{array}{rcl}
    \den i\,u\,v \neq 0
    &\iff& \den g\,(\den{h_1}\,u\,v)\,(\den{h_2}\,u\,v) \neq 0\\
    &\iff& \langle \den{h_1}\,u\,v, \den{h_2}\,u\,v\rangle \in \den{e_g}_p\\
    &\iff& \langle u, v\rangle \in \den{\mathsf{Vimage}\,L\,e_g}_p,
  \end{array}
  \]
  by the equation for substitution, the induction hypothesis at the
  point $\langle \den{h_1}\,u\,v, \den{h_2}\,u\,v\rangle$, and the
  definitions with the projections of a pair.  Substitution costs a
  preimage under a fan-out of black-box labels.
\item \emph{Recursion} $i = \mathit{Rec}(g, h, h')$, the hardest case.
  It uses \emph{no} induction hypothesis.  Put
  \[
    e = \mathsf{Collect}\,(\mathsf{OrbitMeets}\,(\mathit{step}(h, h'))\,(\mathit{seed}(g))\,(\mathsf{Pos}\,\mathit{test})).
  \]
  The only indices in $e$ are $g$, $h$ and $h'$, proper subterms of
  $i$, so $e$ is well formed at $i$.  Fix $p, u, v$.  Because the
  collecting former rebinds the parameter, $\langle u, v\rangle \in
  \den e_p$ holds exactly when the inner expression at the parameter
  $\langle u, v\rangle$ is nonempty:
  \[
    \mathrm{orbit}\,\den{\mathit{step}(h, h')}_{\langle u,v\rangle}\,
    (\den{\mathit{seed}(g)}\,\langle u, v\rangle\,0)
    \cap \{t \mid \den{\mathit{test}}\,\langle u, v\rangle\,t \neq 0\}
    \neq \emptyset .
  \]
  The parameter is now the point, so $\mathsf L\,\mathsf{Par}$ reads $u$
  and $\mathsf R\,\mathsf{Par}$ reads $v$.  By the three denotation
  lemmas this says that the orbit of $\mathit{step}_{\den h, \den{h'}}\,u$
  from $\mathit{seed}_{\den g}\,u$ meets $\{t \mid \isn{cpx}\,t = v
  \wedge \isn{cpy}\,t \neq 0\}$.  Unfolding the orbit, this is
  $\exists y.\; \isn{cpx}\,(\mathit{sim}\;u\;y) = v \wedge
  \isn{cpy}\,(\mathit{sim}\;u\;y) \neq 0$.  By the two invariants it is
  $\exists y.\; y = v \wedge \mathit{rec}\;u\;y \neq 0$, which is
  $\den i\,u\,v \neq 0$.  So positivity at $(u, v)$ is ``the machine
  from $u$'s seed reaches counter $v$ with a nonzero value'', and the
  collecting former turns that pointwise question into a set of pairs.
\item \emph{The section} (\isn{halt\_master\_sect}).  Take $e$ from the
  theorem.  For each $x$:
  \[
  \begin{array}{rcl}
    \mathit{sf} \text{ halts at } x
    &\iff& \exists t.\; \den i\,x\,t \neq 0\\
    &\iff& \exists t.\; \langle x, t\rangle \in \den e_x\\
    &\iff& \den{\mathsf{Vimage}\,(\mathsf P\,\mathsf{Par}\,\mathsf{Pt})\,e}_x \neq \emptyset,
  \end{array}
  \]
  the middle step being the theorem at $p = x$, $u = x$, $v = t$, and
  the last because the label $\mathsf P\,\mathsf{Par}\,\mathsf{Pt}$
  sends the point $t$ to $\langle x, t\rangle$ at the parameter $x$.
  The parameter does double duty as the input.
\end{enumerate}
The induction recurses only along the outer function $g$ of a
substitution.  The functions $h_1$, $h_2$ of a substitution and all
three constituents of a recursion stay as black-box labels, so the
reduction does not descend to the initial functions.  Every master
expression is therefore a stack of preimages over either a positivity
leaf or one collection around one orbit.  The techniques are
\emph{structural induction on index syntax under a proper-subterm
label discipline}, \emph{recursion as iteration}, certified by an
equational invariant proved by induction on the iteration count, and
\emph{parameter rebinding}, which turns a pointwise question into an
expression.  The motivating one-step lemmas \isn{halt\_sub\_red} and
\isn{halt\_rec\_red} are the two shapes of \cref{sec:halting:master} at
a fixed input; the theorem re-proves both inline.

\subsection{The grammar is \texorpdfstring{$\Sigma_1$}{Sigma-1}-sound}
\label{sec:app-g-sigma}

\begin{thm}[\isn{hsdenote\_renp\_uniform}, \isn{hsdenote\_renp};
  classical]
\label{thm:app-hsdenote-renp}
For every expression $e$, well formed or not, the predicate
$z \mapsto \isn{cpy}\,z \in \den e_{\isn{cpx}\,z}$ is \re  In
particular each $\den e_p$ is an \re\ set.
\end{thm}

\noindent
This is \cref{thm:hsdenote-renp}: the
family is semi-decidable jointly in the pair of parameter and point.
No s-m-n theorem is needed, because the expression is fixed data and
the pairing carries the uniformity.

\paragraph{Proof.}
\begin{enumerate}
\item \emph{Labels are primitive recursive}
  (\isn{n2pr\_hldenote}): induction on the label, the $\mathsf F$ case
  by \isn{pr2fi\_n2pr}.
\item \emph{The iterate is primitive recursive} (\isn{n2pr\_hl\_iter}):
  $(p, y) \mapsto \den{\mathit{st}}_p^{\,y}(\den{\mathit{sd}}\,p\,0)$ is
  a primitive recursion with base $\den{\mathit{sd}}\,p\,0$ and step
  $r \mapsto \den{\mathit{st}}\,p\,r$, checked by induction on $y$,
  then \isn{n2prRec}.  This is the converse of the recursion case of
  \cref{thm:app-halt-master}: an orbit is a recursion.
\item \emph{The main induction}, on $e$, with motive, verbatim:
  \emph{the predicate $z \mapsto \isn{cpy}\,z \in \den
  e_{\isn{cpx}\,z}$ is \re}  Write $p = \isn{cpx}\,z$ and
  $t = \isn{cpy}\,z$.  The closure lemmas of \isn{Step\_Enumerable} are
  generic recursion theory: positivity of a primitive recursive
  function is decidable (\isn{recp\_test}), decidable predicates are
  \re\ (\isn{recp\_renp}), and \re\ predicates are closed under
  precomposition with a primitive recursive map (\isn{renp\_precomp}),
  under conjunction (\isn{renp\_conj}), and under an existential over
  one half of a Cantor pair (\isn{renp\_expair}, by dovetailing: the
  search at $(x, s)$ runs the original search at
  $\langle x, \isn{cpx}\,s\rangle$ for $\isn{cpy}\,s$ steps).
  \begin{itemize}
  \item $\mathsf{Pos}\,\ell$: the predicate is
    $\den\ell\,p\,t \neq 0$, decidable by step~1.
  \item $\mathsf{Vimage}\,\ell\,e$: the induction hypothesis
    precomposed with $z \mapsto \langle p, \den\ell\,p\,t\rangle$.
  \item $\mathsf{OrbitMeets}\,\mathit{st}\,\mathit{sd}\,e$, the worked
    case.  Membership is
    $(\exists y.\; \den{\mathit{st}}_p^{\,y}(\den{\mathit{sd}}\,p\,0) = t)
    \wedge t \in \den e_p$.  The predicate on $s$ ``iterating $\isn{cpy}\,s$
    times from the seed at the parameter $\isn{cpx}\,(\isn{cpx}\,s)$
    gives $\isn{cpy}\,(\isn{cpx}\,s)$'' is decidable, by
    \isn{recp\_test} on the equality test built from step~2.
    \isn{renp\_expair} projects out the iteration count, giving the \re\
    predicate $z \mapsto \exists y.\; \den{\mathit{st}}_p^{\,y}(\ldots)
    = t$.  Conjoin with the induction hypothesis (\isn{renp\_conj}).
    The set equation is \isn{orbit\_def} with \isn{image\_iff}.
  \item $\mathsf{Collect}\,e$: membership of $q$ is $\exists t.\;
    \langle q, t\rangle$ satisfies the induction hypothesis's
    predicate.  Apply \isn{renp\_expair}, then precompose with
    $z \mapsto \isn{cpy}\,z$, since the collecting former ignores the
    ambient parameter.
  \end{itemize}
\item \emph{At a fixed parameter} (\isn{hsdenote\_renp}): precompose
  with $t \mapsto \langle p, t\rangle$.
\end{enumerate}
The grammar has no negation, and that, not anything about orbits, is
what keeps it inside $\Sigma_1$.  The techniques are \emph{joint
induction over parameter and point for uniform enumerability} and
\emph{existential projection by Cantor-pair dovetailing}.

\subsection{The two normal forms}
\label{sec:app-g-nf}

\begin{thm}[\isn{halt\_master\_pos\_nf}, \isn{halt\_master\_nf},
  \isn{sfwalk\_halt}; classical]
\label{thm:app-halt-nf}
The following hold.
\begin{enumerate}
\item For every index $i$ there are labels $\mathit{st}$,
  $\mathit{sd}$, $\mathit{tl}$, each well formed at $i$, such that for
  all $u, v$:
  $\den i\,u\,v \neq 0$ exactly when
  $\mathrm{orbit}\,\den{\mathit{st}}_{\langle u,v\rangle}\,
  (\den{\mathit{sd}}\,\langle u, v\rangle\,0) \cap
  \{t \mid \den{\mathit{tl}}\,\langle u, v\rangle\,t \neq 0\} \neq
  \emptyset$.
\item For every step function $\mathit{sf}$ and input $x$: $\mathit{sf}$
  halts at $x$ exactly when
  $\mathrm{orbit}\,(\mathit{walk}_x)\,(\mathit{walk0}_x) \cap
  \{s \mid \isn{cpy}\,s \neq 0\} \neq \emptyset$, where
  $\mathit{walk}_x\,s = \langle \isn{cpx}\,s + 1,\;
  \mathit{sf}\,x\,(\isn{cpx}\,s + 1)\rangle$ and
  $\mathit{walk0}_x = \langle 0, \mathit{sf}\,x\,0\rangle$
  (\isn{sfwalk}, \isn{sfwalk0}).
\item For every index $i$ there are a primitive recursive state map
  $\mathit{stm}$, a primitive recursive seed $\mathit{sd}$ and a
  recursive set $P$ with: $\den i$ halts at $x$ exactly when
  $\mathrm{orbit}\,(\mathit{stm}\;x)\,(\mathit{sd}\;x) \cap P \neq
  \emptyset$, for every $x$.
\end{enumerate}
\end{thm}

\noindent
These are the structural normal form of \cref{sec:halting:master}
(clause~1) and the flat form noted after it (clauses~2 and~3).

\paragraph{Proof.}
\begin{enumerate}
\item \emph{The structural form} is a second induction on $i$, in
  which the parameter is the point $\langle u, v\rangle$ itself, so no
  collecting former is needed.  For an initial function, the orbit is
  the counter, state map $\mathsf S\,\mathsf{Pt}$ from seed
  $\mathsf K\,0$, whose orbit is all of $\mathbb N$
  (\isn{orbit\_counter\_univ}); the test is the initial function's own
  positivity label, read at the parameter.  For a recursion, the three
  labels of \cref{thm:app-halt-master}, step~3, serve directly.  For a
  substitution $\mathit{Sub}(g, h_1, h_2)$, the worked case, take the
  induction hypothesis's labels for $g$ and substitute the fan-out
  $\mathsf P\,(\mathsf F\,h_1\,(\mathsf L\,\mathsf{Par})\,(\mathsf R\,\mathsf{Par}))\,
  (\mathsf F\,h_2\,(\mathsf L\,\mathsf{Par})\,(\mathsf R\,\mathsf{Par}))$
  for the \emph{parameter} in all three (\isn{hlsubstP}).  By
  \isn{hldenote\_hlsubstP}, the new labels at $\langle u, v\rangle$
  denote the old ones at $\langle \den{h_1}\,u\,v, \den{h_2}\,u\,v
  \rangle$, where the induction hypothesis applies.  Well-formedness is
  \isn{hlwf\_hlsubstP} with \isn{hlwf\_mono}.  The form is pointwise.
  Under the discipline, labels cannot iterate, so one orbit over the
  inputs is out of reach while keeping the discipline (a remark, not
  mechanized).
\item \emph{The walker} (\isn{sfwalk\_iter}): by induction on $y$, the
  walker's state after $y$ steps is $\langle y, \mathit{sf}\,x\,y
  \rangle$.  So the orbit meets ``second component nonzero'' exactly
  when $\mathit{sf}\,x\,y \neq 0$ for some $y$.  A step function is its
  own Kleene matrix, and no dovetailing is needed.
\item \emph{The flat form}: the walker at $\mathit{sf} = \den i$, with
  primitive recursiveness by \isn{pr2fi\_n2pr}, \isn{n2pr\_sfwalk},
  \isn{n2pr\_sfwalk0}, and $P$ recursive by \isn{recs\_cpy\_pos}.  It
  does not use \cref{thm:app-halt-master}.
\end{enumerate}
The pair of forms shows what the label discipline buys, the structure
of the reduction, and what it costs, the flattening over inputs.

\subsection{Escape, the halting set, and positivity sets}
\label{sec:app-g-escape}

\begin{thm}[\isn{orbit\_escape}; classical]
\label{thm:app-orbit-escape}
There are a primitive recursive $\mathit{stm}$, a primitive recursive
$\mathit{sd}$ and a recursive set $P$ such that the set
$\{a \mid \mathrm{orbit}\,(\mathit{stm}\;a)\,(\mathit{sd}\;a) \cap P
\neq \emptyset\}$ is not recursive.
\end{thm}

\noindent
This is clause~3 of \cref{thm:orbit-escape}.

\paragraph{Proof.}  Let $\mathit{sf}\,a\,y = \mathit{sfApp}\,\langle
a, a\rangle\,y$, primitive recursive by \isn{n2pr\_sfAppI}.  Take the
walker of \cref{thm:app-halt-nf}: $\mathit{stm}\;a = \mathit{walk}_a$,
$\mathit{sd}\;a = \mathit{walk0}_a$, and $P = \{s \mid \isn{cpy}\,s
\neq 0\}$.  By \isn{sfwalk\_halt}, the set in question is
$\{a \mid \mathit{sf} \text{ halts at } a\} = K$.  $K$ is not
recursive (\isn{not\_recs\_diagK}): it is \re, and its complement is
not (\isn{not\_rens\_compl\_diagK}, transcribed in the RGA
paper~\cite[``The Diagonal, and the Gap Lemma'']{rga-paper}), so \isn{recs\_co\_rens} applies.
In this witness membership in the orbit is decidable: $s$ is in the
orbit from $a$ exactly when $s = \langle \isn{cpx}\,s, \mathit{sf}\,a\,
(\isn{cpx}\,s)\rangle$.  The undecidability sits in the nonemptiness
of the orbit's meet with $P$, an unbounded search over the orbit's
points.

\paragraph{The plain formers and the collecting binder}
(\isn{sf\_plain}, \isn{hsexp\_free\_n2pr}, \isn{hsexp\_free\_recs},
\isn{collect\_escape}; classical; theory \isn{SF\_Formers}).  These
are clauses~1 and~2 of \cref{thm:orbit-escape}.  An expression is
\emph{plain} (\isn{sf\_plain}) when it is built from $\mathsf{Pos}$ and
$\mathsf{Vimage}$ alone.  For a plain expression $e$, the predicate
$z \mapsto \isn{cpy}\,z \in \den e_{\isn{cpx}\,z}$ is primitive
recursive (\isn{hsexp\_free\_n2pr}), and each $\den e_p$ is recursive
(\isn{hsexp\_free\_recs}).  The mathematics is an induction on $e$:
a positivity set tests a label, and labels are primitive recursive
(step~1 of the proof of \cref{thm:app-hsdenote-renp}); a preimage
precomposes the test with a label.  \isn{collect\_escape} exhibits a
well-formed expression $\mathsf{Collect}\,(\mathsf{Pos}\,\ell)$, one
collecting binder around one positivity set and no orbit, with
$\den{\mathsf{Collect}\,(\mathsf{Pos}\,\ell)}_p = K$ at every $p$.  So
each new former escapes the decidable on its own: the collecting
binder here, and the orbit in \cref{thm:app-orbit-escape}.

\begin{cor}[\isn{halting\_semigrounded\_not\_grounded},
  \isn{rga\_halting\_semigrounded}, \isn{rga\_halting\_not\_grounded},
  \isn{rga\_gcr\_halting\_semigrounded},
  \isn{rga\_gcr\_halting\_not\_grounded},
  \isn{oga\_halting\_semigrounded}, \isn{oga\_halting\_not\_grounded};
  classical]
\label{cor:app-halting-set}
In the locale \isn{bga\_univ}: $\isn{gcr.sgset}\;K$ and not
$\isn{gcr.gset}\;K$.  At \rga\ (written out, and in the generic
predicates through the registration) and at \oga: $K$ is
semi-grounded and not grounded.
\end{cor}

\noindent
This is \cref{cor:halting-set}.  The \bga\ proof follows; the \rga\
and \oga\ forms (theory \isn{SF\_Decided}) are not transcribed here.
At both, semi-grounded coincides with recursively enumerable
(\isn{rga\_sgset\_iff\_re}, \isn{oga\_sgset\_iff\_re}), which gives the
positive face from $K$'s enumerability, and at \oga\ a grounded set is
recursive (\isn{oga\_gset\_imp\_recs}), which gives the negative face
from $K$'s non-recursiveness.

\paragraph{Proof.}  Not grounded: a grounded set at \bga\ has both
faces \re, by searching for a proof of $t = \tofn 1$, respectively
$t = \tofn 0$, with the proof checker (\isn{pts\_rens},
\isn{pts\_re\_decidable}, through \isn{pts\_eq\_gset}, which identifies
\bga's provably terminating sets with the generic grounded sets).  So
it is recursive (\isn{recs\_iff\_rens}), and $K$ is not.  Semi-grounded:
$K$ is \re\ (\isn{rens\_diagK}).  Every \re\ set is the satisfaction set
of a \bga\ formula $c$ (\isn{rens\_res}), and satisfaction at a numeral
is provability of the instance (\isn{tsat\_asn1\_iff\_entails\_sub1}),
so $n \in K$ exactly when $\snull \vdash \subs{\tofn n}{0}{c}$.  The
same two steps apply to every \re\ set, and the theorem states them for
$K$.

\paragraph{Positivity sets are grounded} (\isn{gset\_pos}; classical).
At \isn{ga\_comp}: if $f$ is a grounded total function on the
numbers, then $\{u \mid f\,u \neq 0\}$ is grounded.  This is the
first bridge of \cref{sec:halting:bridge}.  The proof is the branching engine:
$t \mathbin{\kifz} \tofn 0 : \tofn 1$ for $t$ representing $f$, then
\isn{gtf\_rep\_cong}.  It uses only the rules of
\isn{ga\_comp\_rules}.  The variant from a representation, without
the code wrapper of \isn{gtf}, is \isn{gset\_of\_gtf\_rep\_pos}.

\paragraph{The leaves are grounded} (\isn{pga\_gtf\_pr},
\isn{oga\_gtf\_pr}, \isn{rga\_gtf\_pr}, \isn{pga\_hlabel\_gtf},
\isn{oga\_hlabel\_gtf}, \isn{rga\_hlabel\_gtf},
\isn{pga\_hsexp\_free\_gset}, \isn{hsexp\_free\_gset},
\isn{rga\_hsexp\_free\_gset}; at \rga\ in the generic predicates
\isn{rga\_gcr\_gtf\_pr}, \isn{rga\_gcr\_hlabel\_gtf},
\isn{rga\_gcr\_hsexp\_free\_gset}; classical; theories \isn{SF\_Total}
and \isn{GR\_Payoff}).
This is \cref{thm:halt-leaves}.  At \pga\ and at \oga\ every
primitive recursive function is a grounded total function in the
sense of the generic interface (\isn{gcr.gtf}), and at \rga\ the same
holds in a written-out form and, through the registration, in the
generic one; the labels of the calculus are primitive recursive, so
each is a grounded total function.  A plain expression's membership
test is primitive recursive (\isn{hsexp\_free\_n2pr}), hence a
grounded total function, hence its set is a grounded set
(\isn{gset\_iff\_gtf\_char}).  The theorems are stated
per system, not at an interface, because the generic interface
\isn{ga\_comp} represents the recursive functions one numeral at a
time, and a grounded total function needs a schematic termination
judgment.

\subsection{Foundation, no complement, and Mirimanoff}
\label{sec:app-g-found}

In the locale \isn{ga\_prop} (theory \isn{GA\_Set\_Hered}), a code $n$
names the formula $\varphi_n = \isn{decode}\;n$ (\isn{hfm}) and the set
$\hdec\;n = \{m \mid \snull \vdash \subs{\tofn m}{0}{\varphi_n}\}$
(\isn{hdec}).  It is \emph{certified}, $\isn{hcert}\;n$, when
$\mathbf v_0\,\jnat \triangleright \snull \vdash \varphi_n\,\jbool$.
The hereditary codes are the least class closed under the one rule
\isn{hcodeI}: if $\isn{hcert}\;n$ and every $m \in \hdec\;n$ is
hereditary, then $n$ is hereditary (\isn{hcode}).  A set is hereditary
(\isn{hset}) when a hereditary code names it.

\begin{thm}[\isn{hcode\_not\_self}, \isn{hcode\_asym},
  \isn{no\_hcompl}; classical]
\label{thm:app-no-hcompl}
At \isn{ga\_prop}, for every hereditary $n$: $n \notin \hdec\;n$; if
$n \in \hdec\;p$ then $p \notin \hdec\;n$; and there is no hereditary
$p$ with $\hdec\;p = -\,\hdec\;n$.
\end{thm}

\noindent
This is \cref{thm:no-hcompl}, with the two foundation facts it rests
on.

\paragraph{Proof.}
\begin{enumerate}
\item \emph{No self-membership} (\isn{hcode\_not\_self}).  Rule
  induction on \isn{hcode}, with motive, verbatim: \emph{$n \notin
  \hdec\;n$}.  At the rule for $n$, suppose $n \in \hdec\;n$.  The
  rule's premise makes every member of $\hdec\;n$ satisfy the motive,
  and $n$ is such a member, so $n \notin \hdec\;n$.  This is the
  \emph{self-instantiation of an inductive premise}: the premise is
  used at the conclusion's own code.
\item \emph{No two-cycle} (\isn{hcode\_asym}).  Rule induction on
  $\isn{hcode}\;n$ with $p$ generalized, motive: \emph{for every $p$,
  if $n \in \hdec\;p$ then $p \notin \hdec\;n$}.  At the rule for $n$,
  if $p \in \hdec\;n$, the premise at the member $p$, with the roles
  of the two codes swapped, forbids $n \in \hdec\;p$.
\item \emph{No complement} (\isn{no\_hcompl}).  Let $p$ be hereditary
  with $\hdec\;p = -\,\hdec\;n$.  By step~1, $p \notin \hdec\;p$, so
  $p \in \hdec\;n$; and $n \notin \hdec\;n$, so $n \in \hdec\;p$.
  Step~2 forbids the pair.  No disjunction property and no numeral
  faithfulness are used.
\end{enumerate}
Inversion (\isn{hcode\_mem}: members of a hereditary code are
hereditary) and the $\in$-induction principle \isn{hcode\_mem\_induct}
are the rule's inversion and its induction principle, restated.

\begin{thm}[\isn{no\_hset\_of\_all\_hsets}, \isn{hset\_univ\_absent},
  \isn{dgset\_hcode\_absent}, \isn{gset\_hcode\_absent}; classical]
\label{thm:app-mirimanoff}
At \isn{ga\_prop}: no certified $d$ has $\hdec\;d$ equal to the set of
hereditary codes; that set is not hereditary and not decided.  At
\isn{ga\_prop\_honest} it is not grounded either.
\end{thm}

\paragraph{Proof.}  Let $d$ be certified with $\hdec\;d$ the
hereditary codes.  If $d$ is hereditary, then $d \in \hdec\;d$,
against step~1 above.  If not, every member of $\hdec\;d$ is
hereditary by the assumed equation and $d$ is certified, so
\isn{hcodeI} makes $d$ hereditary after all.  The decided face: a
witness $t$ of \isn{dgset} gives the certified code $\godelnum t$,
whose formula is $t$ again (\isn{decode\_encode}), so the first claim
applies.  The grounded face follows by \cref{thm:app-gset-iff-dgset}.
The variant \isn{no\_semicapture\_hscode}, for the codes whose rule
asks only well-formedness in place of the certificate, is the same
argument.

\subsection{The hereditary constructors}
\label{sec:app-g-constructors}

\begin{thm}[\isn{hsep}, \isn{hpair}, \isn{hunion2}, \isn{hset\_empty},
  \isn{hcode\_hnum}, \isn{hinfinity}, \isn{hchoice\_mem},
  \isn{hchoice\_least}, \isn{hchoice\_hcode}; classical]
\label{thm:app-hered-constructors}
The following hold.
\begin{enumerate}
\item At \isn{ga\_prop}: if $n$ is hereditary and $c$ is certified,
  some hereditary $p$ has $\hdec\;p = \hdec\;n \cap \hdec\;c$.
\item At \isn{ga\_prop\_honest}: if $n_1, n_2$ are hereditary, some
  hereditary $p$ has $\hdec\;p = \{n_1, n_2\}$, and some hereditary $p$
  has $\hdec\;p = \hdec\;n_1 \cup \hdec\;n_2$; the empty set is
  hereditary.
\item At \isn{ga\_prop\_honest}: every Zermelo numeral is hereditary,
  where $\mathit{hnum}\;0$ codes $\tofn 0 = \tofn 1$ and
  $\mathit{hnum}\;(k{+}1)$ codes $\mathit{eq}_{\mathit{hnum}\,k} = \tofn
  1$ (\isn{hnum}).  If $w$ is certified and $\hdec\;w$ is the range of
  $\mathit{hnum}$, then $w$ is hereditary.
\item At \isn{ga\_prop\_honest}, with $\mathit{hchoice}\;n$ the least
  element of $\hdec\;n$: if $\hdec\;n \neq \emptyset$ then
  $\mathit{hchoice}\;n \in \hdec\;n$; it is below every member; and if
  $n$ is hereditary, so is $\mathit{hchoice}\;n$.
\end{enumerate}
\end{thm}

\noindent
This is \cref{thm:hered-constructors} with the choice, Zermelo-numeral
and $\omega$-set facts noted after it in \cref{sec:hered:holds}.  The
hypothesis of
\isn{hinfinity}, a certified code for the range, is discharged by no
system yet.

\paragraph{Proof.}
\begin{enumerate}
\item \emph{The certificate engine} (\isn{ir\_conj\_boolTI},
  \isn{ir\_disj\_boolTI}).  From $\Gamma \vdash a\,\jbool$ and
  $\Gamma \vdash b\,\jbool$, case analysis on $a$ under hypotheses: if
  $a$ holds, a second case analysis on $b$ gives $a \wedge b$ or its
  negation (\isn{ir\_conjI3}); if $a$ fails, $a \wedge b$ fails
  (\isn{ir\_conjI2}).  Disjunction is dual.
\item \emph{Separation} (\isn{hsep}), the worked case.  Take $p$ to
  code $\varphi_n \wedge \varphi_c$.  Its certificate is step~1.
  Substitution distributes over the conjunction, so $\hdec\;p =
  \hdec\;n \cap \hdec\;c$ by conjunction introduction and its two
  eliminations (\isn{ir\_conj\_provI}, \isn{ir\_conj\_provE1},
  \isn{ir\_conj\_provE2}), with no disjunction property.  Every member
  lies in $\hdec\;n$ and so is hereditary (\isn{hcode\_mem}), and
  \isn{hcodeI} concludes.
\item \emph{Pairing and binary union} (\isn{hpair}, \isn{hunion2}).
  Take $p$ to code $(\mathbf v_0 = \tofn{n_1}) \lor (\mathbf v_0 =
  \tofn{n_2})$, respectively $\varphi_{n_1} \lor \varphi_{n_2}$.  The
  certificate is \isn{ir\_eqTI} on each disjunct and step~1.  The
  inclusion $\hdec\;p \subseteq \ldots$ splits a proved disjunction at
  $m$ by the disjunction property.  For the pair, numeral faithfulness
  then reads off $m = n_1$ or $m = n_2$.  The reverse inclusion is
  disjunction introduction, with the other disjunct's well-formedness
  from \isn{hfm\_inst\_wff}.
\item \emph{The empty set} (\isn{hset\_empty}, via
  \isn{hcode\_empty\_witness} and \isn{hdec\_empty}).  The constant
  formula $\tofn 0 = \tofn 1$ is schematically decided (\isn{ir\_eqTI}),
  and its every instance is $\snull \vdash \tofn 0 = \tofn 1$, which
  numeral faithfulness refutes.  So $\hdec$ is empty, and the base of
  the hierarchy already needs the faithful tier: emptiness is a fact
  about non-derivability.
\item \emph{Zermelo numerals} (\isn{hcode\_hnum}), by induction on $k$.
  The base is step~4.  At $k + 1$, the certificate is \isn{ir\_eqTI}
  applied to the termination of the equality test (\isn{trmEqk\_TI}) and
  of the numeral.  The named set is $\{\mathit{hnum}\;k\}$ by
  \isn{trmEqk\_val} and numeral faithfulness (\isn{hdec\_eqk1},
  \isn{hcert\_eqk1}), and its one member is hereditary by the induction
  hypothesis.  The successor uses the equation $\mathit{eq}_j = \tofn
  1$, not the test term $\mathit{eq}_j$ itself, because the interface
  has no rule certifying a branch as decided: a computed indicator is
  a certified number, not a schematically decided formula.
\item \emph{The $\omega$-set} (\isn{hinfinity}): \isn{hcodeI} with the
  assumed certificate, the members being Zermelo numerals.
\item \emph{Choice} (\isn{hchoice\_mem}, \isn{hchoice\_least},
  \isn{hchoice\_hcode}): HOL's least-element facts \isn{LeastI} and
  \isn{Least\_le}, and \isn{hcode\_mem}.  Nothing system-specific is
  used.  The lemmas sit at \isn{ga\_prop\_honest} though their proofs
  do not need it.
\end{enumerate}

\subsection{Hereditariness is not semi-decidable}
\label{sec:app-g-notsd}

The locale \isn{hered\_selfref} extends \isn{ga\_prop\_honest} by one
assumption, \isn{hered\_diag}: for every primitive recursive
$\mathit{sf}$ there are codes $d$ and $\mathit{bad}$ and a map
$\mathit{msf}$ with $\mathit{bad}$ not hereditary, $d$ certified,
$\hdec\;d$ the range of $\mathit{msf}$, and, for every $s$,
$\mathit{msf}\;s$ certified with $\hdec\,(\mathit{msf}\;s) =
\{\mathit{bad}\}$ if $\mathit{sf}\,d\,s \neq 0$ and $\emptyset$
otherwise.

\begin{thm}[\isn{hcode\_not\_semidecided}, \isn{provability\_shortfall},
  \isn{pga\_hered\_diag}, \isn{pga\_quine\_atom}, \isn{rga\_quine\_atom},
  \isn{gi\_quine\_atom}, \isn{oga\_quine\_atom}; classical]
\label{thm:app-hered-not-sd}
In \isn{hered\_selfref}: no primitive recursive $\mathit{sf}$ has
$\isn{hcode}\;n \iff \exists s.\;\mathit{sf}\,n\,s \neq 0$ for all
$n$.  Hence, if $\mathit{sf}$ is primitive recursive and
$\snull \vdash \subs{\tofn n}{0}{W}$ exactly when $\exists s.\;
\mathit{sf}\,n\,s \neq 0$, for all $n$, then $\{n \mid \snull \vdash
\subs{\tofn n}{0}{W}\}$ is not the set of hereditary codes.  \pga\
realizes the locale (\isn{pga\_hered\_diag}; the two consequences at
\pga\ are \isn{pga\_T3a} and \isn{pga\_T3b}), and at \pga\ some
certified $q$ has $\hdec\;q = \{q\}$ (\isn{pga\_quine\_atom}), and so
at \rga, \iga\ and \oga\ (\isn{rga\_quine\_atom}, \isn{gi\_quine\_atom},
\isn{oga\_quine\_atom}), each not hereditary
(\isn{rga\_quine\_decided\_not\_hereditary} and its companions).  Only
\pga\ is known to realize \isn{hered\_selfref}.
\end{thm}

\noindent
This is \cref{thm:hered-not-sd} and \cref{cor:prov-shortfall}, with
the Quine atom of \cref{sec:hered:forbidden}.

\paragraph{Proof.}
\begin{enumerate}
\item \emph{The dilemma} (\isn{hcode\_not\_semidecided}).  Suppose
  $\mathit{sf}$ semi-decides hereditariness, and take $d$,
  $\mathit{bad}$, $\mathit{msf}$ from \isn{hered\_diag}.  If some stage
  $s$ has $\mathit{sf}\,d\,s \neq 0$, then $d$ is hereditary by the
  assumption.  Then $\mathit{msf}\;s \in \hdec\;d$ is hereditary
  (\isn{hcode\_mem}); its one member $\mathit{bad}$ is hereditary
  (\isn{hcode\_mem} again), a contradiction.  If no stage hits, every
  $\hdec\,(\mathit{msf}\;s)$ is empty, so each $\mathit{msf}\;s$ is
  hereditary by \isn{hcodeI} with no members to check.  Then every
  member of $\hdec\;d$ is hereditary and $d$ is certified, so $d$ is
  hereditary, and the assumption produces a hit, a contradiction.  The
  diagonal tree has rank~$2$.
\item \emph{The shortfall} (\isn{provability\_shortfall}).  If the
  provable instances of $W$ were the hereditary codes, $\mathit{sf}$
  would semi-decide them.
\item \emph{The code-level diagonal lemma} (\isn{diag\_lemma}, in the
  locale \isn{rep\_subc}), exhibited here once.  Self-substitution on
  codes is $\mathit{subc}\;y = \godelnum{\subs{\tofn y}{1}{\isn{decode}\;y}}$,
  represented by a unary term constructor $\mathit{tcSubc}$
  (\isn{pr1\_rep\_subc}, at \isn{ga\_comp}, given the system's
  numeral-code fact).  Given a formula $G$ with subject slot
  $\mathbf v_0$ and self slot $\mathbf v_1$, let
  $A = \subs{\mathit{tcSubc}\;\mathbf v_1}{1}{G}$, $a = \godelnum A$,
  $q = \mathit{subc}\;a$ and $t = \mathit{tcSubc}\;\tofn a$.  Then
  $\isn{decode}\;q = \subs{\tofn a}{1}{A} =
  \subs{\subs{\tofn a}{1}{(\mathit{tcSubc}\;\mathbf v_1)}}{1}{G}$
  (\isn{sub1\_sub1\_trm}), which is $\subs{t}{1}{G}$ because a term
  constructor commutes with substitution.  And
  $\snull \vdash t = \tofn q$ is $\mathit{tcSubc}$'s value equation at
  $a$.  The term $t$ is closed.
\item \emph{The Quine atom} (\isn{quine\_code\_realized}).  Apply
  step~3 with $G$ the formula $\mathbf v_0 = \mathbf v_1$.  This gives
  $q$ whose formula is $\mathbf v_0 = t$ with $\snull \vdash t =
  \tofn q$.  It is certified by \isn{ir\_eqTI}, and $\hdec\;q =
  \{q\}$, since $\snull \vdash \tofn m = t$ holds exactly when $m = q$
  (numeral faithfulness one way, reflexivity the other).  It is not
  hereditary, by \isn{hcode\_not\_self}.  At \pga\ this is
  \isn{pga\_quine\_atom}.
\item \emph{Realizing the assumption} (\isn{hered\_diag\_realized},
  in the locale \isn{rep\_subc\_honest}; compressed).  Let $c$ be the
  compiled term of $\mathit{sf}$.  The \emph{stage formula} of
  $(b, d, s)$ is $(\mathbf v_0 = \tofn b) \wedge \neg(c\,(\tofn d,
  \tofn s) = 0)$, with code $\mathit{sgcode}\;c\;b\;d\;s$.  It is
  certified and names $\{b\}$ when stage $s$ hits and $\emptyset$
  otherwise (\isn{stage\_hcert}, \isn{stage\_hdec}).  In the miss case a
  member would give $\snull \vdash \neg(u = \tofn 0)$ against the
  provable $u = \tofn 0$, and the value bridges collapse the pair to
  $\snull \vdash \tofn 0 = \tofn 1$.  The range decider ``$v$ is
  $\mathit{sgcode}\;c\;b\;d'\;s$ for some $s \le v$'' (\isn{sgrin},
  primitive recursive by \isn{n2pr\_sgrin}) is represented
  schematically by a term $t_R$ in $\mathbf v_0, \mathbf v_1$.  Apply
  step~3 with $G$ the formula $t_R = \tofn 1$, obtaining $d$ and a
  closed $t_w$ with $\snull \vdash t_w = \tofn d$.  Certificate of $d$:
  substitute $t_w$ for $\mathbf v_1$ in $t_R$'s schematic judgment and
  cut (\isn{entails\_wfcsub1}, \isn{ir\_cut}), then \isn{ir\_eqTI}.
  Membership: $\snull \vdash \subs{\tofn m}{0}{\varphi_d}$ holds,
  by equality substitution with $t_w = \tofn d$ (\isn{ir\_eq\_subs})
  and the commutation of closed substitutions
  (\isn{sub1\_sub1\_swap}), exactly when the decider's value at
  $(m, d)$ is $1$.  By numeral faithfulness that is exactly when $m$ is
  a stage code of $d$.  The bound $s \le \mathit{sgcode}\;c\;b\;d\;s$
  turns the unbounded range question into a bounded search.  So
  $\hdec\;d$ is the range of $\mathit{msf}\;s =
  \mathit{sgcode}\;c\;b\;d\;s$, and \pga\ takes $\mathit{bad}$ to be
  the Quine atom of step~4.  \pga\ supplies the ingredients (\isn{pga\_hered\_diag}): its
  compiled terms for $c$ and for the decider's schematic
  representation, its numeral-code fact, and the encoding-monotonicity
  bound.
\end{enumerate}
The techniques are a \emph{rank-2 diagonal over a least fixed point},
the hit-or-miss dilemma of step~1; the \emph{code-level Carnap
diagonal lemma} of step~3; and \emph{bounded search from an
encoding-monotonicity bound}, in step~5.  No companion appendix
transcribes the diagonal lemma of step~3.

\section{The Certified Sets, Graded Equality and the Table}
\label{sec:app-certified}

This appendix gives the proofs behind \cref{sec:fset,sec:graded,sec:table}.
From here on the ambient system is \oga\ (theories \isn{OGA\_Fset},
\isn{OGA\_Tfset}, \isn{OGA\_Tier}, \isn{OGA\_Halt}, \isn{OGA\_Godel},
\isn{OGA\_RE}, and the theories \isn{SF\_Slot}, \isn{SF\_Graded} and
\isn{SF\_Decided} of the session \isn{OGA\_GSet}), except for the
wall, which is about \rga.  Much of the machinery is \rga's
representation of searches and \oga's value semantics, transcribed in
the companion papers' appendices: the representing term and its
evaluation in the RGA paper~\cite[appendix ``The Representation
Theorem in Detail'']{rga-paper}, witnessed evaluation and the
equivalence of grounded truth with provability in the same
paper~\cite[appendix ``Soundness in Detail'']{rga-paper}, the gap
lemma there~\cite[``The Diagonal, and the Gap Lemma'']{rga-paper}, and
the value semantics with its truth lemma in the \oga\
paper~\cite[appendix ``The Fafi Machinery, and the Proof of the
Characterization'']{oga-paper}.  This
appendix transcribes what is specific to the sets.  Every theorem is
classical: a HOL theorem about \oga's (or \rga's) derivability or
about $\Mw$.  Where a theorem's conclusion is a derivation, the header
says so.  The techniques exhibited here are listed at the end of
Appendix~\ref{sec:app-c-union}, the subsection that exhibits most of them.

\subsection{The wall}
\label{sec:app-c-wall}

\begin{thm}[\isn{rga\_rrep\_not\_decided}; classical]
\label{thm:app-wall}
In \rga\ there is an $n$ such that \rga\ does not derive
$\snull \vdash (\mathsf{rrep}\;\mathit{sfiApp} \cdot \tofn n)\,\jbool$.
\end{thm}

\noindent
This is \cref{thm:wall}.  Here $\mathit{sfiApp}$ is an index of the
universal step function $\mathit{sfApp}$, and the witness instance is
at the pair $\langle x, x\rangle$, so the theorem names one
representer and one closed instance.  A schematic certificate would instantiate to that
instance, so no schematic certificate exists either.

\paragraph{Proof.}  Take the point $x$ of the gap lemma
\isn{rga\_ouniv\_gap}: $x \notin K$, and \rga\ does not derive
$\mathit{ouniv}\;x = \mathbf A \cdot \mathit{ofam}\;x$, the gated
universal ``the program $x$ never halts on $x$''.  Let $t$ be
$\mathsf{rrep}\;\mathit{sfiApp} \cdot \tofn{\langle x, x\rangle}$; by
unfolding, $\mathsf{rmat}\;\mathit{sfiApp}\;\langle x, x\rangle =
\mathit{ofam}\;x$.  Suppose $\snull \vdash t\,\jbool$.
\begin{enumerate}
\item Grounded truth is provability at well-formed terms
  (\isn{rga\_open\_iff}), so $t\,\jbool$, which is $t \lor \neg t$,
  evaluates to true.  It is closed, so the evaluation is witnessed
  (\isn{osr\_wosr\_ex}).
\item Inverting the witnessed disjunction (\isn{wosr\_or\_inv}): $t$
  evaluates to true, or $\neg t$ does.
\item If $t$ evaluates to true, \isn{rrep\_true\_only\_if} gives a stage
  $i$ with $\mathit{sfApp}\,\langle x, x\rangle\,i \neq 0$: $x$ halts
  on $x$, against $x \notin K$.
\item If $\neg t$ evaluates to true, inverting the negation
  (\isn{wosr\_not\_inv}) makes $t$ evaluate to false.  By the
  evaluation of the representer (\isn{rrep\_beta}),
  $\neg(\mathbf A \cdot \mathit{ofam}\;x)$ evaluates to false.
  Inverting the negation again, $\mathit{ouniv}\;x$ evaluates to true,
  so \rga\ derives it (\isn{rga\_open\_iff}), against the choice of
  $x$.
\end{enumerate}
The witness is not computed: \isn{rga\_ouniv\_gap} is a proof by
contradiction from \isn{not\_rens\_compl\_diagK}.  A computed witness
exists given an explicit enumerator index
(\isn{rga\_ouniv\_gap\_witness\_idx}).  The cone, \isn{rga\_open\_iff},
\isn{osr\_wosr\_ex}, the inversions, \isn{rrep\_beta},
\isn{rrep\_true\_only\_if} and the gap lemma, is the RGA paper's.  The
inversion of a witnessed evaluation is exhibited there in full
(``Instance Evaluation, in Both Directions'') and here in
the four steps above.

\subsection{The grades}
\label{sec:app-c-grades}

The definitions are those of the common vocabulary.  Three facts are
used throughout.  For a code $n$ in the set discipline and every $m$,
the membership of $m$ is affirmed, denied or fictional
(\isn{fset\_trichotomy}, by unfolding).  Affirmed and denied exclude
each other, with no discipline needed (\isn{fmem\_fnonmem\_excl}):
$\snull \vdash \varphi$ gives $\snull \vdash \varphi = \tofn 1$
(\isn{pr\_true\_eqI}), $\snull \vdash \neg\varphi$ gives
$\snull \vdash \varphi = \tofn 0$ (\isn{ir\_false\_eqI}), so
$\snull \vdash \tofn 0 = \tofn 1$, against \oga's consistency, a
consequence of \isn{oga.omega\_sound}.  A grounded membership is
affirmed (\isn{fmem\_ground\_fmem}): a membership instance that is
well formed and evaluates to true in \rga\ is derivable in \oga\
(\isn{c2\_true\_oga}).

\subsection{The diagonal set}
\label{sec:app-c-fdiag}

The diagonal set of $f$ is $\mathit{fdiag}\;f =
\godelnum{(\mathbf v_0 = \tofn 0) \wedge \mathbf A \cdot
\mathsf{rrep}\;f}$; write $a_f = \mathbf A \cdot \mathsf{rrep}\;f$,
the totality universal $\varphi_f$ of \cref{sec:fset:diag}.

\begin{thm}[\isn{fdiag\_fsetc}, \isn{fdiag\_fcert},
  \isn{fdiag\_value}, \isn{fdiag\_denied}, \isn{fdiag\_fict0},
  \isn{fdiag\_cert\_fict\_member}, \isn{fdiag\_fmped\_fict},
  \isn{fdiag\_fmped\_fict\_uncond}; classical, with the certificate a
  derivation in \oga]
\label{thm:app-fdiag}
For every index $f$: $\mathit{fdiag}\;f$ satisfies the set discipline
and is certified.  The value of the membership of $m$ is
$b_m \wedge \mathit{atom}(a_f)$, with $b_m$ top for $m = 0$ and bottom
otherwise, and every $m \neq 0$ is denied.  If \oga\ neither derives
nor refutes $a_f$, the membership of $0$ is fictional.  If every
instance $\mathsf{rrep}\;f \cdot \tofn n$ is true in $\Mw$ and \oga\
does not derive $a_f$, the membership of $0$ has pedigree
$\{a_f\}$.  Some $f$ has that pedigree.
\end{thm}

\noindent
This is \cref{thm:fdiag}.  The pedigree clause needs no
irrefutability hypothesis: irrefutability follows from the truth in
$\Mw$ (step~6).  The main text's last sentence, that one $f$ meets
the hypotheses of both clauses, is the combination of step~3 of
Appendix~\ref{sec:app-c-boundary} with the two clauses.

\paragraph{Proof.}
\begin{enumerate}
\item \emph{Value} (\isn{fdiag\_value}).  The instance at $m$ is
  $(\tofn m = \tofn 0) \wedge a_f$ (\isn{fdiag\_inst}).  The first
  conjunct is grounded: it evaluates in \rga\ to the truth value of
  $m = 0$ (\isn{osr\_eq\_num0}), so the evaluation gives it top or
  bottom.  The second conjunct is decided in \oga\
  (\isn{totality\_decided}, \textsc{ati} on the decidedness of the
  representer's instances~\cite{oga-paper}), so its value is its atom.
  Conjunction is the derived clause $\neg(\neg\cdot \lor \neg\cdot)$.
\item \emph{Discipline} (\isn{fdiag\_fsetc}): step~1 at every $m$.
\item \emph{Certificate} (\isn{fdiag\_fcert}).  Under $\mathbf
  v_0\,\jnat$: $(\mathbf v_0 = \tofn 0)\,\jbool$ by \isn{ir\_eqTI},
  $a_f\,\jbool$ by weakening \isn{totality\_decided}, and the
  conjunction by \isn{ir\_andTI}.
\item \emph{Denial off $0$} (\isn{fdiag\_denied}).  For $m = k + 1$,
  $\snull \vdash \neg(\tofn m = \tofn 0)$ (\isn{ir\_suc\_ne0}); then
  $\neg a \lor \neg b$ and double negation give the negated
  conjunction.
\item \emph{Fiction at $0$} (\isn{fdiag\_fict0}), the hardest step.
  At $0$ the value is $\mathrm{top} \wedge \mathit{atom}(a_f) =
  \mathit{atom}(a_f)$.  The characterization theorem of the value
  semantics (\isn{c1\_characterisation}: a well-formed formula with a
  value is derivable exactly when its value is super-true) is applied
  twice to the same super-truth, once at the instance and once at
  $a_f$ itself.  So the instance is derivable exactly when $a_f$ is,
  which the first hypothesis forbids.  Likewise, with the negation
  clause, the negated instance is derivable exactly when $\neg a_f$
  is, which the second hypothesis forbids.  The value exists by
  step~1, so the membership is fictional.  The technique, the
  \emph{transfer of derivability through a shared value} between a
  formula and its atom, appears only here.
\item \emph{Irrefutability from truth in $\Mw$}
  (\isn{oga\_irrefutable\_of\_omtrue}), exhibited here once.  If every
  instance $u \cdot \tofn n$ is $\omega$-true and \oga\ derived
  $\neg(\mathbf A \cdot u)$, then $\neg(\mathbf A \cdot u)$ would be
  $\omega$-true (\isn{oga.omega\_sound}), so $\mathbf A \cdot u$
  $\omega$-false, so some instance $\omega$-false
  (\isn{rga.omv\_not\_all\_witness}), against the uniqueness of
  $\omega$-values (\isn{omv\_unique\_excl}).  So under the pedigree
  hypotheses $a_f$ is decided, unprovable and irrefutable: a fiction
  (\isn{oga\_genuine\_fict\_rrep}).  The value at $0$ is
  $\mathit{atom}(a_f)$, so its pedigree is $\{a_f\}$
  (\isn{pedigree\_fatom\_fict}).
\item \emph{Existence} (\isn{fdiag\_fmped\_fict\_uncond}): the $f$ of
  the gap at \oga, Appendix~\ref{sec:app-c-boundary}, step~1.
\end{enumerate}

\subsection{The halting set in three grades}
\label{sec:app-c-halt}

The search set of $f$ is $R_f = \godelnum{\mathit{gmat}\;f}$, with
$\mathit{gmat}\;f = \neg(\mathbf A \cdot \mathsf{rmatG}\;f\;\mathbf
v_0)$, where $\mathsf{rmatG}\;f\;Y \cdot i$ is the compiled equation
$\mathsf{cmp}\,f \cdot Y \cdot i = 0$, ``stage $i$ misses''
(\isn{frset}).  The instance at $m$ says ``not every stage of the
search at $m$ misses''.  \rga\ \emph{proves the divergence} at
$(f, m)$ when it derives $\mathbf A \cdot \mathsf{rmat}\;f\;m$
(\isn{rga.PDrga\_at}).  A universal-headed sentence $\psi$ is a
\emph{genuine fiction} (\isn{genuine\_fict}) when its value is its own
atom and grounded evaluation gives it no value at all.  This is a
different notion from \isn{fict}.

\begin{thm}[\isn{oga\_halting\_set\_graded}, \isn{fict\_iff\_gap};
  classical]
\label{thm:app-halt-graded}
For every index $f$: $R_f$ satisfies the set discipline; every
membership in it is affirmed, denied or fictional; $m$ is affirmed
exactly when $\den f\,m\,i \neq 0$ for some $i$; if $m$ is denied, then
$\den f\,m\,i = 0$ for every $i$; if \rga\ proves the divergence at
$(f, m)$, then $m$ is denied; and if $m$ is fictional, then
$\mathbf A \cdot \mathsf{rmat}\;f\;m$ is a genuine fiction.  Moreover
$\mathbf A \cdot \mathsf{rmat}\;f\;n$ is a genuine fiction exactly when
every stage at $n$ misses and \rga\ does not prove the divergence at
$(f, n)$.
\end{thm}

\noindent
This is \cref{thm:halt-graded}.  The classification is one-directional:
a fictional membership lies in the gap, and no theorem says that every
point of the gap is a fictional membership.

\paragraph{Proof.}
\begin{enumerate}
\item \emph{Discipline} (\isn{fsetc\_frset}).  Each instance is the
  negation of a universal-headed sentence that \oga\ decides by the
  gate of Appendix~\ref{sec:app-c-union} (\isn{frset\_gate}), so its value is
  the negation of an atom.
\item \emph{Affirmed exactly at a hit} (\isn{frset\_mem\_iff}).  A hit
  makes the instance derivable (\isn{rmatG\_hitI}, the search-hit step
  of Appendix~\ref{sec:app-c-union}).  Conversely, an affirmed instance is
  $\omega$-true by \isn{oga.omega\_sound}, and inversion through $\Mw$
  (\isn{rmatG\_omv\_hit}, the technique of Appendix~\ref{sec:app-c-pow}) yields
  a hit (\isn{fmem\_frset\_hit}).
\item \emph{Denied.}  A denied point never hits, since a hit would
  affirm, against exclusion (\isn{frset\_nonmem\_never}).  If \rga\
  proves the divergence, its derivation embeds into \oga\
  (\isn{entails\_embed}), and double negation denies the instance
  (\isn{frset\_nonmem\_if\_PD}).
\item \emph{Fictional} (\isn{frset\_fict\_gap}).  Not affirmed gives no
  hit by step~2, not denied gives no proof of the divergence by step~3,
  and the backward direction of step~5 concludes.
\item \emph{The gap} (\isn{fict\_iff\_gap}).  Let $u = \mathbf A \cdot
  \mathsf{rmat}\;f\;n$, closed and well formed.  Its value is its atom by
  \textsc{ati}.
  \begin{enumerate}
  \item A hit at $i$ makes $u$ evaluate to false in \rga: the instance
    at $\tofn i$ evaluates to false (\isn{rmat\_app\_osr}), its negation
    is derivable (\isn{rga\_open\_iff}), and that derivation is the
    refutation certificate of the universal's false clause.
  \item With no hit, $u$ has no false value: collapse to witnessed
    evaluation, invert the universal to some instance evaluating to
    false, and contradict the uniqueness of witnessed values against
    the instance's computed value true.
  \item $u$ evaluates to true exactly when \rga\ derives $u$
    (\isn{rga\_open\_iff}), that is, when \rga\ proves the divergence.
  \item Any value of $u$ is true or false, by inversion at the
    universal.
  \end{enumerate}
  Forward: no value excludes (a), so there is no hit, and excludes (c).
  Backward: (c) excludes true, (b) excludes false, (d) excludes
  anything else.  Parts (a) and (b) repeat, at $\mathsf{rmat}$, the
  reasoning of the two halves of the RGA paper's representation
  theorem, transcribed there~\cite[appendix ``The Representation
  Theorem in Detail'']{rga-paper}.
\end{enumerate}

\subsection{The boundary facts}
\label{sec:app-c-boundary}

Let $\mathit{gfam}\;x$ be the index with
$\den{\mathit{gfam}\;x}\,n\,s = 1$ if $\mathit{sfApp}\,\langle x,
x\rangle\,n = 0$ and $0$ otherwise (\isn{gfam}).  Its search at $n$
hits, already at stage~$0$, exactly when the program $x$ has not
halted on $x$ at step $n$.  So $\mathbf A \cdot
\mathsf{rrep}\,(\mathit{gfam}\;x)$ says that $x$ never halts on $x$.

\begin{thm}[\isn{rrep\_univ\_gap}, \isn{oga\_totality\_fict\_uncond},
  \isn{oga\_totality\_fict\_true}, \isn{decided\_not\_complete},
  \isn{fcert\_not\_grounded}; classical]
\label{thm:app-boundary}
The following hold.
\begin{enumerate}
\item Some $x \notin K$ has \oga\ not deriving
  $\mathbf A \cdot \mathsf{rrep}\,(\mathit{gfam}\;x)$.
\item Some $f$ has $\mathbf A \cdot \mathsf{rrep}\;f$ a fiction.
\item If \oga\ decides $\mathbf A \cdot u$, every instance $u \cdot
  \tofn n$ is $\omega$-true, and \oga\ does not derive $\mathbf A \cdot
  u$, then $\mathbf A \cdot u$ is a fiction and $\omega$-true.
\item If \oga\ neither derives nor refutes $\mathbf A \cdot
  \mathsf{rrep}\;f$, then $\mathit{fdiag}\;f$ is certified and the
    membership of $0$ in it is not grounded.
\end{enumerate}
\end{thm}

\noindent
This is \cref{thm:boundary}: clause~1 there is items~2 and~3 here,
with the witness's truth in $\Mw$ exported by
\isn{oga\_totality\_fict\_true} (step~3 below), and clause~2 there is
item~4.  The powerset fact that the main text places in
\cref{thm:fpow}, clause~5, is step~5 of the proof below.

\paragraph{Proof.}
\begin{enumerate}
\item \emph{The gap at \oga} (\isn{rrep\_univ\_gap}).  If \oga\ derives
  $\mathbf A \cdot \mathsf{rrep}\,(\mathit{gfam}\;x)$, it derives each
  instance, which is $\omega$-true (\isn{oga.omega\_sound}), and
  inversion through $\Mw$ (\isn{rrep\_omv\_hit}) gives a hit, so
  $\mathit{sfApp}\,\langle x, x\rangle\,n = 0$ for each $n$, and
  $x \notin K$ (\isn{rrep\_univ\_prov\_diag}).  The set of $x$ for
  which \oga\ derives the sentence is \re: \oga's derivation search
  composed with the primitive recursive code map
  (\isn{n2pr\_rrep\_univ\_code}).  If it contained every $x \notin K$
  it would be the complement of $K$, which is not \re\
  (\isn{not\_rens\_compl\_diagK}).  This is the RGA paper's gap
  argument~\cite[``The Diagonal, and the Gap
  Lemma'']{rga-paper}, with $\omega$-soundness of \oga\ in place of
  \rga's soundness and \oga's search in place of \rga's.
\item \emph{A fiction} (\isn{oga\_totality\_fict\_uncond},
  \isn{decided\_not\_complete}).  With $x$ from step~1 and
  $f = \mathit{gfam}\;x$, every instance $\mathsf{rrep}\;f \cdot
  \tofn n$ is derivable (\isn{rrep\_hitI}, a hit at stage~$0$), hence
  $\omega$-true; $\mathbf A \cdot \mathsf{rrep}\;f$ is decided
  (\isn{totality\_decided}); it is unprovable by step~1; and it is
  irrefutable by the irrefutability step of
  Appendix~\ref{sec:app-c-fdiag}.  \isn{decided\_not\_complete} is the same
  argument for any decided universal, and adds the truth of the
  universal in $\Mw$ (\isn{omv\_allT}).
\item \emph{One $f$ for all of \cref{thm:app-fdiag}}
  (\isn{oga\_totality\_fict\_true}).  \isn{oga\_totality\_fict\_true}
  exports, for one $f$, the fiction, the $\omega$-truth of every
  instance and the unprovability: the $f$ of step~2, whose instances
  are $\omega$-true by \isn{rrep\_hitI} and \isn{omega\_sound}, with
  the fiction from \isn{oga\_genuine\_fict\_rrep}.  These are the
  hypotheses of \isn{fdiag\_fict0} (the fiction gives
  neither-provable-nor-refutable) and of \isn{fdiag\_fmped\_fict}, so
  one $f$ serves both clauses; their combination is one step, not a
  named theorem.  \isn{oga\_totality\_fict\_true\_univ} adds the truth
  of the universal in $\Mw$ (\isn{decided\_not\_complete} with
  \isn{totality\_decided}).
\item \emph{Certified, not grounded} (\isn{fcert\_not\_grounded}).
  \isn{fdiag\_fict0} makes $0$ not affirmed, and a grounded membership
  would be affirmed (\isn{fmem\_ground\_fmem}).
\item \emph{An affirmed powerset member reaches a search hit}
  (\isn{pf.fpow\_provable\_grounded}): step~3 of
  Appendix~\ref{sec:app-c-pow}, stopped at the hit.  This is clause~5 of
  \cref{thm:fpow}.
\end{enumerate}

\begin{thm}[\isn{oga\_dgset\_not\_gset}, \isn{oga\_halting\_not\_grounded},
  \isn{oga\_gp\_dgset\_not\_gset}; classical]
\label{thm:app-dgset-not-gset}
At \oga, some formula $t$ has $\mathbf v_0\,\jnat \triangleright
\snull \vdash t\,\jbool$ and, for every $a$, $a \in K$ exactly when
$\snull \vdash \subs{\tofn a}{0}{t}$; and $K$ is not a grounded set.
\end{thm}

\noindent
This is \cref{thm:dgset-not-gset}, in theory \isn{SF\_Decided}, which
this appendix does not transcribe step by step.  The mathematics uses
only facts transcribed above.  For $t$ take the representer of the
diagonal search at the slot, ``some stage of the search at $\langle
\mathbf v_0, \mathbf v_0\rangle$ hits''.  Its schematic certificate is
\oga's decidedness of a representer at a schematic argument
(\isn{rrep\_decided\_gen}, as in step~1 of
Appendix~\ref{sec:app-c-union}).  A hit makes the instance derivable
(the search-hit step of Appendix~\ref{sec:app-c-union}), and a derivable
instance is $\omega$-true and yields a hit by inversion through $\Mw$
(Appendix~\ref{sec:app-c-pow}, step~3).  $K$ is not grounded because a
grounded set at \oga\ is recursive (\isn{oga\_gset\_imp\_recs}) and
$K$ is not (\isn{not\_recs\_diagK}).  Since \oga\ instantiates
\isn{ga\_prop}, the same statement in the generic predicates is
\isn{oga\_gp\_dgset\_not\_gset}: the halting set is a decided set in
the sense of \cref{sec:gsets:decided} and not a grounded one.

\subsection{Union, totalized}
\label{sec:app-c-union}

The union is
\[
  \bigcup A = \godelnum{\exists \mathbf v_0.\;\varphi_A \wedge
  \mathsf{rrep}\;\mathit{gI} \cdot (\mathsf{cmp}\;\mathit{pI} \cdot
  \mathbf v_0 \cdot \mathbf v_1)}
\]
(\isn{funion}).  Here $\mathit{pI}$ computes pairing, and the index
$\mathit{gI}$ computes the search step $\langle m, x\rangle, s \mapsto
\mathit{sfPfO}\,(\mathit{instc}\;m\;x)\,s$, with $\mathit{instc}\;m\;x$
the code of the membership instance of $x$ in $m$.  So $x \in
\bigcup A$ says: some $m$ satisfies $A$'s formula, and the search for
an \oga\ proof of ``$x \in m$'' hits.  The outer membership is
internal and the inner one is a proof search.  A search in the outer
position would lose the fictional members of $A$.  The search in the
inner position loses the fictional members of $A$'s members, the same
loss one step down: the union collects affirmed inner memberships,
and its extent in $\Mw$ is the union of the affirmed parts of $A$'s
members in $\Mw$ (\cref{sec:fset:constructors}).  The reason for a
provability search is Tarski's: \oga\ has no truth predicate for the
membership formula of an arbitrary code.  The extent is
\isn{funion\_omega\_extent} (at every search \isn{sfunion\_omega\_extent}):
for every single-slot $A$, $x \in \bigcup A$ is $\omega$-true exactly
when some $n$ has $n \in A$ $\omega$-true and $x$ affirmed in $n$.
The forward direction is \isn{fc\_union\_omv\_wit}; the backward one
is the soundness of a search hit.  At the diagonal set the union drops
a fiction (\isn{funion\_drops\_fiction}): for an $f$ whose totality
universal is an $\omega$-true fiction, the diagonal set is $\{0\}$ in
$\Mw$, while every membership in the union of $\{\isn{fdiag}\,f\}$
is $\omega$-false and none is affirmed.  Write
$S_x(Y) = \mathsf{rrep}\;\mathit{gI} \cdot (\mathsf{cmp}\;\mathit{pI}
\cdot Y \cdot \tofn x)$ and $\beta_x = \varphi_A \wedge S_x(\mathbf
v_0)$.

\begin{thm}[\isn{pf.funion\_spec}; classical, with each instance of
  the implication clause a derivation in \oga]
\label{thm:app-funion}
If $A$ is certified and single-slot, then $\bigcup A$ satisfies the
set discipline; if $m$ is affirmed in $A$ and $x$ affirmed in $m$,
then $x$ is affirmed in $\bigcup A$; and if $x$ is affirmed in $m$,
then $\snull \vdash \subs{\tofn m}{0}{\varphi_A} \limp
\subs{\tofn x}{0}{\varphi_{\bigcup A}}$.
\end{thm}

\noindent
This is \cref{thm:funion}.  The theorem is proved in the locale
\isn{oga\_pf\_search} and holds at both searches.

\paragraph{Proof.}
\begin{enumerate}
\item \emph{The gate} (\isn{funion\_gate}), the hardest step and the
  model for every later certificate.  Under the hypothesis
  $\mathbf v_0\,\jnat$: $(\mathsf{cmp}\;\mathit{pI} \cdot \mathbf v_0
  \cdot \tofn x)\,\jnat$ by the totality of compiled terms
  (\isn{cmp\_total\_app}~\cite[``The
  compiler'']{conrga-paper}); hence $S_x(\mathbf v_0)\,\jbool$, by
  \oga's decidedness of a representer at a schematic argument
  (\isn{rrep\_decided\_gen}~\cite{oga-paper}).  $\varphi_A\,\jbool$ is
  the certificate of $A$.  So $(\neg\beta_x)\,\jbool$, by
  \isn{ir\_andTI} and \isn{ir\_negTI}.  Convert it to the form
  ``the abstraction $\lambda.\neg\beta_x$, lifted, applied to
  $\mathbf v_0$, is decided'' (\isn{ir\_bool\_conv} along the beta step
  \isn{hs\_beta}).  Close the schematic premise (\isn{ir\_allI\_open})
  and apply \textsc{ati} (\isn{ir\_allTI}): $\snull \vdash (\mathbf A
  \cdot \lambda.\neg\beta_x)\,\jbool$.
\item \emph{Discipline} (\isn{funion\_value}, \isn{fsetc\_funion}).  By
  single-slotness the instance at $x$ is $\neg(\mathbf A \cdot
  \lambda.\neg\beta_x)$ (\isn{funion\_inst}).  Its value is the
  negation of the gate's atom, by the atom and negation clauses.
\item \emph{A search hit gives a derivable search sentence}
  (\isn{search\_hitI}).  From $\mathit{sfPfO}\,(\mathit{instc}\;m\;x)\,
  s = k + 1$: \oga\ derives $\mathsf{cmp}\;\mathit{gI} \cdot
  \tofn{\langle m, x\rangle} \cdot \tofn s = \tofn{(k+1)}$ (the
  compiled value equation, embedded), hence its inequality with
  $\tofn 0$ (\isn{ir\_suc\_ne0}, \isn{ir\_eq\_subs}).  Rewrite the
  numeral pair as $\mathsf{cmp}\;\mathit{pI} \cdot \tofn m \cdot
  \tofn x$ (the value equation at $\mathit{pI}$).  A beta step turns the
  matrix application into that equation, \isn{ir\_conv\_neg} gives the
  negated instance at $\tofn s$, and \isn{ir\_not\_allI\_oga} (through
  \isn{pr\_not\_allI}) gives
  $\neg(\mathbf A \cdot \mathsf{rmatG}\;\mathit{gI}\;Y)$ at the pair.
  \isn{rrep\_step\_gen} converts it to $S_x(\tofn m)$.  The same step
  gives \isn{rmatG\_hitI} for search sets and \isn{search\_hitI\_pow}
  for the powerset.
\item \emph{Internal membership introduction} (\isn{funion\_memI\_ctx}).
  In any context $\Gamma$, from $\Gamma \vdash
  \subs{\tofn m}{0}{\varphi_A}$ and $\Gamma \vdash S_x(\tofn m)$:
  conjoin, double-negate, and beta-convert $(\lambda.\neg\beta_x) \cdot
  \tofn m$ to the negated conjunction.  Single-slotness makes the beta
  substitution the plain substitution at $\mathbf v_0$
  (\isn{bsub\_slot\_only}).  Then \isn{ir\_conv\_neg} and
  \isn{ir\_not\_allI\_oga} (through \isn{pr\_not\_allI}) at $\tofn m$
  give $\Gamma \vdash \neg(\mathbf A
  \cdot \lambda.\neg\beta_x)$, the instance.
\item \emph{Clause~2} (\isn{fmem\_funionI}).  $x$ affirmed in $m$ means
  \oga\ derives the sentence coded by $\mathit{instc}\;m\;x$, so
  \isn{sfPfO\_iff} gives a hit.  Apply step~3, then step~4 with
  $\Gamma$ empty.
\item \emph{Clause~3} (\isn{funion\_lindenbaum}).  Step~4 with
  $\Gamma = \{\subs{\tofn m}{0}{\varphi_A}\}$: the first premise is the
  hypothesis rule, and the second is step~3's derivation, weakened.
  Then the deduction theorem at a decided antecedent
  (\isn{ir\_impI\_bool}~\cite[``The Deduction Theorem,
  Exactly at Decided Hypotheses'']{rga-paper}); the antecedent is
  decided by $A$'s certificate instantiated at $\tofn m$ and cut
  against $\tofn m\,\jnat$ (\isn{fcert\_inst}).  Nothing is assumed of
  $m$'s grade.
\end{enumerate}
The union's membership value is the negated gate atom.  At the
checker search the membership of every $x$ in the union of
$\{\emptyset\}$ is a fiction, unconditionally
(\cref{sec:universes:negative}).

\paragraph{Techniques.}  This appendix exhibits, once each:
the \textsc{ati} \emph{gate} (step~1 above: a schematic certificate,
beta-conversion, the open universal introduction, \textsc{ati}),
invoked by name for search sets (\isn{frset\_gate}), replacement
(\isn{frepl\_gate}), the powerset (\isn{fpow\_search\_gate},
\isn{fcert\_atiprem}) and the showpiece (\isn{gsent\_gate});
\emph{search hit to derivable search sentence} (step~3);
\emph{internal membership introduction with the deduction theorem at a
decided antecedent} (steps~4 and~6); \emph{transfer of derivability
through a shared value} (Appendix~\ref{sec:app-c-fdiag}, step~5);
\emph{irrefutability from truth in $\Mw$}
(Appendix~\ref{sec:app-c-fdiag}, step~6); \emph{inversion through $\Mw$}
(Appendix~\ref{sec:app-c-pow}, step~3); the \emph{truth-lemma transfer}
(Appendix~\ref{sec:app-c-ladder}); and \emph{schematic to universal}
(Appendix~\ref{sec:app-c-ladder}, step~2).

\subsection{Replacement, totalized}
\label{sec:app-c-repl}

For a binary index $\mathit{fI}$, the image is
$\godelnum{\exists \mathbf v_0.\;\varphi_A \wedge \mathsf{cmp}\;
\mathit{fI} \cdot \mathbf v_0 \cdot 0 = \mathbf v_1}$
(\isn{frepl}), so the function applied is $m \mapsto \den{\mathit{fI}}
\,m\,0$.

\begin{thm}[\isn{frepl\_spec}; classical, with each instance of
  clause~3 a derivation in \oga]
\label{thm:app-frepl}
In \oga, with no search locale: if $A$ is certified and single-slot,
the image satisfies the set discipline; if $m$ is affirmed in $A$ and
$\den{\mathit{fI}}\,m\,0 = x$, then $x$ is affirmed in the image; and
if $\den{\mathit{fI}}\,m\,0 = x$, then $\snull \vdash
\subs{\tofn m}{0}{\varphi_A} \limp
\subs{\tofn x}{0}{\varphi_{\mathrm{image}}}$.
\end{thm}

\noindent
This is \cref{thm:frepl}.

\paragraph{Proof.}  As for the union, with the search conjunct replaced
by the decided graph conjunct $\mathsf{cmp}\;\mathit{fI} \cdot \mathbf
v_0 \cdot 0 = \tofn x$.  The gate's graph part is decided by
\isn{ir\_cmp\_matrix\_bool} (the totality of compiled terms and
\isn{ir\_eqTI}), so no search is needed and no locale.  The hit step is
replaced by the compiled value equation (\isn{oga\_cmp\_eq\_num},
\isn{frepl\_graphI}).  The remaining steps are \isn{frepl\_gate},
\isn{frepl\_value}, \isn{fsetc\_frepl}, \isn{frepl\_memI\_ctx},
\isn{fmem\_freplI} and \isn{frepl\_lindenbaum}, each the union's step
of the same name.

\subsection{The powerset of names}
\label{sec:app-c-pow}

A code $b$ has the \emph{subset shape over $A$} when $b$ codes
$\varphi_A \wedge \psi$ for some formula $\psi$ whose code is at most
$b$ (\isn{shp}, \isn{andc}).  Its \emph{internal certificate premise}
is the closed sentence $\mathit{atipremc}\;b$, ``for every $Y$, the
abstraction of $\varphi_b$ applied to $Y$ is decided''
(\isn{atipremc}), and $\mathit{gpI}$ is the index of the search for an
\oga\ proof of it.  The powerset is
\[
  \mathcal P_f(A) = \godelnum{(\mathsf{cmp}\,(\mathit{shpI}\;A) \cdot
  \mathbf v_0 \cdot 0 = 1) \wedge \neg(\mathbf A \cdot
  \mathsf{rmatG}\;\mathit{gpI}\;\mathbf v_0)}
\]
(\isn{fpow}), where $\mathit{shpI}\;A$ computes the shape test.
Write $\mathit{fname}\;A\;\psi$ for the code of $\varphi_A \wedge \psi$
(\isn{fname}).

\begin{thm}[\isn{pf.fsetc\_fpow}, \isn{pf.fcert\_fpow},
  \isn{pf.fname\_fpowI}, \isn{pf.fmem\_fpow\_shape},
  \isn{pf.fmem\_fpow\_cert}, \isn{pf.fpow\_fsub}, \isn{pf.fpow\_relsub},
  \isn{fpow\_ext\_complete}, \isn{pf.fpow\_provable\_grounded};
  classical]
\label{thm:app-fpow}
For every code $A$: $\mathcal P_f(A)$ satisfies the set discipline and
is certified.  If $\mathit{fname}\;A\;\psi$ is certified, it is an
affirmed member.  If $b$ is an affirmed member, then $b$ has the subset
shape over $A$ and \oga\ derives $\mathit{atipremc}\;b$; if moreover
$b$ is certified, then $\mathbf v_0\,\jnat \triangleright \snull
\vdash \varphi_b \limp \varphi_A$ (\isn{fsub}), and hence every
instance of the implication is derivable (\isn{fsubpw}).  If $A$ and
$B$ are certified and $\mathbf v_0\,\jnat \triangleright \snull
\vdash \varphi_B \limp \varphi_A$, then $\mathit{fname}\;A\;\varphi_B$
is an affirmed member, and at every $m$ the implications between the
instances of $B$ and of the name are derivable both ways
(\isn{feqpw}).  If $b$ is an affirmed member, the search for a proof
of $b$'s internal certificate premise hits at some stage.
\end{thm}

\noindent
This is \cref{thm:fpow}, with the schematic containment of clause~3,
the completeness of clause~4 and the search hit of clause~5 (step~3
below, stopped at the hit).  Every clause except the completeness of
clause~4 holds at both searches, and the names given are those at the
original search; the completeness (\isn{fpow\_ext\_complete}) is
stated at the original search only.

\paragraph{Proof.}
\begin{enumerate}
\item \emph{Discipline and certificate, with no hypothesis on $A$}
  (\isn{fsetc\_fpow}, \isn{fcert\_fpow}).  The shape conjunct is a
  compiled equation: grounded in \rga\ for the value
  (\isn{cmp\_correct\_num}, \isn{osr\_eqI}), and schematically decided
  (\isn{ir\_cmp\_matrix\_bool}).  The search conjunct is a negated gated
  universal, decided by the gate (\isn{fpow\_search\_gate}).  Neither
  mentions $\varphi_A$ as a formula, which is why nothing is assumed of
  $A$.
\item \emph{Certified names are members} (\isn{fname\_fpowI}).  A
  certified name derives its own internal premise
  (\isn{fcert\_atiprem}: the gate of Appendix~\ref{sec:app-c-union} stopped
  before \textsc{ati}), so \isn{sfPfO\_iff} gives a hit, and the search
  hit step gives the search conjunct (\isn{search\_hitI\_pow}).  The
  shape holds because a formula's code is at most the code of a
  conjunction containing it (\isn{shp\_fname}).
\item \emph{Inversion through $\Mw$} (\isn{fmem\_fpow\_cert}), exhibited
  here once.  From an affirmed membership take the second conjunct,
  $\snull \vdash \neg(\mathbf A \cdot u)$ with $u =
  \mathsf{rmatG}\;\mathit{gpI}\;\tofn b$.  By $\omega$-soundness,
  $\neg(\mathbf A \cdot u)$ is $\omega$-true, so $\mathbf A \cdot u$ is
  $\omega$-false (\isn{omv\_not\_inv}).  Inverting the universal
  (\isn{omh\_A\_inv}), some instance $u \cdot \tofn i$ is
  $\omega$-false.  Inverting the abstraction (\isn{omh\_lam\_inv}), the
  equation $\mathsf{cmp}\;\mathit{gpI} \cdot \tofn b \cdot \tofn i = 0$
  is $\omega$-false.  That equation evaluates in \rga\
  (\isn{cmp\_correct\_num}) to the truth value of
  $\mathit{sfPfO}\,(\mathit{atipremc}\;b)\,i = 0$, and grounded
  evaluation of a closed term transfers to $\Mw$ (\isn{osr\_omv}).  By
  the uniqueness of $\omega$-values (\isn{omv\_unique}),
  $\mathit{sfPfO}\,(\mathit{atipremc}\;b)\,i \neq 0$, and
  \isn{sfPfO\_iff} turns the hit into $\snull \vdash
  \mathit{atipremc}\;b$.  \isn{fmem\_fpow\_shape} is the same argument
  on the first conjunct, with no universal to invert.  The technique
  is invoked by name at \isn{rrep\_omv\_hit}, \isn{rmatG\_omv\_hit} and
  \isn{search\_hitE}.
\item \emph{Subset} (\isn{fpow\_fsub}, \isn{fpow\_relsub}).  The shape
  gives $b = \mathit{fname}\;A\;\psi$.  For a certified name, under
  $\mathbf v_0\,\jnat$, assume the conjunction, eliminate to
  $\varphi_A$ (\isn{pr\_disjE2}, \isn{pr\_dnegE}), and discharge by the
  deduction theorem at the decided antecedent (\isn{fname\_fsub}).
  Instantiating at $\tofn m$ and cutting against $\tofn m\,\jnat$ gives
  the pointwise form (\isn{fsub\_fsubpw}).
\item \emph{Completeness} (\isn{fpow\_ext\_complete}).  For certified
  $B$ schematically contained in certified $A$, the name
  $\mathit{fname}\;A\;\varphi_B$ is certified (\isn{fcert\_fname},
  \isn{ir\_andTI}), hence a member by step~2.  At each $m$, the
  instances of $B$ and of the name are interderivable: from $B$ to $A$
  by the containment, conjunction introduction under the decided
  hypothesis, and \isn{ir\_impI\_bool} in both directions.
\end{enumerate}

\subsection{The ladder and graded extensionality}
\label{sec:app-c-ladder}

The containments of \cref{sec:graded:ladder} are: $\isn{fsub}\;n_1\;n_2$,
$\mathbf v_0\,\jnat \triangleright \snull \vdash \varphi_{n_1} \limp
\varphi_{n_2}$; $\isn{fsubfml}\;n_1\;n_2 = \mathbf A \cdot
\lambda.(\varphi_{n_1} \limp \varphi_{n_2})$; and
$\isn{fsubpw}\;n_1\;n_2$, derivability of every instance of the
implication.  \isn{feq} and \isn{feqpw} are the mutual forms, and the
equality sentence is $\isn{eqsent}\;n_1\;n_2 = \mathbf A \cdot
\lambda.(\varphi_{n_1} \liff \varphi_{n_2})$.  Uniform equality gives
pointwise equality (\isn{feq\_feqpw}, by instantiation), and it gives
the equality sentence (\isn{feq\_eqsent}; theory \isn{SF\_Graded}):
the two schematic implications combine into the schematic
biconditional, which the open universal introduction closes.

\begin{lem}[\isn{feq\_adm\_agree}; classical]
\label{lem:app-feq-agree}
If $\isn{feq}\;n_1\;n_2$, the values $v_1, v_2$ of the memberships of
$m$ in $n_1, n_2$ agree at every admissible valuation.
\end{lem}

\paragraph{Proof.}  By the truth lemma of the value semantics
(\isn{TL\_iff}, transcribed in the \oga\ paper~\cite[``Soundness: the
truth lemma'']{oga-paper}), a value is true at an
admissible valuation $w$ exactly when some context endorsed by $w$
derives the formula.  Weaken the derivable implication into that
context (\isn{ir\_weaken\_sub}) and apply modus ponens (\isn{ir\_mp}:
disjunction elimination with ex falso, so no decidedness is needed).
Both directions are the same.  This \emph{truth-lemma transfer} is
invoked again in Appendix~\ref{sec:app-c-table}.

The showpiece uses $\Vall = \godelnum{0 = 0}$ (\isn{ftop}), the search
set $R_f$ of Appendix~\ref{sec:app-c-halt}, and the sentence $\gamma_f =
\mathbf A \cdot \lambda.\mathit{gmat}\;f$ (\isn{gsent}), ``for every
$n$, the search at $n$ hits''.

\begin{thm}[\isn{graded\_extensionality}, \isn{feq\_proves\_gsent},
  \isn{gsent\_feq}, \isn{feq\_iff\_gsent}, \isn{eqsent\_gsent\_iff},
  \isn{eqsent\_pair\_decided}, \isn{eqsent\_pair\_feval},
  \isn{eqsent\_pair\_fict}, \isn{graded\_extensionality\_eqsent},
  \isn{graded\_extensionality\_omtrue},
  \isn{graded\_extensionality\_uncond}; classical]
\label{thm:app-graded-ext}
Suppose (i) for every $n$ some $i$ has $\den f\,n\,i \neq 0$, and (ii)
\oga\ does not derive $\gamma_f$.  Then $\Vall$ and $R_f$ are
pointwise equal and not uniformly equal; $\gamma_f$ has its own atom
as value; and $\gamma_f$ is a fiction with pedigree $\{\gamma_f\}$.
For every $f$, with no hypothesis, $\Vall$ and $R_f$ are uniformly
equal exactly when \oga\ derives $\gamma_f$ (\isn{feq\_iff\_gsent};
the two directions are \isn{feq\_proves\_gsent} and
\isn{gsent\_feq}).  The equality sentence $e = \isn{eqsent}\;\Vall\;R_f$
of the pair is derivable in \oga\ exactly when $\gamma_f$ is
(\isn{eqsent\_gsent\_iff}), is decided (\isn{eqsent\_pair\_decided}),
has its own atom as value
(\isn{eqsent\_pair\_feval}), and under (i) and (ii) is a fiction
(\isn{eqsent\_pair\_fict}) with pedigree $\{e\}$; the bundle is
\isn{graded\_extensionality\_eqsent}.  The variant
\isn{graded\_extensionality\_omtrue} replaces (i) by the truth in $\Mw$
of every instance $\mathsf{rrep}\;f \cdot \tofn n$ and concludes the
pointwise equality, the failure of uniform equality, the fiction and
the pedigree of $\gamma_f$.  Some $f$ has all of these
(\isn{graded\_extensionality\_uncond}).
\end{thm}

\noindent
This is \cref{thm:graded-ext}.  The facts about the pair's equality
sentence (theory \isn{SF\_Graded}) are compositions of the steps below
with the decidedness of equality sentences
(Appendix~\ref{sec:app-c-adopt}) and are not transcribed step by
step.

\paragraph{Proof.}
\begin{enumerate}
\item \emph{Pointwise equality} (\isn{feqpw\_ftop\_frset}).  At each
  $m$ take the hit $i$ of hypothesis~(i).  $m$ is affirmed in $\Vall$
  (a grounded equation, \isn{c2\_true\_oga}) and in $R_f$
  (\isn{rmatG\_hitI}).  Both instances are decided (\isn{ir\_eqTI}, and
  the negation of the gate), and each implication follows by
  \isn{ir\_impI\_bool} with the consequent weakened in.
\item \emph{Uniform equality yields $\gamma_f$} (\isn{feq\_proves\_gsent}),
  the hardest step.  $\isn{fsub}\;\Vall\;R_f$ is $\mathbf v_0\,\jnat
  \triangleright \snull \vdash (0 = 0) \limp \mathit{gmat}\;f$.  The
  derivable $0 = 0$ weakens into the context, and \isn{ir\_mp} gives
  $\mathbf v_0\,\jnat \triangleright \snull \vdash \mathit{gmat}\;f$.
  \isn{ir\_allI\_open} closes the schematic premise into $\snull \vdash
  \mathbf A \cdot \lambda.\mathit{gmat}\;f$, which is $\gamma_f$.  Only
  one of the two containments is used.  This is the step
  \emph{schematic to universal}.  Under hypothesis~(ii) it gives the
  failure of uniform equality (\isn{not\_feq\_ftop\_frset}).  The
  converse direction, from a derivation of $\gamma_f$ back to uniform
  equality, is \isn{gsent\_feq}: instantiating $\gamma_f$ at the slot
  gives $\mathit{gmat}\;f$ under $\mathbf v_0\,\jnat$, from which both
  implications with $0 = 0$ follow, each read as a disjunction and
  introduced on its right side (\isn{ir\_disjI2}).
\item \emph{Value and status}.  The gate gives $\gamma_f$ its atom as
  value (\isn{gsent\_gate}, \isn{gsent\_feval}).  Each instance
  $(\lambda.\mathit{gmat}\;f) \cdot \tofn n$ is $\omega$-true at the hit
  (\isn{gmat\_inst\_omv}: the compiled equation at the hit is grounded
  false, then \isn{omv\_appLam}, \isn{omv\_allF}, \isn{omv\_notT}).  So
  $\gamma_f$ is irrefutable by the irrefutability step of
  Appendix~\ref{sec:app-c-fdiag} (\isn{gsent\_irrefutable}); with
  hypothesis~(ii) it is a fiction (\isn{gsent\_fict}), and its
  pedigree is $\{\gamma_f\}$ (\isn{gsent\_pedigree}, via
  \isn{pedigree\_fatom\_fict}).
\item \emph{Existence} (\isn{gsent\_gap},
  \isn{graded\_extensionality\_uncond}).  Take $f = \mathit{gfam}\;x$
  at a suitable $x \notin K$, which the gap argument of
  Appendix~\ref{sec:app-c-boundary}, step~1, supplies (with
  \isn{gsent\_prov\_diag} and \isn{n2pr\_gsent\_gfam\_code}): its search
  hits at stage~$0$ at every $n$, and \oga\ does not derive $\gamma_f$.
  Not every $x \notin K$ will do, since \oga\ proves some
  non-halting.  For this $f$, $\gamma_f$ says that $x$ never halts on
  $x$.
\end{enumerate}

\paragraph{The pair's equality sentence.}  The equivalence
\isn{eqsent\_gsent\_iff} is between two derivability statements: one
direction instantiates $e$ at the slot and reads off
$\mathit{gmat}\;f$ by modus ponens from $0 = 0$, then closes it by
open universal introduction; the other is \isn{gsent\_feq} followed by
\isn{feq\_eqsent}.  Under hypothesis~(ii) neither sentence is
derivable, so the equivalence says nothing about deriving one from the
other.  Under hypothesis~(i) every instance of $e$ is $\omega$-true
(\isn{eqsent\_pair\_inst}, via \isn{feqpw\_ftop\_frset} and
\isn{omega\_sound0}), so $e$ is irrefutable
(\isn{eqsent\_pair\_irrefutable}); being decided and, by (ii),
unprovable, it is a fiction (\isn{eqsent\_pair\_fict}), and
\isn{decided\_not\_complete} makes it $\omega$-true.  That \oga\ also
proves $e$ and $\gamma_f$ equivalent is a remark: both are decided, so
\isn{ir\_impI\_bool} applies after open universal elimination.

\subsection{Adoption, confluence, and Leibniz}
\label{sec:app-c-adopt}

A sentence $g$ is \emph{adoptable} (\isn{adoptable}) when it is well
formed and $\omega$-true.

\begin{thm}[\isn{omtrue\_fset\_consistent},
  \isn{gsent\_adoption\_consistent}, \isn{adoption\_confluent},
  \isn{eqsent\_decided}, \isn{eqsent\_leibniz\_mem},
  \isn{omtrue\_cert\_exactly\_one}; classical, the
  Leibniz clause with its conclusion a derivation in \oga\ from the
  hypothesis]
\label{thm:app-adopt}
The following hold.
\begin{enumerate}
\item If every member of a finite set $E$ is well formed and
  $\omega$-true, there is no $q$ with $E \vdash q$ and $E \vdash \neg
  q$.  If every $n$ has a hit of $f$, there is no $q$ with $\gamma_f
  \triangleright \snull \vdash q$ and $\gamma_f \triangleright \snull
  \vdash \neg q$.
\item If every member of the finite sets $E_1$ and $E_2$ is adoptable,
  there is no $q$ with $E_1 \cup E_2 \vdash q$ and $E_1 \cup E_2 \vdash
  \neg q$.
\item If $m$ and $n$ are certified, $\snull \vdash
  (\isn{eqsent}\;m\;n)\,\jbool$.
\item If $\isn{eqsent}\;m\;n$ is well formed and no variable other than
  $\mathbf v_0$ is free in $\varphi_m \liff \varphi_n$, then
    $\isn{eqsent}\;m\;n \triangleright \snull \vdash
  \subs{\tofn k}{0}{\varphi_m} \limp \subs{\tofn k}{0}{\varphi_n}$ for
  every $k$.
\item If $\snull \vdash \varphi\,\jbool$, exactly one of $\varphi$ and
  $\neg\varphi$ is $\omega$-true.
\end{enumerate}
\end{thm}

\noindent
These are the adoption facts of \cref{sec:graded:adoption}: safety,
confluence, the decided equality sentence, Leibniz on the set side,
and \cref{thm:omtrue-one} (clause~5).
The bundle \isn{gsent\_adoptable\_bundle} assembles \isn{gsent\_gate},
\isn{gsent\_irrefutable}, \isn{gsent\_fict} and clause~1 for the
showpiece.

\paragraph{Proof.}
\begin{enumerate}
\item \emph{Consistency} (\isn{omtrue\_fset\_consistent}).  By
  $\omega$-soundness at the context $E$, whose members are all
  $\omega$-true, both $q$ and $\neg q$ would be $\omega$-true.  Then $q$
  is $\omega$-false (\isn{omv\_not\_inv}), and uniqueness
  (\isn{omv\_unique}) gives true equal to false.  No induction over $E$
  is needed.  For $\gamma_f$ (\isn{gsent\_adoption\_consistent}), its
  truth in $\Mw$ follows from the instances (\isn{omv\_allT}, with
  step~3 of Appendix~\ref{sec:app-c-ladder}); no unprovability hypothesis is
  used.  This is the irrefutability step of Appendix~\ref{sec:app-c-fdiag} used
  for consistency.
\item \emph{Confluence} (\isn{adoption\_confluent}): clause~1 at the
  union, since the hypotheses are per sentence.
\item \emph{Decided equality} (\isn{eqsent\_decided}).  Under $\mathbf
  v_0\,\jnat$ both bodies are decided by the certificates, so the
  biconditional is (\isn{ir\_impTI} twice, \isn{ir\_andTI}), and
  \textsc{ati} in its open form (\isn{ir\_allTI\_open}) decides the
  universal.
\item \emph{Leibniz} (\isn{eqsent\_leibniz\_mem}).  The hypothesis rule,
  then universal elimination at $\tofn k$ (\isn{ir\_allE},
  \isn{ir\_num\_N}), then a beta step (\isn{hs\_beta}, \isn{ir\_convE}),
  whose reduct is the biconditional of the two instances because of
  the slot condition (\isn{bsub\_slot\_only}), then the forward
    conjunct (\isn{oga\_conj\_provE1}).  The substitution is on the set
  side only.  On the member side it fails: the empty set is affirmed
  in $\{\emptyset\}$ (\isn{fmem\_fpairI1}) while $\bigcup\emptyset$, a
  distinct code with no affirmed member (\isn{zfcore\_fempty\_ne\_union},
  \isn{zfcore\_union\_fempty\_empty}), is denied there
  (\isn{fpair\_denied}).  The two codes are uniformly equal
  (\isn{feq\_fempty\_union}: \oga\ refutes both membership formulas at
  an open argument, so both schematic implications hold), their
  equality sentence is derivable (\isn{eqsent\_fempty\_union}), and the
  four facts together are \isn{pair\_not\_leibniz}; so uniformly equal
  codes need not agree as members (\isn{feq\_not\_member\_leibniz}).
\item \emph{Exactly one is $\omega$-true} (\isn{omtrue\_cert\_exactly\_one}).
  $\omega$-soundness makes $\varphi \lor \neg\varphi$ $\omega$-true, so
  one disjunct is $\omega$-true, and both cannot be, by the uniqueness
  of $\omega$-values (\isn{omv\_unique}) with the negation clause
  (\isn{omv\_not\_inv}).
\end{enumerate}

\subsection{Hereditary self-denial and the table}
\label{sec:app-c-table}

The hereditary fictional codes are the least class closed under the
rule: if $n$ satisfies the set discipline and every $m$ whose
membership in $n$ is not denied is in the class, then $n$ is
(\isn{fhcode}).

\begin{thm}[\isn{fhcode\_self\_denied},
  \isn{fhcode\_self\_admiss\_denied}; classical, with each denial a
  derivation in \oga]
\label{thm:app-fhcode}
Every hereditary fictional code $n$ denies its own membership:
$\snull \vdash \neg\subs{\tofn n}{0}{\varphi_n}$.  If $v$ is the value
of that membership, every admissible valuation makes $v$ false.
\end{thm}

\noindent
This is the hereditary self-denial of \cref{sec:table}.

\paragraph{Proof.}  Rule induction on the class, with motive: \emph{$n$
denies its membership in $n$}.  At the rule for $n$, suppose the
membership is not denied.  Then $n$ is one of the $m$ of the premise,
so the induction hypothesis at $m = n$ gives the denial, a
contradiction.  This is the self-instantiation of an inductive premise,
exhibited at \isn{hcode\_not\_self} in Appendix~\ref{sec:app-g-found}.  The
admissible form follows from the derivable negation by the truth lemma
at the empty context, which every admissible valuation endorses
(\isn{TL\_iff\_neg}, \isn{honest\_empty}).

\paragraph{The table's middle column.}  The interpretation theorem
\isn{tfset\_interpretation} packages the fictional-world entries of
\cref{tab:graded-zf}: the empty set and pairing (\isn{fempty\_denied},
\isn{fmem\_fpairI1}, \isn{fpair\_denied} and the discipline and
certificate facts of \isn{OGA\_Tfset}, each a grounded numeral equation
through \isn{c2\_true\_oga} and the conjunction rules), separation by
names (\isn{fname\_fsub}), the everything set (\isn{fsetc\_ftop},
\isn{fcert\_ftop}, \isn{fmem\_ftop}), the union, replacement and the powerset with its completeness clause
(\cref{thm:app-funion,thm:app-frepl,thm:app-fpow}), uniform equality
implying pointwise equality, and foundation in the admissible form of
\cref{thm:app-fhcode}.  No further proof is owed for the table: the
core column is \cref{sec:zf}'s, the decided-world column is
Appendix~\ref{sec:app-grounded}'s, and the proof-grounded column is
Appendix~\ref{sec:app-pg}'s.

\section{The Universes, the Transitive Core and G\"odel's Second Theorem at \oga}
\label{sec:app-core}

This appendix gives the proofs behind \cref{sec:universes}.  The
transitive core (Appendix~\ref{sec:app-core:core}), the trilemma
(Appendix~\ref{sec:app-core:trilemma}) and the union of $\{\emptyset\}$
(Appendix~\ref{sec:app-core:empty}) are transcribed in full.  The Tarski
constructor, the core inside every universe and the checker-keyed
union at \oga\ are compressed: their steps are named and one case is
worked.  The constructor closure is routine.  For G\"odel's second
theorem at \oga\ the shared machinery is the G\"odel
paper's~\cite{goedel-paper}, and only the part specific to \oga\ is
transcribed here.

Every fact below lives in the locale \isn{oga}, which has no
parameters, unless a different context is named.  The universe is
stated at the original search \isn{pf}.  The core is stated at every
search of the locale \isn{oga\_pf\_search} (as \isn{sfcore}); the
paper's \isn{fcore} is its instance at \isn{pf} (\isn{fcore\_eq}), and
\isn{fcoreT} its instance at the checker search \isn{pfT}.  Without a
subscript, $\Gamma \vdash \varphi$ is derivability in \oga, and
$\snull \vdash \varphi$ is derivability from no hypotheses.

\paragraph{Notation local to this appendix.}
The shared vocabulary (compilation, pairing, the representer, the
omega model, the two searches) is the preamble's.  A function of
replacement takes its argument and a dummy $0$, so $f(m)$ below
abbreviates $\den f(m, 0)$.  We write $p_I$ for the index that
computes the Cantor pairing.  The constructors used below decode as follows:
the empty set $\isn{fempty}$ to $\mathbf S\,\mathbf 0 = \mathbf 0$;
the pair $\isn{fpair}\;m\;n$ to $v_0 = \tofn m \lor v_0 = \tofn n$;
the everything set $\isn{ftop}$ to $\mathbf 0 = \mathbf 0$; the
separation-name $\isn{fname}\;A\;\psi$ to $A(v_0) \land \psi$.  Here
$A(t)$ is the formula that $A$ codes, with $t$ in its slot.  The image
and the union are existentials, and inside their body $v_0$ is the
bound candidate member and $v_1$ the slot.  The image
$\isn{frepl}\;A\;f$ has the body $A(v_0) \land \mathsf{cmp}\,f \cdot
v_0 \cdot 0 = v_1$.  The union $\isn{funion}\;A$ has the body
\[
  \mathrm{ubody}\,A \;=\; A(v_0) \land \mathsf{rrep}\,g_I \cdot
  (\mathsf{cmp}\,p_I \cdot v_0 \cdot v_1),
\]
which says that $A$ holds at the candidate and that the search with
index $g_I$ hits at the pair of the candidate and the slot.  With the
numeral $\tofn x$ in the slot it is written $\mathrm{ubody}_x\,A$
(\isn{ubodyx}).
The search index $g_I$ (\isn{gI}) is an explicit index tree with
$\den{g_I}(u, s) = \den{s_I}(\mathrm{instc}(\pi_1 u, \pi_2 u), s)$
(\isn{gI\_pr2fi}), where $\mathrm{instc}\;m\;x$ is the code of the
membership instance $\isn{fmfml}\;m\;x$, $s_O$ is the locale's
searcher and $s_I$ its index (at \isn{pf}, $\isn{priof}\;s_O$; at
\isn{pfT}, \isn{sfPfTIdxS}).

\subsection{The Tarski constructor}
\label{sec:app-core:tarski}

\begin{thm}[\isn{tarski\_constructor}, \isn{tg\_interpretation};
  classical]
\label{thm:app-tarski}
Let $x$ be any code and $U = \isn{funiv}\;x$.  Then
$\isn{fsetc}\;U$ and $\isn{fcert}\;U$, and the following hold.
\begin{enumerate}
\item $\isn{fmem}\;x\;U$ and $\isn{fmem}\;\isn{fempty}\;U$.
\item If $\isn{fmem}\;m\;U$ and $\isn{fmem}\;n\;U$, then
  $\isn{fmem}\;(\isn{fpair}\;m\;n)\;U$.
\item If $\isn{fmem}\;A\;U$ and $\isn{fcert}\;(\isn{fname}\;A\;\psi)$,
  then $\isn{fmem}\;(\isn{fname}\;A\;\psi)\;U$.
\item If $\isn{fmem}\;A\;U$, $\isn{fcert}\;A$ and $\isn{fslot}\;A$,
  then $\isn{fmem}\;(\isn{pf.funion}\;A)\;U$, and
  $\isn{fmem}\;(\isn{frepl}\;A\;f)\;U$ for every index $f$.
\item If $\isn{fmem}\;A\;U$, then $\isn{fmem}\;(\isn{pf.fpow}\;A)\;U$.
\item If $\isn{fmem}\;A\;U$, $\isn{fmem}\;b\;A$ and $\isn{fcert}\;b$,
  then $\isn{fmem}\;b\;U$.
\item If $\isn{fmem}\;A\;U$, $\isn{fcert}\;A$, $\isn{fcert}\;B$ and
  $\isn{fsub}\;B\;A$, then
  $\isn{fmem}\;(\isn{fname}\;A\;(\mathrm{decode}\,B))\;U$.
\end{enumerate}
Moreover $\isn{fcert}\;A$ implies $\isn{fcert}\;(\isn{pf.funion}\;A)$
(\isn{tg\_union\_cert}) and $\isn{fcert}\;(\isn{frepl}\;A\;f)$
(\isn{tg\_repl\_cert}), and if $\isn{fcert}\;x$ then every $b$ with
$\isn{fmem}\;b\;U$ has $\isn{fcert}\;b$ (\isn{tg\_univ\_hered}).
\end{thm}

This is \cref{thm:tarski}.  The appendix adds that union and powerset
are those of the original search, and that the certified subset of
clause~7 is $\isn{fcert}\;B$ together with $\isn{fsub}\;B\;A$, the
schematic implication $v_0\;\jnat \vdash B(v_0) \to A(v_0)$.

\paragraph{Proof.}
\begin{enumerate}
\item \emph{The gates} (\isn{fcert\_funion}, \isn{fcert\_frepl}).  This
  is where \textsc{ati} enters the universe.  The argument is the gate
  of Appendix~\ref{sec:app-c-union}, here with the subject schematic
  ($v_1\;\jnat$ in the context); only that difference is shown.  Let
  $A$ be certified and work under the context $\{v_1\;\jnat,
  v_0\;\jnat\}$: the slot and the candidate are natural numbers.  The
  first conjunct of $\mathrm{ubody}\,A$ is decided by
  $\isn{fcert}\;A$, weakened to the larger context, and the search
  formula by \isn{rrep\_decided\_gen}, now at an open argument.  The
  gate's chain (a beta head step, \isn{ir\_allI\_open}, then
  \isn{ir\_allTI}) gives the decidedness of $\forall
  \lambda.\,\neg\,\mathrm{ubody}\,A$ under $v_0\;\jnat$, and negation
  preserves decidedness.  That is $\isn{fcert}\;(\isn{pf.funion}\;A)$.
  The replacement gate is the same argument with the equation
  $\mathsf{cmp}\,f \cdot v_0 \cdot 0 = v_1$, decided by
  \isn{ir\_cmp\_matrix\_bool}, in place of the search formula.  Every
  other step of this proof is about codes, at the level of HOL.
\item \emph{The generation relation.}  $\isn{uderiv}\;x$ is the
  inductive relation with nine rules: the seed $x$; the empty set;
  pairs; certified separation-names of a generated code; the union and
  every image of a generated code that is certified and single-slot;
  the powerset of a generated code; certified affirmed members of a
  generated code; and certified subset-names of a generated certified
  code.  \emph{Hereditary certification} (\isn{uderiv\_fcert}) is a
  rule induction on $\isn{uderiv}\;x\;b$ with motive: if
  $\isn{fcert}\;x$ then $\isn{fcert}\;b$.  The seed is the hypothesis.
  The empty set and pairs close by \isn{fcert\_fempty} and
  \isn{fcert\_fpair}.  The separation, transitivity and subset rules
  carry certification in their premises (the subset rule through
  \isn{fcert\_fname}).  Union and image close by step~1, and powerset
  by \isn{pf.fcert\_fpow}.
\item \emph{A checker for the generation relation.}  A certificate
  list $Z$ is a list of entries, each naming a subject, a rule tag from
  $0$ to $8$ and, for the gated rules, earlier subjects of the list and
  numeric certificates.  Those certificates are checked by primitive
  recursive tests: \isn{certchk} accepts coded derivations of
  certification, affirmed membership or the subset implication, and is
  sound and complete for each (\isn{certchk\_fcert},
  \isn{fcert\_certchk}, and their companions); \isn{fslotc} decides
  single-slotness (\isn{fslotc\_correct}); for replacement the
  compilation certificate of the index is checked (\isn{ccert\_sound},
  \isn{ccert\_complete}).  $\isn{udl}\;x\;Z$ holds when every entry
  passes the one-entry test $\isn{udt}\;x$ against the tail of the
  list behind it.  Soundness (\isn{udl\_sound}) is an induction on $Z$:
  every subject of a valid list is generated.  Completeness
  (\isn{udl\_complete}) is a rule induction on $\isn{uderiv}$: every
  generated code is the subject of a valid list, built by appending
  the premises' lists (\isn{udl\_append}) and using that the test is
  monotone in the tail (\isn{udt\_mono}).  The checker is primitive
  recursive (\isn{n2pr\_udlI}).
\item \emph{The universe as one code.}  This step exhibits the second
  technique of the subsection: a universe presented as the hit-set of
  a primitive recursive checker of coded meta-level derivations.  The
  index $\isn{uI}\;x$ computes ``$w$ decodes to a valid certificate
  list from the seed $x$ that names $b$ as a subject''
  (\isn{pr2fi\_uI}), and
  $\isn{funiv}\;x = \isn{frset}\;(\isn{uI}\;x)$, the search set of
  \cref{sec:fset:diag}.  Its membership instance at $b$ is
  $\neg\forall w.\ \mathsf{cmp}\,(\isn{uI}\;x) \cdot \tofn b \cdot w =
  0$.  \isn{fsetc\_frset} and \isn{fcert\_frset} give the set
  discipline and the certificate.  Introduction (\isn{fmem\_funivI}):
  for a generated $b$, \isn{udl\_complete} gives a list $Z$, so the
  matrix hits at the code of $Z$, and \isn{rmatG\_hitI} derives the
  membership.  Elimination (\isn{fmem\_funivE}): an affirmed membership
  is true in $\Mw$ by \isn{omega\_sound}; inverting the value of the
  negated universal yields a hit (\isn{fmem\_frset\_hit}), and the hit
  decodes to a valid list, whose subject is generated by
  \isn{udl\_sound}.
\item \emph{The clauses.}  Each clause is \isn{fmem\_funivI} applied to
  the matching rule of $\isn{uderiv}$, whose premises come from
  \isn{fmem\_funivE} applied to the clause's hypotheses
  (\isn{funiv\_pair} through \isn{funiv\_sub}).  The final sentence is
  \isn{uderiv\_fcert} through \isn{fmem\_funivE}.
\end{enumerate}

\paragraph{The extent of a universe} (\isn{funiv\_extent},
\isn{funiv\_extent\_cert}, \isn{funiv\_extent\_set},
\isn{funiv\_mem\_funiv}, \isn{funiv\_self\_mem}; classical; theory
\isn{SF\_Univ}).  This is \cref{thm:funiv-extent}.  For every $x$ and
every certified $b$: $\Vall$ is generated (\isn{fc\_uderiv\_ftop},
Appendix~\ref{sec:app-core:inside}), $b$ is an affirmed member of
$\Vall$ (\isn{fmem\_ftop}, with no premise), so the transitivity rule
generates $b$, and \isn{fmem\_funivI} makes it an affirmed member of
$\isn{funiv}\;x$.  Conversely, if $x$ is certified, every affirmed
member is certified (\isn{tg\_univ\_hered}).  For every seed, the rule
induction with the motive ``$b = x$ or $b$ is certified'' goes through
case by case, since every rule other than the seed's concludes a
certified code (\isn{uderiv\_cert\_or\_seed}), and \isn{fmem\_funivE}
turns an affirmed member into a generated one.  The universe code is
certified with no hypothesis (\isn{fcert\_funiv}), so it is generated
in every universe, its own included.

\subsection{The constructor closure}
\label{sec:app-core:closure}

\begin{thm}[\isn{funiv\_g\_fcert}, \isn{fmem\_fpair\_iff},
  \isn{funiv\_g\_trans\_pair}, \isn{funiv\_g\_repl\_not\_trans};
  classical]
\label{thm:app-closure}
$\isn{funiv\_g}$ is the inductive collection with the rules
\isn{fg\_empty}, \isn{fg\_pair}, \isn{fg\_union} (at \isn{pf}),
\isn{fg\_repl} (any index, no guard) and \isn{fg\_pow} (at \isn{pf}).
Every code in it is certified, and
\[
  \isn{fmem}\;b\;(\isn{fpair}\;m\;n) \leftrightarrow b = m \lor b = n.
\]
Let $f_4 =
\isn{frepl}\;(\isn{fpair}\;\isn{fempty}\;\isn{fempty})\;(\isn{rga.cidx}\;\isn{ftop})$,
the image of $\{\emptyset\}$ under the constant map with value
$\Vall$ (\isn{fc\_f4w}).  Then $\isn{funiv\_g}\;f_4$,
$\isn{fmem}\;\isn{ftop}\;f_4$ and not $\isn{funiv\_g}\;\isn{ftop}$.
\end{thm}

This is \cref{thm:closure}, unchanged.

\paragraph{Proof.}
Certification is an induction on $\isn{funiv\_g}$ with one
certification lemma per rule, the gates of
Appendix~\ref{sec:app-core:tarski} at union and image.  For the pair, if $b$
is neither $m$ nor $n$, the pair denies $b$ (\isn{fpair\_denied}), and
an affirmed and denied membership would contradict consistency
(\isn{fmem\_fnonmem\_excl}); this is \isn{fmem\_fpair\_cases}.  The
everything set is an affirmed member of $f_4$ by \isn{fmem\_freplI} at
the affirmed member $\emptyset$ of $\{\emptyset\}$, since
$\den{\isn{rga.cidx}\;\isn{ftop}}$ is constant (\isn{pr2fi\_cidx};
\isn{fc\_f4w\_mem}).  That $\Vall$ is not in the closure is
code-shape inversion (\isn{funiv\_g\_not\_ftop}), the technique
exhibited in Appendix~\ref{sec:app-core:trilemma}: $\Vall$ decodes to the
equation $\mathbf 0 = \mathbf 0$, and no rule of $\isn{funiv\_g}$
produces a code that decodes to an equation of that shape.

\subsection{The transitive core}
\label{sec:app-core:core}

\paragraph{The definitions.}  The definitions below are those at the
original search; at the checker search they are the same with
\isn{pfT.funion} for \isn{pf.funion}.  The successor is
$\isn{fc\_suc}\;x = \isn{pf.funion}\;(\isn{fpair}\;x\;(\isn{fpair}\;x\;x))$,
the union $\bigcup\{x, \{x\}\}$.  The von Neumann numerals are
$\isn{fc\_vn}\;0 = \isn{fempty}$ and $\isn{fc\_vn}\;(n+1) =
\isn{fc\_suc}\;(\isn{fc\_vn}\;n)$.  An index $v_I$ computes the
numeral map when $\den{v_I}(n, 0) = \isn{fc\_vn}\;n$ for every $n$
($\isn{fomega\_idx}\;v_I$), and then $\isn{fomega}\;v_I =
\isn{frepl}\;\isn{ftop}\;v_I$ is the image of the everything set under
it.  The transitive core $\isn{fcore}$ is the inductive collection
with five rules:
\begin{itemize}
\item \isn{fc\_empty}: $\isn{fcore}\;\isn{fempty}$;
\item \isn{fc\_pair}: $\isn{fcore}\;m$ and $\isn{fcore}\;n$ give
  $\isn{fcore}\;(\isn{fpair}\;m\;n)$;
\item \isn{fc\_union}: $\isn{fcore}\;A$ gives
  $\isn{fcore}\;(\isn{pf.funion}\;A)$;
\item \isn{fc\_repl}: $\isn{fcore}\;A$, together with
  $\isn{fcore}\;(f(m))$ for every $m$ with $\isn{fmem}\;m\;A$, gives
  $\isn{fcore}\;(\isn{frepl}\;A\;f)$; and
\item \isn{fc\_omega}: $\isn{fomega\_idx}\;v_I$ gives
  $\isn{fcore}\;(\isn{fomega}\;v_I)$.
\end{itemize}

\begin{thm}[\isn{fcore\_fcert}, \isn{fcore\_fslot}, \isn{fcore\_fsetc},
  \isn{fcore\_omega\_complete}, \isn{fcore\_fmem\_iff\_omv},
  \isn{fcore\_trans}, \isn{fcore\_mem\_induct}; classical]
\label{thm:app-core}
Let $\isn{fcore}\;A$.  Then $\isn{fcert}\;A$, $\isn{fslot}\;A$ and
$\isn{fsetc}\;A$, and:
\begin{enumerate}
\item \emph{omega-completeness}: if
  $\mathrm{val}_\omega(\isn{fmfml}\;A\;m) = \ctrue$, then
  $\isn{fmem}\;m\;A$; so $\isn{fmem}\;m\;A \leftrightarrow
  \mathrm{val}_\omega(\isn{fmfml}\;A\;m) = \ctrue$;
\item \emph{transitivity}: if $\isn{fmem}\;m\;A$, then
  $\isn{fcore}\;m$;
\item \emph{$\in$-induction}: if every core $B$ for which $P\,m$ holds
  at every $m$ with $\isn{fmem}\;m\;B$ satisfies $P\,B$, then $P\,A$.
  Consequently: if $x \in S$ and every element of $S$ is a core code,
  then some $y \in S$ has no affirmed member in $S$
  (\isn{fcore\_mem\_minimal}); there is no $g$ with
  $\isn{fcore}\;(g\,0)$ and $\isn{fmem}\;(g\,(n+1))\;(g\,n)$ for every
  $n$ (\isn{fcore\_no\_descending\_chain}); and not
  $\isn{fmem}\;A\;A$ (\isn{fcore\_not\_self\_mem});
\item \emph{the constructors' members}: $\isn{fmem}\;x\;(\isn{pf.funion}\;A)
  \leftrightarrow \exists n.\ \isn{fmem}\;n\;A \land \isn{fmem}\;x\;n$
  (\isn{fcore\_funion\_mem\_iff}), and
  $\isn{fmem}\;x\;(\isn{frepl}\;A\;f) \leftrightarrow \exists n.\
  \isn{fmem}\;n\;A \land f(n) = x$ (\isn{fcore\_frepl\_mem\_iff}).
\end{enumerate}
If $\isn{fomega\_idx}\;v_I$, then $\isn{fmem}\;x\;(\isn{fomega}\;v_I)
\leftrightarrow \exists n.\ x = \isn{fc\_vn}\;n$
(\isn{fomega\_mem\_iff}).  The witness $f_4$ of
\cref{thm:app-closure} is not a core code (\isn{fcore\_not\_f4w}).
\end{thm}

This is \cref{thm:core}.  The appendix adds that the induction
premise of clause~3 ranges over every affirmed member of $B$, which
is a core code anyway by clause~2.  The $\Sigma_1$ reading of
clause~1 is \isn{fcore\_s1fm} and \isn{fcore\_s1fm\_inst} (theory
\isn{SF\_Sigma1}): by induction over the core, every core code's
membership formula, and each of its numeral instances, lies in the
class \isn{s1fm} generated from equations of terms built by variables,
zero, successor and compiled primitive recursive functions, and from
searches over a primitive recursive matrix, by conjunction,
disjunction and the existential quantifier; the guard of replacement
plays no syntactic role.

\paragraph{Proof.}
The proof has seven steps.  Steps A to C are the omega-completeness
of clause~1; the technique they exhibit, omega-completeness by
induction on an inductive class with each existential discharged by
a witness in $\Mw$, appears nowhere else in this appendix.  Steps E
and F exhibit the second technique: ranks replaced by an inductive
hereditary predicate, whose induction rule is $\in$-induction.
Certification, single-slotness and the set discipline are routine:
\isn{fcore\_fcert} is one certification lemma per rule
(Appendix~\ref{sec:app-core:tarski}, step~1), \isn{fcore\_fslot} a syntactic
free-variable computation, and \isn{fcore\_fsetc} uses
\isn{pf.fsetc\_funion}, \isn{fsetc\_frepl} and \isn{fsetc\_fomega}.
\begin{enumerate}
\item[A.] \emph{The search cell} (\isn{fc\_search\_omv\_fmem}).  Suppose
  the search conjunct at $m, x$ is true in $\Mw$:
  $\mathrm{val}_\omega(\mathsf{rrep}\,g_I \cdot (\mathsf{cmp}\,p_I
  \cdot \tofn m \cdot \tofn x)) = \ctrue$.  Let $v = \langle m,
  x\rangle$.  A compiled term has the value of its function at numeral
  arguments (\isn{fc\_omv\_cmp}: \oga\ derives the numeral equation,
  \isn{oga\_cmp\_eq\_num}, and soundness transfers it), so the argument
  has value $v$.  Value replacement (\isn{ovcr\_appI},
  \isn{ovcr\_swap}, \isn{omv\_vcr\_ex}) makes $\mathsf{rrep}\,g_I \cdot
  \tofn v$ true in $\Mw$.  Inverting the value of the negated universal
  (\isn{rrep\_omv\_hit}) gives a stage $i$ with $\den{g_I}(v, i) \neq
  0$.  \isn{rrep\_hitI} turns the hit into a derivation $\snull \vdash
  \mathsf{rrep}\,g_I \cdot \tofn v$.  \oga\ derives $\tofn v =
  \mathsf{cmp}\,p_I \cdot \tofn m \cdot \tofn x$, and Leibniz's rule
  (\isn{ir\_eq\_subs}) moves the derivation onto the search conjunct.
  \isn{pf.search\_hitE} turns a derivation of the search formula into a
  hit of the searcher at $\mathrm{instc}\;m\;x$, and \isn{sfPfO\_iff}
  turns that hit into $\snull \vdash \isn{fmfml}\;m\;x$, which is
  $\isn{fmem}\;x\;m$.  No value of the original search's index is read: the
  route passes through a derivation.
\item[B.] \emph{The union cell} (\isn{fc\_union\_omv\_wit}).  Suppose
  $\isn{fslot}\;A$ and $\mathrm{val}_\omega(\isn{fmfml}\;(\isn{pf.funion}\;A)\;x)
  = \ctrue$.  The instance is $\neg\forall\lambda.\,\neg\,\mathrm{ubody}_x
  A$, with the body at $x$ (\isn{pf.funion\_inst'}).  A true negated
  universal has a false instance (\isn{omv\_not\_all\_witness}): some
  $n$ has $(\lambda.\,\neg\,\mathrm{ubody}_x A) \cdot \tofn n$ false in
  $\Mw$.  Beta inversion (\isn{omv\_app\_inv}, \isn{omh\_lam\_inv}) and
  the single-slot substitution identity (\isn{bsub\_slot\_only}: the
  formula of $A$ at $\tofn n$ is $\isn{fmfml}\;A\;n$) make
  $\neg(\isn{fmfml}\;A\;n \land S)$ false, with $S$ the search conjunct
  at $n, x$.  Negation inversion (\isn{omv\_not\_inv}) makes the
  conjunction true, and \isn{pf.omv\_conj\_split} separates
  $\mathrm{val}_\omega(\isn{fmfml}\;A\;n) = \ctrue$ from
  $\mathrm{val}_\omega(S) = \ctrue$.  Step A on $S$ gives
  $\isn{fmem}\;x\;n$.  So some $n$ has $\isn{fmfml}\;A\;n$ true in
  $\Mw$ and $\isn{fmem}\;x\;n$.  The image cell
  \isn{fc\_repl\_omv\_wit} has the same shape, with the equation
  $\mathsf{cmp}\,f \cdot \tofn n \cdot 0 = \tofn x$ in place of $S$.
  Inverting the equation's value (\isn{omv\_eq\_inv}, \isn{omv\_num\_inv},
  \isn{omv\_unique} with \isn{fc\_omv\_cmp}) gives $f(n) = x$.
\item[C.] \emph{Omega-completeness} (\isn{fcore\_omega\_complete}).
  Rule induction on $\isn{fcore}\;A$, for arbitrary $m$, with motive:
  \emph{for every $m$, if $\mathrm{val}_\omega(\isn{fmfml}\;A\;m) =
  \ctrue$, then $\isn{fmem}\;m\;A$.}
  \begin{itemize}
  \item \isn{fc\_union} (the hardest case).  By step~B, with
    \isn{fcore\_fslot}, some $n$ has $\isn{fmfml}\;A\;n$ true in $\Mw$
    and $\isn{fmem}\;m\;n$.  The induction hypothesis at $n$ gives
    $\isn{fmem}\;n\;A$.  From an affirmed member $n$ of $A$ and an
    affirmed member $m$ of $n$, \isn{pf.fmem\_funionI} gives
    $\isn{fmem}\;m\;(\isn{pf.funion}\;A)$.  This is the case that
    \cref{sec:universes:core} describes in prose: the only universal in
    sight is the search formula, and its truth in $\Mw$ already supplies
    a finite hit, so no positive universal is ever proved.
  \item \isn{fc\_empty}: the instance $\mathbf S\,\mathbf 0 = \mathbf
    0$ is false in $\Mw$ (\isn{omv\_eqI}, \isn{omv\_sucI},
    \isn{omv\_0I}), and uniqueness of values contradicts the hypothesis.
  \item \isn{fc\_pair}: the instance is $\tofn m = \tofn a \lor \tofn m
    = \tofn b$; \isn{omv\_or\_inv} and \isn{fc\_omv\_numeq} give $m =
    a$ or $m = b$, closed by \isn{fmem\_fpairI1} or \isn{fmem\_fpairI2}.
  \item \isn{fc\_repl}: \isn{fc\_repl\_omv\_wit} gives $n$ with
    $\isn{fmfml}\;A\;n$ true in $\Mw$ and $f(n) = m$; the induction
    hypothesis gives $\isn{fmem}\;n\;A$, and \isn{fmem\_freplI} closes.
    The guard is not used.
  \item \isn{fc\_omega}: \isn{fomega\_omv\_memE} gives $n$ with
    $\den{v_I}(n, 0) = m$, and \isn{fmem\_freplI} closes at the
    affirmed member $n$ of $\Vall$ (\isn{fmem\_ftop}).  The index
    hypothesis is not used.
  \end{itemize}
  The converse in \isn{fcore\_fmem\_iff\_omv} is soundness
  (\isn{fc\_fmem\_omv}).
\item[D.] \emph{The constructors' members.}  For
  \isn{fcore\_funion\_memE}: from $\isn{fmem}\;x\;(\isn{pf.funion}\;A)$,
  soundness gives truth in $\Mw$, step~B a witness $n$ with
  $\isn{fmfml}\;A\;n$ true and $\isn{fmem}\;x\;n$, and step~C at $A$
  turns the first into $\isn{fmem}\;n\;A$.  \isn{fcore\_frepl\_memE} is
  the same with the image cell.  With the introductions
  \isn{pf.fmem\_funionI} and \isn{fmem\_freplI} these are clause~4.
  \isn{fomega\_mem\_iff} is the image case at the domain $\Vall$, where
  the index hypothesis now identifies the images as numerals.
\item[E.] \emph{Transitivity without ranks.}  The hereditary core
  $\isn{fc\_hered}$ is inductive with the one rule \isn{fc\_heredI}:
  if $\isn{fcore}\;A$ and every affirmed member of $A$ is in
  $\isn{fc\_hered}$, then $A$ is.  \isn{fcore\_hered} is a rule
  induction on $\isn{fcore}\;A$ with motive $\isn{fc\_hered}\;A$.
  \begin{itemize}
  \item \isn{fc\_repl}, where the guard is used: an affirmed member $x$
    of the image is $f(n)$ for an affirmed member $n$ of $A$ (step~D),
    and the induction hypothesis attached to the guard premise says
    that every such image is hereditary.  Without the guard this case
    fails, and the witness $f_4$ of \cref{thm:app-closure} shows that
    it must.
  \item \isn{fc\_union}: an affirmed member $x$ of $\bigcup A$ has, by
    step~D, an affirmed member $n$ of $A$ with $\isn{fmem}\;x\;n$; two
    uses of \isn{fc\_hered\_mem} ($A$ hereditary, so $n$ is, so $x$ is)
    close.
  \item \isn{fc\_empty}: there is no affirmed member
    (\isn{fc\_fmem\_fempty\_False}, from \isn{fempty\_denied} and
    consistency).  \isn{fc\_pair}: the affirmed members are the two
    components (\isn{fmem\_fpair\_cases}), hereditary by induction.
    \isn{fc\_omega}: the members are numerals (\isn{fomega\_mem\_iff}),
    hereditary by \isn{fc\_hered\_vn}, an induction on $n$ through
    \isn{fc\_hered\_suc}.
  \end{itemize}
  \isn{fcore\_trans} follows from \isn{fc\_hered\_mem} and
  \isn{fc\_hered\_core}.
\item[F.] \emph{$\in$-induction} (\isn{fcore\_mem\_induct}).  Convert
  $\isn{fcore}\;A$ into $\isn{fc\_hered}\;A$ (step~E) and induct on
  $\isn{fc\_hered}$ with motive $P\,B$.  Its single case supplies
  $\isn{fcore}\;B$ and $P$ at every affirmed member of $B$, which is
  the step hypothesis.  Each corollary is one instance of $P$:
  \isn{fcore\_not\_self\_mem} at $P\,B := \neg\,\isn{fmem}\;B\;B$;
  \isn{fcore\_no\_descending\_chain} at $P\,B := \forall k.\ B \neq
  g\,k$, then $B := g\,0$; \isn{fcore\_mem\_minimal} by contradiction
  at $P\,B := B \notin S$.
\item[G.] \emph{The witness is not core} (\isn{fcore\_not\_f4w}).  No
  core code is $\Vall$ (\isn{fcore\_ne\_ftop}, code shape as in
  Appendix~\ref{sec:app-core:trilemma}).  Since $\Vall$ is an affirmed member
  of $f_4$ (\isn{fc\_f4w\_mem}), \isn{fcore\_trans} would put $\Vall$
  in the core.
\end{enumerate}

\paragraph{The core's fictions.}
\begin{thm}[\isn{fcert\_omv\_valued}, \isn{fcore\_omv\_valued},
  \isn{fcore\_fict\_omega\_false}, \isn{fcore\_fict\_iff}; classical]
\label{thm:app-core-fict}
If $\isn{fcert}\;A$, then $\isn{fmfml}\;A\;m$ has a value in $\Mw$ for
every $m$; in particular this holds if $\isn{fcore}\;A$.  If
$\isn{fcore}\;A$ and $\isn{ffictmem}\;m\;A$, then
$\mathrm{val}_\omega(\isn{fmfml}\;A\;m) = \cfalse$.  If $\isn{fcore}\;A$,
then $\isn{ffictmem}\;m\;A$ holds exactly when
$\mathrm{val}_\omega(\neg\,\isn{fmfml}\;A\;m) = \ctrue$ and $\snull
\not\vdash \neg\,\isn{fmfml}\;A\;m$.
\end{thm}

This is \cref{thm:core-fict}.

\paragraph{The argument.}  The theorem combines the facts above with
soundness; its steps are these.
\begin{enumerate}
\item \emph{A value in $\Mw$.}  A certified code's formula is decided at
  an open member, so each instance $\isn{fmfml}\;A\;m$ is decided in
  \oga: \oga\ derives its disjunction with its negation.  Soundness for
  $\Mw$ makes that disjunction true, and a true disjunction has a true
  disjunct, so the instance has a value.
\item \emph{Fictions are false.}  A fictional membership is not
  affirmed.  Were its instance true in $\Mw$, clause~1 of
  \cref{thm:app-core} would affirm it.  It has a value by step~1, so
  the value is false.
\item \emph{The characterization.}  If the membership is fictional,
  its instance is false in $\Mw$ by step~2, so the denial is true, and
  \oga\ does not derive the denial, by the definition of a fiction.
  Conversely, if the denial is true in $\Mw$ and not derived, the
  membership is not affirmed, since an affirmation would be true in
  $\Mw$ (\isn{omega\_sound}) against the true denial
  (\isn{omv\_unique}), and it is not denied.  It is valued by
  \isn{fcore\_fsetc}, so it is fictional.
\end{enumerate}

\subsection{The trilemma}
\label{sec:app-core:trilemma}

Write $\{\emptyset\}$ for $\isn{fpair}\;\isn{fempty}\;\isn{fempty}$
and, for an index $f$, let $\mathrm{T}_f = \mathbf A \cdot
\mathsf{rrep}\,f$ be its totality universal: at every argument, some
stage of $f$ returns a nonzero value.  The witness is
the separation-name $\isn{fc\_sepw}\;f =
\isn{fname}\;\{\emptyset\}\;\mathrm T_f$.

\begin{thm}[\isn{fcore\_not\_pow\_member}, \isn{fc\_trilemma};
  classical]
\label{thm:app-trilemma}
The following hold, at the original search.  At the checker search
the third clause is \isn{fcT\_trilemma}, and at every search of the
locale it is \isn{sfc\_trilemma}.
\begin{enumerate}
\item If $\isn{fcore}\;C$, then $C \neq \isn{fname}\;A\;\psi$ for all
  $A, \psi$ (\isn{fcore\_not\_fname}).  If $\isn{fcore}\;b$, then not
  $\isn{fmem}\;b\;(\isn{pf.fpow}\;A)$, for every $A$.
\item $\isn{fcert}\;(\isn{fc\_sepw}\;f)$ and
  $\isn{fmem}\;(\isn{fc\_sepw}\;f)\;(\isn{pf.fpow}\;\{\emptyset\})$,
  for every $f$ (\isn{fcert\_fc\_sepw}, \isn{fc\_sepw\_pow}).  If
  $\snull \not\vdash \mathrm T_f$ and $\snull \not\vdash \neg\mathrm
  T_f$, then $\isn{ffictmem}\;\isn{fempty}\;(\isn{fc\_sepw}\;f)$
  (\isn{fc\_sepw\_fict0}).  Some $f$ has $\snull \not\vdash \mathrm
  T_f$ and $\snull \not\vdash \neg\mathrm T_f$
  (\isn{fc\_undecided\_ex}).
\item Let $K$ be any predicate on codes with $K\,\{\emptyset\}$, with
  $K\,A \Rightarrow K\,(\isn{pf.fpow}\;A)$, and with $K\,A \land
  \isn{fmem}\;m\;A \Rightarrow K\,m$.  Then some $A$ and $m$ have
  $K\,A$ and $\isn{ffictmem}\;m\;A$
  (\isn{fc\_no\_transitive\_pow\_fictionfree} is the negated form).
\end{enumerate}
\end{thm}

This is \cref{thm:trilemma}, with its witness and the hypotheses on
$K$ as the mechanization states them.

\paragraph{Proof.}
\begin{enumerate}
\item \emph{Code shape} (\isn{fcore\_not\_fname}).  This step exhibits
  code-shape inversion, which Appendix~\ref{sec:app-core:closure},
  Appendix~\ref{sec:app-core:core} (step~G) and Appendix~\ref{sec:app-zf} invoke by
  name.  Suppose $\isn{fcore}\;C$ and $C = \isn{fname}\;A\;\psi$.  Then
  $\mathrm{decode}\,C$ is the conjunction $A(v_0) \land \psi$, which
  unfolds to a negated disjunction $\neg(\neg\cdot \lor \neg\cdot)$.
  Case analysis on $\isn{fcore}\;C$ (\isn{fcore.cases}) lists the
  possible shapes.  The empty set decodes to an equation, a pair to a
  disjunction, and a union, an image or $\omega$ to a negated
  application $\neg(\mathbf A \cdot \lambda\ldots)$, the form of an
  existential.  None is a negated disjunction.  The decode equations
  (\isn{fempty\_decode}, \isn{fpair\_decode}, \isn{funion\_decode},
  \isn{frepl\_decode}, \isn{fomega\_def}) and the definitions of the
  connectives close each case by simplification.
\item \emph{No core code is a powerset member}
  (\isn{fcore\_not\_pow\_member}).  An affirmed member $b$ of
  $\isn{pf.fpow}\;A$ passes the powerset's shape test
  (\isn{pf.fmem\_fpow\_shape}, \isn{shp\_eq\_1\_iff}), so it is
  $\isn{andc}\;\godelnum{\mathrm{decode}\,A}\;k$, which is
  $\isn{fname}\;A\;(\mathrm{decode}\,k)$ (\isn{andc\_fname}).  Step~1
  excludes it.
\item \emph{The witness is a certified name} (\isn{fcert\_fc\_sepw},
  \isn{fc\_sepw\_pow}).  The formula of $\isn{fc\_sepw}\;f$ is the
  pair's formula conjoined with $\mathrm T_f$.  The first conjunct is
  decided at the open subject (\isn{fcert\_fpair}).  The second is
  decided by \isn{totality\_decided}, which is \textsc{ati} applied to
  a totality universal over a primitive recursive matrix, weakened to
  the context.  \isn{ir\_andTI} combines them.  A certified name over
  $\{\emptyset\}$ is a powerset member (\isn{pow\_member\_is\_fname},
  which is \isn{pf.fname\_fpowI}).
\item \emph{Its member $\emptyset$ is fictional} (\isn{fc\_sepw\_fict0}).
  The instance at $\emptyset$ is $(\tofn\emptyset = \tofn\emptyset \lor
  \tofn\emptyset = \tofn\emptyset) \land \mathrm T_f$.  Its value is
  the meet of the top element with the atom of $\mathrm T_f$
  (\isn{fpair\_value}, \isn{feval\_and}, \isn{feval\_totality\_fict}),
  so it is valued.  The fiction then follows by the C1
  characterization (\isn{c1\_characterisation}), exhibited in
  Appendix~\ref{sec:app-certified} at the diagonal set
  (\isn{fdiag\_fict0}): a valued well-formed formula is derivable
  exactly when its value is true at every admissible valuation.
  Applied to the instance and to $\mathrm T_f$, with \isn{feval\_neg}
  for the negations, it shows that the instance is derivable exactly
  when $\mathrm T_f$ is, and refutable exactly when $\mathrm T_f$ is.
  The two hypotheses exclude both.
\item \emph{A totality universal that \oga\ neither proves nor refutes
  exists} (\isn{fc\_undecided\_ex}; the Isabelle name's ``undecided''
  means neither derived nor refuted, not the status of
  \cref{sec:bg:frame}).  It is read off
  \isn{oga\_totality\_fict\_uncond} (\cref{thm:boundary};
  Appendix~\ref{sec:app-certified}): some totality universal is a fiction,
  that is, valued and neither derivable nor refutable.
\item \emph{The trilemma} (\isn{fc\_trilemma}).  Take $f$ from step~5.
  $K$ contains $\{\emptyset\}$, hence $\isn{pf.fpow}\;\{\emptyset\}$,
  hence, by transitivity at the affirmed member of step~3,
  $\isn{fc\_sepw}\;f$.  Step~4 gives its fictional member $\emptyset$.
\end{enumerate}

\paragraph{The remark after the trilemma (argued).}  The remark after
\cref{thm:trilemma} says that the witness's fiction can be true in
$\Mw$.  The $f$ of \isn{oga\_totality\_fict\_true\_univ} (the family
$\isn{rga.gfam}\;x$ at a point $x$ outside the diagonal halting set)
has $\mathrm T_f$ a fiction, true in $\Mw$ and underivable.  A
fiction is neither derivable nor refutable, so this $f$ meets both
hypotheses of \isn{fc\_sepw\_fict0}.  The instance at $\emptyset$ is
the conjunction of the pair's instance, affirmed by
\isn{fmem\_fpairI1} and so true in $\Mw$ by \isn{oga.omega\_sound},
with $\mathrm T_f$, so it is true in $\Mw$.  Only this combination is
unnamed; it is a remark, argued from the mechanized facts.

\subsection{The core inside every universe}
\label{sec:app-core:inside}

\begin{thm}[\isn{fc\_uderiv\_ftop}, \isn{fcore\_uderiv},
  \isn{fcore\_funiv}; classical]
\label{thm:app-core-funiv}
For every code $x$: $\isn{uderiv}\;x\;\isn{ftop}$, and so
$\isn{fmem}\;\isn{ftop}\;(\isn{funiv}\;x)$ by \isn{fmem\_funivI}.  If
$\isn{fcore}\;A$, then $\isn{uderiv}\;x\;A$ and
$\isn{fmem}\;A\;(\isn{funiv}\;x)$.
\end{thm}

This is \cref{thm:core-funiv}.  The statement that $\Vall$ is an
affirmed member of every universe has no single name; it is
\isn{fmem\_funivI} applied to \isn{fc\_uderiv\_ftop}.  The
induction of step~2 below is not needed for the theorem: every core
code is certified (\isn{fcore\_fcert}), and every certified code is
generated in every universe by the route of step~1 followed by the
transitivity rule, as in the extent paragraph of
Appendix~\ref{sec:app-core:tarski}.

\paragraph{Proof.}
\begin{enumerate}
\item \emph{$\Vall$ is generated} (\isn{fc\_uderiv\_ftop}).  The code
  $\{\emptyset\}$ is generated (the pair rule applied to the empty-set
  rule), certified and single-slot.  So the image rule admits $f_4$,
  the image of $\{\emptyset\}$ under the constant map with value
  $\Vall$.  $\Vall$ is an affirmed member of $f_4$ (\isn{fc\_f4w\_mem})
  and certified (\isn{fcert\_ftop}), so the transitivity rule admits
  it.
\item \emph{The core is generated} (\isn{fcore\_uderiv}).  Induction on
  $\isn{fcore}\;A$ with motive $\isn{uderiv}\;x\;A$.  The empty set,
  pairs, unions and images close by the matching rules of
  $\isn{uderiv}$, with \isn{fcore\_fcert} and \isn{fcore\_fslot}
  supplying the gates' side conditions.  The $\omega$ case is the image
  rule at the domain $\Vall$, which is generated by step~1.
\item \isn{fcore\_funiv} is \isn{fmem\_funivI} applied to step~2.
\end{enumerate}

\subsection{G\"odel's second theorem at \oga}
\label{sec:app-core:goedel2}

\paragraph{The definitions.}  \oga's checker table is $\isn{chkO} =
\isn{drvChkList} \mathbin{@} [\isn{atiIdx}]$: \rga's list of rule
checks with one cell for \textsc{ati} appended.  Write
$\mathrm{iChk}_{\mathrm O}\;v\;c$ for the compiled checker formula
$\isn{iChkD}\;(\isn{drvChkIdxG}\;\isn{chkO})\;v\;c$, ``$v$ is accepted
as a proof of the formula with code $c$''.  The consistency sentence
is $\ConO = \mathbf A \cdot \lambda.\,\neg\,\mathrm{iChk}_{\mathrm
O}\;v_0\;\godelnum{0 = 1}$ (\isn{ConOGA}).

\begin{thm}[\isn{oga\_goedel2}, \isn{oga\_ConOGA\_open}; classical,
  with the certificate a derivation in \oga]
\label{thm:app-oga-goedel2}
These are theorems of the locale \isn{rga}, where the names carry
the prefix \isn{rga.}, and they state the following.
\begin{enumerate}
\item the table fires at the node with the list $P$ of earlier
  judgments, the context $\Gamma$ and the conclusion $c$ exactly when
  that node is a step of an \oga\ derivation:
  $\den{\isn{drvChkIdxG}\;\isn{chkO}}(\langle\godelnum P,
  \godelnum\Gamma\rangle, \godelnum c) \neq 0 \leftrightarrow
  \isn{oga.derives}\;P\;\Gamma\;c$ (\isn{drvChkO\_fires\_iff});
\item $\snull \not\vdash \ConO$ (\isn{oga\_goedel2});
\item $\Gamma \vdash \ConO\;\jbool$ for every context $\Gamma$ (a
  derivation in \oga; \isn{oga\_ConOGA\_decided});
\item $\snull \not\vdash \neg\ConO$ (\isn{oga\_not\_refutes\_ConOGA}).
\end{enumerate}
\isn{oga\_ConOGA\_open} is the conjunction of 2 to 4 at
$\Gamma = \snull$.
\end{thm}

This is \cref{thm:oga-goedel2}, with the faithfulness of the table
that \cref{sec:universes:negative} states in prose.  In the status
frame, the conjunction \isn{oga\_ConOGA\_open} says that $\ConO$ is a
fiction of \oga.

\paragraph{Proof.}
The shared machinery is transcribed in the G\"odel
paper~\cite{goedel-paper}: the generic theorem
\isn{g2\_con.goedel2\_textbook} and its conditions in the appendix
``The locale layers and the interpretations'' (under ``The conditions
as the development states them'' and ``The layer of each theorem'');
the proof in the appendix ``G\"odel II in full'' (with ``The
assembly''); the generic checker at a table, the shift law and closed
faithfulness in the appendix ``The generic checker's and \iga's
tables'' (under ``Definitions at a table'', ``The shift law'' and
``Closed faithfulness and the facts at \iga's table'').
The generic transformer laws \isn{G\_cut1M\_chk}, \isn{G\_goedelE\_chk},
\isn{G\_exfIdx\_chk\_sf}, \isn{G\_d2M\_chk}, \isn{G\_cut2M\_chk} and
\isn{chkG\_iChkD\_d3SigmaAt} are the ones that paper proves at any
table; \oga's \textsc{ati} cell plays the part that \iga's
ground-induction tag plays there.  What follows is specific to \oga.
\begin{enumerate}
\item \emph{The \textup{\textsc{ati}} cell.}  This step exhibits a citation
  cell that recomputes a premise from a conclusion, the one checker
  technique specific to \oga.  \oga's one rule beyond \rga's is
  \textsc{ati} (\isn{oga.ir\_allTI}): from $\Gamma \vdash \mathbf A
  \cdot \lambda.\,(({\uparrow} u) \cdot v_0)\;\jbool$ infer $\Gamma \vdash
  (\mathbf A \cdot u)\;\jbool$.  The cell $\isn{atiIdx} =
  \isn{citeIdx}\;\isn{atiPay}$ is a one-premise citation in the same
  context.  Its payload sees only the node's conclusion code $c$ and
  the cited conclusion code $c'$.  It reads $u$ off $c$ by two child
  readers (\isn{ati\_kid\_read}).  It checks that the reading is a term
  code, that $c$ is the code of $(\mathbf A \cdot u)\;\jbool$, and that
  $c'$ is the code of the premise, recomputed from $u$ by the code
  formers for application, lift, abstraction and the Boolean judgment
  (\isn{atiPay0\_code}; $u$ is unique in $(\mathbf A \cdot
  u)\;\jbool$).  With the generic citation lemma
  \isn{cite\_rule\_correct}, \isn{ati\_correct} and
  \isn{ati\_fires\_iff} follow: the cell fires at
  $\langle P, \Gamma\rangle, c$ exactly when $c$ is the code of
  $(\mathbf A \cdot u)\;\jbool$ and $P$ contains $\Gamma \vdash
  \mathbf A \cdot \lambda.\,(({\uparrow} u) \cdot v_0)\;\jbool$.
\item \emph{Faithfulness} (\isn{drvChkO\_fires\_iff}).  \rga's
  or-nest of rule checks fires exactly at \rga's steps
  (\isn{drvChk\_fires\_iff}, from the G\"odel paper).  The \textsc{ati}
  cell fires exactly at the \textsc{ati} rule (step~1).
  \isn{oga\_derives\_iffA}, a case analysis on \isn{oga.derives}, joins
  them: the \textsc{ati} case is the \textsc{ati} rule, and every other
  case is a rule of \rga.
\item \emph{The table shift} (\isn{tblShift\_ati}, \isn{tblShift\_O};
  derivations in \rga\ at open codes).  The payload is blind to the
  table, so its reading at an open node is one compiled application to
  the node's conclusion slot (\isn{ir\_atiPay\_read}).  The congruence
  obligation of the generic shift lemma
  \isn{ndFire\_cite\_table\_shift\_read} is then one use of
  \isn{cmp\_argI}.  \isn{tblShift\_orNest} lifts the shift to the
  whole table, with \rga's cells handled by \isn{tblShift\_drvChkList}.
\item \emph{The witnesses.}  \oga\ strips ill-formed hypotheses
  (\isn{oga\_gcalc\_strip}, from \isn{oga.ir\_strip}), so the generic
  calculus applies.  The conditions of
  \isn{g2\_con.goedel2\_textbook}, in the G\"odel paper's names, are
  discharged as follows.  Substitution, well-formedness and
  decidedness of the checker formula are the compiled checker's laws
  at any table (\isn{adi\_subf\_iChkD}, \isn{adi\_wft\_iChkD},
  \isn{adi\_hq\_iChkD}), the last carried into \oga\ by
  \isn{ogc.g\_via2}.  NEC is witnessed by $T(v) =
  \mathrm{cut1M}\;Q\;B \cdot v \cdot v$ for an \oga\ proof $Q$ of
  $\{A\} \vdash B$ (\isn{chkO\_cut1M\_chk}).  D3 is the decided-D3
  transformer at $\godelnum\varphi$ (\isn{chkO\_d3SigmaAt}).  EXPL is
  $\mathrm{goedelE} \cdot u \cdot v$ (\isn{chkO\_goedelE\_chk}).  D1 is
  closed acceptance of a proof's code (\isn{chkO\_proves\_sf}, through
  the gate).  CON is \isn{g2o\_con0}, that is, \isn{OGA\_Sound.oga.consistent},
  which rests on \oga's soundness for $\Mw$.  Each transformer law is a
  derivation in \rga\ at open codes, carried into \oga\ by cut
  transfer: \isn{ogc.g\_via1}, \isn{ogc.g\_via2} and the four-premise
  \isn{oga\_via4} weaken the \rga\ derivation's hypotheses into \oga\
  and cut them away one by one.  The witnesses are \isn{g2\_syn\_oga}
  through \isn{g2\_nec2\_oga}.  The rewrite \isn{g2\_rw\_con\_oga}
  identifies the locale's consistency sentence with $\ConO$, and
  \isn{oga\_goedel2} is \isn{g2O.goedel2\_textbook}.
\item \emph{Decidedness} (\isn{oga\_ConOGA\_decided}).  At the open
  natural $v_0$ the checker verdict is decided in \rga\
  (\isn{adi\_hq\_iChkD} at \isn{cEq01\_N}), so its negation is decided
  (\isn{ConOGA\_inst\_bool}).  The open form of \textsc{ati}
  (\isn{oga.ir\_allTI\_open}) gathers the instances into the
  decidedness of the universal, in any context.  A build-time check
  records that this proof's dependency cone contains
  \isn{ir\_allTI\_open} and no fact of soundness or consistency.
\item \emph{Non-refutation} (\isn{oga\_not\_refutes\_ConOGA}).  Each
  numeral instance $\neg\,\mathrm{iChk}_{\mathrm O}\;\tofn
  n\;\godelnum{0 = 1}$ is derivable in \rga\
  (\isn{ConOGA\_instances\_refuted}).  The verdict is decided, so by
  the disjunction property of decided closed Booleans
  (\isn{ir\_disj\_prop}) \rga\ derives either it or its negation.  An
  accepting verdict at a numeral would be read back, by closed
  faithfulness at the gate (\isn{chkG\_iChkD\_genuine\_proves}), as an
  \oga\ proof of $0 = 1$, which \isn{g2o\_con0} excludes.  So every
  instance is true in $\Mw$, and so is $\ConO$
  (\isn{omv\_all\_of\_instances}; \isn{omv\_ConOGA\_true}).  Soundness
  for $\Mw$ excludes a derivation of $\neg\ConO$.
\end{enumerate}

\subsection{The union of \texorpdfstring{$\{\emptyset\}$}{\{0\}}}
\label{sec:app-core:empty}

This unit is transcribed in full because it exhibits two techniques: a bridge from the denial of a
membership to the consistency sentence through the ex falso
transformer and the open-code law
(Appendix~\ref{sec:app-kripke:conv} reaches it by rewriting a checker
code instead), and the reading of an explicit index tree at an open
code.  The second gives an
unconditional theorem at the checker search.

Write $U_\emptyset$ for $\isn{funion}\;\{\emptyset\}$ at a search of
the locale, $Y_x = \mathsf{cmp}\,p_I \cdot \tofn\emptyset \cdot \tofn
x$ for the search argument at the member $\emptyset$, and
$\mathrm{iChk}_{\mathrm O}$ as in Appendix~\ref{sec:app-core:goedel2}.  The
\emph{open-code law} at $x$ is the hypothesis: for every context
$\Delta$ and term $v$, if $\Delta \vdash_{\rga} v\;\jnat$ and $\Delta
\vdash_{\rga} \mathrm{iChk}_{\mathrm O}\;v\;\godelnum{\mathbf
S\,\mathbf 0 = \mathbf 0}$, then $\Delta \vdash_{\rga}
\mathsf{cmp}\,g_I \cdot \tofn{\langle\emptyset, x\rangle} \cdot v
\neq 0$.

\begin{thm}[The union of $\{\emptyset\}$ at every search; classical]
\label{thm:app-empty-union}
In the locale \isn{oga\_pf\_search}, that is, at every search, and
for every number $x$:
\begin{enumerate}
\item $\snull \not\vdash \isn{fmfml}\;U_\emptyset\;x$
  (\isn{oga\_empty\_union\_not\_affirmed});
\item $\mathrm{val}_\omega(\neg\,\isn{fmfml}\;U_\emptyset\;x) =
  \ctrue \leftrightarrow \snull \not\vdash 0 = 1$
  (\isn{oga\_empty\_union\_denial\_is\_Con}); with \isn{OGA\_Sound.oga.consistent},
  the denial is true in $\Mw$ (\isn{oga\_empty\_union\_denial\_true});
\item under the open-code law at $x$: $\snull \not\vdash
  \neg\,\isn{fmfml}\;U_\emptyset\;x$, and
  $\isn{ffictmem}\;x\;U_\emptyset$
  (\isn{oga\_empty\_union\_undeniable\_of\_law},
  \isn{oga\_empty\_union\_fict\_of\_law}).
\end{enumerate}
\end{thm}

\noindent
The instances of the theorem are also stated in the locale
\isn{oga}.  At the original search they are
\isn{oga\_pf\_union\_not\_affirmed},
\isn{oga\_pf\_union\_denial\_is\_Con} and
\isn{oga\_pf\_union\_undeniable\_of\_law}, with the
fiction under the law as
\isn{pf.oga\_empty\_union\_fict\_of\_law}.  Those at
the checker search include
\isn{oga\_pfT\_union\_denial\_is\_Con},
\isn{oga\_pfT\_union\_undeniable\_of\_law} and
\isn{oga\_pfT\_union\_fict\_of\_law}.

\begin{thm}[\isn{oga\_pfT\_open\_code\_law},
  \isn{oga\_empty\_union\_fict}; classical]
\label{thm:app-empty-union-fict}
At the checker search the open-code law holds at every $x$, with no
hypothesis.  Hence, for every number $x$, $\snull \not\vdash
\neg\,\isn{fmfml}\;(\isn{pfT.funion}\;\{\emptyset\})\;x$
(\isn{oga\_empty\_union\_undeniable}) and
$\isn{ffictmem}\;x\;(\isn{pfT.funion}\;\{\emptyset\})$.
\end{thm}

\paragraph{The core at the checker search.}  The checker search's
core $\isn{fcoreT}$ contains $\isn{pfT.funion}\;\{\emptyset\}$, by the
empty-set, pair and union rules.  At it,
\cref{thm:app-empty-union-fict} gives every membership a fiction
(\isn{fcoreT\_empty\_union\_fict}), clause~2 of
\cref{thm:app-empty-union} its true denial
(\isn{fcoreT\_empty\_union\_denial\_true}), and so $\isn{fcoreT}$ has a
code with a fictional member (\isn{fcoreT\_not\_fiction\_free}).
Together these are \cref{thm:empty-union}.  The appendix adds the
open-code law as the hypothesis of clause~3 and states where it is a
theorem.  At the original search \isn{pf} the law is not proved.

\paragraph{Proof.}
\begin{enumerate}
\item \emph{Not affirmed} (every search).  Suppose \oga\ derives the
  instance at $x$, which is $\neg\forall\lambda.\,\neg\,\mathrm{ubody}_x
  \{\emptyset\}$.  Under the hypotheses $\mathrm{ubody}_x\{\emptyset\}$
  and $v_0\;\jnat$, the first conjunct gives $v_0 = \tofn\emptyset \lor
  v_0 = \tofn\emptyset$, and the second the search formula at $v_0$.
  In either disjunct Leibniz's rule moves the search formula to $v_0 =
  \tofn\emptyset$.  $\Sigma$-elimination (\isn{ogs.sigma\_elim}) yields
  $\snull \vdash \mathsf{rrep}\,g_I \cdot Y_x$.  \isn{search\_hitE}
  turns it into a hit of the searcher at $\mathrm{instc}\;\emptyset\;x
  = \godelnum{\mathbf S\,\mathbf 0 = \mathbf 0}$, and
  \isn{oga\_hit\_iff\_0eq1} into an \oga\ proof of $0 = 1$, against
  \isn{OGA\_Sound.oga.consistent}.
\item \emph{The denial's truth is consistency}
  (\isn{oga\_empty\_union\_denial\_is\_Con}).  ($\Rightarrow$) If \oga\
  derives $0 = 1$, it derives $\mathbf S\,\mathbf 0 = \mathbf 0$, the
  searcher hits at its code (\isn{oga\_hit\_iff\_0eq1}), so the
  membership is derivable (\isn{funion\_memI\_ctx},
  \isn{search\_hitI}) and true in $\Mw$, and the denial is false.
  ($\Leftarrow$, the hard direction) Under consistency the step function
  never hits at $\langle\emptyset, x\rangle$ (\isn{oga\_gI\_empty\_val},
  \isn{oga\_hit\_iff\_0eq1}).  We show that every instance at $\tofn n$
  of the universal $\forall\lambda.\,\neg\,\mathrm{ubody}_x\{\emptyset\}$
  is true in $\Mw$.  If $n \neq \emptyset$, the pair denies $n$
  (\isn{fpair\_denied}), so \oga\ derives $\neg(\isn{fmfml}\;\{\emptyset\}\;n
  \land S)$, which is true by soundness.  If $n = \emptyset$, every
  matrix instance $\mathsf{cmp}\,g_I \cdot Y_x \cdot \tofn i = 0$ is
  derivable in \rga: \isn{cmp\_eq\_num} evaluates $Y_x$ to the numeral
  of $\langle\emptyset, x\rangle$ and the step value to $0$, since
  there is no hit.  So the inner universal is true in $\Mw$
  (\isn{omv\_all\_of\_instances}), the search formula $\mathsf{rrep}\,g_I
  \cdot Y_x$ is false (beta, \isn{omv\_appLam}), and the negated
  conjunction is true.  So the universal is true (\isn{omv\_allT}), the
  membership instance is false, and its denial is true.
  \isn{oga\_empty\_union\_denial\_true} adds \isn{OGA\_Sound.oga.consistent}.
\item \emph{The bridge under the law}
  (\isn{oga\_empty\_union\_undeniable\_of\_law}).  This is the first
  technique of the subsection, a decided case split on the checker's
  verdict followed by the ex falso transformer.  Suppose \oga\ derives
  the denial $d$ of $x \in U_\emptyset$.
  \begin{enumerate}
  \item Double-negation elimination and $\forall$-elimination at
    $\tofn\emptyset$ (\isn{ir\_dnegE}, \isn{g\_allE\_beta}) give
    $\neg(a \land b)$, with $a$ the pair's instance at $\emptyset$ and
    $b = \mathsf{rrep}\,g_I \cdot Y_x$.  The formula $a$ is derivable
    (\isn{fmem\_fpairI1}), so a case split on the disjunction gives
    $\snull \vdash \neg b$.
  \item $b$ head-steps to $\neg Z$ with $Z = \forall\lambda.\,
    (\mathsf{cmp}\,g_I \cdot Y_x \cdot v_0 = 0)$ (\isn{hs\_beta}), so
    $\snull \vdash Z$ (\isn{ir\_conv\_negE}, \isn{ir\_dnegE}).
  \item Work under $G_1 = \{v_0\;\jnat\}$ and let $C =
    \mathrm{iChk}_{\mathrm O}\;v_0\;\godelnum{0 = 1}$.  $C$ is decided
    (\isn{adi\_hq\_iChkD}, carried into \oga\ by \isn{g\_via2}), so
    split on it.  In the case $C$, the ex falso transformer gives $w =
    \mathsf{cmp}\,(\isn{exfIdx}\;\godelnum{\mathbf S\,\mathbf 0 =
    \mathbf 0}) \cdot v_0 \cdot v_0$ with $w\;\jnat$ and
    $\mathrm{iChk}_{\mathrm O}\;w\;\godelnum{\mathbf S\,\mathbf 0 =
    \mathbf 0}$ (\isn{chkO\_exfIdx\_chk\_sf}).  The law gives
    $\mathsf{cmp}\,g_I \cdot \tofn{\langle\emptyset, x\rangle} \cdot w
    \neq 0$.  The universal $Z$ at $w$ gives $\mathsf{cmp}\,g_I \cdot
    Y_x \cdot w = 0$, and the equation $Y_x = \tofn{\langle\emptyset,
    x\rangle}$ (\isn{cmp\_eq\_num}, \isn{cmp\_argI}) turns it into
    $\mathsf{cmp}\,g_I \cdot \tofn{\langle\emptyset, x\rangle} \cdot w =
    0$.  The contradiction yields $\neg C$.  In the case $\neg C$,
    $\neg C$ is the hypothesis.  So $G_1 \vdash \neg C$.
  \item Open $\forall$-introduction (\isn{ir\_allI\_open}) gives
    $\snull \vdash \ConO$, against \isn{oga\_goedel2}
    (\cref{thm:app-oga-goedel2}).
  \end{enumerate}
  \isn{oga\_empty\_union\_fict\_of\_law} adds the value, by
  \isn{fsetc\_funion} at the certified single-slot $\{\emptyset\}$, and
  step~1.
\item \emph{The law at the checker search}
  (\isn{oga\_pfT\_open\_code\_law}).  This is the second technique, the
  reading of an explicit index tree at an open code.
  \begin{enumerate}
  \item \isn{gI\_open\_read}: inside \rga, at a numeral pair $u$ and an
    open natural $v$, $\mathsf{cmp}\,g_I \cdot \tofn u \cdot v =
    \mathsf{cmp}\,s_I \cdot \tofn{\mathrm{instc}(\pi_1 u, \pi_2 u)}
    \cdot v$.  The tree's projections read their arguments
    (\isn{cmpi\_L\_eq}, \isn{cmpi\_R\_eq}), and its closed head, the
    instance-code function, evaluates at the numeral
    (\isn{cmp\_eq\_num}).  At the checker search $s_I =
    \isn{sfPfTIdxS}$, and at $u = \langle\emptyset, x\rangle$ the
    instance code is $\godelnum{\mathbf S\,\mathbf 0 = \mathbf 0}$.
  \item \isn{sfPfTIdxS\_read}: the compiled index at $y, v$ equals the
    conjunction (\isn{andT}) of four tests: the validity fold of \oga's
    table at $v$ equals $1$; the sign of $v$; the root hypotheses of
    $v$ (the first of the first of $v - 1$) equal the code of the empty
    list; and the root conclusion equals $y$.
  \item \isn{sfPfTIdxS\_open\_ne0}: each test is made nonzero by one
    conjunct of the checker formula at $v, y$ (\isn{chkG\_iChkD\_accD},
    \isn{chkG\_iChkD\_neD}, \isn{chkG\_iChkD\_hypD},
    \isn{chkG\_iChkD\_concD}).  For the hypotheses, the checker formula
    gives a list of length $0$, and a decided case split identifies it
    with the code of the empty list.
  \item The transport across the equation of~(a)
    (\isn{ir\_ne0\_eq\_transport}) gives the law.
  \end{enumerate}
  Then \isn{oga\_empty\_union\_undeniable} and \isn{oga\_empty\_union\_fict}
  are the theorems of step~3 at the checker search, with this law.
  The explicit index $\isn{sfPfTIdx}$ accepts at $\godelnum\varphi$
  exactly the codes of \oga\ proofs of $\varphi$ from no hypotheses
  (\isn{sfPfTIdx\_correct}, from \isn{chkG\_validChkD\_correct} at the
  gate \isn{drvChkO\_fires\_iff} and \isn{chkG\_proves\_iff\_valid\_head}),
  which makes the checker search an instance of the locale
  (\isn{sfPfT\_iff}).
\item \emph{Why the original search stays open.}  At \isn{pf} the
  searcher's index is $\isn{priof}\;s_O$, a closed head selected by a
  choice operator among the indices that compute the original
  searcher.  Step~4(a) still applies, but the compiled value of that
  head at an open proof code obeys no law, and the original searcher
  is not tied to the checker formula.  So step~4(b) has no
  counterpart, and the fiction of $U_\emptyset$ in $\isn{fcore}$ stays
  a prediction.
\end{enumerate}

\subsection{The checker-keyed union at \oga}
\label{sec:app-core:kunion}

Let $e_1 = \godelnum{0 = 1}$ and $\isn{kUO} =
\isn{kunion}\;(\isn{drvChkIdxG}\;\isn{chkO})\;(\isn{oga.fpair}\;e_1\;e_1)$,
the checker-keyed union of $\{e_1\}$ at \oga's table, written
$\bigcup_{\mathrm O}\{e_1\}$.

\begin{thm}[\isn{oga\_kunion\_fict}, \isn{kUO\_denial\_omega\_true};
  classical]
\label{thm:app-kunion-fict}
In the locale \isn{rga}, for every number $x$: \oga\ neither affirms
nor denies $x \in \bigcup_{\mathrm O}\{e_1\}$
(\isn{oga\_kunion\_not\_affirmed}, \isn{oga\_kunion\_not\_denied}); its
membership formula is decided (\isn{oga\_kunion\_decided}) and valued
(\isn{oga\_kunion\_fsetc}); $\isn{oga.ffictmem}\;x\;\isn{kUO}$; and
$\mathrm{val}_\omega(\neg\,\isn{oga.fmfml}\;\isn{kUO}\;x) = \ctrue$.
\end{thm}

This is \cref{thm:kunion-fict}.  The conversions it uses are
\cref{thm:kunion-conversions}, proved in
Appendix~\ref{sec:app-kripke} for every calculus with \rga's rules that strips
ill-formed hypotheses and every table.

\paragraph{Proof.}
At \oga's table the consistency sentence of the conversions is
$\ConO$ by unfolding (\isn{ku\_Con\_chkO}), which gives
\isn{kUO\_den\_iff\_Con} and \isn{kUO\_mem\_iff\_negCon}.
\begin{enumerate}
\item \emph{Not denied}: a denial converts to $\ConO$, which
  \isn{oga\_goedel2} excludes.
\item \emph{Not affirmed}: an affirmation converts to $\neg\ConO$,
  which \isn{oga\_not\_refutes\_ConOGA} excludes.
\item \emph{Decided}, where \textsc{ati} enters.  This step exhibits
  deciding a formula by cases on a decided sentence it converts to.
  \isn{oga\_ConOGA\_decided} gives $\ConO \lor \neg\ConO$.  Let $W$
  be the inner universal, so that the membership formula is $\neg W$.
  Under $\ConO$ the conversion gives the denial, which is $W$.  Under
  $\neg\ConO$ it gives the membership $\neg W$.  So $W \lor \neg W$,
  that is, $W\;\jbool$ (\isn{ir\_boolI}), and the membership formula
  $\neg W$ is decided (\isn{ir\_negTI}; \isn{oga\_kunion\_gate}).
\item \emph{Valued}: the value is the negation of an atom
  (\isn{feval\_neg}, \isn{feval\_atom}; \isn{oga\_kunion\_value}), so
  the set discipline holds (\isn{oga\_kunion\_fsetc}).  Steps 1 to 4
  give \isn{oga\_kunion\_fict}.
\item \emph{The denial is true}: \oga\ derives it from the hypothesis
  $\ConO$ (the conversion at that context), $\ConO$ is true in $\Mw$
  (\isn{omv\_ConOGA\_true}), and soundness with hypotheses transfers
  the truth.
\end{enumerate}

\section{The Classical Model over the Transitive Core}
\label{sec:app-zf}

This appendix gives the proofs behind \cref{sec:zf}.  The soundness
of the roster and the failures of powerset and separation are
transcribed in full; the consistency theorem and the failure of
extensionality are short.  The facts of the transitive core come from
Appendix~\ref{sec:app-core:core} and are cited by name.  Everything is in the
locale \isn{zf\_interp} unless a different context is named; it
extends \isn{oga} with the constants that code the object language's
operators (assumed pairwise distinct, \isn{opr\_distinct}) and a flag
for choice, and it contains the object calculus as the sublocale
\isn{zf}.

\subsection{The object calculus and its satisfaction}
\label{sec:app-zf:calculus}

\paragraph{The calculus} (\isn{zf\_syntax}).  The primitive operators
are $\neg$, $\lor$, $=$, $\in$ and $\forall$; the connectives $\land$,
$\to$, $\leftrightarrow$ and $\exists$ are defined.  The axioms are
\isn{zf\_ext}, \isn{zf\_pair}, \isn{zf\_union}, \isn{zf\_pow},
\isn{zf\_inf}, \isn{zf\_found} and \isn{zf\_ac}, with the schemas
$\isn{zf\_sep}\;\varphi$ and $\isn{zf\_rep}\;\varphi$; the inductive
predicate $\isn{zf\_axiom}$ collects them, with choice when its flag
is set.  Infinity and foundation read
\begin{align*}
  &\exists w.\ (\exists e.\ e \in w \land \forall z.\ \neg\, z \in e)
   \land \forall x.\ x \in w \to \exists y.\ y \in w \land
   \forall z.\ (z \in y \leftrightarrow z \in x \lor z = x),\\
  &\forall x.\ (\exists y.\ y \in x) \to \exists y.\ y \in x \land
   \neg\exists z.\ z \in y \land z \in x.
\end{align*}
The rules of $\isn{zf.derives}\;P\;\Gamma\;c$ are \isn{pr\_subs} (a
simultaneous substitution applied to a whole judgment),
\isn{pr\_hyp}, \isn{pr\_wk1}, \isn{pr\_negI}, \isn{pr\_dnegE},
\isn{pr\_disjI1}, \isn{pr\_disjI2}, \isn{pr\_disjE},
\isn{pr\_eq\_subs} (Leibniz's rule), \isn{pr\_eq\_refl},
\isn{pr\_eq\_sym}, \isn{pr\_eq\_trans}, \isn{pr\_allI}, \isn{pr\_allE}
(instantiation $\mathrm{binst}\;a\;b$ of the bound variable of $b$ by
the term $a$), \isn{pr\_exI}, \isn{pr\_exE} and \isn{pr\_ax}.  A proof
is an unlabeled list of judgments that grows at its head, each
judgment obtained by one rule from judgments further down the list
(\isn{zf.valid}, the proof-validity predicate of the generic
proof-system locale of the session \isn{GD}, inherited at the
interpretation \isn{zf}).

\paragraph{Satisfaction} (\isn{satD}).  Fix a domain $D$, a predicate
on codes, and an assignment $\rho$ from variable indices to codes.
The atom $x_i \in x_j$ is satisfied when
$\isn{fmem}\;(\rho\,i)\;(\rho\,j)$, and $x_i = x_j$ when $\rho\,i =
\rho\,j$.  Negation and disjunction are HOL's.  $\forall b$ is
satisfied when $b$ is satisfied at $\isn{zsh}\;\rho\;m$ for every $m$
with $D\,m$, where $\isn{zsh}\;\rho\;m$ is the de Bruijn shift of
$\rho$ by $m$.  A bare variable, and every shape not listed, is
unsatisfied.  An assignment is valid when every value is in $D$
($\isn{uvalidD}\;D\;\rho$).  $\isn{zwf}$ is the well-formedness predicate of the variable-only
language:
the atoms $\in$ and $=$ between variables, closed under $\neg$,
$\lor$ and $\forall$, and nothing else.  $\isn{zwf\_prf}\;P$ asks it
of every context and conclusion of $P$.  A judgment is satisfied over
$D$ ($\isn{zjs}\;D\;\Gamma\;c$) when every valid assignment that
satisfies all of $\Gamma$ satisfies $c$.  Over the core,
$\isn{satC} = \isn{satD}\;\isn{fcore}$ and $\isn{uvalidC} =
\isn{uvalidD}\;\isn{fcore}$.

That language excludes junk the unrestricted calculus derives, such as
an equation between two negations by \isn{pr\_eq\_refl}.  That the
restriction loses no theorem whose formulas are variable-only is
the conservativity prediction of \cref{sec:zf:calculus}.

\subsection{The roster and its soundness}
\label{sec:app-zf:roster}

The four axioms over the core form the inductive predicate
\isn{zf\_axiom\_c}.  A proof list keeps to them when every line whose
conclusion is a ZF axiom has one of the four as that conclusion:
$\isn{gaxc\_prf}\;P$ holds when every $(H, c)$ in $P$ with
$\isn{zf.zf\_axiom}\;c$ has $\isn{zf\_axiom\_c}\;c$.

\begin{thm}[\isn{axc\_pair\_sat}, \isn{axc\_union\_sat},
  \isn{axc\_inf\_sat}, \isn{axc\_found\_sat}, \isn{axc\_sat},
  \isn{zf\_sound\_c}; classical]
\label{thm:app-zf-roster}
For every assignment $\sigma$, $\isn{satC}\;\sigma$ holds of
\isn{zf\_pair}, \isn{zf\_union}, \isn{zf\_inf} and \isn{zf\_found}.
Hence $\isn{uvalidC}\;\sigma$ and $\isn{zf\_axiom\_c}\;c$ give
$\isn{satC}\;\sigma\;c$.  If $\isn{zf.valid}\;P$,
$\isn{zwf\_prf}\;P$, $\isn{gaxc\_prf}\;P$ and $P$ contains the
judgment $\Gamma \vdash c$, then $\isn{zjs}\;\isn{fcore}\;\Gamma\;c$.
\end{thm}

This is \cref{thm:zf-roster}.  The appendix adds that the four axioms
are satisfied at every assignment, since they are sentences, and that
the condition on axioms is the per-line condition \isn{gaxc\_prf}.

\paragraph{Proof.}
The pattern, soundness of a coded first-order calculus by induction
on an unlabeled proof list, is transcribed for \rga\ in the
coinduction paper~\cite{coind-paper} (\isn{prf\_mjt}).
Here only the two cases specific to the variable-only language are worked.
\begin{enumerate}
\item \emph{Soundness of one step} (\isn{zf\_sound\_step}, at any
  domain $D$).  It is parametrized by a predicate $\mathit{Ag}$ on
  axioms and assumes AX: every ZF axiom with $\mathit{Ag}$ is
  satisfied at every valid assignment.  Rule induction on
  $\isn{zf.derives}\;P\;\Gamma\;c$, with motive: \emph{if
  $\isn{zwf\_prf}\;P$, every judgment $\Gamma' \vdash c'$ of $P$ has
  $\isn{zjs}\;D\;\Gamma'\;c'$, the context $\Gamma$ and the conclusion
  $c$ are variable-only, and $c$ being a ZF axiom implies
  $\mathit{Ag}\;c$, then $\isn{zjs}\;D\;\Gamma\;c$.}
  \begin{itemize}
  \item \isn{pr\_allE} and \isn{pr\_exI} (worked).  From $\isn{zwf}\;b$
    and $\isn{zwf}\;(\mathrm{binst}\;a\;b)$, \isn{zwf\_binst\_var}
    gives a variable index $q$ with $\mathrm{binst}\;a\;b =
    \mathrm{binst}\;(x_q)\;b$.  Either $a$ is a variable, or the bound
    variable does not occur in $b$, since substituting a non-variable
    term into a membership or equality atom leaves that language
    (\isn{zwf\_sub1\_var}).  Then \isn{sat\_binst\_var} gives
    $\isn{satD}\;D\;\rho\;(\mathrm{binst}\;(x_q)\;b) =
    \isn{satD}\;D\;(\isn{zsh}\;\rho\;(\rho\,q))\;b$, and $\rho\,q$ is in
    $D$ by validity.  So instantiation at a variable is instantiation
    at that variable's value, and the premise's satisfaction at every
    domain element covers it.
  \item \isn{pr\_subs} (worked).  \isn{sat\_subm}: for $\isn{zwf}\;c$
    and $\isn{zwf}\;(M{\downarrow}c)$, $\isn{satD}\;D\;\rho\;(M{\downarrow}c)
    = \isn{satD}\;D\;(\isn{msat}\;\rho\;M)\;c$.  Here
    $\isn{msat}\;\rho\;M\;i$ is $\rho\,j$ when $M$ sends $i$ to the
    variable $x_j$, and $\rho\,i$ otherwise.  The proof is an induction
    on $c$, with the binder case by \isn{msat\_zsh}.  \isn{uvalid\_msat}
    keeps validity, and the substituted context pulls back the same
    way.
  \item \isn{pr\_eq\_subs}: the equation is between variables
    (\isn{zwf\_Eq\_var}), so it is the code identity $\rho\,p_a =
    \rho\,p_b$, and \isn{sat\_sub1\_var\_upd} turns the substitution of
    a variable into an update of the assignment.
  \item \isn{pr\_allI} and \isn{pr\_exE}: shift the assignment by a
    domain element (\isn{uvalid\_zsh}).  The lifted context is satisfied
    under the shift (\isn{sat\_ctx\_lift\_all}, from \isn{sat\_lift0}),
    and for \isn{pr\_exE} the lifted conclusion drops the shift
    (\isn{sat\_lift0}).
  \item \isn{pr\_ax} is AX at $\mathit{Ag}\;c$.  The remaining rules
    (\isn{pr\_hyp}, \isn{pr\_wk1}, \isn{pr\_negI}, \isn{pr\_dnegE}, the
    disjunction rules, \isn{pr\_eq\_refl}, \isn{pr\_eq\_sym},
    \isn{pr\_eq\_trans}) close by HOL's connectives and because code
    identity is an equivalence.
  \end{itemize}
  The axiom condition is used only in the \isn{pr\_ax} case.
\item \emph{Soundness of proofs} (\isn{zf\_sound\_c}).  Induction on
  the proof list: a judgment of $j :: P$ is either in $P$, by the
  induction hypothesis, or $j$, which is one step from $P$.
  \isn{zf\_sound\_step} applies with $D = \isn{fcore}$, $\mathit{Ag} =
  \isn{zf\_axiom\_c}$ and AX $=$ \isn{axc\_sat}; the line's axiom
  obligation comes from \isn{gaxc\_prf}.  \isn{zf\_sound} and
  \isn{zf\_consistent} are the forms with every axiom satisfied, at
  any domain.
\item \emph{Union} (\isn{axc\_union\_sat}, worked).  Unfolded, the
  axiom over the core says: for every core $F$ there is a core $U$
  such that, for every core $x$, $\isn{fmem}\;x\;U$ holds exactly when
  some core $y$ has $\isn{fmem}\;x\;y$ and $\isn{fmem}\;y\;F$.  The
  witness is $U = \isn{pf.funion}\;F$, core by \isn{fc\_union}.  By
  \isn{fcore\_funion\_mem\_iff}, $\isn{fmem}\;x\;U$ holds exactly when
  some $n$ has $\isn{fmem}\;n\;F$ and $\isn{fmem}\;x\;n$, and every
  such $n$ is core by \isn{fcore\_trans}.  So the restriction of the
  quantifier to the core costs nothing.
\item \emph{Infinity} (\isn{axc\_inf\_sat}, worked).  Choose an index
  with $\isn{fomega\_idx}\;v_I$ (\isn{fomega\_idx\_ex}).  The witness
  $w = \isn{fomega}\;v_I$ is core (\isn{fc\_omega}).  For the empty
  member, $e = \isn{fempty} = \isn{fc\_vn}\;0$ is an affirmed member
  (\isn{fomega\_memI}), core, and has no affirmed member
  (\isn{fc\_fmem\_fempty\_False}).  For the successor, a core affirmed
  member $x$ of $w$ is $\isn{fc\_vn}\;n$ (\isn{fomega\_mem\_iff}).  Then
  $y = \isn{fc\_suc}\;x = \isn{fc\_vn}\;(n+1)$ is an affirmed member of
  $w$ and core (\isn{fcore\_suc}).  Its affirmed members are those of
  $x$ and $x$ itself (\isn{fc\_suc\_mem\_iff}, from
  \isn{fcore\_funion\_mem\_iff} at the pair $\{x, \{x\}\}$ and
  \isn{fmem\_fpair\_cases}).
\item \emph{Foundation} (\isn{axc\_found\_sat}).  For a core $F$ with
  a core affirmed member, apply \isn{fcore\_mem\_minimal} to the
  collection of core affirmed members of $F$.  Some element of it has
  no affirmed member in it.
\item \emph{Pairing} (\isn{satD\_pair}, at any domain closed under
  pairs; \isn{axc\_pair\_sat}).  The witness is $\isn{fpair}\;x\;y$,
  with \isn{fmem\_fpair\_iff}.
\end{enumerate}

\subsection{Consistency of the roster}
\label{sec:app-zf:consistent}

\begin{thm}[\isn{zfcore\_consistent}; classical]
\label{thm:app-zf-consistent}
There is no $P$ with $\isn{zf.valid}\;P$, $\isn{zwf\_prf}\;P$,
$\isn{gaxc\_prf}\;P$ and $P$ containing the judgment $\snull \vdash
\neg(v_0 = v_0)$.
\end{thm}

This is \cref{thm:zf-consistent}, with its per-line condition on
axioms.

\paragraph{Proof.}
By \isn{zf\_sound\_c}, $\isn{zjs}\;\isn{fcore}\;\snull\;\neg(v_0 =
v_0)$.  The assignment that sends every variable to \isn{fempty} is
valid (\isn{uvalidC\_fempty}, from \isn{fc\_empty}), and at it the
judgment says $\isn{fempty} \neq \isn{fempty}$ in HOL, which is false.
\isn{zf\_consistent} is the form with every axiom satisfied, at any
domain; it takes AX and one valid assignment as hypotheses.

\subsection{Extensionality and powerset at the constructor}
\label{sec:app-zf:negative}

\begin{thm}[\isn{zfcore\_fempty\_ne\_union},
  \isn{zfcore\_union\_fempty\_empty}, \isn{axc\_ext\_fails},
  \isn{axc\_pow\_not\_fpow}; classical]
\label{thm:app-zf-negative}
$\isn{fempty} \neq \isn{pf.funion}\;\isn{fempty}$, and no $z$ has
$\isn{fmem}\;z\;(\isn{pf.funion}\;\isn{fempty})$.  For every $\sigma$,
not $\isn{satC}\;\sigma\;\isn{zf\_ext}$.  For every code $x$, it is
false that every core $y$ has $\isn{fmem}\;y\;(\isn{pf.fpow}\;x)$
exactly when every core affirmed member of $y$ is an affirmed member
of $x$.
\end{thm}

This is \cref{thm:zf-negative}, unchanged.  The extensionality
failure reads equality as code identity, as $\isn{satC}$ does.  The
two codes are moreover uniformly equal (\isn{feq\_fempty\_union}).

\paragraph{Proof.}
The two codes differ by shape: one decodes to an equation, the other
to a negated application (code-shape inversion,
Appendix~\ref{sec:app-core:trilemma}).  Both are core (\isn{fc\_empty},
\isn{fc\_union}), and neither has an affirmed member
(\isn{fc\_fmem\_fempty\_False}, and
\isn{fcore\_funion\_mem\_iff} at $\isn{fempty}$).  Extensionality at these two codes fails at every
assignment.  For powerset, $y = \isn{fempty}$ is core and vacuously a
core subset of $x$, but no core code is an affirmed member of
$\isn{pf.fpow}\;x$ (\isn{fcore\_not\_pow\_member}).

\subsection{No powerset and no full separation}
\label{sec:app-zf:full}

\paragraph{The definitions.}  $\mathit{K}$ is the diagonal halting set
\isn{diagK}, the set of $e$ with $\exists s.\ \mathrm{sfApp}\;\langle
e, e\rangle\;s \neq 0$; its complement is not recursively enumerable
(\isn{not\_rens\_compl\_diagK}).  $\isn{zfc\_hb}\;e\;k$ says that the
computation of $e$ on $e$ has halted by stage $k$, by a bounded search
(\isn{mub}); $(\exists k.\ \isn{zfc\_hb}\;e\;k) \leftrightarrow e \in
K$ (\isn{zfc\_hb\_diagK}).  $\isn{zfc\_vinv}\;m$, the inverse of the
numeral map, is computed by a bounded minimization (\isn{mub}) up to
$m + 1$: the least $k \le m$ with $\isn{fc\_vn}\;k = m$, when there is
one.  For powerset,
\[
  \isn{zfc\_powg}\;e\;m = \begin{cases}
    \{\emptyset\} & \text{if } \isn{zfc\_hb}\;e\;(\isn{zfc\_vinv}\;m),\\
    \emptyset & \text{otherwise,}
  \end{cases}
\]
and, for an index $G$ with $\den G = \isn{zfc\_powg}$ and a numeral
index $v_I$,
\[
  y_e = \isn{zfc\_y}\;v_I\;G\;e =
  \isn{pf.funion}\;(\isn{frepl}\;(\isn{fomega}\;v_I)\;(\isn{zfc\_idx1}\;G\;e)).
\]
Here $\isn{zfc\_idx1}\;G\;e$ is the explicit index tree with
$\den{\isn{zfc\_idx1}\;G\;e}(m, y) = \den G(e, m)$
(\isn{pr2fi\_zfc\_idx1}).  For separation, with $k =
\isn{zfc\_vinv}\;m$,
\[
  \isn{sepc\_g}\;m = \begin{cases}
    \isn{fc\_vn}\;(\pi_1 k) & \text{if } \mathrm{sfApp}\;\langle \pi_1 k,
      \pi_1 k\rangle\;(\pi_2 k) \neq 0,\\
    \{\emptyset\} & \text{otherwise.}
  \end{cases}
\]
$\isn{sepc\_gidx}\;g_K$ says that $\den{g_K}(m, 0) = \isn{sepc\_g}\;m$
for every $m$, and the parameter is $p = \isn{sepc\_par}\;v_I\;g_K =
\isn{frepl}\;(\isn{fomega}\;v_I)\;g_K$.  The formula of the failing
instance is $\isn{sepc\_phi} = \neg(v_0 \in v_1)$.

\begin{thm}[\isn{axc\_pow\_fails}, \isn{axc\_sep\_fails}; classical]
\label{thm:app-zf-negative-full}
The following hold.
\begin{enumerate}
\item If $\isn{fomega\_idx}\;v_I$ and $\den G = \isn{zfc\_powg}$, then
  for every $e$: $\isn{fcore}\;y_e$, and $y_e$ has an affirmed member
  exactly when $e \in K$ (\isn{zfc\_pow\_family}).
\item No core $P$ has, for every core $y$, $\isn{fmem}\;y\;P$ exactly
  when $y$ has no affirmed member (\isn{zfc\_no\_core\_pow\_empty}).
  For every $\sigma$, not $\isn{satC}\;\sigma\;\isn{zf\_pow}$.
\item If $\isn{fomega\_idx}\;v_I$ and $\isn{sepc\_gidx}\;g_K$, then
  $\isn{fmem}\;(\isn{fc\_vn}\;n)\;p \leftrightarrow n \in K$ for every
  $n$ (\isn{sepc\_par\_vn\_iff}), and no core $B$ has, for every core
  $x$, $\isn{fmem}\;x\;B$ exactly when $\isn{fmem}\;x\;(\isn{fomega}\;v_I)$
  and not $\isn{fmem}\;x\;p$ (\isn{sepc\_no\_core\_difference}).
\item Under the same two hypotheses, if $\sigma\,0 = p$, then not
  $\isn{satC}\;\sigma\;(\isn{zf\_sep}\;\isn{sepc\_phi})$.  Some valid
  $\sigma$ has not $\isn{satC}\;\sigma\;(\isn{zf\_sep}\;\isn{sepc\_phi})$
  (\isn{axc\_sep\_fails\_ex}).
\end{enumerate}
\end{thm}

This is \cref{thm:zf-negative-full}.  The appendix adds that the
failure of the separation instance holds at every assignment with
$\sigma\,0 = p$, valid or not; the main text's ``every core
assignment'' is the case that matters.  Both failures read equality
as code identity; the separation failure in that form is
\isn{sep\_fails\_code\_identity}, and its parameter's junk member
$\{\emptyset\}$ is co-extensive with the core numeral
$\isn{fc\_vn}\;1$ and a different code
(\isn{sepc\_par\_junk\_coextensive}).  The proofs below use that the
affirmed extent of a code is recursively enumerable (step~1; for a
single code \isn{fmem\_extent\_rens}, \isn{fcore\_extent\_rens}), and
they do not use the core's $\Sigma_1$-completeness.

\paragraph{Proof.}
Steps 1 and 4 exhibit the technique of the subsection: a core family
that encodes the complement of the halting set, against the recursive
enumerability of affirmed membership.  Step~2 exhibits a bounded
inverse by code growth.  Separation repeats the technique at the
family of numerals and is compressed.
\begin{enumerate}
\item \emph{Affirmed membership along a primitive recursive family is
  recursively enumerable} (\isn{zfc\_renp\_fmem\_elt}).  For a
  primitive recursive $c$ and a code $P$, the set of $x$ with
  $\isn{fmem}\;(c\,x)\;P$ is the halting domain of the judgment search
  \isn{sfPfJ} at the pair of the empty context's code and
  $\mathrm{instc}\;P\;(c\,x)$, the code of the instance, which is
  primitive recursive in $x$ (\isn{sfdomp\_sfPfJ\_enc}: $H \vdash c$
  exactly when the search at $\langle\godelnum H, \godelnum c\rangle$
  halts).  So the set is recursively enumerable (\isn{renpI}).
\item \emph{The inverse of the numeral map} (\isn{zfc\_vinv\_vn}).
  Codes grow: the code of the numeral of $x$ appears inside the code
  of $\isn{fc\_suc}\;x$, and an argument's code is below its
  operator's (\isn{zfc\_suc\_gt}, \isn{arg\_lt\_op};
  \isn{zfc\_num\_code\_ge}).  So $\isn{fc\_vn}$ is strictly increasing
  on codes (\isn{zfc\_vn\_strict\_mono}), injective
  (\isn{zfc\_vn\_inj}), and $k \le \isn{fc\_vn}\;k$
  (\isn{zfc\_vn\_ge}).  The least $k \le m$ with $\isn{fc\_vn}\;k = m$
  is therefore found by bounded minimization, and
  $\isn{zfc\_vinv}\;(\isn{fc\_vn}\;k) = k$.  The inverse is primitive
  recursive (\isn{n2pr\_zfc\_vinv}).
\item \emph{The family} (\isn{zfc\_pow\_family}).  Every value of
  \isn{zfc\_powg} is core (\isn{zfc\_powg\_core}), so the guarded
  replacement of $\omega$ is core, and so is its union
  (\isn{zfc\_frepl\_omega\_core}, \isn{zfc\_y\_core}).  Its affirmed
  members are the affirmed members of $\isn{zfc\_powg}\;e\;(\isn{fc\_vn}\;k)$
  for some $k$ (\isn{zfc\_y\_mem\_iff}, from \isn{fcore\_funion\_mem\_iff}
  and \isn{zfc\_frepl\_omega\_mem\_iff}).  With \isn{zfc\_vinv\_vn},
  $y_e$ has an affirmed member exactly when $e$ has halted on $e$ by
  some stage, that is, when $e \in K$ (\isn{zfc\_hb\_diagK}).  The code
  of $y_e$ is primitive recursive in $e$ (\isn{n2pr\_zfc\_y}, through
  \isn{n2pr\_frepl\_idx1\_code}).
\item \emph{No core powerset of $\emptyset$} (\isn{zfc\_no\_core\_pow\_empty},
  worked).  Suppose a core $P$ has, among the core codes, exactly the
  codes without affirmed members as its affirmed members.  Fix $v_I$
  (\isn{fomega\_idx\_ex}) and an index $G$ of \isn{zfc\_powg}
  (\isn{n2pr\_zfc\_powg}, \isn{n2pr\_pr2fi}).  For every $e$, $y_e$ is
  core, so $\isn{fmem}\;y_e\;P$ holds exactly when $y_e$ has no
  affirmed member, that is, when $e \notin K$ (step~3).  Hence the
  complement of $K$ is $\{e \mid \isn{fmem}\;y_e\;P\}$, which is
  recursively enumerable by step~1 at the family $e \mapsto y_e$.  This
  contradicts \isn{not\_rens\_compl\_diagK}.
\item \emph{The axiom fails} (\isn{axc\_pow\_fails}).  The axiom at $x
  = \isn{fempty}$ gives a core $P$ such that, for core $y$,
  $\isn{fmem}\;y\;P$ holds exactly when every core affirmed member of
  $y$ is an affirmed member of \isn{fempty}.  Every affirmed member of
  a core $y$ is core (\isn{fcore\_trans}), and \isn{fempty} has none,
  so the right side says that $y$ has no affirmed member.  Step~4
  excludes such a $P$.
\item \emph{The separation parameter} (\isn{sepc\_par\_vn\_iff}).  The
  map \isn{sepc\_g} has an index (\isn{n2pr\_sepc\_g},
  \isn{sepc\_gidx\_ex}), and each of its values is core
  (\isn{sepc\_g\_core}), so $p$ is core (\isn{sepc\_par\_core}).  By
  \isn{zfc\_frepl\_omega\_mem\_iff}, $\isn{fc\_vn}\;n$ is an affirmed
  member of $p$ exactly when some $k$ has
  $\isn{sepc\_g}\;(\isn{fc\_vn}\;k) = \isn{fc\_vn}\;n$.  If the halting
  test at $k$ succeeds, this means $\pi_1 k = n$ (\isn{zfc\_vn\_inj}),
  so $n \in K$.  Otherwise it would say $\{\emptyset\} =
  \isn{fc\_vn}\;n$, which code shape excludes
  (\isn{sepc\_fpair\_ne\_vn}).  Conversely, a halting stage $s$ of $n$
  on $n$ gives $k = \langle n, s\rangle$.
\item \emph{No core set difference} (\isn{sepc\_no\_core\_difference}).
  A core $B$ whose core affirmed members are exactly the affirmed
  members of $\omega$ not in $p$ would satisfy, for every $n$,
  $\isn{fmem}\;(\isn{fc\_vn}\;n)\;B \leftrightarrow n \notin K$, since
  $\isn{fc\_vn}\;n$ is core and in $\omega$ (step~6).  Step~1 at the
  family $\isn{fc\_vn}$ makes the complement of $K$ recursively
  enumerable, as in step~4.
\item \emph{The instance fails} (\isn{axc\_sep\_fails},
  \isn{axc\_sep\_fails\_ex}).  \isn{sepc\_sat\_unfold} unfolds the
  instance at $\sigma$: for every core $A$ there is a core $B$ whose
  core affirmed members are exactly the affirmed members of $A$ not in
  $\sigma\,0$.  At $A = \omega$ (\isn{fc\_omega}) and $\sigma\,0 = p$,
  step~7 excludes $B$.  The constant assignment with value $p$ is
  valid, which gives \isn{axc\_sep\_fails\_ex}.
\end{enumerate}

\subsection{The atoms' internal names}
\label{sec:app-zf:names}

The internal name of a membership atom at an assignment $\rho$ is
$\isn{satC\_name\_mem}\;\rho\;i\;j = \isn{fmfml}\;(\rho\,j)\;(\rho\,i)$,
the membership formula of $\rho\,j$ at $\rho\,i$.  The name of an
equality atom, $\isn{satC\_name\_eq}\;\rho\;i\;j$, is the equation
$\tofn{\rho\,i} = \tofn{\rho\,j}$.  \oga\ derives the membership name
exactly when the atom is satisfied, by definition of affirmed
membership (\isn{satC\_name\_mem\_iff}).  At a core assignment the
name is true in $\Mw$ exactly then (\isn{satC\_name\_mem\_omv}, from
\isn{fcore\_fmem\_iff\_omv}).  The equation is derivable exactly when
the two codes are equal, by reflexivity in one direction and by
soundness with \isn{fc\_omv\_numeq} in the other
(\isn{satC\_name\_eq\_iff}), and true in $\Mw$ exactly then
(\isn{satC\_name\_eq\_omv}).

\begin{thm}[\isn{fcore\_not\_re}, \isn{fcore\_reduce\_compl\_diagK},
  \isn{zfc\_rex\_core\_iff}; classical]
\label{thm:app-zf-core-not-re}
The set of core codes $\{A \mid \isn{fcore}\;A\}$ is not recursively
enumerable: the complement of $K$ reduces to it by a primitive
recursive many-one reduction.
\end{thm}

\noindent
This is the fact cited in \cref{sec:zf:negative}: it is why an
unbounded existential over the core is not expected to have an
internal name.

\paragraph{Proof.}  Let $h = \isn{zfc\_reh}$, with $h(e, m) = \Vall$
if $\isn{zfc\_hb}\;e\;(\isn{zfc\_vinv}\;m)$ and $h(e, m) = \emptyset$
otherwise; it is primitive recursive (\isn{n2pr\_zfc\_reh}).  Take $G$
with $\den G = h$, fix $v_I$ with $\isn{fomega\_idx}\;v_I$, and let
$X_e = \isn{zfc\_rex}\;v_I\;G\;e = \isn{frepl}\;(\isn{fomega}\;v_I)\;
(\isn{zfc\_idx1}\;G\;e)$.  The map $e \mapsto X_e$ is primitive
recursive (\isn{n2pr\_zfc\_rex}, from \isn{n2pr\_frepl\_idx1\_code}).
\begin{enumerate}
\item \emph{If $e \notin K$, then $X_e$ is core}
  (\isn{zfc\_rex\_core\_compl}).  Since $e$ never halts on itself, no
  $k$ has $\isn{zfc\_hb}\;e\;k$ (\isn{zfc\_hb\_diagK}), so $h(e, m) =
  \emptyset$ for every $m$, which is core by \isn{fc\_empty}.  So the
  guarded replacement of $\omega$ is core
  (\isn{zfc\_frepl\_omega\_core}, by \isn{fc\_omega} and
  \isn{fc\_repl}).
\item \emph{If $e \in K$, then $X_e$ is not core}
  (\isn{zfc\_rex\_not\_core\_diagK}).  Some $k$ has
  $\isn{zfc\_hb}\;e\;k$ (\isn{zfc\_hb\_diagK}), so the image of
  $\isn{fc\_vn}\;k$ is $\Vall$ (\isn{zfc\_vinv\_vn})
  and $\isn{fmem}\;\isn{ftop}\;X_e$
  (\isn{zfc\_frepl\_omega\_mem\_iff}).  If $X_e$ were core,
  \isn{fcore\_trans} would make $\Vall$ core, against
  \isn{fcore\_not\_ftop}.  This is the shape of \isn{fcore\_not\_f4w}.
\item \emph{The reduction} (\isn{zfc\_rex\_core\_iff},
  \isn{fcore\_reduce\_compl\_diagK}): by steps~1 and~2, $e$ is in the
  complement of $K$ exactly when $X_e$ is core.
\item \emph{Conclusion} (\isn{fcore\_not\_re}).  If the core were
  \re, precomposing with the primitive recursive $e \mapsto X_e$
  (\isn{renp\_precomp}) would make the complement of $K$ \re, against
  \isn{not\_rens\_compl\_diagK}.
\end{enumerate}

\section{The Kripke Universes}
\label{sec:app-kripke}
\sloppy	%

This appendix gives the proofs behind \cref{sec:kripke}: the
specification of the checker-keyed union, the four conversions between
its memberships and the consistency sentence of its table, the tower
in set clothing, and the status rows with the Liar.  The conversions
carry the section and are transcribed in full.  The tower is the
consistency tower of the companion paper on induction, restated
through the conversions.  That tower is proved in the companion
paper's main text, in its subsection on the consistency tower (the
theorems on the level consistency sentence, on G\"odel's second
theorem at a level and on the strict separation of the
levels)~\cite{iga-paper}.  No appendix of that paper transcribes it,
so this appendix cites those theorems by their Isabelle names.  The
checker's faithfulness and the substitution term are transcribed in
the G\"odel paper~\cite{goedel-paper}, in its appendices ``The generic
checker's and \iga's tables'' and ``The locale layers and the
interpretations''.

\paragraph{Calculi.}  The theorems are stated in locales of calculi.
\isn{gcalc} is a calculus with \rga's rules.  \isn{gcalc\_strip} adds
one admissible rule, the \emph{strip}: if $\Gamma \vdash c$, then
$\Gamma' \vdash c$, where $\Gamma'$ keeps the well-formed members of
$\Gamma$ and drops the others.  \rga (\isn{gcalc\_strip\_rga}), \iga
(\isn{gig\_gcalc\_strip}), \oga (\isn{oga\_gcalc\_strip}) and the
calculus of every list of truth terms (\isn{cf\_lvl\_strip}, with no
hypothesis on the list) are instances.  So every theorem of this
appendix stated in \isn{gcalc\_strip} holds in each of them.  Below,
$\uparrow\!\Gamma$ is $\Gamma$ with its free variables shifted past one
new binder, and $v_0$ is the variable that binder introduces.

\paragraph{The union.}  The definitions are those of the theory
\isn{KU\_Core}.
\begin{itemize}
\item $e_1$ (\isn{ku\_e1}) is the code of the formula $\mathbf 0 =
  \tofn 1$, written $\quo{0 = 1}$ below.
\item For a checker table $D$, $\mathrm{Chk}_D(p, c)$ (\isn{iChkD}) is
  the compiled checker formula: the number $p$ is accepted by the
  checker of $D$ as a proof of the sentence with code $c$.
\item $\mathrm{Prv}_D(c) \ldef \neg\forall p.\,\neg\mathrm{Chk}_D(p,
  c)$ (\isn{kPrv}): some number is accepted as a proof of $c$, written
  as a negated universal.
\item $\mathit{Con}_D \ldef \forall p.\,\neg\mathrm{Chk}_D(p, e_1)$
  (\isn{ku\_Con}).  So $\mathrm{Prv}_D(e_1)$ is literally
  $\neg\mathit{Con}_D$ (\isn{ku\_kPrv\_cEq01}).
\item $\mathrm{sub}(a, b)$ (\isn{g2DiagSub}) is an explicit primitive
  recursive term: the code of the instance at $b$ of the formula with
  code $a$.  Its law \isn{g2DiagSub\_closed} holds at numerals: for a
  well-formed $t$, $\snull \vdash_{\mathrm{RGA}} \mathrm{sub}(\quo t, \tofn x)
  = \quo{t[\tofn x]}$, where $t[\tofn x]$ substitutes $\tofn x$ for
  the slot variable of $t$.  The law and the term are transcribed in
  the G\"odel paper~\cite{goedel-paper}, in its appendix ``The locale
  layers and the interpretations''.
\item For a code $S$ and a number $x$, the membership formula $x \in S$
  (\isn{fmfml}) is the formula that $S$ decodes to, with its slot
  instantiated at $x$.
\item The union $\bigcup_D A$ (\isn{kunion}) is the code of
  $\exists m.\,(m \in A \land \mathrm{Prv}_D(\mathrm{sub}(m, v_0)))$,
  whose body is \isn{kbody}.  Its membership formula unfolds, at a
  single-slot $A$, to
  \[
    x \in \textstyle\bigcup_D A \;=\; \exists m.\,\bigl(m \in A \land
    \mathrm{Prv}_D(\mathrm{sub}(m, \tofn x))\bigr)
  \]
  (\isn{ku\_inst}), a syntactic identity.
\end{itemize}

\subsection{The specification}
\label{sec:app-kripke:spec}

\begin{thm}[\isn{kunion\_honest}; classical]
\label{thm:app-kunion-spec}
Work in a calculus of \isn{gcalc\_strip}.  Let $D$ be a checker table
and $R$ a rule relation, with $R(P, \Gamma, c)$ saying that $P$ is a
step from the hypotheses $\Gamma$ to the conclusion $c$.  Suppose the
table is step-faithful to $R$: for all $P$, $\Gamma$ and $c$, the
step function $\den D$ that the table denotes is nonzero at $\langle \quo P, \quo
\Gamma\rangle$ and $\quo c$ exactly when $R(P, \Gamma, c)$.  Let $P$
be an $R$-proof of $t[\tofn x]$ from no hypotheses, with $t$
well-formed, let $A$ be single-slot, and let $\Gamma \vdash \quo t \in
A$.  Then $\Gamma \vdash x \in \bigcup_D A$.
\end{thm}

This is \cref{thm:kunion-spec}.  The appendix spells out the main
text's ``faithful to a rule relation'': the table accepts a node
exactly when the node is a step of the relation.

\paragraph{Proof.}
\begin{enumerate}
\item \emph{Faithfulness at the numeral.}  By
  \isn{chkG\_iChkD\_faithful}, at a table faithful to $R$, \rga
  derives $\mathrm{Chk}_D(\quo P, \quo c)$ from no hypotheses exactly
  when $P$ is an $R$-proof of $c$ from no hypotheses.  The G\"odel
  paper~\cite{goedel-paper} transcribes this under ``Closed
  faithfulness and the facts at \iga's table''.  So $\snull \vdash_{\mathrm{RGA}}
  \mathrm{Chk}_D(\quo P, \quo{t[\tofn x]})$.
\item \emph{Move the conclusion code to the substitution term.}  By
  \isn{g2DiagSub\_closed} at the well-formed $t$, \rga derives
  $\quo{t[\tofn x]} = \mathrm{sub}(\quo t, \tofn x)$.  An \rga equation
  between conclusion codes transports acceptance
  (\isn{adi\_iChkD\_conc\_transport}), so $\snull \vdash_{\mathrm{RGA}}
  \mathrm{Chk}_D(\quo P, \mathrm{sub}(\quo t, \tofn x))$.
\item \emph{Embed.}  The calculus contains \rga (\isn{rga\_embed}),
  and weakening from the empty context (\isn{ir\_weaken0}) puts the
  sentence in $\Gamma$.
\item \emph{Existential introduction at the proof code.}  At the
  numeral witness $\quo P$ (\isn{sigma\_intro}, with the substitution
  bookkeeping of \isn{ku\_bsub\_chk\_closed}), $\Gamma \vdash
  \mathrm{Prv}_D(\mathrm{sub}(\quo t, \tofn x))$.
\item \emph{Conjoin.}  With the hypothesis $\Gamma \vdash \quo t \in
  A$, conjunction introduction (\isn{ir\_disjI3}, \isn{ir\_dnegI})
  gives $\Gamma \vdash \quo t \in A \land \mathrm{Prv}_D(\mathrm{sub}(\quo
  t, \tofn x))$.  At the single-slot $A$ this is the body of the union
  at $m = \quo t$ (\isn{ku\_bsub\_body\_gen}).
\item \emph{Existential introduction at the formula code.}  At the
  witness $\quo t$ (\isn{sigma\_intro}), and by \isn{ku\_inst},
  $\Gamma \vdash x \in \bigcup_D A$.
\end{enumerate}
The two representations of ``the instance at $x$'', the substitution
of the metatheory and the term $\mathrm{sub}$, meet only at numerals,
in step~2.  This is why the main text says the instance's code is
read only at numerals.

\paragraph{Technique.}  Existential introduction at a numeral proof
code, obtained through closed faithfulness, is exhibited here.  The
faithfulness itself is the G\"odel paper's.

\subsection{The conversions}
\label{sec:app-kripke:conv}

Fix a table $D$ and a number $x$, and write
\[
  U \;\ldef\; x \in \textstyle\bigcup_D\{e_1\}, \qquad C \;\ldef\;
  \mathit{Con}_D,
\]
where $\{e_1\}$ (\isn{fpair} of $e_1$ with itself) is the code whose
membership formula is $v_0 = e_1 \lor v_0 = e_1$ (\isn{ku\_A}).  By
\isn{ku\_inst\_e1},
\[
  U \;=\; \exists m.\,\bigl((m = e_1 \lor m = e_1) \land
  \mathrm{Prv}_D(\mathrm{sub}(m, \tofn x))\bigr).
\]

\begin{thm}[\isn{kunion\_den\_of\_Con}, \isn{kunion\_Con\_of\_den},
  \isn{kunion\_negCon\_of\_mem}, \isn{kunion\_mem\_of\_negCon},
  \isn{kunion\_den\_iff\_Con}, \isn{kunion\_mem\_iff\_negCon};
  classical, each direction turning a derivation in the calculus into
  another]
\label{thm:app-kunion-conv}
In every calculus of \isn{gcalc\_strip}, at every table $D$, every $x$
and every context $\Gamma$:
\begin{enumerate}
\item if $\Gamma \vdash C$, then $\Gamma \vdash \neg U$
  (\isn{kunion\_den\_of\_Con});
\item if $\Gamma \vdash \neg U$, then $\Gamma \vdash C$
  (\isn{kunion\_Con\_of\_den});
\item if $\Gamma \vdash U$, then $\Gamma \vdash \neg C$
  (\isn{kunion\_negCon\_of\_mem}); and
\item if $\Gamma \vdash \neg C$, then $\Gamma \vdash U$
  (\isn{kunion\_mem\_of\_negCon}).
\end{enumerate}
So $\Gamma \vdash \neg U$ exactly when $\Gamma \vdash C$
(\isn{kunion\_den\_iff\_Con}), and $\Gamma \vdash U$ exactly when
$\Gamma \vdash \neg C$ (\isn{kunion\_mem\_iff\_negCon}).
\end{thm}

This is \cref{thm:kunion-conversions}, with its four directions
separated.  None of them uses any property of $D$.

The proof rewrites a checker conclusion code along an \rga equation.
The rewriting rule \isn{ir\_eq\_subs} acts on a formula with a free
variable: from $\Gamma \vdash a = b$ and $\Gamma \vdash \varphi[a]$ it
derives $\Gamma \vdash \varphi[b]$.  So the proof uses a
\emph{pattern} (\isn{ku\_pat}) in which the conclusion code is that
free variable:
\[
  \pi_D \;\ldef\; \neg\forall p.\,\neg\mathrm{Chk}_D(p, w),
\]
with $w$ the free variable, so that $\pi_D[a] = \mathrm{Prv}_D(a)$
(\isn{ku\_pat\_sub}) and $(\neg\pi_D)[a] = \neg\mathrm{Prv}_D(a)$
(\isn{ku\_pat\_sub\_neg}).  Two facts about the substitution term at
$e_1$ are used.  First, \rga derives $\mathrm{sub}(e_1, \tofn x) =
\quo{0=1}$ from no hypotheses (\isn{ku\_diag\_e1}, \isn{ku\_diag\_e1\_g}):
the formula $0 = 1$ has no free variable, so its instance at $x$ is
itself, and \isn{g2DiagSub\_closed} applies.  Second, under the
hypothesis $v_0 = e_1$ at an open $v_0$, the calculus derives
$\mathrm{sub}(v_0, \tofn x) = \quo{0=1}$ (\isn{ku\_diag\_open\_e1}):
congruence of the compiled term in its first argument
(\isn{cmp\_argI}) moves the hypothesis inside, and the first fact
closes.

\paragraph{Proof.}
\begin{enumerate}
\item \emph{Direction~1, the hardest (\isn{kunion\_den\_of\_Con}).}
  Assume $\Gamma \vdash C$.  $C$ is closed, so $\uparrow\!\Gamma
  \vdash C$ (\isn{ku\_lift\_Con}).  Work under the context
  \[
    H \;=\; v_0\,\jnat,\ \uparrow\!\Gamma ,
  \]
  with $v_0$ a fresh number.  Let $E$ be the equation $v_0 = e_1$.
  $E$ is an equation between two numbers, so it is decided:
  $H \vdash E \lor \neg E$ (\isn{ir\_eqTI}).  The goal at $H$ is
  \[
    H \;\vdash\; \neg(E \lor E) \;\lor\;
    \neg\mathrm{Prv}_D(\mathrm{sub}(v_0, \tofn x)),
  \]
  which is the negated body $\neg\bigl((E \lor E) \land
  \mathrm{Prv}_D(\mathrm{sub}(v_0, \tofn x))\bigr)$ by the definition
  of conjunction.
  \begin{itemize}
  \item \emph{Case $E$.}  \isn{ku\_diag\_open\_e1} gives $\quo{0=1} =
    \mathrm{sub}(v_0, \tofn x)$.  From $C$, double-negation
    introduction gives $\neg\neg C$, which is $(\neg\pi_D)[\quo{0=1}]$
    by \isn{ku\_pat\_sub\_neg} and \isn{ku\_kPrv\_cEq01}.
    \isn{ir\_eq\_subs} along the equation rewrites it to
    $(\neg\pi_D)[\mathrm{sub}(v_0, \tofn x)]$, which is
    $\neg\mathrm{Prv}_D(\mathrm{sub}(v_0, \tofn x))$.  This is the
    right disjunct.
  \item \emph{Case $\neg E$.}  From $\neg E$ twice, \isn{ir\_disjI3}
    gives $\neg(E \lor E)$.  This is the left disjunct.
  \end{itemize}
  The case split on the decided $E$ (\isn{ir\_disjE1}) gives the
  disjunction at $H$.  Universal introduction at the open number
  variable (\isn{ir\_allI\_open}) gives $\Gamma \vdash \forall
  m.\,\neg(\ldots)$, which is $\neg U$ after double-negation
  introduction (\isn{ku\_inst\_e1}).  The proof introduces no
  implication.  So it needs no decidedness of $U$ or of $C$, only that
  of the numeral equation $E$.
\item \emph{Direction~2 (\isn{kunion\_Con\_of\_den}).}  $\neg U$ is
  $\neg\neg\forall m.\,\neg(\ldots)$.  Double-negation elimination and
  instantiation at $\tofn{e_1}$ followed by a $\beta$-step
  (\isn{g\_allE\_beta}, \isn{ku\_bsub\_body}) give
  \[
    \Gamma \vdash \neg\bigl((e_1 = e_1 \lor e_1 = e_1) \land
    \mathrm{Prv}_D(\mathrm{sub}(e_1, \tofn x))\bigr).
  \]
  The first conjunct is derivable by reflexivity, so the case split on
  $\neg a \lor \neg b$ yields $\Gamma \vdash
  \neg\mathrm{Prv}_D(\mathrm{sub}(e_1, \tofn x))$.  \isn{ir\_eq\_subs}
  along \isn{ku\_diag\_e1\_g} rewrites the code to $\quo{0=1}$, which
  gives $\neg\neg C$.  Double-negation elimination gives $C$.
\item \emph{Direction~3 (\isn{kunion\_negCon\_of\_mem}).}  Existential
  elimination on $U$ (\isn{sigma\_elim}) works under the witness
  hypothesis $(E \lor E) \land \mathrm{Prv}_D(\mathrm{sub}(v_0, \tofn
  x))$ at an open $v_0$.  Both conjuncts follow.  In either case of
  $E \lor E$, \isn{ku\_diag\_open\_e1} and \isn{ir\_eq\_subs} turn
  $\mathrm{Prv}_D(\mathrm{sub}(v_0, \tofn x))$ into
  $\mathrm{Prv}_D(\quo{0=1})$, which is $\neg C$.
\item \emph{Direction~4 (\isn{kunion\_mem\_of\_negCon}).}  $\neg C$ is
  $\mathrm{Prv}_D(\quo{0=1})$.  \isn{ku\_diag\_e1\_g}, read backwards,
  rewrites it to $\mathrm{Prv}_D(\mathrm{sub}(e_1, \tofn x))$.
  Conjunction with $e_1 = e_1 \lor e_1 = e_1$ and existential
  introduction at $\tofn{e_1}$ give $U$.
\item The two equivalences are the pairs (1, 2) and (3, 4).
\end{enumerate}

\paragraph{Techniques.}  Two techniques are exhibited here.  The first
rewrites a checker conclusion code along an \rga equation through a
pattern with the code as a free variable (\isn{ku\_pat} with
\isn{ir\_eq\_subs}).  The second is a case split on a decided numeral
equation at an open variable, followed by universal introduction, in
place of an implication introduction; Appendix~\ref{sec:app-pg:hc} uses it
again for \isn{hc\_not\_self}.

At \oga's checker the conversions give \cref{thm:kunion-fict}, whose
proof (\isn{oga\_kunion\_fict}) uses all three clauses of
\cref{thm:oga-goedel2}: \isn{oga\_goedel2} for the absence of a
denial, \isn{oga\_not\_refutes\_ConOGA} for the absence of an
affirmation, and \isn{oga\_ConOGA\_decided}, through the gate
\isn{oga\_kunion\_gate}, for the decidedness.

\subsection{The tower in set clothing}
\label{sec:app-kripke:tower}

The levels are given by lists of truth terms.  For a list $L$,
\isn{lvl\_ent}~$L$ is the entailment of \iga with the bivalence of
every term in $L$.  The constant-free stratified lists form the
inductive set \isn{stratC}: the empty list is in it, and if $L$ is,
so is $L$ followed by the constant-free truth term \isn{cfTrL}~$L$
of $L$.  At the level checker $\mathrm{chkL}\,L$ of $L$, whose table
is $\mathrm{drvChkIdxG}(\mathrm{chkL}\,L)$, the union is
\[
  \textstyle\bigcup_L\{e_1\} \;\ldef\;
  \bigcup_{\mathrm{drvChkIdxG}(\mathrm{chkL}\,L)}\{e_1\}
\]
(\isn{kU}), and its consistency sentence is the level consistency
sentence of the companion paper:
$\mathit{Con}_{\mathrm{drvChkIdxG}(\mathrm{chkL}\,L)} = \ConL$
(\isn{ku\_Con\_chkL}).  Write $L^+$ for $L$ followed by
\isn{cfTrL}~$L$, and $U_L$ for $x \in \bigcup_L\{e_1\}$.

\begin{thm}[\isn{kU\_tower}, \isn{kU\_tower\_strict},
  \isn{kU\_Nil\_undecided}, \isn{kU\_denial\_omega\_true}; classical,
  with the denial in clause~1 a derivation in the next level]
\label{thm:app-ku-tower}
For every $L$ in \isn{stratC} and every number $x$:
\begin{enumerate}
\item $\mathrm{lvl\_ent}\,L^+\ \snull \vdash \neg U_L$;
\item $\mathrm{lvl\_ent}\,L$ derives neither $\neg U_L$ nor $U_L$
  from no hypotheses, and $\mathrm{lvl\_ent}\,L^+$ does not derive
  $U_L$;
\item $\neg U_L$ is true in $\Mw$ (\isn{kU\_denial\_omega\_true}); and
\item \iga does not derive $U_{[\,]}\,\jbool$
  (\isn{kU\_Nil\_undecided}).
\end{enumerate}
Moreover, for $i < j \le$ the length of $L$, the level of the
length-$j$ prefix of $L$ derives $\neg U_{L_i}$, where $L_i$ is the
length-$i$ prefix, and the level of $L_i$ derives neither $\neg
U_{L_i}$ nor $U_{L_i}$ (\isn{kU\_tower\_strict}).
\end{thm}

This is \cref{thm:ku-tower}.  The restatement makes explicit that
every level's derivations here are from no hypotheses.

The proof cites the companion paper's tower~\cite{iga-paper}: the
level consistency \isn{cf\_lvl\_Con} ($\mathrm{lvl\_ent}\,L^+$
derives $\ConL$ at every $L$ in \isn{stratC}), G\"odel's second
theorem at a level \isn{cf\_lvl\_goedel2} ($\mathrm{lvl\_ent}\,L$
does not derive $\ConL$), the strict separation \isn{cf\_tower\_strict},
the consistency of every stratified level \isn{level\_consistentC}
(from its soundness for the closed-off model), and the monotonicity
\isn{cf\_lvl\_mono} (a level's entailment grows with the set of the
list's elements).  The generic G\"odel theorem behind
\isn{cf\_lvl\_goedel2} is transcribed in the G\"odel
paper~\cite{goedel-paper}, in its appendices ``G\"odel II in full''
and ``The locale layers and the interpretations''.  First, the conversions
are restated at the levels: at the calculus of any list $L'$
(through \isn{cf\_lvl\_strip}) and the table of any $L$,
\isn{kU\_den\_iff\_Con} says that $L'$ derives $\neg U_L$ exactly when
it derives $\ConL$, and \isn{kU\_mem\_iff\_negCon} says that $L'$
derives $U_L$ exactly when it derives $\neg\ConL$.  Both are
\cref{thm:app-kunion-conv} rewritten by \isn{ku\_Con\_chkL}.

\paragraph{Proof.}
\begin{enumerate}
\item \emph{Clause~1.}  By \isn{kU\_den\_iff\_Con} at $L' = L^+$, the
  goal is $\mathrm{lvl\_ent}\,L^+\ \snull \vdash \ConL$, which is
  \isn{cf\_lvl\_Con}.
\item \emph{Clause~2, not denied at $L$.}  By \isn{kU\_den\_iff\_Con}
  at $L' = L$, a denial would be a derivation of $\ConL$ at $L$,
  which \isn{cf\_lvl\_goedel2} excludes.
\item \emph{Clause~2, not affirmed one level up}
  (\isn{ku\_next\_not\_negCon}).  By \isn{kU\_mem\_iff\_negCon}, an
  affirmation at $L^+$ is a derivation of $\neg\ConL$ there.  With
  \isn{cf\_lvl\_Con} and negation elimination (\isn{ir\_negE}) this
  gives $\mathrm{lvl\_ent}\,L^+\ \snull \vdash 0 = 1$.  $L^+$ is
  stratified (\isn{stratC\_snoc}), so \isn{level\_consistentC}
  excludes it.
\item \emph{Clause~2, not affirmed at $L$.}  The elements of $L$ are
  among those of $L^+$, so an affirmation at $L$ transfers to $L^+$
  (\isn{cf\_lvl\_mono}), against step~3.
\item \emph{The strict form.}  Instantiate \isn{cf\_tower\_strict}
  (its second conjunct, through \isn{kU\_den\_iff\_Con} at the
  length-$j$ prefix) and the first two clauses at the length-$i$
  prefix, which is stratified (\isn{cf\_stratC\_take}).
\item \emph{Clause~4.}  The level of the empty list is \iga
  (\isn{cf\_lvl\_Nil\_derives}).  A decidedness certificate is a
  derivable disjunction (\isn{ir\_boolE}).  By \iga's disjunction
  property (\isn{gi\_disj\_prop}) one disjunct would be derivable.
  Steps~2 and~4 at $L = [\,]$ exclude both.
\item \emph{Clause~3.}
  \begin{enumerate}
  \item \isn{ku\_ConL\_instances\_refuted}: for every $n$, \rga
    refutes $\mathrm{Chk}(\tofn n, e_1)$ at the level table of $L$.
    The instance is decided in \rga (\isn{adi\_hq\_iChkD}), so by
    \rga's disjunction property (\isn{ir\_disj\_prop}) \rga affirms
    or refutes it.  An affirmation would be read back, through
    \isn{drvChkL\_fires\_iff} and
    \isn{chkG\_iChkD\_genuine\_proves}, as a proof of $0 = 1$ at the
    level of $L$, against \isn{level\_consistentC}.
  \item \isn{ku\_omv\_ConL}: every numeral instance of $\ConL$ is
    therefore an \rga theorem, true in $\Mw$, and a universal whose
    numeral instances are all true is true
    (\isn{omv\_all\_of\_instances}).  So $\ConL$ is true in $\Mw$.
  \item In \iga, from the hypothesis $\ConL$, the conversion
    \isn{kU\_den\_iff\_Con} at $L' = [\,]$ derives $\neg U_L$.  \iga
    is sound for $\Mw$ (\isn{gi.omega\_sound}), and the hypothesis is
    true there, so $\neg U_L$ is true in $\Mw$.
  \end{enumerate}
\end{enumerate}

\paragraph{Techniques.}  Two techniques are exhibited here.  The first
restates a consistency tower through a conversion lemma (steps~1--5).
The second shows a sentence undecided at a proof-grounded system from
three facts: it is not affirmed, it is not denied, and the system has
the disjunction property (step~6).  The Liar's row at level~$0$
invokes the second by name.

\subsection{The statuses and the Liar}
\label{sec:app-kripke:liar}

The statuses are definitions in \isn{KU\_Core}; they mechanize the
status frame of \cref{sec:bg:frame}.  Each is a predicate
of an entailment $\vdash$ and a sentence $\varphi$, with every
derivation from no hypotheses.
\begin{itemize}
\item \emph{affirmed} (\isn{kst\_affirmed}): $\vdash \varphi$;
  \emph{denied} (\isn{kst\_denied}): $\vdash \neg\varphi$;
  \emph{decided} (\isn{kst\_decided}): $\vdash \varphi\,\jbool$.
\item \emph{open} (\isn{kst\_open}): neither affirmed nor denied;
  \emph{fiction} (\isn{kst\_fict}): decided and open;
  \emph{undecided} (\isn{kst\_undec}): not decided and open.
\item \emph{omega fact} (\isn{kst\_ofact}): affirmed with $\varphi$
  true in $\Mw$, or denied with $\neg\varphi$ true in $\Mw$.
\item \emph{Kripke fact} (\isn{kst\_kfact}): affirmed or denied, with
  $\varphi$ having no value in $\Mw$.
\item \emph{split} at a truth term $T$ and a point $p$
  (\isn{kst\_split}): affirmed, with $\vdash \neg(T\cdot p)$.
\end{itemize}
The Liar is $\lambda_{\mathrm L} \ldef \neg(\Tr\cdot p_{\mathrm L})$
(\isn{trLiar}), at its own point $p_{\mathrm L} \ldef \langle 0,
\langle\quo{\lambda_{\mathrm L}}, 1\rangle\rangle$ (\isn{liarPt}): the
truth term is false at the code of the Liar itself.  Level~$1$ of the
tower of $\Tr$ is \isn{itb}, \iga with the bivalence of $\Tr$.
$\mathrm{MC}$ is the valuation of the closed-off model.

\begin{thm}[\isn{liar\_valueless}, \isn{liar\_row\_0},
  \isn{liar\_row\_1}, \isn{lvl\_mix\_sound}, \isn{kU\_mixed\_level\_1};
  classical, with the Liar's affirmation at level~$1$ a derivation in
  that level]
\label{thm:app-liar-rows}
The Liar and the mixed level have the following statuses.
\begin{enumerate}
\item The Liar has no value in $\Mw$ (\isn{liar\_valueless}).
\item The Liar is undecided at \iga (\isn{liar\_row\_0}).
\item At \isn{itb}, the Liar is affirmed, a Kripke fact and split at
  $\Tr$ and $p_{\mathrm L}$; it is true in the closed-off model; and
  \isn{itb} does not derive $\Tr\cdot p_{\mathrm L}$
  (\isn{liar\_row\_1}).
\item For every $L$ in \isn{stratC}, the level of $L$ followed by
  $\Tr$ does not derive $0 = 1$ (\isn{lvl\_mix\_sound}).
\item The level of $[\Trc, \Tr]$ denies $U_{[\,]}$, does not affirm
  it, affirms the Liar and does not derive $0 = 1$
  (\isn{kU\_mixed\_level\_1}).
\end{enumerate}
\end{thm}

This is \cref{thm:liar-rows} with the mixed level of the paragraph
after it.

\paragraph{Proof.}
\begin{enumerate}
\item \emph{No value.}  The Liar is not true in $\Mw$
  (\isn{up\_liar\_not\_true}, in the companion paper's main text, in
  its subsection measuring one closing-off~\cite{iga-paper}).  It is
  not false either (\isn{liar\_omv\_not\_false}).  If it were false,
  $\Tr\cdot p_{\mathrm L}$ would be true, which puts the Liar's
  value-$1$ point into the least fixed point of the truth body
  (\isn{gfix\_omv\_eq\_lfp}), against \isn{liar\_pt\_not\_lfp}.
\item \emph{Level~$0$.}  \iga does not affirm the Liar
  (\isn{gi\_not\_liar}): \iga is sound for $\Mw$, and the Liar is not
  true there.  \iga does not deny it either.  A denial at \iga, the
  level of the empty list, would transfer to the level of $[\Tr]$,
  which is \isn{itb} (\isn{cf\_lvl\_mono}, \isn{lvl\_itb\_ent}).
  There it is excluded by the fourth conjunct of \isn{itb\_kf\_triple}.
  Undecidedness follows by the technique of
  Appendix~\ref{sec:app-kripke:tower}, step~6.
\item \emph{Level~$1$.}  \isn{itb} derives the Liar
  (\isn{itb\_liar}).  The Liar is true in the closed-off model by the
  closed-off soundness of \isn{itb} (\isn{itb\_closed\_off\_sound\_L}).
  It is a Kripke fact by step~1.  It is split because it is literally
  $\neg(\Tr\cdot p_{\mathrm L})$.  \isn{itb} does not derive $\Tr\cdot
  p_{\mathrm L}$ by \isn{itb\_kf\_triple}.  \isn{itb\_liar} and
  \isn{itb\_kf\_triple} are summarized in the companion
  paper~\cite{iga-paper}, in its appendix ``The ordinal: stage-indexed
  soundness'' (the step on the truth term's self-application clause
  and the Liar).
\item \emph{The mixed level.}  \isn{lvl\_mix\_sound} is the general
  consistency theorem \isn{level\_consistent\_gen}, whose hypotheses
  are that every element of the list is closed and decided in the
  closed-off model (\isn{stratC\_LD}, \isn{stratL\_MCdec}).  In
  \isn{kU\_mixed\_level\_1} the denial comes from
  \isn{kU\_Nil\_denied\_next} by monotonicity, since $[\Trc]$ is
  contained in $[\Trc, \Tr]$.  The Liar comes from \isn{itb} by
  monotonicity.  An affirmation together with the denial would derive
  $0 = 1$, against \isn{lvl\_mix\_sound}.
\end{enumerate}

\paragraph{Technique.}  Monotonicity of a level's entailment along its
list (\isn{cf\_lvl\_mono}) moves facts between the two towers, the
constant-free one and the one of $\Tr$.  It is exhibited here.

\paragraph{The status rows.}  The rows of \cref{tab:kripke-status} are
one-line unfoldings of the status definitions.  \isn{kU\_row\_Nil}
(undecided at \iga) is clause~4 of \cref{thm:app-ku-tower}.
\isn{kU\_row\_open} (open at every stratified $L$) is clause~2.
\isn{kU\_row\_next} (denied and an omega fact one level up) is
clauses~1 and~3.  The level-$2$ entry of the row of $U_{[\,]}$ is
\isn{kU\_tower\_strict} at a stratified list of length~$2$, with $i =
0$ and $j = 2$, and clause~3 for the denial's truth.  \isn{kUO\_row}
(a fiction at \oga) is
\cref{thm:kunion-fict}, through \isn{oga\_kunion\_decided},
\isn{oga\_kunion\_not\_affirmed} and \isn{oga\_kunion\_not\_denied}.
The Liar's level~$1$ is on the tower of $\Tr$, and the union's levels
are on the constant-free tower.  The mixed level of clause~5 is the
one level that carries rows from both.

\section{Sets and Types without \textsc{ati}}
\label{sec:app-pg}
\sloppy	%

This appendix gives the proofs behind \cref{sec:pg}, and the full
statements of the two results that the main text summarizes in prose,
the data fragment (\cref{thm:pg-dfrag}) and restricted quantification over
undecided domains (\cref{thm:pg-shadow}).  Three proofs
are transcribed in full: bivalence for the inductive predicate against the halting gap
(Appendix~\ref{sec:app-pg:wbiv}), the boundary of the data fragment
(Appendix~\ref{sec:app-pg:boundary}), and the equivalence of the shadow
quantifier's decidedness rule with \textsc{ati}
(Appendix~\ref{sec:app-pg:xihi}).  The short proofs of the status theorem and
of the failure of the $\in$-induction sentence are transcribed too,
because the rest of the appendix invokes them.  The inductive-predicate locale, the internal transitive core and
the data fragment are compressed: their steps are named and one case
of each is worked.  Ground induction's soundness, which stands behind
\isn{gfix\_TI}, \isn{o\_ind} and \isn{wt\_elim}, is transcribed in the
companion paper on induction~\cite{iga-paper}, in its appendix ``The
soundness case of ground induction''.

\paragraph{Proof-grounded calculi.}  The locale \isn{gsem\_sound}
fixes a calculus, written $\vdash$ below, whose step relation is sound
for its own certificate semantics, the semantics whose certificates
are the calculus's own derivations (\cref{sec:pg:status}).  Three
consequences carry everything below.  They are proved in the companion
paper on induction, in its theorem on proof-groundedness, and are
used here as an interface.
\begin{itemize}
\item The \emph{disjunction property} (\isn{gs\_disj\_prop}): if
  $\snull \vdash a \lor b$, then $\snull \vdash a$ or $\snull \vdash
  b$.
\item The \emph{witness property} (\isn{gs\_not\_all\_witness}): if
  $\snull \vdash \neg\forall v.\,\varphi$, then $\snull \vdash
  \neg\varphi[\tofn n]$ for some $n$.
\item \emph{Truth in $\Mw$} (\isn{gs\_omega\_true}): a closed sentence
  derivable from no hypotheses is true in $\Mw$.  It rests on
  \isn{gwosr\_omv}: the certificate semantics refines the omega model $\Mw$.
\end{itemize}
The statuses are those of Appendix~\ref{sec:app-kripke:liar}.  A calculus
\emph{certifies} a family $f$ (\isn{pg\_cert}) when it derives, from
no hypotheses, the uniform decidedness sentence $\forall
v.\,((\uparrow\!f)\cdot v)\,\jbool$, written $\forall v.\,(f\,v)\,\jbool$
below (\isn{pg\_certfm}).

\subsection{No fictions}
\label{sec:app-pg:status}

\begin{thm}[\isn{pg\_decided\_iff}, \isn{pg\_no\_fict},
  \isn{pg\_no\_kfact}, \isn{pg\_status}, \isn{pg\_cert\_factual},
  \isn{pg\_cert\_not\_gap}; classical]
\label{thm:app-pg-status}
In every calculus of \isn{gsem\_sound}, for every sentence $\varphi$
and every family $f$:
\begin{enumerate}
\item $\varphi$ is decided exactly when it is affirmed or denied
  (\isn{pg\_decided\_iff});
\item $\varphi$ is not a fiction (\isn{pg\_no\_fict}) and not a Kripke
  fact (\isn{pg\_no\_kfact});
\item $\varphi$ is an omega fact or undecided (\isn{pg\_status});
\item if the calculus certifies $f$, then $f\cdot\tofn n$ is an omega
  fact for every $n$ (\isn{pg\_cert\_factual}); and
\item if some $f\cdot\tofn n$ is undecided, the calculus does not
  certify $f$ (\isn{pg\_cert\_not\_gap}).
\end{enumerate}
The instances are \rga (\isn{pg\_rga\_gsem\_sound}), \iga
(\isn{gi\_gsem\_sound}), \iga with $\mathrm{AccBiv}$ at the Veblen
order and at Buchholz's order, and \iga with $\mathrm{AccBiv}_R$ at a
closed, well-formed order $R$ under two hypotheses
(\isn{givR\_gsem\_sound}): the pairs $(m, n)$ at which \iga does not
refute $R\,\tofn m\,\tofn n$ form a well-founded relation, and the
extended system derives $\mathrm{Acc}_R\cdot v_0$ from $v_0\,\jnat$.
\end{thm}

This is \cref{thm:pg-status}, with its clauses separated.  The
instance theorems carry the prefixes \isn{pg\_rga\_}, \isn{pg\_iga\_},
\isn{pg\_giv\_}, \isn{pg\_givR\_} and \isn{pg\_givbh\_}.  The
soundness of the accessibility rungs for their certificate semantics
is transcribed in the companion paper~\cite{iga-paper}, in its
appendix ``The ordinal: stage-indexed soundness'' (the step with
\isn{gs\_acc\_total}).

\paragraph{Proof.}
\begin{enumerate}
\item \emph{No fiction.}  A decided open $\varphi$ gives $\snull
  \vdash \varphi \lor \neg\varphi$.  The disjunction property gives
  one side, so $\varphi$ is affirmed or denied, against its openness.
\item \emph{Decided exactly when affirmed or denied.}  The forward
  direction is step~1.  The backward direction is disjunction
  introduction.
\item \emph{Omega fact or undecided.}  An affirmed $\varphi$ is true
  in $\Mw$, and a denied one has $\neg\varphi$ true in $\Mw$, both by
  \isn{gs\_omega\_true}.  So a verdict is an omega fact.  Without a
  verdict, $\varphi$ is not decided, by step~2, and so it is
  undecided.
\item \emph{No Kripke fact.}  A verdict makes $\varphi$ or
  $\neg\varphi$ true in $\Mw$ (\isn{gs\_omega\_true}, and
  \isn{omv\_not\_inv} for a denial), so $\varphi$ has a value in
  $\Mw$.
\item \emph{Certified families.}  Instantiating the uniform
  certificate at $\tofn n$ and taking a $\beta$-step gives
  $\snull \vdash (f\cdot\tofn n)\,\jbool$ (\isn{pg\_certfm\_decided}).
  Steps~2 and~3 then make $f\cdot\tofn n$ an omega fact.
\item \emph{Gaps.}  \isn{pg\_cert\_not\_gap} is step~5 contraposed:
  an undecided instance is not an omega fact.
\end{enumerate}
A dependency check in the theory confirms that \isn{pg\_no\_fict}
reaches \isn{gs\_disj\_prop}.

\paragraph{Technique.}  The proof-grounded reading of a status, by
the disjunction property together with truth in $\Mw$, is the
technique of Appendix~\ref{sec:app-kripke:tower}, step~6, at a generic
proof-grounded calculus.

\paragraph{The halting family.}  For a point $x$, the family
$\mathrm{ofam}(x) \ldef \lambda y.\,\mathrm{sfiApp}\cdot\langle x,
x\rangle\cdot y = 0$ (\isn{ofam}) says, at $y$, that the diagonal
computation at $x$ has not halted by stage $y$.  \rga certifies it at
every $x$ (\isn{pg\_rga\_cert\_ofam}): each instance is decided by
computation (\isn{ir\_ofam\_instance\_bool}), and universal
introduction at an open number (\isn{ir\_allI\_open}) collects them.
Some non-halting $x$ has $\snull \nvdash_{\mathrm{IGA}} (\forall
\mathrm{ofam}(x))\,\jbool$ (\isn{gi\_halting\_undecided}; the companion
paper~\cite{iga-paper} states it by that name).  At that point
\isn{pg\_iga\_cert\_not\_halting} holds: for every well-formed $f$ and
every $n$ such that $f\cdot\tofn n$ head-reduces in one step to
$\forall\mathrm{ofam}(x)$, \iga does not certify $f$.  Its proof is
\isn{pg\_cert\_not\_gap\_step}, clause~5 moved along one head step
(\isn{pg\_decided\_step}).

\subsection{The hereditarily finite sets}
\label{sec:app-pg:hf}

The set rules are an interface of packages, each a locale over a
calculus.  It names a set predicate $\mathrm{sS}$, membership and
equality between sets, set-relativized quantifiers $\forall^{\mathrm
s}$ and $\exists^{\mathrm s}$, bounded quantifiers $\forall z \in a$
and $\exists z \in a$, separation $\mathrm{sSep}$, replacement
$\mathrm{sRep}$ and a choice term $\mathrm{sCh}$.
\isn{gset\_bati} carries the \emph{bounded rule} (\isn{gs\_bati}):
from $\Gamma \vdash \mathrm{sS}\,a$ and $\Gamma \vdash \forall z \in
a.\,((\uparrow\!f)\cdot z)\,\jbool$, derive $\Gamma \vdash (\forall z
\in a.\,f\,z)\,\jbool$.  \isn{gset\_ext\_bati} adds the
extensionality rule \isn{gs\_ext}, and \isn{gzf\_hf\_minus}, the
interface without set-level \textsc{ati}, contains
\isn{gset\_ext\_bati}.  Every calculus with \rga's rules realizes
\isn{gzf\_hf\_minus} at the hereditarily finite sets (the sublocale
\isn{hfR}, in \isn{HF\_InstB}): the set predicate is $a\,\jnat$, set
equality is \rga's $=$, and membership is the Ackermann membership
\isn{rga.hfMem}.  The $\Delta_0$ formulas are the inductive set
\isn{d0\_fm}: $\mathrm{d0}(k, \varphi)$ holds when $\varphi$ is built
from membership and equality atoms between the variables below $k$
by negation, disjunction and bounded quantifiers over a variable.

\begin{thm}[\isn{gs\_zf\_ext\_bati}, \isn{gs\_d0\_fm\_decided},
  \isn{gs\_zf\_sep\_d0}, \isn{gs\_zf\_coll\_d0\_rule}; classical, with
  each conclusion a derivation in the calculus]
\label{thm:app-pg-hf}
Over the interface of set packages:
\begin{enumerate}
\item In \isn{gset\_ext\_bati}, at every context $\Gamma$:
  $\Gamma \vdash \forall^{\mathrm s} a\, \forall^{\mathrm s} b\,
  \bigl(\forall^{\mathrm s} z\,(z \in a \liff z \in b) \limp a =
  b\bigr)$.
\item In \isn{gset\_bati}: if $\mathrm{d0}(k, \varphi)$ and
  $\mathrm{sS}\,v_i \in \Gamma$ for every $i < k$, then $\Gamma \vdash
  \varphi\,\jbool$.
\item In \isn{gzf\_hf\_minus}: if $\Gamma$ is well-formed,
  $\mathrm{d0}(k + 1, \varphi)$, $\mathrm{sS}\,v_i \in \Gamma$ for
  every $i < k$, and $\Gamma \vdash \mathrm{sS}\,a$, then
  \[
    \Gamma \vdash \forall^{\mathrm s} z\,\bigl(z \in
    \mathrm{sSep}(a, \lambda\varphi) \liff z \in a \land \varphi[z]\bigr).
  \]
\item In \isn{gzf\_hf\_minus}: if $\Gamma$ is well-formed,
  $\mathrm{d0}(k + 2, \varphi)$, $\mathrm{sS}\,v_i \in \Gamma$ for
  every $i < k$, $\Gamma \vdash \mathrm{sS}\,a$ and $\Gamma \vdash
  \forall x \in a\, \exists^{\mathrm s} y\, \varphi$, then
  \[
    \Gamma \vdash \forall x \in a\; \exists y \in \mathrm{sRep}(a,
    \lambda x.\,\mathrm{sCh}(\lambda y.\,\varphi)).\; \varphi .
  \]
\end{enumerate}
\end{thm}

This is \cref{thm:pg-hf}.  The restatement shows the form of
separation: a schema whose instances quantify over $z$, with the set
parameters as hypotheses, while extensionality is one closed sentence
(at \rga, \isn{hf\_rga\_ext\_sentence}).  The inheritance at \rga and
\iga is \isn{hf\_rga\_zf\_ext\_bati}, \isn{hf\_iga\_zf\_ext\_bati},
\isn{hf\_rga\_zf\_sep\_d0}, \isn{hf\_iga\_zf\_sep\_d0},
\isn{hf\_rga\_zf\_coll\_d0} and \isn{hf\_iga\_zf\_coll\_d0}.  With
set-level \textsc{ati}, in the interface \isn{gzf\_hf}, the
collection sentence for pure formulas holds at any set term
(\isn{gs\_zf\_coll\_sent}), and \oga\ inherits it
(\isn{hf\_oga\_zf\_coll\_sent}), beside foundation and separation for
pure formulas as sentences (\isn{hf\_oga\_zf\_found},
\isn{hf\_oga\_zf\_sep\_pure}).

\paragraph{Proof.}
\begin{enumerate}
\item \emph{Inclusion is decided} (\isn{gs\_sub\_TB}).  For set
  variables $v_i$ and $v_j$, $v_i \subseteq v_j$ is the bounded
  universal $\forall z \in v_i.\, z \in v_j$.  Membership between
  sets is decided (\isn{gs\_memTI}), so the bounded rule decides the
  inclusion.
\item \emph{A failed inclusion refutes the antecedent}
  (\isn{gs\_nsub\_wit}, \isn{gs\_nsub\_not\_ext}).  From $\neg(v_i
  \subseteq v_j)$ the calculus derives a member of $v_i$ outside
  $v_j$, and that member refutes $\forall^{\mathrm s} z\,(z \in v_i
  \liff z \in v_j)$.
\item \emph{The antecedent is decided} (\isn{gs\_ext\_ante\_TB}), the
  key step.  Let $H'$ be $v_i \subseteq v_j \land v_j \subseteq v_i$.
  $H'$ is decided by step~1 (\isn{gs\_and\_TB}).
  \begin{itemize}
  \item \emph{Case $H'$.}  Under an eigen-set $z$, the two inclusions
    give $z \in v_i \limp z \in v_j$ and back (\isn{gs\_subD}).  Both
    memberships are decided (\isn{gs\_memTI}), so \isn{gs\_iffI}
    gives the biconditional.  Universal introduction
    (\isn{gs\_allI\_open}) gives the antecedent.
  \item \emph{Case $\neg H'$.}  $\neg H'$ gives $\neg(v_i \subseteq
    v_j) \lor \neg(v_j \subseteq v_i)$ (\isn{gs\_nandE}).  Each side
    refutes the antecedent by step~2.
  \end{itemize}
  So the antecedent is affirmed or refuted in each case, and it is
  decided.
\item \emph{Extensionality} (\isn{gs\_zf\_ext\_bati}).  Under two
  eigen-sets the antecedent is decided, by step~3.  Under the
  antecedent the interface's extensionality rule \isn{gs\_ext} gives
  the equation.  Implication introduction at a decided antecedent
  (\isn{ir\_impI\_bool}) gives the implication, and two universal
  introductions (\isn{gs\_allI\_open}) close.  Set-level \textsc{ati}
  is not used: the theory's dependency check confirms that the proof
  avoids \isn{gs\_sati} and \isn{gs\_zf\_ext}.
\item \emph{$\Delta_0$ decidedness} (\isn{gs\_d0\_fm\_decided}), by
  rule induction on $\mathrm{d0}(k, \varphi)$, with motive: \emph{for
  every $\Gamma$ that contains $\mathrm{sS}\,v_i$ for every $i < k$,
  $\Gamma \vdash \varphi\,\jbool$}.  The atoms are decided by
  \isn{gs\_memTI} and \isn{gs\_eqTI}.  Negation and disjunction
  preserve decidedness (\isn{ir\_negTI}, \isn{ir\_orTI}).  The
  bounded quantifiers are the worked case.  The induction hypothesis
  is applied at the lifted context with one more set hypothesis, for
  the bound variable; a $\beta$-step (\isn{gs\_conv\_TB}) matches the
  body, and the bounded rule closes (\isn{gs\_ball\_TB\_open},
  \isn{gs\_bex\_TB\_open}).
\item \emph{$\Delta_0$ separation} (\isn{gs\_zf\_sep\_d0}).  The
  separation package's gate, $\forall z \in a.\,\varphi[z]\,\jbool$,
  holds by step~5, so $\mathrm{sSep}(a, \lambda\varphi)$ is a set.
  Both sides of the biconditional are decided, by step~5 and
  \isn{gs\_memTI}.  \isn{gs\_sep\_memD} and \isn{gs\_sep\_memI} give
  the two implications, and \isn{gs\_iffI} with \isn{gs\_allI\_open}
  closes.
\item \emph{$\Delta_0$ collection as a rule}
  (\isn{gs\_zf\_coll\_d0\_rule}).  At a member $v_0$ of $a$, $\varphi$
  is decided at every set (step~5) and has a witness (the premise).
  So the chosen witness $\mathrm{sCh}(\lambda y.\,\varphi)$ is a set
  satisfying $\varphi$ (\isn{gs\_ch\_S}, \isn{gs\_ch\_spec}).
  \isn{gs\_eq\_conv} identifies the $\beta$-redex of the replacing
  operation with it, and the image $\mathrm{sRep}(\ldots)$ contains
  it (\isn{gs\_rep\_memI}).  Bounded existential introduction closes.
  The premise $\forall x \in a\,\exists^{\mathrm s} y\,\varphi$ is an
  unbounded existential at each member, and it is not claimed decided.
  So the result is a rule and not a sentence.
\end{enumerate}

\paragraph{Techniques.}  Two techniques are exhibited here: the
passage from a rule to a sentence through a decided antecedent
(\isn{ir\_impI\_bool}, step~4), and bounded decidedness by rule
induction on the formula grammar (step~5).

\subsection{The \texorpdfstring{$\in$}{membership}-induction sentence}
\label{sec:app-pg:found}

\begin{thm}[\isn{pg\_found\_sentence\_fails},
  \isn{gi\_found\_sentence\_fails}, \isn{rga\_found\_sentence\_fails};
  classical]
\label{thm:app-pg-found}
The sentence form of $\in$-induction fails as follows.
\begin{enumerate}
\item In every calculus of \isn{gsem\_sound}: if $f$ is well-formed
  and $\snull \nvdash (\forall\cdot f)\,\jbool$, then
  \[
    \snull \nvdash \bigl(\forall y.\,((\forall z \in y.\, f\,z) \limp
    f\,y)\bigr) \limp \forall\cdot f ,
  \]
  with $\forall z \in y$ the hereditarily finite bounded quantifier
  (\isn{hfBall}).
\item There is an $x$ outside the diagonal halting set \isn{diagK}
  such that \rga certifies $\mathrm{ofam}(x)$ and \iga does not
  derive that sentence at $f = \mathrm{ofam}(x)$
  (\isn{gi\_found\_sentence\_fails}).  The same holds with \rga in
  place of \iga (\isn{rga\_found\_sentence\_fails}).
\end{enumerate}
\end{thm}

This is \cref{thm:pg-found}, with the general form at every
proof-grounded calculus stated as clause~1.
\isn{gi\_found\_dec\_sentence\_fails} restates clause~2 in the
interface's vocabulary.

\paragraph{Proof.}
\begin{enumerate}
\item By the definition of implication, the sentence is the
  disjunction $\neg\mathit{Ant} \lor \forall\cdot f$, with
  $\mathit{Ant}$ the induction antecedent.  If it were derivable, the
  disjunction property would make one side derivable.
\item \emph{Right side.}  A derivation of $\forall\cdot f$ gives
  $(\forall\cdot f)\,\jbool$ by disjunction introduction, against the
  hypothesis.
\item \emph{Left side.}  $\neg\mathit{Ant}$ refutes a universal.  The
  witness property gives a numeral $n$ with $\snull \vdash
  \neg(\ldots)\cdot\tofn n$.  A $\beta$-step (\isn{ir\_conv\_negE} at
  \isn{hs\_beta}) gives $\neg(\neg(\forall z \in \tofn n.\, f\,z)
  \lor f\cdot\tofn n)$.  \isn{ir\_disjE3} extracts $\neg(f\cdot\tofn
  n)$, and \isn{ir\_not\_allI} refutes $\forall\cdot f$.  That again
  decides the universal.
\item \emph{Instances.}  At \iga, take the point $x$ of
  \isn{gi\_halting\_undecided} and the certification
  \isn{pg\_rga\_cert\_ofam}.  At \rga, the undecidedness at \iga
  transfers down, since \rga's derivations embed in \iga's
  (\isn{pg\_iga\_embed}).
\end{enumerate}
The theory's dependency check confirms that the proof uses the
disjunction and witness properties and the halting gap, and avoids
\iga's consistency, G\"odel's second theorem at \iga, \textsc{ati} and
set-level \textsc{ati}.

The proof never inspects the antecedent's bounded quantifier: in
step~3 it enters only as the opaque left disjunct that \isn{ir\_disjE3}
discards.  So the same steps refute the sentence for any well-formed
antecedent in place of $\forall z \in y.\,f\,z$, the step of numeric
induction included; this generalization is a remark, argued and not
mechanized.

\paragraph{Technique.}  A sentence that is a disjunction fails at an
undecided universal by the disjunction and witness properties.  This
is exhibited here, and Appendix~\ref{sec:app-pg:wbiv} invokes it by name.

\subsection{The inductive-predicate locale}
\label{sec:app-pg:w}

A \emph{clause table} is a list of clauses $(k, p, h, \mathit{rs})$:
$k$ witnesses, a tag path $p$, a head term $h$ and a list
$\mathit{rs}$ of side conditions, in which the collection being
defined may occur.  A tag path wraps a term in nested pairs with
numeral tags, written $\mathrm{tag}_p(h)$.  The clause's formula is
\[
  \mathrm{wtCl}(k, p, h, \mathit{rs}) \;\ldef\; \exists w_1 \ldots
  w_k.\,\bigl(v_k = \mathrm{tag}_p(h) \land \textstyle\bigwedge
  \mathit{rs}\bigr)
\]
(\isn{wtCl}), the body is the disjunction of the clauses (\isn{wtPhi}),
and the collection $W$ is the least fixed point term \isn{trmGfix} of the
body (\isn{wtFix}).  The locale \isn{gcalc\_wtype} extends
\isn{gcalc} by a clause table whose body is positive in the recursive
variable, closed after abstraction, and well-formed, and whose heads
are codes (variables, numerals and pairs).
\isn{gcalc\_wtype\_ind} adds ground induction (\isn{gcalc\_gfix}).
Below, $h[\vec w, W, x]$ is the head with the witnesses, the
collection and the point substituted, and likewise for a side
condition.

\begin{thm}[\isn{wt\_intro}, \isn{wt\_inv\_node}, \isn{wt\_elim},
  \isn{wt\_omv\_eq\_lfp}, \isn{wt\_o\_phi}, \isn{wt\_o\_fix}; classical,
  with each conclusion a derivation in the calculus]
\label{thm:app-pg-wtype}
For every clause table:
\begin{enumerate}
\item \emph{Introduction}, in \isn{gcalc\_wtype}: if $(k, p, h,
  \mathit{rs})$ is a clause, $\vec w$ is a list of $k$ terms with
  $\Gamma \vdash w\,\jnat$ for each, $\Gamma \vdash x =
  \mathrm{tag}_p(h[\vec w, W, x])$, and $\Gamma \vdash r[\vec w, W,
  x]$ for each $r \in \mathit{rs}$, then $\Gamma \vdash W\cdot x$.
\item \emph{Inversion}, in \isn{gcalc\_wtype}: let $\Gamma$ be
  well-formed, $\Gamma \vdash W\cdot x$, $\Gamma \vdash x\,\jnat$, let
  $(k, p, h, \mathit{rs})$ be a clause whose tag path is apart from
  the path of every other clause, and let $\Gamma \vdash x =
  \mathrm{tag}_p(a)$ with $\Gamma \vdash a\,\jnat$.  Let $c$ be
  well-formed, and suppose that for every $\Delta \supseteq \Gamma$
  and every list $\vec w$ of $k$ numbers, $\Delta \vdash a = h[\vec w,
  W, x]$ and $\Delta \vdash r[\vec w, W, x]$ for all $r \in
  \mathit{rs}$ give $\Delta \vdash c$.  Then $\Gamma \vdash c$.
\item \emph{Elimination}, in \isn{gcalc\_wtype\_ind}: let $\Gamma$ and
  $c$ be well-formed, $\Gamma \vdash W\cdot x$ and $\Gamma \vdash
  x\,\jnat$.  Suppose the closure condition: for every clause, every
  $\Delta \supseteq \Gamma$, every $z$ with $\Delta \vdash z\,\jnat$
  and every list $\vec w$ of $k$ terms with $\Delta \vdash
  w\,\jnat$ for each, $\Delta \vdash z = \mathrm{tag}_p(h[\vec
  w, \lambda c, z])$ and $\Delta \vdash r[\vec w, \lambda c, z]$ for
  all $r \in \mathit{rs}$ give $\Delta \vdash c[z]$.  Then $\Gamma
  \vdash c[x]$.
\item $\{q \mid W\cdot\tofn q \text{ is true in } \Mw\}$ is the least
  fixed point of the clause operator (\isn{wt\_omv\_eq\_lfp}).
\item Kleene's $\Ord$ is an instance: its body is the body of a
  seven-clause table (\isn{wt\_o\_phi}: zero, successor, limit and
  four order clauses), whose fixed point term is $\Ord$'s
  (\isn{wt\_o\_fix}).  Inside \iga, \isn{wt\_o\_ind} is another name
  for \isn{o\_ind}.
\end{enumerate}
\end{thm}

This is \cref{thm:pg-wtype}.  The restatement adds the hypotheses of
inversion that the main text leaves implicit: the member and the
head's argument are derivably numbers.  Inversion and elimination are
stated with a closure condition over every extension $\Delta$ of the
context, a metatheoretic quantification rather than a single
hypothetical derivation at eigenvariables.

\paragraph{Proof.}
\begin{enumerate}
\item \emph{Introduction.}  Build the clause instance, inject it into
  the disjunction of clauses, and fold the fixed point
  (\isn{wt\_fold}, three head steps of \isn{trmGfix}).
\item \emph{Inversion} (\isn{wt\_inv\_node}), the worked case.
  Unfold $W\cdot x$ (\isn{wt\_unfold}) and split the member by
  \isn{wt\_cases}: the disjunction of clauses is split
  (\isn{wt\_disjL\_subf\_E}), the existentials are opened
  (\isn{wt\_exsN\_subf\_E}), and the conjunction is read
  (\isn{wt\_conjL\_subf\_D}).  This gives some clause $(k', p', h',
  \mathit{rs}')$ and witnesses with $x = \mathrm{tag}_{p'}(h'[\ldots])$.
  Combine with the hypothesis $x = \mathrm{tag}_p(a)$.
  \begin{itemize}
  \item If the clause is the given one, pair injectivity along the
    path (\isn{wt\_tag\_inj}) yields $a = h[\ldots]$, and the
    continuation applies.  Pair injectivity needs both sides to be
    numbers.  The head is one by \isn{wt\_code\_N}, and $a$ is one by
    hypothesis.
  \item Otherwise the two paths are apart, and \isn{wt\_tag\_clash}
    derives anything: at the first tag where the paths differ, a
    numeral inequality is violated.
  \end{itemize}
\item \emph{Elimination.}  Apply ground induction (\isn{gfix\_TI}) at
  the body, with the motive substituted in the recursive position.
  The induction step is \isn{wt\_split} at that predicate, followed by
  the closure condition.  No decidedness is used anywhere.
\item \emph{Kleene's $\Ord$.}  The seven clauses of $\Ord$'s body form
  a table literally (\isn{wt\_o\_phi}, by unfolding), so $\Ord$ is an
  instance, and its elimination is \isn{o\_ind}, the companion paper's
  induction along $\Ord$ (used in its appendix ``The $\Gamma_0$
  equivalence, the one-claim theorem, and the
  triangle'')~\cite{iga-paper}.
\item \emph{The omega reading.}  \isn{wt\_omv\_eq\_lfp} is
  \isn{gfix\_omv\_eq\_lfp} at the body.
\end{enumerate}

\paragraph{Technique.}  The generic inversion of a tagged clause by
tag-path apartness is exhibited here.  \isn{pw\_lim\_E}, in
Appendix~\ref{sec:app-pg:wbiv}, is its predecessor specific to $\Ord$.

\subsection{Bivalence for the inductive predicate and the halting gap}
\label{sec:app-pg:wbiv}

\paragraph{The limit code.}  For a point $x$, the primitive recursive
tree $\mathrm{pwH}(x)$ (\isn{pwH}) has the value
\[
  \mathrm{pwH}(x)(m, n) \;=\;
  \begin{cases}
    \langle 1, \mathrm{oFinN}\,n\rangle & \text{if the diagonal
    computation at } x \text{ has not halted by stage } n,\\
    \langle 3, 0\rangle & \text{otherwise}
  \end{cases}
\]
(\isn{pr2fi\_pwH}).  $\langle 1, \mathrm{oFinN}\,n\rangle$ is the
successor of the finite notation for $n$, the notation $n + 1$, and
$\langle 3, 0\rangle$ (\isn{pwBad}) has no shape of $\Ord$.  The
code $\mathrm{pwE}(x)$ (\isn{pwE}) is the step function of that tree
(\isn{prStepOf}), and $c(x) \ldef \langle 2, \quo{\mathrm{pwE}(x)}\rangle$
(\isn{pwc}) is the limit code with that step function.  Inside the
calculus, the limit code is also a term, $\mathrm{oLC}(\tofn{\quo{\mathrm{pwE}(x)}})$
(\isn{oLC}).  $\mathrm{oMem}$ is membership in $\Ord$.

\begin{thm}[\isn{pw\_mem\_I}, \isn{pw\_mem\_E},
  \isn{pw\_omv\_true\_iff}, \isn{pw\_omv\_false\_iff},
  \isn{pg\_oMem\_undecided\_gen}, \isn{pg\_O\_not\_cert\_gen},
  \isn{pg\_oMem\_witness\_status}, \isn{imb\_oMem\_biv},
  \isn{imb\_O\_cert}; classical, with the conclusions of clauses~1
  and~4 derivations in \rga and in the class rung]
\label{thm:app-pg-wbiv}
Membership in Kleene's $\Ord$ at the limit code behaves as follows.
\begin{enumerate}
\item In \rga, at a well-formed $\Gamma$: if $\Gamma \vdash
  \forall\mathrm{ofam}(x)$, then $\Gamma \vdash
  \mathrm{oMem}(\mathrm{oLC}(\tofn{\quo{\mathrm{pwE}(x)}}))$
  (\isn{pw\_mem\_I}), and conversely (\isn{pw\_mem\_E}).  The same
  holds at the numeral $\tofn{c(x)}$ (\isn{pw\_mem\_I\_num},
  \isn{pw\_mem\_E\_num}) and in hypothetical form (\isn{pw\_rule\_I},
  \isn{pw\_rule\_E}).
\item $\mathrm{oMem}(\tofn{c(x)})$ is true in $\Mw$ exactly when $x
  \notin \mathrm{diagK}$, and false exactly when $x \in
  \mathrm{diagK}$ (\isn{pw\_omv\_true\_iff}, \isn{pw\_omv\_false\_iff}).
\item In every calculus of \isn{gsem\_sound}: if $x \notin
  \mathrm{diagK}$ and $\snull \nvdash (\forall\mathrm{ofam}(x))\,\jbool$,
  then $\snull \nvdash \mathrm{oMem}(\tofn{c(x)})\,\jbool$
  (\isn{pg\_oMem\_undecided\_gen}), and the calculus does not certify
  the membership family $\lambda v.\,\mathrm{oMem}\,v$ of $\Ord$
  (\isn{pg\_O\_not\_cert\_gen}).  At \iga and at \rga such an $x$
  exists (\isn{pg\_oMem\_undecided}, \isn{pg\_rga\_oMem\_undecided}),
  and there $\mathrm{oMem}(\tofn{c(x)})$ is true in $\Mw$ and
  undecided at \iga (\isn{pg\_oMem\_witness\_status}).
\item In the class rung \isn{imb}: if $\Gamma \vdash c\,\jnat$, then
  $\Gamma \vdash \mathrm{oMem}(c)\,\jbool$ (\isn{imb\_oMem\_biv}), and
  \isn{imb} certifies the membership family (\isn{imb\_O\_cert}).
  \isn{imb} is sound for the closed-off model and consistent
  (\isn{imb\_closed\_off\_sound}, \isn{mubivD\_consistent}), and it is
  neither omega-sound nor proof-grounded
  (\isn{imb\_not\_omega\_sound}, \isn{imb\_not\_proof\_grounded}).
\end{enumerate}
\end{thm}

This is \cref{thm:pg-wbiv}.  The restatement separates the forms of
the two rules: at the limit-code term, at the numeral $c(x)$ and in
hypothetical form.

\paragraph{Proof.}
\begin{enumerate}
\item \emph{Introduction} (\isn{pw\_mem\_I}).  Apply
  \isn{o\_lim\_of\_tree} to the tree $\mathrm{pwH}(x)$.  It says that
  a limit code of an explicit tree is in $\Ord$ when every branch is
  in $\Ord$ and consecutive branches increase.  At an open branch $n$
  with $\Delta \vdash n\,\jnat$, the halting universal gives
  $\mathrm{sfiApp}\cdot\langle x, x\rangle\cdot n = 0$
  (\isn{pw\_ofam\_inst}).  So \isn{pw\_H\_run} evaluates the branch
  to the successor of the finite notation for $n$, which is in $\Ord$
  (\isn{o\_suc} at \isn{o\_fin\_open}); \isn{o\_mem\_transport}
  carries the membership across the evaluation.  The increase is the
  same evaluation at $n$ and $n + 1$, with \isn{lt\_suc} and the
  transports \isn{o\_lt\_transport2} and \isn{pw\_lt\_transport1}.
  The dependency check confirms that introduction uses neither
  \isn{o\_ind}, nor \isn{gfix\_TI}, nor \textsc{ati}, nor the class
  rule.
\item \emph{Elimination} (\isn{pw\_mem\_E}), the hardest cell.
  \begin{enumerate}
  \item \isn{pw\_lim\_E}.  From $\mathrm{oMem}(\mathrm{oLC}(e))$ at a
    number $e$, unfold $\Ord$ (\isn{o\_unfold}) and split over its
    seven clauses (\isn{rp\_disjL\_subf\_E}).  The zero and successor
    clauses clash with the limit head (\isn{pw\_head\_clash}: the outer
    tag $2$ is neither $0$ nor $1$).  The four order clauses clash
    with the membership tag (\isn{pw\_tag\_clash}).  In the limit
    clause, pair injectivity gives a code $w$ with $e = w$ and
    $\mathrm{oLim1}(w)$, which says that for every $j$ some $r$
    satisfies $\mathrm{oGr}(w, j, r) \land \mathrm{oMem}(r)$.
  \item Fix an open stage $j$.  From $\mathrm{oLim1}(w)$ obtain such an
    $r$ (\isn{rp\_exqE}).
  \item \isn{pw\_gr\_val}: the graph atom is functional.  The atom
    $\mathrm{oGr}(w, j, r)$, at $w = \tofn{\quo{\mathrm{prStepOf}\,F}}$,
    gives $r = \mathsf{cmp}\,F\cdot 0\cdot j$, the branch computed
    from the tree.  The atom reads the step function through a locked
    reader, $\mathrm{lockT}\cdot(\mathrm{dcmp}\cdot w)\cdot j\cdot s$,
    at a step count $s$.  \isn{pw\_lockK} proves, by number induction
    on $s$ with motive \emph{$\mathrm{lockK}(D, j, s) =
    \mathbf S(\mathsf{cmp}\,F\cdot 0\cdot j)$}, where $D$ is the
    decompiled step function (\isn{nat\_ind\_fresh}), that the locked
    reader of a constant nonzero step function is that constant at
    every open step count.  The base is \isn{lockK\_zero}.  The step
    is \isn{ir\_ifzR\_suc}: the conditional at a successor keeps the
    locked value.  Successor injectivity (\isn{ir\_suc\_eqE}) removes
    the $\mathbf S$.  This makes the atom functional at an open
    argument.
  \item Split on the halting test at $j$, a decided disjunction
    (\isn{ir\_zero\_or\_sucR}: every number is $0$ or a successor).
    At $0$ the goal $\mathrm{sfiApp}\cdot\langle x, x\rangle\cdot j
    = 0$ is the case hypothesis.  At a successor, \isn{pw\_H\_halt}
    evaluates the branch to $\langle 3, 0\rangle$, so $r =
    \mathrm{pwBad}$ and $\mathrm{oMem}(\mathrm{pwBad})$.  A code of
    no shape of $\Ord$ is refuted (\isn{o\_refute\_shape}, with
    \isn{pwBad\_shape}), and negation elimination (\isn{ir\_negE})
    closes the case.
  \item Universal introduction at $j$ (\isn{wpI\_all}) gives
    $\forall\mathrm{ofam}(x)$.
  \end{enumerate}
  The dependency check confirms that elimination uses
  \isn{pw\_lim\_E}, \isn{pw\_gr\_val}, \isn{o\_refute\_shape} and
  \isn{ir\_zero\_or\_sucR}, and neither \isn{o\_ind}, nor
  \isn{gfix\_TI}, nor \textsc{ati}, nor the class rule, nor \iga's
  soundness for its certificate semantics.
\item \emph{The omega reading.}  Truth: \rga's soundness for $\Mw$,
  applied to the hypothetical rules \isn{pw\_rule\_E} and
  \isn{pw\_rule\_I}, with \isn{omv\_ouniv\_iff} (the halting universal
  is true in $\Mw$ exactly off \isn{diagK}).  Falsity: at a halting
  $x$, some branch is $\langle 3, 0\rangle$, so the code is ill-shaped
  in the omega model $\Mw$ (\isn{ob\_val}, \isn{ob\_shape}), and
  \isn{o\_false\_iff} makes the membership false.
\item \emph{Undecided in every proof-grounded calculus}
  (\isn{pg\_oMem\_undecided\_gen}).  A certificate $\snull \vdash m
  \lor \neg m$ for the membership $m$ gives a side by the disjunction
  property.  An affirmation, cut with the embedded rule
  \isn{pw\_rule\_E} (\isn{gS.rga\_embed}), gives
  $\forall\mathrm{ofam}(x)$, hence its decidedness, against the
  hypothesis.  A denial is true in $\Mw$ by \isn{gs\_omega\_true}.
  But $m$ is true in $\Mw$ off \isn{diagK} (\isn{pw\_omv\_true\_iff}),
  and a term has at most one value (\isn{omv\_unique}).  The family is
  uncertified by \isn{pg\_cert\_not\_gap\_step} at the head step from
  $\mathrm{pwOFam}\cdot\tofn{c(x)}$ to $\mathrm{oMem}(\tofn{c(x)})$
  (\isn{pw\_OFam\_step}).  The instances at \iga and \rga take the
  point of \isn{gi\_halting\_undecided}.  This is the technique of
  Appendix~\ref{sec:app-pg:found}.
\item \emph{Decided at the class rung} (\isn{imb\_oMem\_biv}).  The
  class rule \isn{ir\_mubivD} (the locale \isn{gcalc\_mubivD}) makes
  membership in the least fixed point of a body decided at every
  number.  Its side conditions at $\Ord$'s body are positivity
  (\isn{posP\_oPhi}), genuine recursion (\isn{free1\_oPhi}),
  leaf-decidedness (\isn{dpos\_oPhi}: $\Ord$'s leaves have a value in
  $\Mw$ at every numeral environment, with \isn{dpos\_oGr} for the
  graph atom), closedness and well-formedness.  One application, with
  the argument a number, gives the decidedness.  \isn{imb\_O\_cert} is
  universal introduction plus \isn{ir\_bool\_conv} along the
  $\beta$-step.
\item \emph{The class rung's category.}  Soundness for the closed-off
  model and consistency come from the generic soundness theorem of an
  omega model (\isn{omega\_model.step\_M\_sound},
  \isn{step\_M\_consistent}) at the closed-off model
  (\isn{MC\_omega\_model}), from the companion paper on
  induction~\cite{iga-paper}.  For the failure of omega-soundness, take
  the order $\mathrm{stepD}$ in which the only predecessor of each
  number is its successor.  The class rule yields
  $\mathrm{AccBiv}$ at that order (\isn{imb\_accbiv}), so \isn{imb}
  derives $\neg\mathrm{Acc}(0) \lor \mathrm{Acc}(0)$
  (\isn{imb\_stepD\_lem}).  In $\Mw$, $\mathrm{Acc}(0)$ is not true
  (\isn{stepD\_not\_acc}) and never false
  (\isn{acc\_omv\_never\_false}), so the disjunction is not true
  (\isn{stepD\_lem\_not\_true}).  For the failure of
  proof-groundedness: a sound certificate semantics containing
  \isn{imb}'s steps would make that disjunction true in $\Mw$
  (\isn{gs\_omega\_true}).
\item \emph{W-elimination at $\Ord$} (\isn{pw\_W\_elim}) is
  \isn{o\_ind}.
\end{enumerate}

\paragraph{Techniques.}  Three techniques are exhibited here.  The
first proves a locked reader functional at an open argument by number
induction on the step count (\isn{pw\_lockK}).  The internal core of
Appendix~\ref{sec:app-pg:hc} avoids it by reading its enumeration at step~$0$.
The second is a decided split on ``$0$ or a successor'' at an open
stage, inside a universal introduction (step~2d).  The third shows a
rung neither omega-sound nor proof-grounded by deriving a
disjunction with no value in $\Mw$ (step~6).

\subsection{The internal transitive core}
\label{sec:app-pg:hc}

A code $x$ is read through the decompiler at step~$0$:
$D(x, n) \ldef \mathrm{dcmp}\cdot x\cdot n\cdot 0$ (\isn{hcD}).
Membership is $y \hcin x \ldef \exists n.\,D(x, n) = \mathbf S(\mathbf
S\,y)$ (\isn{hcMem}).  The body of the one clause is
\[
  \mathrm{hcB} \;\ldef\; \forall n.\,\bigl(D(x, n) = \mathbf S\,\mathbf
  0 \;\lor\; \exists m.\,(D(x, n) = \mathbf S(\mathbf S\,m) \land
  X\,m)\bigr)
\]
(\isn{hcBb}, \isn{hcB}), with $X$ the recursive variable.  The table
\isn{hcW} has the one clause $(0, [\,], v_0, [\mathrm{hcB}])$, and
$\HC$ is its fixed point (\isn{trmHC}).

\begin{thm}[\isn{hc\_trans}, \isn{hc\_empty}, \isn{hc\_empty\_sent},
  \isn{hc\_sing}, \isn{hc\_pair}, \isn{hc\_pair\_E}, \isn{hc\_ind},
  \isn{hc\_not\_self}, \isn{hc\_no\_desc}; classical, with each
  conclusion a derivation in the calculus]
\label{thm:app-pg-hc}
In \isn{gcalc}, at a well-formed $\Gamma$:
\begin{enumerate}
\item if $\Gamma \vdash \HC\cdot x$ and $\Gamma \vdash y \hcin x$, then
  $\Gamma \vdash \HC\cdot y$ (\isn{hc\_trans});
\item $\Gamma \vdash \HC\cdot\mathrm{hcEmpty}$ (\isn{hc\_empty}), and
  if $\Gamma \vdash y\,\jnat$, then $\Gamma \vdash \neg(y \hcin
  \mathrm{hcEmpty})$ (\isn{hc\_empty\_sent});
\item if $\Gamma \vdash \HC\cdot a$ and $\Gamma \vdash \HC\cdot b$,
  then $\Gamma \vdash \HC\cdot\mathrm{hcSing}\,a$ (\isn{hc\_sing})
  and $\Gamma \vdash \HC\cdot\mathrm{hcPair}\,a\,b$ (\isn{hc\_pair});
  if $\Gamma \vdash a\,\jnat$, $\Gamma \vdash b\,\jnat$ and $\Gamma
  \vdash y \hcin \mathrm{hcPair}\,a\,b$, then $\Gamma \vdash y = a
  \lor y = b$ (\isn{hc\_pair\_E}).
\end{enumerate}
In \isn{gcalc\_gfix}, at a well-formed $\Gamma$:
\begin{enumerate}\setcounter{enumi}{3}
\item \emph{$\in$-induction} (\isn{hc\_ind}): let $c$ be well-formed
  and $\Gamma \vdash \HC\cdot a$.  Suppose that for every $\Delta
  \supseteq \Gamma$ and every $z$ with $\Delta \vdash z\,\jnat$ and
  $\Delta \vdash \HC\cdot z$, if $\Delta' \vdash c[y]$ for every
  $\Delta' \supseteq \Delta$ and every $y$ with $\Delta' \vdash y
  \hcin z$, then $\Delta \vdash c[z]$.  Then $\Gamma \vdash c[a]$.
\item if $\Gamma \vdash \HC\cdot a$, then $\Gamma \vdash \neg(a \hcin
  a)$ (\isn{hc\_not\_self}); and
\item \emph{no descending sequence} (\isn{hc\_no\_desc}): if $f$ is
  closed and well-formed, $\Gamma \vdash \forall i.\,(f\cdot i)\,\jnat$,
  $\Gamma \vdash \HC\cdot(f\cdot 0)$ and $\Gamma \vdash \forall
  i.\,f\cdot(\mathbf S\,i) \hcin f\cdot i$, then $\Gamma \vdash q$ for
  every well-formed $q$.
\end{enumerate}
The instances at \iga and \rga carry the prefixes \isn{hc\_iga\_} and
\isn{hc\_rga\_}.  The statuses \isn{hc\_iga\_status} and
\isn{hc\_rga\_status} are instances of \cref{thm:app-pg-status}.
\end{thm}

This is \cref{thm:pg-hc}.  Clause~2 holds at every term the context
derives to be a number, not only at numerals.

\paragraph{Proof.}
\begin{enumerate}
\item \emph{Transitivity.}  Unfold $\HC\cdot x$ (\isn{hc\_unfold}).
  The branch at the $n$ that lists $y$ is not a skip, so it lists a
  member of $\HC$.  Successor injectivity identifies that member with
  $y$.
\item \emph{$\in$-induction} (\isn{hc\_ind}).  Apply \isn{wt\_elim}
  at the motive $\HC\cdot v_0 \land c$.  Its closure step rebuilds
  $\HC\cdot z$ (\isn{hc\_intro} with \isn{hc\_body\_map}) and supplies
  the induction hypothesis at every member (\isn{hc\_body\_member}).
\item \emph{No self-membership} (\isn{hc\_not\_self}), the worked
  case.  Apply \isn{hc\_ind} at $c = \neg(v_0 \hcin v_0)$.  At $z$,
  with the induction hypothesis at every member, prove $\forall
  n.\,\neg(D(z, n) = \mathbf S(\mathbf S\,z))$ by universal
  introduction (\isn{wpI\_all}).  At an open $n$, split the branch
  (\isn{hc\_branch\_E}).
  \begin{itemize}
  \item A skip refutes the equation, since $\mathbf S\,\mathbf 0$ is
    not $\mathbf S(\mathbf S\,z)$ (\isn{hc\_skip\_clash}, inside
    \isn{hc\_neq\_I}).
  \item A listed member $u$, under the hypothesis $D(z, n) = \mathbf
    S(\mathbf S\,z)$, gives $u = z$ (\isn{hc\_SS\_inj}).  Then $z \hcin
    z$ would hold, while the induction hypothesis at $u$ gives
    $\neg(u \hcin u)$, a contradiction.  \isn{hc\_neq\_I} refutes a
    decided equation from its own consequences.
  \end{itemize}
  Double negation turns $\forall n.\,\neg(\ldots)$ into $\neg(z \hcin
  z)$.  No implication is introduced at an undecided hypothesis.  This
  is the technique of Appendix~\ref{sec:app-kripke:conv}: a case split on a
  decided numeral equation at an open variable, then universal
  introduction.
\item \emph{No descending sequence.}  Apply \isn{hc\_ind} at the
  motive $\forall i.\,\neg(f\cdot i = v_0)$: the sequence never hits
  the code.  At $i = 0$, reflexivity refutes it.  The result is a
  rule because the premise $\forall i.\,f\cdot(\mathbf S\,i) \hcin
  f\cdot i$ is $\Pi_2$.
\item \emph{Constructors.}  Constant trees (\isn{hcConst},
  \isn{dcmp\_constCode}) give the empty set, with value $1$
  everywhere, and singletons, with value $a + 2$ everywhere.  Pairs
  come from \isn{prPairT}.
\end{enumerate}

\paragraph{The finite stage.}  In the context \isn{oga}, the
translation \isn{hcTr} is the inductive relation with
$\mathrm{hcTr}(\mathrm{fempty}, \mathrm{hcEmpty})$ and, from
$\mathrm{hcTr}(m, t)$ and $\mathrm{hcTr}(n, u)$,
$\mathrm{hcTr}(\mathrm{fpair}\,m\,n, \mathrm{hcPair}\,t\,u)$.  Its
three theorems, which are \cref{thm:pg-hc-tr}, read as follows.  If
$\mathrm{hcTr}(A, T)$, then $\snull \vdash_{\mathrm{RGA}} \HC\cdot T$
(\isn{hc\_tr\_HC}).  If moreover $m$ is a member of the core code $A$
(\isn{fmem}), then some $t$ has $\mathrm{hcTr}(m, t)$ and $\snull
\vdash_{\mathrm{RGA}} t \hcin T$ (\isn{hc\_tr\_mem}).  If $\snull
\vdash_{\mathrm{RGA}} y \hcin T$, then some $m$ and $t$ have $\mathrm{hcTr}(m,
t)$, $m$ a member of $A$, and $\snull \vdash_{\mathrm{RGA}} y = t$
(\isn{hc\_tr\_mem\_rev}).  All three are proved by rule induction on
$\mathrm{hcTr}$.  For \isn{hc\_tr\_mem}, \isn{fmem\_fpair\_iff} splits
the core member, and \isn{hc\_pair\_I1} and \isn{hc\_pair\_I2} close.
For \isn{hc\_tr\_mem\_rev}, the empty set is the worked case:
\isn{hc\_empty\_E} derives both $0 = 0$ and $\neg(0 = 0)$, against
\rga's consistency (\isn{rga\_consistent}).  At a pair,
\isn{hc\_pair\_E} gives a derivable disjunction, and \rga's
disjunction property (\isn{ir\_disj\_prop}) picks a side.  So the
reverse direction is classical in an essential way: it uses \rga's
consistency and disjunction property.  The open items the theory's
closing text lists are those of the paragraph after
\cref{thm:pg-hc-tr}.

\subsection{The data fragment}
\label{sec:app-pg:dfrag}

The types are a datatype \isn{dty} with the formers $N$
($\mathrm{DN}$), the identity type $I(N, s, t)$ ($\mathrm{DId}\,s\,t$),
the product over $N$ ($\mathrm{DPiN}\,B$), the product over an
identity domain ($\mathrm{DPiI}\,s\,t\,B$), binary products
($\mathrm{DSig}$) and sums ($\mathrm{DSum}$).  The relation
$\mathrm{dper}\,A\,x\,y$ (\isn{dper}) is an \rga formula, defined by
recursion on $A$.  $\mathrm{Val}(x, n)$ says that the machine code
$x$ evaluates to the machine numeral $\mathrm{num}\,n$.
\begin{align*}
  \mathrm{dper}\,\mathrm{DN}\,x\,y &\ldef \exists n.\,(\mathrm{Val}(x,
  n) \land \mathrm{Val}(y, n)),\\
  \mathrm{dper}\,(\mathrm{DId}\,s\,t)\,x\,y &\ldef s = t \land
  \mathrm{Val}(x, 0) \land \mathrm{Val}(y, 0),\\
  \mathrm{dper}\,(\mathrm{DPiN}\,B)\,x\,y &\ldef \forall
  n.\,\mathrm{dper}\,B\,(x\cdot\mathrm{num}\,n)\,(y\cdot\mathrm{num}\,n),\\
  \mathrm{dper}\,(\mathrm{DPiI}\,s\,t\,B)\,x\,y &\ldef (s = t) \limp
  \mathrm{dper}\,B\,(x\cdot\mathrm{num}\,0)\,(y\cdot\mathrm{num}\,0).
\end{align*}
$\mathrm{DSig}$ is read through the Church projections and
$\mathrm{DSum}$ through the evaluated tag.

\begin{thm}[The data fragment; \isn{dfd\_sound}, \isn{df\_pi\_I};
  classical, with each rule's instance a derivation in \rga]
\label{thm:pg-dfrag}
In \rga:
\begin{enumerate}
\item if $v_0\,\jnat, \uparrow\!\Gamma \vdash \mathrm{dper}\,B\,
  (\uparrow\!x\cdot\mathrm{num}\,v_0)\,(\uparrow\!y\cdot\mathrm{num}\,v_0)$,
  then $\Gamma \vdash \mathrm{dper}\,(\mathrm{DPiN}\,B)\,x\,y$
  (\isn{df\_pi\_I}); its instances include \isn{df\_pi\_suc},
  \isn{df\_pi\_K} and \isn{df\_pi\_refl};
\item at codes derivably numbers, every $\mathrm{dper}\,A$ is
  symmetric, transitive and closed under joinability (\isn{df\_sym},
  \isn{df\_trans}, \isn{df\_sat});
\item if $\Gamma \vdash s\,\jnat$, $\Gamma \vdash t\,\jnat$ and $(s =
  t), \Gamma \vdash \mathrm{dper}\,B\,(x\cdot\mathrm{num}\,0)\,
  (y\cdot\mathrm{num}\,0)$, then $\Gamma \vdash
  \mathrm{dper}\,(\mathrm{DPiI}\,s\,t\,B)\,x\,y$ (\isn{df\_piI\_I});
\item the locale \isn{dfrag} states the fragment's rules as seventeen
  assumptions on an entailment and a relation, the inductive judgment
  \isn{dfd} has sixteen rules, and every derivable judgment is sound:
  $\mathrm{dfd}(\Gamma, A, x, y)$ gives $\Gamma \models \mathrm{per}\,
  A\,x\,y$ (\isn{dfd\_sound}); the interpretation \isn{dfRGA}
  realizes \isn{dfrag} at \rga's entailment with $\mathrm{dper}$;
\item if $\snull \vdash \mathrm{dper}\,\mathrm{DN}\,c\,c$, then
  $\snull \vdash \mathrm{Val}(c, \tofn n)$ for some $n$
  (\isn{df\_canon\_N}); and
\item the strict application $\mathrm{dfSA}\,z\,a$ runs to
  $z\cdot\mathrm{num}\,n$ when $a$ runs to $\mathrm{num}\,n$
  (\isn{cm\_strict\_frame}).
\end{enumerate}
\end{thm}

The main text summarizes this theorem in \cref{sec:pg:fun}.  The
remaining names are those of the clauses: \isn{df\_sym},
\isn{df\_trans}, \isn{df\_sat}, \isn{df\_piI\_I}, \isn{df\_canon\_N}
and \isn{cm\_strict\_frame}.  Elimination at a non-canonical argument
runs through the strict application of clause~6, derived from the
machine's own recursion and successor frames rather than added as a
new instruction.  The recursor ($N$-elimination into a type family),
the finite types and the dependent sum are not among the mechanized
rules.

\paragraph{Proof.}
\begin{enumerate}
\item \emph{$\Pi$-introduction over $N$} (\isn{df\_pi\_I}) is \rga's
  universal introduction at an eigen-numeral (\isn{df\_allqI}).  No
  implication is introduced.
\item \emph{The relation laws}, by structural induction on the type.
  The $\mathrm{DN}$ case of transitivity is the worked case.  Open
  both value existentials (\isn{df\_perN\_E}).  The machine's value
  is functional at open codes (\isn{cm\_val\_fun}), which identifies
  the two values.  Re-close (\isn{df\_perN\_I}).  Closure under
  joinability (\isn{df\_sat}, joinability \isn{dfJn}) uses
  \isn{df\_jn\_val}.
\item \emph{Soundness} (\isn{dfd\_sound}), by rule induction on
  \isn{dfd}.  Each rule is closed by the corresponding locale
  assumption.  The interpretation at \rga discharges the seventeen
  assumptions by the theorems of the \isn{df\_} family.  The
  eliminations \isn{df\_pi\_Es} and \isn{df\_piI\_E} run through the
  strict application, which is derived from the machine's own
  recursion and successor frames (\isn{cm\_frame}).
\item \emph{Canonicity} is \rga's witness property, a classical fact
  (\isn{rga\_not\_all\_witness}), at the value existential.
\item \emph{The dependency check.}  Every rule and machine law avoids
  \textsc{ati}, \isn{gfix\_TI}, omega-soundness, \rga's soundness,
  \isn{rga\_not\_all\_witness} and \isn{rga\_consistent}.
  \isn{ir\_impI\_bool} occurs only under \isn{df\_piI\_I}.
  \isn{df\_canon\_N} reaches \isn{rga\_not\_all\_witness}, a live
  control.
\end{enumerate}

\subsection{The boundary}
\label{sec:app-pg:boundary}

In the context \isn{rga}, $\mathrm{dfPiApp}\,f\,x\,y\,P \ldef
\mathrm{Val}(f\cdot x, y) \limp P$ (\isn{dfPiApp}), a plain
definition and not a former of \isn{dty}.  Write $V$ for the value
atom $\mathrm{Val}(f\cdot x, y)$.

\begin{thm}[\isn{df\_dom\_app\_iff}; classical]
\label{thm:app-pg-boundary}
Let $f$, $x$ and $y$ be well-formed.  Then the following are
equivalent, at every context $\Gamma$ of \rga:
\begin{itemize}
\item for every well-formed $P$, if $V, \Gamma \vdash P$, then $\Gamma
  \vdash \mathrm{dfPiApp}\,f\,x\,y\,P$; and
\item $\Gamma \vdash V\,\jbool$.
\end{itemize}
\end{thm}

This is \cref{thm:pg-boundary}.  The restatement shows that the
quantifier ranges over every well-formed formula $P$, not over the
relations of codomain types.

\paragraph{Proof.}
\begin{enumerate}
\item \emph{From decidedness to introduction.}  Implication
  introduction at a decided antecedent (\isn{ir\_impI\_bool}) applies
  at every $P$.
\item \emph{From introduction to decidedness.}  Take $P$ to be $V$
  itself.  $V, \Gamma \vdash V$ holds by hypothesis (\isn{ir\_hyp}),
  so the assumed rule gives $\Gamma \vdash V \limp V$, which is $\neg V
  \lor V$.  That is $V$'s decidedness up to the order of the
  disjuncts (\isn{ir\_disjE1}, \isn{ir\_boolI}).
\end{enumerate}
Step~2 is where the restatement matters: $V$ is not the relation of
any type, so the converse for codomain types is not what the theorem
says.  The decidedness of $V$ at open $f$ and $x$ is the fragment's
open obligation, predicted false in \rga\ (confidence $0.95$).

\paragraph{Technique.}  The admissibility of implication introduction
at a hypothesis, for every conclusion, is exactly the hypothesis's
decidedness: the restricted deduction theorem of \cref{sec:pg}.  This is
exhibited here.  Appendix~\ref{sec:app-pg:xihi} is its
analog for a restricted universal.

\subsection{Restricted quantification over undecided domains}
\label{sec:app-pg:shadow}

The locale \isn{gcalc\_trbiv} adds to \isn{gcalc} the bivalence rule
of the truth term: if $\Gamma \vdash x\,\jnat$, then $\Gamma \vdash
(\Tr\cdot x)\,\jbool$.  For a domain term $X$, $\mathrm{shC}(X, x)$
(\isn{shC}) is the code of $X\cdot x$ at an open $x$, built from
$\quo X$ and the numeral code of $x$ (\isn{mkAppS}, \isn{trNumC}).  The
shadow is $\shad X(x) \ldef \mathrm{trV}(\mathrm{shC}(X, x), 1)$
(\isn{shA}), the truth term at the point $\mathrm{shPt}(X, x)$ with the
value true.  $\mathrm{shD}(X) = \shad X(v_0)$ (\isn{shD}), the
quantifier is $\forall x : \shad X.\,\varphi \ldef \forall
v.\,(\neg\mathrm{shD}(X) \lor \varphi)$ (\isn{shq}, the relativized
quantifier \isn{rq\_all}), and $\mathrm{shL}(X) \ldef \forall
v.\,\mathrm{shD}(X)\,\jbool$ (\isn{shL}).

\begin{thm}[Restricted quantification over undecided domains; \isn{sh\_L},
  \isn{MC\_shq\_iff}; classical, with each rule's conclusion a
  derivation in the calculus]
\label{thm:pg-shadow}
For every domain term $X$:
\begin{enumerate}
\item in \isn{gcalc\_trbiv}: $\Gamma \vdash x\,\jnat$ gives $\Gamma
  \vdash \shad X(x)\,\jbool$ (\isn{sh\_dec}), and $\Gamma \vdash
  \mathrm{shL}(X)$ (\isn{sh\_L});
\item in \isn{gcalc\_trbiv}:
  \begin{itemize}
  \item $\Xi$I (\isn{shq\_I}): $\mathrm{shD}(X), v_0\,\jnat,
    \uparrow\!\Gamma \vdash \varphi$ gives $\Gamma \vdash \forall x :
    \shad X.\,\varphi$;
  \item $\Xi$E (\isn{shq\_E}): $\Gamma \vdash \forall x : \shad
    X.\,\varphi$, $\Gamma \vdash a\,\jnat$ and $\Gamma \vdash \shad
    X(a)$ give $\Gamma \vdash \varphi[a]$;
  \item $\neg\Xi$I (\isn{shq\_notI}): $\Gamma \vdash a\,\jnat$,
    $\Gamma \vdash \shad X(a)$ and $\Gamma \vdash \neg\varphi[a]$ give
    $\Gamma \vdash \neg\forall x : \shad X.\,\varphi$;
  \item $\neg\Xi$E (\isn{shq\_notE}): $\Gamma \vdash \neg\forall x :
    \shad X.\,\varphi$ and $\mathrm{shD}(X), \neg\varphi, v_0\,\jnat,
    \uparrow\!\Gamma \vdash \uparrow\!c$ give $\Gamma \vdash c$;
  \end{itemize}
\item in the closed-off model: $\shad X(\tofn x)$ is true exactly when
  $X\cdot\tofn x$ is true in $\Mw$, and false exactly when it is not
  (\isn{MC\_shA\_iff}, \isn{MC\_shA\_false\_iff}); and $\forall x :
  \shad X.\,\varphi$ is true exactly when $\varphi[\tofn n]$ is true
  in the closed-off model at every $n$ with $X\cdot\tofn n$ true in $\Mw$ (\isn{MC\_shq\_iff});
  and
\item for $\mathrm{shHalt} \ldef \lambda p.\,\forall
  n.\,\mathrm{sfiApp}\cdot p\cdot n = 0$: \iga does not derive its
  decidedness (\isn{gi\_shHalt\_not\_Dec}), \isn{itb} derives
  $\mathrm{shL}(\mathrm{shHalt})$ (\isn{itb\_shHalt\_L}), and
  $\widehat{\mathrm{shHalt}}(\tofn{\langle x, x\rangle})$ is true in
  the closed-off model exactly when $x \notin \mathrm{diagK}$
  (\isn{MC\_shHalt\_iff}).
\end{enumerate}
\end{thm}

The main text summarizes this theorem in \cref{sec:pg:fun}.  The
remaining names are those of the clauses: \isn{sh\_dec},
\isn{shq\_I}, \isn{shq\_E}, \isn{shq\_notI}, \isn{shq\_notE},
\isn{MC\_shA\_iff}, \isn{MC\_shA\_false\_iff},
\isn{gi\_shHalt\_not\_Dec}, \isn{itb\_shHalt\_L} and
\isn{MC\_shHalt\_iff}.  No hypothesis on $X$ is needed: the code
$\quo X$ is a numeral whatever $X$ is.  Read as a function type, the
quantifier $\forall x : \shad X.\,\varphi$ is introduced at a fresh
point whose shadow is assumed ($\Xi$I), and eliminated at a point
whose shadow is affirmed ($\Xi$E).

\paragraph{Proof.}
\begin{enumerate}
\item \emph{Decidedness of the shadow} (\isn{sh\_dec}) is one
  application of the bivalence rule at the point $\mathrm{shPt}(X,
  x)$, which is a number by the code builders.
\item \emph{Czajka's four rules} are those of the material relativized
  quantifier of the illative theory (\isn{rq\_I}, \isn{rq\_E},
  \isn{rq\_notI}, \isn{rq\_notE}), with the domain's decidedness
  supplied at an eigen-number by \isn{sh\_dec\_eigen}.  So no
  decidedness of $X$ is used.
\item \emph{The closed-off reading.}  The closed-off model reads the
  truth atom at a numeral point through the closed-off pair: true on
  the least fixed point, false elsewhere (\isn{sh\_lfp\_MC},
  \isn{sh\_nlfp\_MC}).  At a value point, membership in the least
  fixed point is the value in the omega model $\Mw$ (\isn{tr\_lfp\_code},
  \isn{MC\_tr\_val\_iff}).  \isn{MC\_tr\_arg} moves the point term to
  its numeral value (\isn{omv\_shPt}).  \isn{MC\_shq\_iff} follows from
  \isn{MC\_shA\_iff} and the inversion of the model's universal.
\item \emph{The non-halting domain.}  Decidedness of
  $\mathrm{shHalt}\cdot\langle x, x\rangle$ would move along the head
  step to the halting universal at $x$ (\isn{sh\_bool\_convE}), which
  is undecided at the point of \isn{gi\_halting\_undecided}.
\end{enumerate}
The dependency check confirms that the rules avoid \textsc{ati}
(\isn{ir\_allTI}), \isn{omv\_MC}, \isn{MC\_omega\_model},
omega-soundness and \isn{itb\_closed\_off\_sound}.

\subsection{The decidedness rule is \textsc{ati}}
\label{sec:app-pg:xihi}

\begin{thm}[\isn{shq\_XiHI\_iff\_ATI}; classical]
\label{thm:app-pg-xihi}
In \isn{gcalc\_trbiv}, the following two admissibility statements are
equivalent:
\begin{itemize}
\item $\Xi$HI: for every $\Gamma$, $X$ and $\varphi$, if
  $\mathrm{shD}(X), v_0\,\jnat, \uparrow\!\Gamma \vdash \varphi\,\jbool$,
  then $\Gamma \vdash (\forall x : \shad X.\,\varphi)\,\jbool$; and
\item \textup{\textsc{ati}} in its open form: for every $\Gamma$ and $c$, if
  $v_0\,\jnat, \uparrow\!\Gamma \vdash c\,\jbool$, then $\Gamma \vdash
  (\forall\cdot\lambda c)\,\jbool$.
\end{itemize}
\end{thm}

This is \cref{thm:pg-xihi}.  Both sides are admissibility statements
of the one calculus, quantified over all its contexts.  Neither is the
closed rule \isn{ir\_allTI} of the locale \isn{gcalc\_ati}.  At
level~$1$ the instance is \isn{itb\_shq\_XiHI\_iff\_ATI}.

The direction from $\Xi$HI to \textsc{ati} uses the full domain
$\mathrm{ill\_dom\_N} \ldef \lambda v_0.\,v_0\,\jnat$, whose shadow is
derivable at every number (\isn{sh\_full}, in the context \isn{rga}):
$\Gamma \vdash x\,\jnat$ gives $\Gamma \vdash
\widehat{\mathrm{ill\_dom\_N}}(x)$.  Its proof uses \rga's rules
only.  The truth term affirms the coded equation $\quo{x = x}$, since
both sides evaluate to $x$ (\isn{tr\_eqT}, \isn{trV\_trNumC\_open}).
It passes through a coded $\lambda$-application (\isn{tv\_lamapp}).
The built code equals the code of $\mathrm{ill\_dom\_N}$ applied to
the numeral code (\isn{qC\_closed}, \isn{mkAppS\_cong},
\isn{trV\_code\_cong}).

\paragraph{Proof.}
\begin{enumerate}
\item \emph{The key lemma} (\isn{sh\_rq\_full\_dec}, in \isn{gcalc}).
  Let $s$ be derivable at every eigen-number, and let $\Gamma \vdash
  H\,\jbool$ for $H \ldef \forall v.\,(\neg s \lor c)$.  Then $\Gamma
  \vdash (\forall\cdot\lambda c)\,\jbool$.  Split the certificate of
  $H$.
  \begin{itemize}
  \item \emph{Case $H$.}  At an eigen-number, instantiate and take a
    $\beta$-step to $\neg s \lor c$.  The left disjunct contradicts
    the derivable $s$, so $c$.  Universal introduction gives
    $\forall\cdot\lambda c$, the left disjunct of the certificate.
  \item \emph{Case $\neg H$.}  Under an eigen-number with the
    hypothesis $\neg(\neg s \lor c)$, extract $\neg c$
    (\isn{ir\_disjE3}).  So $\neg\forall\cdot\lambda c$ at that witness
    (\isn{ir\_not\_allI}).  The elimination of a refuted universal
    (\isn{ir\_not\_allE}) on $\neg H$ discharges the witness and gives
    $\neg\forall\cdot\lambda c$, the right disjunct.
  \end{itemize}
  No \textsc{ati} is used: the decidedness of the plain universal is
  read off the given decidedness of the relativized one.
  \isn{sh\_full\_dec} is this lemma at the full domain, with
  \isn{sh\_full\_eigen}: $\Gamma \vdash (\forall x :
  \widehat{\mathrm{ill\_dom\_N}}.\,c)\,\jbool$ gives $\Gamma \vdash
  (\forall\cdot\lambda c)\,\jbool$.
\item \emph{From $\Xi$HI to \textup{\textsc{ati}}.}  Let $v_0\,\jnat,
  \uparrow\!\Gamma \vdash c\,\jbool$.  Weaken by the shadow hypothesis
  of the full domain: $\mathrm{shD}(\mathrm{ill\_dom\_N}), v_0\,\jnat,
  \uparrow\!\Gamma \vdash c\,\jbool$.  $\Xi$HI gives $\Gamma \vdash
  (\forall x : \widehat{\mathrm{ill\_dom\_N}}.\,c)\,\jbool$, and
  \isn{sh\_full\_dec} gives $\Gamma \vdash
  (\forall\cdot\lambda c)\,\jbool$.
\item \emph{From \textup{\textsc{ati}} to $\Xi$HI.}  Let $\mathrm{shD}(X),
  v_0\,\jnat, \uparrow\!\Gamma \vdash \varphi\,\jbool$.  The shadow is
  decided at the eigen-number (\isn{sh\_dec\_eigen}).  From the
  decidedness of $a$, and of $b$ under $a$, \isn{rq\_or\_dec\_neg}
  derives the decidedness of $\neg a \lor b$.  So $v_0\,\jnat,
  \uparrow\!\Gamma \vdash (\neg\mathrm{shD}(X) \lor \varphi)\,\jbool$.
  \textsc{ati} in its open form gives $\Gamma \vdash
  (\forall\cdot\lambda(\neg\mathrm{shD}(X) \lor \varphi))\,\jbool$,
  which is $(\forall x : \shad X.\,\varphi)\,\jbool$ by definition.
\end{enumerate}
The dependency check confirms that \isn{shq\_XiHI\_iff\_ATI} avoids
\isn{ir\_allTI}.  With \textsc{ati} added (the locale
\isn{gcalc\_trbiv\_ati}), the shadow quantifier over a decided body is
decided (\isn{shq\_B\_ati}), by \isn{rq\_B}: \isn{rq\_or\_dec\_neg}
followed by the open form \isn{ir\_allTI\_open}, a live control.

\paragraph{Technique.}  A rule's strength is read off the full domain.
The shadow of the full domain is derivable at every point, so the
relativized quantifier over it coincides with the plain one.  This is
exhibited here.  The reason the closing-off cannot supply $\Xi$HI on
its own is that the negative half of a universal needs a witness,
and no fact about the truth term at an atom supplies one.

\subsection{Level-\texorpdfstring{$0$}{0} propositions and \texorpdfstring{$\mathrm{AccBiv}$}{AccBiv}}
\label{sec:app-pg:univ}

The domain of level-$0$ propositions is $\mathrm{shProp}
\ldef \lambda v.\,(\mathrm{trV}(v, 1) \lor \mathrm{trV}(v, 0))$
(\isn{shProp}).  Its shadow at level~$1$ is true in the closed-off
model at the code of $t$ exactly when $t$ is true or false in $\Mw$
(\isn{MC\_shProp\_iff}).  At the Liar's code it is false
(\isn{MC\_shProp\_liar}), by the reasoning of \isn{liar\_valueless}
(\cref{thm:app-liar-rows}).  Both are unfoldings of
\isn{MC\_shA\_iff}.  Nothing beyond these two facts is mechanized for
$\mathrm{shProp}$: neither a decoding of its members into types nor
its closure under the connectives, natively or in the closed-off
model.

The remark on $\mathrm{AccBiv}$ in \cref{sec:pg:picture} combines
mechanized facts by an argument.  \isn{gs\_acc\_total} holds in
\isn{gsem\_sound} under three hypotheses: the calculus has the rule
$\mathrm{AccBiv}_R$ (\isn{gcalc\_accbiv}), $R$ is closed and
well-formed, and the calculus is omega-sound at closed sentences,
which \isn{gs\_omega\_true} supplies.  With
\isn{acc\_omv\_never\_false}, \isn{giv\_WF\_gamma0} and
\isn{gi\_not\_WF\_gamma0} it gives the remark.  The companion paper
states \isn{gs\_acc\_total}~\cite{iga-paper} in its appendix ``The
ordinal: stage-indexed soundness''.

\end{document}